\documentclass[11pt,reqno,a4paper]{amsart}

\usepackage[T1]{fontenc}
\usepackage[utf8]{inputenc}
\usepackage{lmodern}
\usepackage{microtype}
\usepackage{geometry}
\usepackage{amsmath,amssymb,amsthm,mathtools,mathrsfs,bm}
\usepackage{enumitem}
\usepackage{booktabs,array,tabularx}
\usepackage{aliascnt}
\usepackage[numbers,sort&compress]{natbib}
\usepackage[colorlinks=true,linkcolor=blue,citecolor=blue,urlcolor=blue]{hyperref}
\usepackage[nameinlink,noabbrev]{cleveref}

\allowdisplaybreaks
\setlist[itemize]{topsep=4pt,itemsep=2pt,parsep=1pt}
\setlist[enumerate]{topsep=4pt,itemsep=2pt,parsep=1pt}

\numberwithin{equation}{section}
\newtheorem{theorem}{Theorem}[section]
\newaliascnt{proposition}{theorem}
\newtheorem{proposition}[proposition]{Proposition}
\aliascntresetthe{proposition}
\newaliascnt{lemma}{theorem}
\newtheorem{lemma}[lemma]{Lemma}
\aliascntresetthe{lemma}
\newaliascnt{corollary}{theorem}
\newtheorem{corollary}[corollary]{Corollary}
\aliascntresetthe{corollary}
\theoremstyle{definition}

\newaliascnt{definition}{theorem}

\aliascntresetthe{definition}
\theoremstyle{remark}
\newaliascnt{remark}{theorem}
\newtheorem{remark}[remark]{Remark}
\aliascntresetthe{remark}

\crefname{theorem}{theorem}{theorems}
\Crefname{theorem}{Theorem}{Theorems}
\crefname{proposition}{proposition}{propositions}
\Crefname{proposition}{Proposition}{Propositions}
\crefname{lemma}{lemma}{lemmas}
\Crefname{lemma}{Lemma}{Lemmas}
\crefname{corollary}{corollary}{corollaries}
\Crefname{corollary}{Corollary}{Corollaries}
\crefname{definition}{definition}{definitions}
\Crefname{definition}{Definition}{Definitions}
\crefname{remark}{remark}{remarks}
\Crefname{remark}{Remark}{Remarks}
\Crefname{assumption}{Assumption}{Assumptions}

\newcommand{\supp}{\operatorname{supp}}

\title[Strange attractors in 2D Navier--Stokes equations]{Strange attractors in 2D stochastic Navier--Stokes equations. Part II: positivity of the top Lyapunov exponent}

\author{Zeng Lian}
\address{School of Mathematics, Sichuan University, Chengdu, Sichuan 610016, P.~R.~China}
\email{lianzeng@scu.edu.cn}

\author{Rongchang Liu}
\address{School of Mathematics, Sichuan University, Chengdu, Sichuan 610064, P.~R.~China}
\email{rcliu@scu.edu.cn}

\author{Kening Lu}
\address{School of Mathematics, Sichuan University, Chengdu, Sichuan 610064, P.~R.~China}
\email{keninglu@scu.edu.cn}

\author{Jianhua Zhang}
\address{School of Mathematical Sciences, Chengdu University of Technology, Chengdu, 610059, China}
\email{leapfrog@cdut.edu.cn}



\thanks{This work was supported by the Fundamental Research Funds for the Central Universities and the National Natural Science Foundation of China (Grant Nos.~12090010, 12090013, 12526207).}

\begin{document}
\begin{abstract}
In Part I we proved that, for a class of stochastic two-dimensional Navier--Stokes equations, positivity of the top Lyapunov exponent implies the SRB property and Pesin's entropy formula. In this paper we establish positivity through an infinite-dimensional realization of the mechanism of \emph{shear-induced chaos}. This gives examples of fluid flows with random SRB measures and positive metric entropy.

More precisely, for every viscosity we construct families of steady forces for which these conclusions hold under arbitrarily weak noise in three Fourier modes. The key is to construct Hopf equilibria with arbitrarily large ratios of cubic twist to radial damping. By controlling the concentration of the state near the equilibrium and of the tangent direction near the center subspace, we show that the top Lyapunov exponent satisfies 
$\lambda_{\rm top}(\sigma)=\sigma\Lambda_*+o(\sigma)$, 
where $\sigma$ is the noise amplitude and $\Lambda_*$ is the top Lyapunov exponent of a planar stochastic Hopf normal form obtained by averaging over the fast rotation. A sufficiently large ratio of cubic twist to radial damping ensures
that $\Lambda_*>0$.

\end{abstract}
\maketitle

\begingroup
\vspace{-\baselineskip}
\tableofcontents
\par\removelastskip\allowbreak
\endgroup

\section{Introduction}

In his work on turbulence, Kolmogorov~\cite{Kolmogorov04,Sinai89}
emphasized that the motion of a fluid can be highly irregular
while its long-time statistics are largely independent of the
initial state. He proposed to study such statistically steady
regimes through the invariant measures of the Navier--Stokes
equations. A central problem in this approach is to identify,
among the many invariant measures these equations may admit,
those that describe the statistics of typical fluid motions.

Ruelle and Takens~\cite{RT71} later proposed the formation of strange
attractors as a mechanism for the onset of turbulence.
In Ruelle's program~\cite{Ruelle78,ER85}, the measures of physical
interest are the Sinai--Ruelle--Bowen (SRB) measures on these
attractors. An SRB measure may be singular in phase space, yet
its conditional measures on unstable manifolds are absolutely
continuous with respect to the induced volume~\cite{YoungICM}.
This property links the expansion of volume along unstable
manifolds to the production of information~\cite{LS82,LY85}.
For an ergodic SRB measure in the classical finite-dimensional
setting, Pesin's entropy formula~\cite{Pesin77} equates the
metric entropy with the sum of the positive Lyapunov exponents,
counted with multiplicity.

In Part~I~\cite[Theorem~A and Section~5.1]{PartI} we studied the
two-dimensional stochastic Navier--Stokes equations with smooth
steady forcing and saturating finite-rank Brownian noise.
We proved that positivity of the top Eulerian Lyapunov exponent
implies that almost every sample measure is SRB. Pesin's entropy
formula relative to the noise then follows from the corresponding
results for random dynamical systems~\cite{LiShu13,LuoZhao24}.
This entropy measures the rate at which the fluid itself produces
information~\cite[Section~4, (6)]{Ruelle84}.

In Part~II we show how arbitrarily weak noise can produce a positive
top Lyapunov exponent through shear near a locally attracting
equilibrium. We consider the vorticity equation
\begin{align}\label{intro:ns}
 \mathrm dw_t+\bigl((\mathcal K w_t)\cdot\nabla w_t
                   -\nu\Delta w_t\bigr)\,\mathrm dt
 = f_*\,\mathrm dt+\sigma Q\,\mathrm dW_t
\end{align}
on the rectangular torus $\mathbb T_\alpha^2
=\bigl(\mathbb R/(2\pi/\alpha)\mathbb Z\bigr)
\times\bigl(\mathbb R/2\pi\mathbb Z\bigr)$. Here $\mathcal K w_t$ is the velocity
field, $\nu>0$ is the viscosity, $f_*$ is a steady force and $W$
is a standard Brownian motion in $\mathbb R^6$ with law $\mathbb P$.
Our phase space $H$ consists of the mean-zero $L^2$ vorticities.
The operator $Q$ forces both phases of the Fourier modes $(1,0)$,
$(m,0)$ and $(m,1)$, and $\sigma>0$ is the overall noise amplitude.
The admissible choices of $m$ and the relative amplitudes are
independent of $\nu$ (see Theorem~\ref{main:positivity}).

\medskip
\noindent\textbf{Main Theorem.}
\emph{For every sufficiently small $\alpha>0$ and every viscosity
$\nu>0$, there is a real-analytic family of steady trigonometric
polynomial forces for which equation~\eqref{intro:ns} admits a unique
stationary law $\mu_\sigma$ with full support in $H$ for every
admissible $Q$ and every $\sigma>0$. Furthermore, for each fixed pair $(f_*,Q)$,
the top Eulerian Lyapunov exponent exists $\mu_\sigma\otimes\mathbb P$-almost
surely, is deterministic and satisfies}
\begin{align*}
 \lambda_{\rm top}(\sigma)=\sigma\Lambda_*+o(\sigma)
 \qquad\text{as }\sigma\downarrow0,\qquad \Lambda_*>0 .
\end{align*}
Thus, by Part~I, for all sufficiently small $\sigma>0$, almost every
sample measure is SRB and the stationary skew product satisfies
Pesin's entropy formula with strictly positive metric entropy.

The top Eulerian Lyapunov exponent $\lambda_{\rm top}(\sigma)$
measures the maximal exponential growth rate of infinitesimal
errors in the initial vorticity along typical stationary trajectories
with the noise held fixed (see~\cite{Ruelle82,Ruelle84}).
The growth of initial errors is central to the study of predictability
in turbulence~\cite{Lorenz69,LeithKraichnan72,Ruelle79}. In
two-dimensional simulations, Boffetta and Musacchio~\cite{BM01}
observed exponential error growth at short times under a common
random force. Clark, Tarra and Berera~\cite{CTB20} also studied the
scaling of the maximal Lyapunov exponent and the Kolmogorov--Sinai
entropy.

Bedrossian and Punshon-Smith~\cite{BP}
proved positivity at small viscosity for each sufficiently high
stochastic Galerkin truncation. For other Galerkin systems, Hairer
and Stacy~\cite[Remark~3.2]{HS26} obtained small-viscosity
asymptotics for the transverse exponent of an unstable invariant
measure. Our result concerns typical trajectories of the unique
stationary law of the full equation at fixed viscosity.

We also mention that the positive Lagrangian exponent in~\cite{BBPS,CR26,NZZ24,CZ26}
measures the separation of particles in a given velocity field. Such separation also plays a role in Batchelor's law for passive scalars~\cite{BBPS22}. 
The Eulerian exponent instead measures the growth of perturbations of the
field itself. For related linear equations and projective processes,
see~\cite{HPRY24,LLL26,PR26,LLL}.

We now describe the challenges of realizing shear-induced chaos in the Navier--Stokes equations.  
Near a Hopf bifurcation, oscillations of different amplitudes may
have different angular velocities. This shear turns a radial
displacement into a separation in phase. As noise changes the
phase, a tangential perturbation can acquire a radial component
on which the shear acts again~\cite{LY08}. Lu, Wang and
Young~\cite{LWY} used shear to construct strange attractors for
periodically forced parabolic equations, including the Brusselator. For the planar stochastic
Hopf normal form, Baxendale~\cite[Corollary~3.2]{Baxendale} proved
positivity at criticality when the ratio of cubic twist to radial
damping is sufficiently large. See also~\cite{ChemnitzEngel}.
For a stochastic Euler triad, Kalgi and Punshon-Smith~\cite{KP26}
derived a positive leading term from shear along periodic orbits
as damping and noise both tend to zero.

Our task is to produce strong shear in the Navier--Stokes equations
and to show that it determines the long-time growth rate of the full equation.
Note that amplitude equations have been used to approximate finite-time
Lyapunov exponents near bifurcations of stochastic PDEs~\cite{BN23},
including for stationary initial data~\cite[Theorem~5.9]{BB26}, while here time tends to infinity at fixed noise amplitude.
Write $U(t,0)=D_{w_0}w_t$ for the linearized solution operator.
Along almost every stationary trajectory, the Furstenberg--Khasminskii
formula~\eqref{eq:operator-time-average-growth} gives
\begin{align*}
 \lambda_{\rm top}(\sigma)
 &=\lim_{t\to\infty}\frac1t\log\|U(t,0)\|_{\mathcal L(H)}
 =\int_{H\times\mathsf P(H)}\mathbf G(w,p)\,
       \mathrm d\widehat\mu_\sigma(w,[p]),\\
 \text{ where }\mathbf G(w,p)&=-\nu\|\nabla p\|_{L^2}^2
                 -\langle p,(\mathcal K p)\cdot\nabla w\rangle .
\end{align*}
Here $\widehat\mu_\sigma$ is the unique joint stationary law of the
state $w$ and the tangent direction $[p]$, with $p$ a unit vector
spanning $[p]$. We justify this formula in
Section~\ref{sec:local-growth} using~\cite{LLL26,LLL}.
We must therefore compute the stationary mean of the instantaneous
logarithmic growth rate $\mathbf G$ to within $o(\sigma)$.

\medskip
\noindent\emph{Producing strong shear.}
The cubic twist and the radial damping arise from the same
quadratic transport term. To increase their ratio while retaining
attraction, we start in Section~\ref{sec:hopf-construction} with a
shear flow with zero linear frequency and nonzero cubic twist.
A perturbation of horizontal index $2$ couples the critical modes
of indices $1$ and $-1$. The resulting linear part is
$iA_\varepsilon z+B_\varepsilon\bar z$, where
$B_\varepsilon/A_\varepsilon$ tends to a prescribed $\rho\in(0,1)$
as $\varepsilon\downarrow0$. In coordinates in which the linear
flow is a rotation, we find in \eqref{dt:twist} that the twist
ratio is amplified to leading order by the factor
\begin{align*}
 \frac{2+\rho^2}{2\sqrt{1-\rho^2}}\longrightarrow\infty
 \qquad\text{as }\rho\uparrow1 .
\end{align*}
Although the Hopf frequency tends to zero with $\varepsilon$, for
fixed $\rho$ a Lyapunov function constructed before the cubic normal
form transformation gives a neighborhood of attraction of uniform
size about each equilibrium $w_*$ (see Theorem~\ref{dt:realization}).

\medskip
\noindent\emph{Concentration of the state.}
Local attraction alone gives no estimate of how much time the
fluid spends near $w_*$. We force both phases of $(1,0)$, $(m,0)$
and $(m,1)$ for $m$ sufficiently large. The first two directions
project onto a basis of the center plane. The other four generate
through quadratic interactions the vertical modes needed to steer
the fluid back to the attracting neighborhood~\cite{AS06,GHM18}.
Increasing their relative amplitude lowers the cost of return but
may also facilitate exit. At the reference shear we construct a
transverse Lyapunov function constant along all four directions
in Proposition~\ref{co:structure}. This allows us to keep the cost
of return strictly below that of exit at nearby Hopf equilibria.
Thus the stationary mass outside any fixed neighborhood of $w_*$
is exponentially small as shown in Section~\ref{sec:selection-covariance}.
Near $w_*$ we combine quartic dissipation in the center variables
with viscous dissipation in the stable directions. The stationary
mass outside the $H^4$ ball of radius $d\sigma^{1/4}$ about $w_*$
is then at most $Ce^{-c/\sigma}$ as in Proposition~\ref{prop:stationary-concentration}.

\medskip
\noindent\emph{Concentration of the tangent direction.}
An initial tangent vector may lie entirely in the stable subspace,
and the noise acts only on the state. Adapting the quantitative
H\"ormander argument of Lin, Liu and Lu~\cite[Section~4.2]{LLLPE},
we use a stochastic Taylor expansion and Lie bracket estimates
to bound from below the trace of the Malliavin covariance of
the terminal center component~\eqref{eq:noise-response}.

To estimate the center component itself, we rotate the Brownian
increments against an independent copy. This preserves their law
and yields a conditionally Gaussian first variation with precisely
this covariance. A Gaussian small-ball estimate then gives a lower
bound sufficient to overcome the exponentially decaying error
in \eqref{eq:cone-excess}. Together with the frequency estimate
of~\cite{LLL}, this yields entrance into the center cone within
$O(\log^2(1/\sigma))$ time with probability bounded away from zero,
uniformly in the initial tangent direction for states in the
shrinking ball above
(Theorem~\ref{thm:finite-palette-center-preparation}).
Since exit from the cone requires the state to leave a fixed
neighborhood of $w_*$, the balance of entrance and exit
probabilities in stationarity implies that the stationary mass
outside the cone is exponentially small
(Proposition~\ref{prop:stationary-concentration}).

\medskip
\noindent\emph{Averaging the stationary growth rate.}
Inside the cone, the long-time growth of the tangent vector
is determined by its center component. On the slow time scale
$s=\sigma t$, the center state and tangent direction undergo
a common fast rotation. Combining this rotation with the
exponential stability of the complementary dynamics, we control
the coupling with the stable modes. Averaging over the fast
rotation then yields
$\lambda_{\rm top}(\sigma)=\sigma\Lambda_*+o(\sigma)$,
where $\Lambda_*>0$ is the top Lyapunov exponent of the planar
stochastic Hopf normal form~\eqref{growth:limiting-hopf}.

\section{Setting and main result}\label{sec:framework}
In this section we introduce the functional setting and state
our main result.

\subsection{Functional setting}\label{sec:ns-setting}
For $\alpha>0$, we consider the stochastic Navier--Stokes
equation on the rectangular torus $\mathbb T_\alpha^2$
equipped with the normalized Lebesgue measure $m_\alpha$,
\begin{align*}
 \mathbb T_\alpha^2
 =\bigl(\mathbb R/(2\pi/\alpha)\mathbb Z\bigr)
       \times\bigl(\mathbb R/2\pi\mathbb Z\bigr),\qquad
 \mathrm dm_\alpha=\frac{\alpha}{4\pi^2}\,\mathrm dx\,\mathrm dy .
\end{align*}
We use the real mean-zero vorticity space
$H=L^2_0(\mathbb T_\alpha^2;\mathbb R)$ with the inner product
induced by $\mathrm dm_\alpha$. Write $H^s_0$ for the corresponding
mean-zero Sobolev space. Set $V=H^1_0$ with norm
$\|w\|_V=\|\nabla w\|_{L^2}$ and denote its dual relative to $H$
by $V'$. On $H$, the operator $-\Delta$ has domain $H^2_0$ and
first eigenvalue $\lambda_1=\min\{1,\alpha^2\}$.
For $\boldsymbol{k}=(k_1,k_2)\in\mathbb Z^2\setminus\{0\}$, write
\begin{align*}
 e_{\boldsymbol{k}}(x,y)=\mathrm{e}^{\mathrm{i}(\alpha k_1x+k_2y)},\qquad
 \boldsymbol{\xi}_{\boldsymbol{k}}=(\alpha k_1,k_2).
\end{align*}
Then $-\Delta e_{\boldsymbol{k}}=|\boldsymbol{\xi}_{\boldsymbol{k}}|^2 e_{\boldsymbol{k}}$.
The corresponding real Fourier modes are
\begin{align}\label{eq:real-mode-pair}
 e_{\boldsymbol{k}}^c(x,y)=\sqrt2\cos(\alpha k_1x+k_2y),\qquad
 e_{\boldsymbol{k}}^s(x,y)=\sqrt2\sin(\alpha k_1x+k_2y).
\end{align}
Taking one index from each pair $\{\boldsymbol k,-\boldsymbol k\}$,
say the one with $k_1>0$ or $(k_1=0,\ k_2>0)$, we obtain a real
orthonormal basis of $H$.
We write $|\nabla|=(-\Delta)^{1/2}$ for the Fourier multiplier
with symbol $|\boldsymbol\xi_{\boldsymbol k}|$ and $\Pi_M$ for
the projection onto the modes with $0<|\boldsymbol\xi_{\boldsymbol k}|\le M$.
On complexified spaces the inner product is linear in the first variable.

\medskip
\noindent\emph{The Navier--Stokes equation and its linearization.}
With the convention $w=\partial_y u_1-\partial_x u_2$, the mean-zero
divergence-free velocity is $u=\mathcal K w$, where
$\mathcal K=(-\partial_y,\partial_x)(-\Delta)^{-1}$. Define
\begin{align}\label{eq:symmetrized-bilinear}
 \mathscr B(v,w)
 =-\tfrac12\bigl((\mathcal K v)\cdot\nabla w+
                  (\mathcal K w)\cdot\nabla v\bigr).
\end{align}
We write \eqref{intro:ns} as
\begin{align}\label{eq:proposed-ns}
 \mathrm dw_t
 =\bigl(\nu\Delta w_t+\mathscr B(w_t,w_t)+f_*\bigr)\,\mathrm dt
       +\sigma Q\,\mathrm dW_t,\qquad w(0)=w_0\in H ,
\end{align}
where $\nu>0$ is the viscosity, $\sigma>0$ is the noise amplitude
and $W$ is a standard Brownian motion in $\mathbb R^d$ with law
$\mathbb P$. The steady force $f_*$ and the columns of $Q:\mathbb R^d\to H$
are real trigonometric polynomials.

For each $w_0\in H$, equation~\eqref{eq:proposed-ns} has a unique
global solution in $C([0,T];H)\cap L^2(0,T;V)$ for every $T>0$
(see, e.g.,~\cite{KS12}).
Let $\varphi_t^\sigma(\omega,w_0)$ be the solution map. Its
Fr\'echet derivative $U(t,0)=D_{w_0}\varphi_t^\sigma(\omega,w_0)$
is given by the evolution operator $U(t,s)$ of the tangent equation
\begin{align}\label{eq:tangent}
 \frac{\mathrm d v_t}{\mathrm dt}
 =\nu\Delta v_t+2\mathscr B(w_t,v_t),\qquad v_t=U(t,s)v_s .
\end{align}
For $t>s$, $U(t,s)$ is compact by parabolic smoothing and injective
by backward uniqueness. 

\medskip
\noindent\emph{The top Lyapunov exponent and the projective process.}
Let $\mu_\sigma$ be an ergodic stationary probability measure of the Markov process associated with 
\eqref{eq:proposed-ns}. The top Lyapunov exponent is defined by
\begin{align}\label{eq:top-exponent}
 \lambda_{\rm top}(\sigma)
 :=\lim_{t\to\infty}\frac1t
 \log\|D_{w_0}\varphi_t^\sigma(\omega,w_0)\|_{\mathcal L(H)}
 =\lim_{t\to\infty}\frac1t\log\|U(t,0)\|_{\mathcal L(H)}
\end{align}
whenever the limit exists $\mu_\sigma\otimes\mathbb P$-almost surely.

Let $\mathsf P(H)$ be the real projective space and $[p]$ the line
spanned by $p\ne0$. For $v_0\ne0$, injectivity of $U(t,0)$ allows us
to define
\begin{align*}
 v_t=U(t,0)v_0,\qquad p_t=\frac{v_t}{\|v_t\|_H},\qquad t\ge0.
\end{align*}
By linearity, $[p_t]$ depends on $v_0$ only through $[v_0]$.
We call $(w_t,[p_t])$ the projective process on $H\times\mathsf P(H)$.
For $w,p\in V$ with $\|p\|_H=1$, set
\begin{align}\label{eq:g-vorticity}
 \mathbf G(w,p)=-\nu\|\nabla p\|_{L^2}^2
                 -\langle p,(\mathcal K p)\cdot\nabla w\rangle .
\end{align}
Since $\mathbf G(w,-p)=\mathbf G(w,p)$, we may regard $\mathbf G$
as a function of $(w,[p])$. Taking the inner product of
\eqref{eq:tangent} with $v_t$ and using \eqref{eq:symmetrized-bilinear}
and incompressibility, we obtain
\begin{align}\label{eq:additive-log}
 \log\frac{\|v_T\|_H}{\|v_0\|_H}
 =\int_0^T\mathbf G(w_t,p_t)\,\mathrm dt .
\end{align}
Since $\|\mathcal K p\|_{L^4}\le C_\alpha\|p\|_H$ and
$\|\nabla w\|_{L^4}\le C_\alpha\|w\|_{H^2}$, for $w\in H^2_0$ we have
\begin{align}\label{eq:g-domination}
 |\mathbf G(w,p)|\le\nu\|\nabla p\|_{L^2}^2+C_\alpha\|w\|_{H^2}.
\end{align}

For the forces and noise operators in Theorem~\ref{main:positivity},
the projective process admits a unique stationary probability
measure $\widehat\mu_\sigma$ with first marginal $\mu_\sigma$.
Moreover, the Furstenberg--Khasminskii formula gives
\begin{align}\label{eq:operator-time-average-growth}
 \lambda_{\rm top}(\sigma)
 =\int_{H\times\mathsf P(H)}\mathbf G(w,p)\,
        \mathrm d\widehat\mu_\sigma(w,[p]).
\end{align}
We justify \eqref{eq:operator-time-average-growth} in
Section~\ref{sec:local-growth} using the moment estimates and
unique ergodicity of the projective process in
Theorem~\ref{lgx:frequency-moments}. For nondegenerate noise, such a formula has been proved in \cite{PR26,LLL26}.

\subsection{Main results}\label{sec:main-statement}
We now state our main results. The proofs are given in \Cref{sec:main-proof}. 
Let $m\ge2$ be an integer. Using the real Fourier modes in
\eqref{eq:real-mode-pair}, define the isometric inclusions
\begin{align}\label{co:return-wavevectors}
 \begin{aligned}
 Q_0&=(e_{(1,0)}^c,e_{(1,0)}^s)\colon\mathbb R^2\to H,\\
 Q_m&=(e_{(m,0)}^c,e_{(m,0)}^s,e_{(m,1)}^c,e_{(m,1)}^s)
        \colon\mathbb R^4\to H.
 \end{aligned}
\end{align}
For $\sigma_{\rm ret}>0$, set
\begin{align}\label{frc:noise}
 Q=(Q_0,\sigma_{\rm ret}Q_m)\colon\mathbb R^6\to H .
\end{align}
Thus, for a standard Brownian motion $W=(W^1,\ldots,W^6)$ in
$\mathbb R^6$,
\begin{align*}
 (QW_t)(x,y)
 &=\sqrt2\bigl(W_t^1\cos(\alpha x)+W_t^2\sin(\alpha x)\bigr)\\
 &\quad+\sqrt2\,\sigma_{\rm ret}
       \bigl(W_t^3\cos(m\alpha x)+W_t^4\sin(m\alpha x)\bigr)\\
 &\quad+\sqrt2\,\sigma_{\rm ret}
       \bigl(W_t^5\cos(m\alpha x+y)+W_t^6\sin(m\alpha x+y)\bigr).
\end{align*}
The relative amplitude $\sigma_{\rm ret}$ is held fixed as the
overall noise amplitude $\sigma$ in \eqref{eq:proposed-ns} tends to zero. Our main result is the following theorem. 

\begin{theorem}\label{main:positivity}
Let $\alpha>0$ be sufficiently small and let $m$ be an integer
with $\alpha m\ge5$. There exists $L_{\rm ret}=L_{\rm ret}(\alpha,m)\ge1$ such that for every viscosity $\nu>0$, there exist $\varepsilon_0>0$ and a
real-analytic family of trigonometric polynomial forces
$(f_*(\varepsilon))_{0<\varepsilon<\varepsilon_0}$ in $H$
with the following property.

Fix $0<\varepsilon<\varepsilon_0$ and $\sigma_{\rm ret}\ge L_{\rm ret}$.
Then for each $\sigma>0$, equation~\eqref{eq:proposed-ns} with force
$f_*(\varepsilon)$ and noise operator \eqref{frc:noise} admits a unique
stationary probability measure $\mu_\sigma$ with $\supp\mu_\sigma=H$. Moreover, the limit in \eqref{eq:top-exponent} exists for
$\mu_\sigma\otimes\mathbb P$-almost every $(w_0,\omega)$ and is deterministic. It satisfies 
\begin{align}\label{eq:target}
 \lambda_{\rm top}(\sigma)=\sigma\Lambda_*+o(\sigma)
 \qquad\text{as }\sigma\downarrow0,\qquad \Lambda_*>0.
\end{align}

Consequently, for all sufficiently small $\sigma>0$, the sample
measures associated with $\mu_\sigma$ are almost surely SRB,
and the stationary skew product satisfies Pesin's entropy formula
with strictly positive metric entropy.
\end{theorem}

The coefficient $\Lambda_*$ is the top Lyapunov exponent of the
planar stochastic Hopf normal form
\begin{align*}
 \mathrm dX_s=(-aI+b\mathbb J)X_s|X_s|^2\,\mathrm ds+s_Q\,\mathrm dB_s,
 \qquad \mathbb J(x_1,x_2)=(-x_2,x_1),
\end{align*}
where $B$ is a standard planar Brownian motion. Here $-a+\mathrm{i}b$,
with $a>0$, is the cubic coefficient of the deterministic Hopf
normal form at viscosity $\nu$, and $s_Q>0$ is the effective
noise amplitude in the same center coordinates.
This planar equation was studied by Chemnitz and Engel~\cite{ChemnitzEngel}
and Baxendale~\cite{Baxendale}. As shown in Sections~\ref{sec:hopf-scaling}
and~\ref{sec:main-proof},
\begin{align*}
 \Lambda_*=\lambda_{\rm pl}(0,a,b,s_Q)
 =s_Q\sqrt a\,\lambda_{\rm pl}(0,1,|b|/a,1),
\end{align*}
where the first argument denotes the bifurcation parameter.

To compare different viscosities, let $w$ solve \eqref{eq:proposed-ns}
at unit viscosity with force $f_*(\varepsilon)$ and noise amplitude
$\sigma$. For $\nu>0$, set $\widetilde w_t=\nu w_{\nu t}$ and
$\widetilde W_t=\nu^{-1/2}W_{\nu t}$. By Brownian scaling,
$\widetilde W$ is a standard Brownian motion and $\widetilde w$ satisfies
\begin{align*}
 \mathrm d\widetilde w_t
 =\bigl(\nu\Delta\widetilde w_t
       +\mathscr B(\widetilde w_t,\widetilde w_t)
       +\nu^2 f_*(\varepsilon)\bigr)\,\mathrm dt
       +\nu^{3/2}\sigma Q\,\mathrm d\widetilde W_t .
\end{align*}
Since $D_{\widetilde w_0}\widetilde w_t=D_{w_0}w_{\nu t}$ for
$\widetilde w_0=\nu w_0$, it follows that
\begin{align*}
 \lambda_{\rm top}(\nu,\nu^{3/2}\sigma)
 =\nu\lambda_{\rm top}(1,\sigma).
\end{align*}
Replacing $\sigma$ by $\sigma/\nu^{3/2}$ gives
\begin{align*}
 \lambda_{\rm top}(\nu,\sigma)
 =\nu\lambda_{\rm top}(1,\sigma/\nu^{3/2}).
\end{align*}
Applying \eqref{eq:target} at unit viscosity gives the following uniform bound.

\begin{corollary}\label{main:uniform-viscosity}
Fix $\alpha,m,\varepsilon$ and $\sigma_{\rm ret}$ as in
Theorem~\ref{main:positivity} at unit viscosity.
For each $\nu>0$, take the force $\nu^2 f_*(\varepsilon)$ in
\eqref{eq:proposed-ns}, where $f_*(\varepsilon)$ is the force
at unit viscosity, and keep $Q$ fixed.
There exist $\mathsf c,\sigma_0>0$, independent of $\nu$ and $\sigma$,
such that the top Lyapunov exponent satisfies
\begin{align}\label{eq:uniform-viscosity-bound}
 \lambda_{\rm top}(\nu,\sigma)\ge\mathsf c\,\frac{\sigma}{\sqrt\nu},
 \qquad \nu>0,\quad 0<\sigma\le\sigma_0\nu^{3/2}.
\end{align}
Throughout this range, the sample measures are almost surely SRB
and the stationary time-one skew product satisfies Pesin's entropy
formula with metric entropy at least
$\mathsf c\,\sigma/\sqrt\nu$.
\end{corollary}

Table~\ref{tab:noise-scales} summarizes the consequences of this rescaling
as $\nu\downarrow0$, with $\Lambda_*(1)$ denoting the coefficient in
\eqref{eq:target} at unit viscosity. In the last two cases,
$\sigma/\nu^{3/2}\to\infty$, so the small-noise asymptotics do not
determine the limit.

\begin{table}[!ht]
\caption{The top Lyapunov exponent at different noise scales as $\nu\downarrow0$}
\label{tab:noise-scales}
\centering
\small
\renewcommand{\arraystretch}{1.25}
\begin{tabular*}{\linewidth}{@{\extracolsep{\fill}}lcc@{}}
\toprule
Noise amplitude & $\lambda_{\rm top}(\nu,\sigma)$ & Limit as $\nu\downarrow0$\\
\midrule
$\sigma=\nu^2$ & $\sim\Lambda_*(1)\nu^{3/2}$ & $0^+$\\
$\sigma=\nu^{3/2+\delta}$, fixed $\delta>0$ & $\sim\Lambda_*(1)\nu^{1+\delta}$ & $0^+$\\
$\sigma=c\nu^{3/2}$, fixed $0<c\le\sigma_0$ & $=\nu\lambda_{\rm top}(1,c)>0$ & $0^+$\\
$\sigma=\sqrt\nu$ & $=\nu\lambda_{\rm top}(1,\nu^{-1})$ & Not determined here\\
Fixed $\sigma>0$ & $=\nu\lambda_{\rm top}(1,\sigma\nu^{-3/2})$ & Not determined here\\
\bottomrule
\end{tabular*}
\end{table}

\section{A Hopf equilibrium with arbitrarily large cubic twist}\label{sec:hopf-construction}
The aim of this section is to construct Navier--Stokes equilibria
and their associated forces near the shear with velocity profile
$-\cos2y$, such that the center-manifold dynamics have a Hopf
normal form whose ratio of cubic twist to damping exceeds any
prescribed finite threshold. These equilibria are locally
asymptotically stable, with an attracting neighborhood uniform
in the final perturbation parameter.

Starting in \Cref{sp:section} from the spectral analysis near the shear $-\cos2y$,
we choose in \Cref{sp:cubic-section} small values of $\beta$ and the aspect ratio $\alpha$ and tune
$g$ and $\nu$ in the shear family
\begin{align*}
 U_g(y)=\beta\cos y-\cos2y+g\cos3y,
\end{align*}
yielding a vorticity equilibrium $U_g'$ whose linearization has
a semisimple two-dimensional zero eigenspace and whose reduced
cubic coefficient has negative real part and nonzero imaginary
part. Keeping $\alpha$ and $\beta$ fixed in \Cref{dt:section}, we then consider
the perturbed equilibria
$U_g'+2r\cos(2\alpha x+2y)$ with their corresponding forces.
By adjusting $(\nu,g,r)$ near the reference values, we obtain
a purely imaginary eigenvalue pair and amplify the ratio
of cubic twist to damping in the resulting Hopf normal form.

\subsection{Linearization around a shear flow}
\label{sp:section}
In this subsection we study the linearization around a shear flow and establish, at a critical viscosity, a two-dimensional real center subspace with a strictly stable spectral complement; see Corollary~\ref{sp:full-gap}. This will be used in analyzing center manifolds later.  All shear profiles $U(y)$ in this subsection have zero vertical mean. The velocity $(U(y),0)$ has vorticity $w=U'$, which is an equilibrium of the Navier--Stokes equation
\begin{align*}
      \partial_t w + (\mathcal K w)\cdot\nabla w=\nu\Delta w - \nu U'''.
\end{align*}
The linearized operator at this equilibrium is
\begin{align}\label{sp:full-operator}
 \mathcal L_{\nu,U,\alpha}v=\nu\Delta v-U\partial_xv+(\Delta_y U)\partial_x\Delta^{-1}v,\qquad \Delta=\Delta_x+\Delta_y.
\end{align}
In the complexification $L^2_0(\mathbb T_\alpha^2;\mathbb C)$ of $H$,
define the \emph{horizontal Fourier sector} of index $k\in\mathbb Z$ by
\begin{align}\label{eq:horizontal-sector}
 \mathbb S_k
 :=\bigl\{v\in L^2_0(\mathbb T_\alpha^2;\mathbb C):
   \widehat v(j,n)=0\ \text{for all }j\ne k,\ n\in\mathbb Z\bigr\}.
\end{align}
The corresponding horizontal frequency is $\alpha k$. The sectors
are mutually orthogonal and satisfy
\begin{align*}
 L^2_0(\mathbb T_\alpha^2;\mathbb C)
 =\bigoplus_{k\in\mathbb Z}\mathbb S_k,\qquad
 \overline{\mathbb S_k}=\mathbb S_{-k}.
\end{align*}
Here the bar denotes complex conjugation. With normalized measures, $f(y)\mapsto \mathrm{e}^{\mathrm{i}\alpha kx}f(y)$ identifies
$\mathbb S_k$ isometrically with $L^2(\mathbb T;\mathbb C)$ for $k\ne0$
and with $L^2_0(\mathbb T;\mathbb C)$ for $k=0$.

The coefficients in \eqref{sp:full-operator} depend only on $y$.
Thus the orthogonal projection onto each $\mathbb S_k$ preserves the
domain and commutes with $\mathcal L_{\nu,U,\alpha}$. Under the above
identification, the restriction to $\mathbb S_0$ is $\nu\Delta_y$.
For $k\ne0$ the restriction to $\mathbb S_k$ is given by
\begin{align}\label{sp:block}
 \mathcal L_{\nu,U,\alpha}^{(k)}f=\nu\bigl(\Delta_y-(\alpha k)^2\bigr)f-\mathrm{i}\alpha k\left(Uf-(\Delta_y U)(\Delta_y-(\alpha k)^2)^{-1}f\right).
\end{align}
We extend $\mathscr B$ by complex bilinearity. Since $\mathcal K$ and
spatial derivatives preserve the horizontal Fourier index,
\eqref{eq:symmetrized-bilinear} yields
\begin{align}\label{eq:horizontal-sector-interaction}
 \mathscr B(v,w)\in\mathbb S_{k+l}
 \qquad\text{for }v\in\mathbb S_k\cap H^2,\quad w\in\mathbb S_l\cap H^2.
\end{align}
When $k+l=0$, the zero mean follows from incompressibility.

For vertical profiles, write
$P_0f=(2\pi)^{-1}\int_{\mathbb T}f\,dy$, $P_{\neq0}=I-P_0$ and set
\begin{align}\label{eq:Pneq0U}
      P_{\neq0}^{U}f=P_{\neq0}\!\left(Uf-(\Delta_y U)\Delta_y^{-1}f\right)
\end{align}
With normalized $L^2$ inner products, define $\nu_0(U)\ge0$ and $\nu_{\#}(U)$ by
\begin{align}\label{sp:profile-coefficients}
 \nu_0(U)^2=-\langle U,\Delta_y^{-1}U\rangle=\|U\|_{\dot H^{-1}}^2,\qquad \nu_{\#}(U)=\langle P_{\neq0}^{U}U,\Delta_y^{-2}U\rangle.
\end{align}

The following proposition characterizes the spectrum of the block operator \eqref{sp:block} for small positive horizontal frequencies $\alpha k$.

\begin{proposition}\label{sp:long-wave}
Let $m\geq 12$, let $B\subset H^m(\mathbb T;\mathbb R)$ be bounded, and let $I\Subset (0,\infty)$.  There is $\varepsilon_0=\varepsilon_0(B,I)>0$ such that for $0<\alpha k\leq \varepsilon_0$ and  $(U,\nu)\in B\times I$, the spectrum of the block operator \eqref{sp:block}
\begin{align*}
      \mathcal L_{\nu,U,\alpha}^{(k)}: H^2(\mathbb{T} ; \mathbb{C}) \longrightarrow L^2(\mathbb{T} ; \mathbb{C})
\end{align*}
is contained in $\{\mathrm{Re} z\le-\nu/2\}$ except for  a simple  eigenvalue $\lambda_{\nu,U,\alpha}^{(k)}\in \{\mathrm{Re} z>-\nu/2\}$ with  the following properties.
\begin{enumerate}
      \item $\lambda_{\nu,U,\alpha}^{(k)}$ is real analytic in $\nu,U,\alpha$ through $\alpha =0$ with real part even and imaginary part odd in $\alpha$, and
      \begin{align}
            \mathrm{Re}\lambda_{\nu,U,\alpha}^{(k)}
            &=\frac{\nu_0^2-\nu^2}{\nu}(\alpha k)^2
            +R_{\rm re}(U,\nu,\alpha k),\label{sp:real-expansion}\\
            \mathrm{Im}\lambda_{\nu,U,\alpha}^{(k)}
            &=-\frac{\nu_{\#}}{\nu^2}(\alpha k)^3+R_{\rm im}(U,\nu,\alpha k).
            \label{sp:imag-expansion}
      \end{align}
      where $R_{\rm re}(U,\nu,\alpha k)=O((\alpha k)^4), \, R_{\rm im}(U,\nu,\alpha k)=O((\alpha k)^5)$ and the same remainder orders hold after any fixed finite number of derivatives with respect to $U,\nu$.
      \item For $\nu_0(U)>0$,
      there is an even real-analytic critical curve,
      \begin{align}\label{sp:critical-curve}
       \nu_U(\alpha k)=\nu_0(U)-\nu_2(U)(\alpha k)^2+O((\alpha k)^4),\qquad
       \mathrm{Re}\lambda_{\nu_U(\alpha k),U,\alpha}^{(k)}=0,
      \end{align}
      where $\nu_2(U)$ is real analytic in $U$ and
      $\nu_2(-\cos2y)=3\sqrt2/32$.
\end{enumerate}
\end{proposition}
\begin{proof}
Write $\varepsilon=\alpha k$ for notational convenience.

\emph{(i) Spectral splitting and eigenvalue expansion.}
On $L^2_0(\mathbb T;\mathbb C)$, define
\begin{align}\label{eq:GepsilonA}
 G_\varepsilon=(-\Delta_y+\varepsilon^2)^{-1},
 \qquad
 A_{\nu,U,\varepsilon}g
 =\nu\Delta_y g
  -\mathrm{i}\varepsilon P_{\neq0}\!\left(Ug+(\Delta_y U)G_\varepsilon g\right).
\end{align}
These operators depend analytically on the parameters near
$\varepsilon=0$, with
\begin{align*}
 A_{\nu,U,\varepsilon}
 =\nu\Delta_y-\mathrm{i}\varepsilon P_{\neq0}^{U}+O(\varepsilon^3),\quad \text{ and } A_{\nu, U, \varepsilon} g=P_{\neq 0} \mathcal{L}_{\nu, U, \alpha}^{(k)} g+\nu \varepsilon^2 g
\end{align*}
for $P_{\neq0}^{U}$ defined in \eqref{eq:Pneq0U},
where the remainder is bounded on $L^2_0$, uniformly for
$(U,\nu)\in B\times I$. Note that by \eqref{sp:block},
\begin{align*}
 P_0\!\left(Ug+(\Delta_y U)G_\varepsilon g\right)
 &=P_0\!\left(Ug+gG_\varepsilon \Delta_y U\right)\\
 &=P_0\bigl(Ug+g(-U+\varepsilon^2G_\varepsilon U)\bigr)
 =\varepsilon^2\langle g,G_\varepsilon U\rangle.
\end{align*}
Therefore, setting $\zeta=\lambda+\nu\varepsilon^2$, the block eigenvalue equation  $\mathcal{L}_{\nu, U, \alpha}^{(k)} f=\lambda f$ is equivalent to
\begin{align}\label{sp:mean-system}
 \zeta P_0 f=-\mathrm{i}\varepsilon^3\langle P_{\neq 0}f,G_\varepsilon U\rangle, \quad \text{ and }
 (A_{\nu,U,\varepsilon}-\zeta)P_{\neq 0}f
 =\frac{\mathrm{i}P_0f}{\varepsilon}\left(\Delta_y U+\varepsilon^2U\right).
\end{align}
The system is singular at $\varepsilon=0$. We therefore introduce the rescaled mean coordinate $\bar f=\varepsilon^{-1}P_0f$
and define the bounded isomorphism  $J_\varepsilon(\bar f,g)=\varepsilon\bar f+g$ on $\mathbb C\oplus L^2_0$, so that the block operator in \eqref{sp:block} is similar to
\begin{align}\label{eq:similar}
 \widetilde L_{\nu,U,\varepsilon}
 =J_\varepsilon^{-1}\mathcal L_{\nu,U,\alpha}^{(k)}J_\varepsilon
 =
 \begin{pmatrix}
 -\nu\varepsilon^2 & -\mathrm{i}\varepsilon^2\langle\,\cdot\,,G_\varepsilon U\rangle\\
 -\mathrm{i}\left(\Delta_y U+\varepsilon^2U\right) & A_{\nu,U,\varepsilon}-\nu\varepsilon^2I
 \end{pmatrix}
\end{align}
on $\mathbb C\oplus L^2_0$, with domain $\mathbb C\oplus H^2_0$.
This family extends analytically
through $\varepsilon=0$. The transformation on  $\mathbb C\oplus L^2_0$ given by
\begin{align*}
 T_{\nu,U}(\bar{f},g)=(\bar{f},g+\mathrm{i}\bar{f}U/\nu)
\end{align*}
makes  $\widetilde L_{\nu,U,0}$ diagonal:
\begin{align}\label{eq:diagonal}
 T_{\nu,U}^{-1}\widetilde L_{\nu,U,0}T_{\nu,U}
 =\operatorname{diag}(0,\nu\Delta_y).
\end{align}
Note that both $T_{\nu,U}$ and its inverse are uniformly bounded on
$B\times I$. Moreover, as $\left\|G_{\varepsilon}\right\|_{L_0^2 \rightarrow L_0^2} \leq 1$
and
$\left\|P_{\neq 0}\left(U \cdot+(\Delta_y U) G_{\varepsilon} \cdot\right)\right\| \leq\|U\|_{\infty}+\left\|\Delta_y U\right\|_{\infty}$
for $U\in B$ bounded in $H^m$, we have
\begin{align*}
      \left\|\widetilde{L}_{\nu, U, \varepsilon}-\widetilde{L}_{\nu, U, 0}\right\| \leq C_{B, I}\left(|\varepsilon|+\varepsilon^2\right)=O(|\varepsilon|)
\end{align*}

Let $\nu_-=\inf I>0$ and fix $0<r<\nu_-/4$. Then the resolvent of $\widetilde L_{\nu,U,0}$ is bounded by
\begin{align*}
      \left\|\left(\widetilde{L}_{\nu, U, 0}-z\right)^{-1}\right\| \leq\left\|T_{\nu, U}\right\|\left\|T_{\nu, U}^{-1}\right\| \max \left\{\frac{1}{|z|}, \frac{2}{\nu}\right\}\leq C_{B,I}
\end{align*}
on $C_{\nu,r}:=\{z:\mathrm{Re} z\ge-\nu/2,\ |z|\ge r\}$. Therefore there is $\varepsilon_0>0$ such that the
spectrum of $\widetilde{L}_{\nu, U, \varepsilon}$ lies outside this set for
all $\varepsilon\in (0,\varepsilon_0)$ and $(U,\nu)\in B\times I$.
On $|z|=r$, the Riesz projection has rank one
at $\varepsilon=0$ by \eqref{eq:diagonal}, and hence also for all $\varepsilon\in (0,\varepsilon_0)$.
Thus there is precisely one simple eigenvalue in
$\{\mathrm{Re} z>-\nu/2\}$.
Analytic perturbation theory \cite{Kato} gives a jointly analytic branch
$\lambda_{\nu,U}(\varepsilon)$ for $\widetilde{L}_{\nu, U, \varepsilon}$ with
$\lambda_{\nu,U}(0)=0$. For real $U,\nu,\varepsilon$, complex conjugation of the block
equation and uniqueness of the distinguished eigenvalue imply $\lambda_{\nu,U}(-\varepsilon)
=\overline{\lambda_{\nu,U}(\varepsilon)}$.
Thus its real part is even and its imaginary part is odd. For $\varepsilon=\alpha k\ne0$,
this branch is $\lambda_{\nu,U,\alpha}^{(k)}$ by  \eqref{eq:similar}.

For this eigenvalue, $A_{\nu,U,\varepsilon}-\zeta$ is invertible as a small perturbation of $\nu \Delta_y$ by \eqref{eq:GepsilonA}.
The mean $P_0f$ of an eigenfunction cannot vanish, since the
second equation in \eqref{sp:mean-system} would then give $P_{\neq 0}f=0$. Eliminating $P_{\neq 0}f$ from \eqref{sp:mean-system} yields
\begin{align}\label{sp:dispersion}
 \zeta
 =\varepsilon^2
 \left\langle
 (A_{\nu,U,\varepsilon}-\zeta)^{-1}
       \left(\Delta_y U+\varepsilon^2U\right),\,G_\varepsilon U
 \right\rangle.
\end{align}
Uniform boundedness of the inverse first gives
$\zeta=O(\varepsilon^2)$. Expanding the two inverses, we obtain $G_\varepsilon
=-\Delta_y^{-1}+O(\varepsilon^2)$ and
\begin{align}\label{eq:AnuUepsilon-inverse}
 (A_{\nu,U,\varepsilon}-\zeta)^{-1}
 =\nu^{-1}\Delta_y^{-1}
   +\mathrm{i}\varepsilon\nu^{-2}
       \Delta_y^{-1}P_{\neq0}^{U}\Delta_y^{-1}
   +O(\varepsilon^2).
\end{align}
Since $\Delta_y^{-1}\Delta_y U=U$, substitution into \eqref{sp:dispersion} gives
\begin{align*}
 \zeta
 =-\frac{\langle U,\Delta_y^{-1}U\rangle}{\nu}\varepsilon^2
   -\frac{\mathrm{i}}{\nu^2}
      \bigl\langle
       \Delta_y^{-1}P_{\neq0}^{U}U,\Delta_y^{-1}U
      \bigr\rangle\varepsilon^3
   +O(\varepsilon^4)
 =\frac{\nu_0(U)^2}{\nu}\varepsilon^2
   -\mathrm{i}\frac{\nu_{\#}(U)}{\nu^2}\varepsilon^3
   +O(\varepsilon^4).
\end{align*}
Here we used the self-adjointness of $\Delta_y^{-1}$ to identify
\begin{align*}
 \bigl\langle
 \Delta_y^{-1}P_{\neq0}^{U}U,\Delta_y^{-1}U
 \bigr\rangle
 =
 \bigl\langle P_{\neq0}^{U}U,\Delta_y^{-2}U\bigr\rangle
 =\nu_{\#}(U)
\end{align*}
in \eqref{sp:profile-coefficients}.
Subtracting $\nu\varepsilon^2$ from $\zeta$ proves
\eqref{sp:real-expansion} and \eqref{sp:imag-expansion}, where
the improved $O(\varepsilon^5)$ remainder in the imaginary part follows from oddness.
The preceding construction and bounds hold on a fixed complex
neighborhood of the parameter sets, after choosing $\varepsilon_0$
smaller if necessary. The analytic Taylor remainders therefore
satisfy, by Cauchy's estimates,
\begin{align*}
 D_U^p\partial_\nu^q R_{\rm re}=O(\varepsilon^4),
 \qquad
 D_U^p\partial_\nu^q R_{\rm im}=O(\varepsilon^5)
\end{align*}
uniformly on $B\times I$, for every fixed $p,q\ge0$, where
derivatives with respect to $U$ are measured in the corresponding
multilinear operator norms on $H^m_0$.

\emph{(ii) The critical curve.}
Fix a profile $U_*$ with $\nu_0(U_*)>0$. Apply part~(i) in
a compact positive viscosity interval containing
$\nu_0(U_*)$ in its interior, and let $U$ vary near $U_*$.
The function
\begin{align*}
 \Phi(U,\nu,\varepsilon)
 =
 \begin{cases}
 \varepsilon^{-2}\mathrm{Re}\lambda_{\nu,U}(\varepsilon),
       &\varepsilon\ne0,\\[2mm]
 \nu_0(U)^2/\nu-\nu,
       &\varepsilon=0
 \end{cases}
\end{align*}
is real analytic and even in $\varepsilon$. At $\nu=\nu_0(U)$,
\begin{align*}
 \Phi(U,\nu_0(U),0)=0,
 \qquad
 \partial_\nu\Phi(U,\nu_0(U),0)=-2.
\end{align*}
The analytic implicit-function theorem therefore gives
a unique local real-analytic curve $\nu=\nu_U(\varepsilon)$.
Uniqueness and evenness of $\Phi$ imply that $\nu_U$ is even.
Hence
\begin{align*}
 \nu_U(\varepsilon)
 =\nu_0(U)-\nu_2(U)\varepsilon^2+O(\varepsilon^4),
\end{align*}
where $\nu_2$ is real analytic in $U$ near every nonzero profile.
It remains to compute $\nu_2$ at $U_*=-\cos2y$.
For this profile, \eqref{eq:Pneq0U} and \eqref{eq:GepsilonA} give
\begin{align*}
 \|U_*\|_{L^2}^2=\frac12,\qquad
 \Delta_y U_*=-4U_*,\qquad
 P_{\neq0}^{U_*}U_*=0,\qquad
 G_\varepsilon U_*=\frac{U_*}{4+\varepsilon^2}.
\end{align*}
In particular,
\begin{align*}
 A_{\nu,U_*,\varepsilon}U_*
 =-4\nu U_*
  -\frac{\mathrm{i}\varepsilon^3}{4+\varepsilon^2}P_{\neq0}(U_*^2).
\end{align*}
The scalar eigenvalue equation \eqref{sp:dispersion} consequently becomes
\begin{align*}
 \zeta
 =\frac{\varepsilon^2(4-\varepsilon^2)}
        {2(4+\varepsilon^2)(4\nu+\zeta)}
   +O(\varepsilon^5)
   =\frac{\varepsilon^2}{8 \nu}-\left(\frac{1}{16 \nu}+\frac{1}{256 \nu^3}\right) \varepsilon^4+O\left(\varepsilon^5\right).
\end{align*}
As $\lambda=\zeta-\nu \varepsilon^2$, by
evenness of the real part, we obtain
\begin{align*}
 \mathrm{Re}\lambda_{\nu,U_*}(\varepsilon)
 =
 \left(\frac1{8\nu}-\nu\right)\varepsilon^2
 -
 \left(\frac1{16\nu}+\frac1{256\nu^3}\right)\varepsilon^4
 +O(\varepsilon^6).
\end{align*}
Since $\nu_0(U_*)=1/(2\sqrt2)$, substitution of
$\nu=\nu_0(U_*)-\nu_2(U_*)\varepsilon^2+O(\varepsilon^4)$ gives
\begin{align*}
 \nu_2(U_*)
 =
 \frac12
 \left(
 \frac1{16\nu_0(U_*)}
 +\frac1{256\nu_0(U_*)^3}
 \right)
 =\frac{3\sqrt2}{32}
\end{align*}
by the requirement $\mathrm{Re} \lambda=0$ for the critical curve.
\end{proof}

We next characterize the spectrum of \eqref{sp:block} for positive horizontal frequencies $\varepsilon=\alpha k$ bounded away from zero, with $(U,\nu)$ near $(U_*, \nu_0(U_*))$, where $U_*=-\cos2y$ and $\nu_0(U_*)=1/(2\sqrt{2})$.
\begin{lemma}
\label{sp:intermediate}
For every $\varepsilon_0>0$ there are $\eta,\gamma>0$ such that
\begin{align*}
 \|U+\cos2y\|_{H^m}+|\nu-1/(2\sqrt2)|<\eta,\quad \alpha k\ge\varepsilon_0
 \quad\Longrightarrow\quad
 \operatorname{spec}(\mathcal L_{\nu,U,\alpha}^{(k)})\subset\left\{\operatorname{Re} z \leq-\gamma(\alpha k)^2\right\},
\end{align*}
where $\gamma>0$ is independent of $U, \nu, \alpha, k$.
\end{lemma}

\begin{proof}
Write $\varepsilon=\alpha k$ and take $U_*=-\cos2y$. By \eqref{sp:block},
\begin{align*}
 \mathcal L_{\nu,U_*,\alpha}^{(k)}
 =\nu(\Delta_y-\varepsilon^2)+\mathrm{i}\varepsilon(\cos2y)\mathsf E_\varepsilon, \quad \text{ where } \mathsf E_\varepsilon=I+4(\Delta_y-\varepsilon^2)^{-1}.
\end{align*}
Since multiplication by $\cos2y$ is self-adjoint,
$\mathrm{Re}\langle \mathrm{i}\varepsilon(\cos2y)\mathsf E_\varepsilon f,\mathsf E_\varepsilon f\rangle=0$. However, the weighted energy $\left\langle \mathsf E_\varepsilon f, f\right\rangle$ may not be positive definite for small $\varepsilon$.
For $f=\sum_{j\in\mathbb Z}\widehat f(j)\mathrm{e}^{\mathrm{i}jy}$, let $P_jf=\widehat f(j)\mathrm{e}^{\mathrm{i}jy}$ and consider the modified weight
\begin{align*}
 \mathsf F_\varepsilon=\mathsf E_\varepsilon+\frac8{\varepsilon^2}P_0+\frac8{1+\varepsilon^2}(P_1+P_{-1}).
\end{align*}
Note that the Fourier multiplier of $\mathsf F_\varepsilon$ equals $1+4/(j^2+\varepsilon^2)$ for $|j|\le1$ and $1-4/(j^2+\varepsilon^2)$ for $|j|\ge2$. Hence $\mathsf F_\varepsilon$ is positive and boundedly invertible, with
\begin{align}\label{eq:bounds-Fepsilon}
 \|\mathsf F_\varepsilon-I\|\le\frac4{\varepsilon^2},\qquad
 \|\mathsf F_\varepsilon\|\le1+\frac4{\varepsilon^2}.
\end{align}
It follows that
\begin{align*}
 \mathrm{Re}\langle \mathsf F_\varepsilon\mathcal L_{\nu,U_*,\alpha}^{(k)}f,f\rangle
 =-\nu\mathcal Q_\varepsilon(f)
   +\mathrm{Re}\langle \mathrm{i}\varepsilon(\cos2y)\mathsf E_\varepsilon f,(\mathsf F_\varepsilon-\mathsf E_\varepsilon)f\rangle,
\end{align*}
where
\begin{align}\label{eq:Qepsilon}
\begin{split}
 \mathcal Q_\varepsilon(f)
 :=\langle \mathsf F_\varepsilon(-\Delta_y+\varepsilon^2)f,f\rangle
 &=(4+\varepsilon^2)|\widehat f(0)|^2+(5+\varepsilon^2)(|\widehat f(1)|^2+|\widehat f(-1)|^2)\\
 &\quad+\sum_{|j|\ge2}(j^2+\varepsilon^2-4)|\widehat f(j)|^2
 \ge\varepsilon^2\|f\|_2^2.
\end{split}
\end{align}
The correction $\mathsf F_\varepsilon-\mathsf E_\varepsilon$ is supported on the modes $0,\pm1$. Observing that the mutual coupling of the modes $1$ and $-1$ contributes zero to the real part, we obtain
\begin{align*}
 \mathrm{Re}\langle \mathsf F_\varepsilon\mathcal L_{\nu,U_*,\alpha}^{(k)}f,f\rangle
 ={}&-\nu\mathcal Q_\varepsilon(f)
 -\frac{4\varepsilon}{4+\varepsilon^2}\mathrm{Im}\bigl((\widehat f(2)+\widehat f(-2))\overline{\widehat f(0)}\bigr)\\
 &-\frac{4\varepsilon(5+\varepsilon^2)}{(1+\varepsilon^2)(9+\varepsilon^2)}
   \mathrm{Im}\bigl(\widehat f(3)\overline{\widehat f(1)}+\widehat f(-3)\overline{\widehat f(-1)}\bigr).
\end{align*}
By Cauchy--Schwarz,
\begin{align*}
 &\frac{4\varepsilon}{4+\varepsilon^2}|(\widehat f(2)+\widehat f(-2))\overline{\widehat f(0)}|
 \le\frac{2\sqrt2}{(4+\varepsilon^2)^{3/2}}
 \bigl((4+\varepsilon^2)|\widehat f(0)|^2+\varepsilon^2(|\widehat f(2)|^2+|\widehat f(-2)|^2)\bigr),\\
 &\frac{4\varepsilon(5+\varepsilon^2)}{(1+\varepsilon^2)(9+\varepsilon^2)}
 |\widehat f(3)\overline{\widehat f(1)}+\widehat f(-3)\overline{\widehat f(-1)}|
 \le\frac{2\varepsilon(5+\varepsilon^2)}{(1+\varepsilon^2)(9+\varepsilon^2)}
 \sum_{j\in\{-3,-1,1,3\}}|\widehat f(j)|^2.
\end{align*}
Since $\nu_0(U_*)=1/(2\sqrt2)$ and $\varepsilon/(1+\varepsilon^2)\le1/2$, setting
\begin{align*}
 \theta_0=\max\left\{\frac8{(4+\varepsilon_0^2)^{3/2}},\frac{2\sqrt2}{9}\right\}<1
\end{align*}
gives
\begin{align*}
 \mathrm{Re}\langle \mathsf F_\varepsilon\mathcal L_{\nu,U_*,\alpha}^{(k)}f,f\rangle
 \le-\bigl(\nu-\nu_0(U_*)\theta_0\bigr)\mathcal Q_\varepsilon(f)
 \qquad(\varepsilon\ge\varepsilon_0).
\end{align*}
Thus, for $\nu$ in a sufficiently small fixed neighborhood of $\nu_0(U_*)$, there is $\mathsf{c}_0>0$ such that
\begin{align*}
 \mathrm{Re}\langle \mathsf F_\varepsilon\mathcal L_{\nu,U_*,\alpha}^{(k)}f,f\rangle
 \le-\mathsf{c}_0\varepsilon^2\|f\|_2^2
\end{align*}
by \eqref{eq:Qepsilon}.

For a general profile $U$ near $U_*$, write $W=U-U_*=U+\cos2y$. By \eqref{sp:block},
\begin{align*}
 \mathcal L_{\nu,U,\alpha}^{(k)}-\mathcal L_{\nu,U_*,\alpha}^{(k)}
 =-\mathrm{i}\varepsilon W+\mathrm{i}\varepsilon (\Delta_y W)(\Delta_y-\varepsilon^2)^{-1}.
\end{align*}
Multiplication by $-\mathrm{i}\varepsilon W$ is skew-adjoint. Using the bounds \eqref{eq:bounds-Fepsilon} on $\mathsf F_\varepsilon$ and $\|(\Delta_y-\varepsilon^2)^{-1}\|\le\varepsilon^{-2}$, we obtain
\begin{align*}
 \left|\mathrm{Re}\left\langle \mathsf F_\varepsilon
   \bigl(\mathcal L_{\nu,U,\alpha}^{(k)}-\mathcal L_{\nu,U_*,\alpha}^{(k)}\bigr)f,f\right\rangle\right|\le
 \frac{4\|W\|_\infty+(1+4/\varepsilon^2)\left\|\Delta_y W\right\|_\infty}{\varepsilon}\|f\|_2^2
 \le C\|W\|_{H^m}\|f\|_2^2
\end{align*}
for $\varepsilon\ge\varepsilon_0$.
Choose $\eta$ sufficiently small that $C\|W\|_{H^m}\le \mathsf{c}_0\varepsilon_0^2/2$ to obtain
\begin{align}\label{eq:composition-spectrum}
 \mathrm{Re}\langle \mathsf F_\varepsilon\mathcal L_{\nu,U,\alpha}^{(k)}f,f\rangle
 \le-\frac{\mathsf{c}_0}{2}\varepsilon^2\|f\|_2^2.
\end{align}
For an eigenfunction of $\mathcal L_{\nu,U,\alpha}^{(k)}$ with eigenvalue $\lambda$, positivity of $\mathsf F_\varepsilon$ and \eqref{eq:composition-spectrum}, \eqref{eq:bounds-Fepsilon} imply
\begin{align*}
 \mathrm{Re}\lambda
 \le-\gamma \varepsilon^2 \quad \text{ with } \gamma=\frac{\mathsf{c}_0}{2\left(1+4 / \varepsilon_0^2\right)}
\end{align*}
for $\varepsilon\ge\varepsilon_0$. This finishes the proof as the block has compact resolvent.
\end{proof}

We now give the full spectrum characterization of the operator $\mathcal L_{\nu,U,\alpha}$ in \eqref{sp:full-operator} for $U$ near $U_*=-\cos2y$.

\begin{corollary}\label{sp:full-gap}
There are $\eta_0,\alpha_0>0$ such that, for every real mean-zero profile $U$ satisfying $\|U+\cos2y\|_{H^m}<\eta_0$ and every $0<\alpha<\alpha_0$, the following holds at $\nu_U(\alpha)$. The spectrum of $\mathcal L_{\nu_U(\alpha),U,\alpha}$ on the full mean-zero vorticity space meets the imaginary axis only at $\lambda_{\nu_U(\alpha),U,\alpha}^{(1)}$ and its conjugate $\lambda_{\nu_U(\alpha),U,\alpha}^{(-1)}$. If $\lambda_{\nu_U(\alpha),U,\alpha}^{(1)}\ne0$, both eigenvalues are algebraically simple; otherwise, zero is semisimple with algebraic multiplicity two. All remaining spectrum lies in $\{\operatorname{Re}z\le-\gamma_{U,\alpha}\}$ for some $\gamma_{U,\alpha}>0$. Moreover,
\begin{align}\label{eq:transversality}
 \left.\partial_\nu\operatorname{Re}\lambda_{\nu,U,\alpha}^{(1)}\right|_{\nu=\nu_U(\alpha)}<0.
\end{align}
\end{corollary}

\begin{proof}
Since $\nu_0(U_*)=1/(2\sqrt2)>0$ and $\nu_2(U_*)=3\sqrt2/32>0$ by \Cref{sp:long-wave}, the local analytic construction in Proposition~\ref{sp:long-wave} and \eqref{sp:critical-curve} give a neighborhood of $U_*$ and a cutoff $\varepsilon_0>0$ on which
\begin{align*}
 \frac{\mathrm d \nu_U}{\mathrm d \varepsilon}(\varepsilon)=-2\nu_2(U)\varepsilon+O(\varepsilon^3)<0
 \qquad(0<\varepsilon=\alpha k\le\varepsilon_0).
\end{align*}
Choose a fixed positive viscosity interval containing these critical values. By \eqref{sp:real-expansion} and its uniform derivative estimates, decreasing $\varepsilon_0$ if necessary gives
\begin{align}\label{eq:viscosity-derivative}
 \partial_\nu\operatorname{Re}\lambda_{\nu,U,\alpha}^{(k)}
 =-\left(\frac{\nu_0(U)^2}{\nu^2}+1\right)(\alpha k)^2+O((\alpha k)^4)<0
 \qquad(0<\alpha k\le\varepsilon_0)
\end{align}
uniformly on the chosen profile and viscosity neighborhoods.
For $k\ge2$ with $k\alpha\le\varepsilon_0$, we have $\nu_U(\alpha)>\nu_U(k\alpha)$, and therefore
\begin{align*}
 \operatorname{Re}\lambda_{\nu_U(\alpha),U,\alpha}^{(k)}
 <\operatorname{Re}\lambda_{\nu_U(k\alpha),U,\alpha}^{(k)}=0.
\end{align*}
On $\mathbb S_1$, the distinguished eigenvalue $\lambda_{\nu_U(\alpha),U,\alpha}^{(1)}$ is purely imaginary by \eqref{sp:critical-curve}.
Every other eigenvalue in these positive long-wave blocks has real part at most $-\nu_U(\alpha)/2$ by Proposition~\ref{sp:long-wave}.
It follows from \eqref{sp:critical-curve} that
\begin{align*}
 |\nu_U(\alpha)-1/(2\sqrt2)|
 \le C\bigl(\|U+\cos2y\|_{H^m}+\alpha^2\bigr).
\end{align*}
Choose $\eta_0$ and $\alpha_0<\varepsilon_0$ sufficiently small that $(1+C)\eta_0+C\alpha_0^2<\eta$, where $\eta$ is supplied by Lemma~\ref{sp:intermediate}. Then for $\|U+\cos2y\|_{H^m}<\eta_0$ and $0<\alpha<\alpha_0$,
\begin{align*}
 \|U+\cos2y\|_{H^m}+|\nu_U(\alpha)-1/(2\sqrt2)|<\eta,
\end{align*}
so Lemma~\ref{sp:intermediate} gives a common strictly negative spectral bound for all blocks with $k\alpha\ge\varepsilon_0$.
On $\mathbb S_0$ the restriction is $\nu_U(\alpha)\Delta_y$ on
$L^2_0(\mathbb T;\mathbb C)$, with strictly negative spectrum.
The bounds on $\mathbb S_{-k}$ for $k>0$ follow by complex conjugation.

For fixed $U,\alpha$, only finitely many indices $2\le k<\varepsilon_0/\alpha$
remain, so the preceding bounds give $\gamma_{U,\alpha}>0$.
The full operator has compact resolvent. Since the projections onto
the $\mathbb S_k$ commute with it, every eigenvalue occurs in at least
one block. Algebraic simplicity of the distinguished eigenvalue in
each of $\mathbb S_1$ and $\mathbb S_{-1}$ gives the stated
multiplicities and semisimplicity. The viscosity derivative estimate
\eqref{eq:viscosity-derivative} also proves the transversality
\eqref{eq:transversality}.
\end{proof}

\subsection{A zero-frequency shear with nonzero cubic twist}
\label{sp:cubic-section}
In this section we prove the following theorem that eliminates the linear frequencies while keeping the cubic twist.
\begin{theorem}
\label{sp:zero-center}
There exists $\beta_0>0$ such that, for every $0<\beta<\beta_0$, there is $\alpha_0(\beta)>0$ with the following property. For every $0<\alpha<\alpha_0(\beta)$, there are $g_{\alpha,\beta}\in\mathbb R$ and $\nu_{\alpha,\beta}>0$ such that:
\begin{enumerate}
 \item For the shear
 \begin{align}\label{sp:three-harmonic}
  U(y)=\beta\cos y-\cos2y+g_{\alpha,\beta}\cos3y,
 \end{align}
 the linearized operator $\mathcal L_{\nu_{\alpha,\beta},U,\alpha}$ defined in \eqref{sp:full-operator} has a semisimple zero eigenvalue with a two-dimensional real eigenspace contained in $(\mathbb S_1\oplus\mathbb S_{-1})\cap H$ and a strictly stable complementary spectrum. Moreover, with $U_g=U+(g-g_{\alpha,\beta})\cos3y$, the distinguished eigenvalue $\lambda_{\nu,U_g,\alpha}^{(1)}$ satisfies
 \begin{align}\label{sp:unfolding-nondegeneracy}
  \left.\det D_{(\nu,g)}
  \bigl(\mathrm{Re}\lambda_{\nu,U_g,\alpha}^{(1)},\mathrm{Im}\lambda_{\nu,U_g,\alpha}^{(1)}\bigr)
  \right|_{(\nu,g)=(\nu_{\alpha,\beta},g_{\alpha,\beta})}\ne0.
 \end{align}

 \item The forced Navier--Stokes vorticity equation
 \begin{align*}
  \partial_t w=\nu_{\alpha,\beta}\Delta w-(\mathcal K w)\cdot\nabla w-\nu_{\alpha,\beta}U'''
 \end{align*}
 admits a real two-dimensional local center manifold through the shear equilibrium $w_*=U'$, invariant under horizontal translations. In a complex coordinate $z$ centered at the equilibrium, the translation $w(x,y)\mapsto w(x+s,y)$ acts as $z\mapsto \mathrm{e}^{\mathrm{i}\alpha s}z$, and the restricted dynamics are given by
 \begin{align*}
  \frac{\mathrm d z}{\mathrm dt}=\ell|z|^2z+O(|z|^5),\qquad \mathrm{Re}\ell<0,\quad \mathrm{Im}\ell>0.
 \end{align*}
\end{enumerate}
\end{theorem}
The proof of the theorem is given in \Cref{sec:zero-frequency-shear}.

\subsubsection{The cubic coefficient on the center manifold}

We first compute the cubic coefficient for even shear profiles on the critical viscosity curve $\nu_U$ in \eqref{sp:critical-curve}. The formula below relates the cubic twist to a directional derivative of $\nu_{\#}$ in \eqref{sp:profile-coefficients} and will be used to cancel the linear frequency while retaining a nonzero cubic twist in the proof of Theorem~\ref{sp:zero-center}.

\begin{proposition}
\label{sp:cubic-coefficient}
Let $U$ belong to a sufficiently small fixed $H^m$-neighborhood of $-\cos2y$ within the real even mean-zero profiles. For all sufficiently small $\alpha>0$, set
\begin{align*}
 \nu_c=\nu_U(\alpha),\qquad
 \mathsf R_U(\alpha)=\operatorname{Im}\lambda_{\nu_c,U,\alpha}^{(1)}.
\end{align*}
Then the Navier--Stokes equation
\begin{align}\label{eq:NSUequilibrium}
  \partial_t w + (\mathcal K w)\cdot\nabla w=\nu_{c}\Delta w-\nu_{c}U'''
\end{align}
admits a real two-dimensional local center manifold through $w_*=U'$, invariant under horizontal translations. Its reduced equation can be written as
\begin{align}\label{eq:reduced-center-equation}
 \frac{\mathrm d z}{\mathrm dt}=\mathrm{i}\mathsf R_U(\alpha)z+\ell|z|^2z+O(|z|^5).
\end{align}
The complex coordinate is chosen so that horizontal translation by $s$ acts as $z\mapsto \mathrm{e}^{\mathrm{i}\alpha s}z$ and the vertical profile of the center eigenfunction in $\mathbb S_1$ has $L^2(\mathbb T)$ norm one. Then
\begin{align}\label{sp:cubic-expansion}
 \ell=-\frac{2\|\Delta_y^{-1}U\|_2^2}{\nu_0(U)\|U\|_2^2}\alpha^2+\mathrm{i}\Xi_U\alpha^3+O(\alpha^4),
\end{align}
where
\begin{align}\label{sp:twist-directional-identity}
 \Xi_U=-\frac{13}{3\nu_0(U)^2\|U\|_2^2}\,D\nu_{\#}(U)[\Delta_y^{-1}U].
\end{align}
The $O(\alpha^4)$ remainder is uniform on the chosen profile neighborhood.
\end{proposition}

\begin{proof}
For each fixed $U,\alpha$, we keep the notation $\nu_c=\nu_U(\alpha)$ and $w_*=U'$. We use the symmetric bilinear map in \eqref{eq:symmetrized-bilinear}.

\emph{Step 1: Existence of a local center manifold.}
By \eqref{eq:NSUequilibrium}, the perturbation $v=w-w_*$ around the equilibrium $w_*$ satisfies
\begin{align}\label{eq:shear-perturbation}
 \partial_t v=\mathcal L_{\nu_c,U,\alpha}v+\mathscr B(v, v).
\end{align}
On $X=H^1_0(\mathbb T_\alpha^2;\mathbb R)$, the lower-order part $\mathcal L_{\nu_c,U,\alpha}-\nu_c\Delta$ in \eqref{sp:full-operator} is bounded from $H^2_0$ to $H^1_0$. Hence $\mathcal L_{\nu_c,U,\alpha}$ generates an analytic $C_0$-semigroup with domain $H^3_0$, and, for sufficiently large $\rho>0$,
\begin{align*}
 D\bigl((\rho I-\mathcal L_{\nu_c,U,\alpha})^{1/2}\bigr)=H^2_0
\end{align*}
with equivalent norms; see \cite[Corollary~1.4.5 and Theorem~1.4.6]{Henry}. The estimate
\begin{align*}
 \|(\mathcal K u)\cdot\nabla v\|_{H^1}
 \le C\|\mathcal K u\|_{W^{1,\infty}}\|v\|_{H^2}
 \le C\|u\|_{H^2}\|v\|_{H^2}
\end{align*}
and incompressibility show that $v\to \mathscr B(v, v)$ is a continuous quadratic map from $H^2_0$ to $H^1_0$, hence $C^\infty$.

By elliptic regularity, the realizations of $\mathcal L_{\nu_c,U,\alpha}$ on $L^2_0$ and $H^1_0$ have the same spectrum and algebraic multiplicities. Corollary~\ref{sp:full-gap} therefore gives a real two-dimensional center space $E_c$ and a strictly stable complementary spectrum on $H^1_0$. Applying Theorem~\ref{app:parabolic-center-manifold} to \eqref{eq:shear-perturbation} with $\vartheta=1/2$ and $r=5$ yields a $C^5$ local center manifold in $H^2_0$. In the original vorticity variable, it has the form
\begin{align}\label{eq:Mcloc}
 \mathcal M^c_{\mathrm{loc}}=\{w_*+\xi+h(\xi):\xi\in V\},
\end{align}
where  $h:V\subset E_c\to(I-P_c)H^2_0$ is $C^5$, with $h(0)=Dh(0)=0$ and $P_c:H\to E_c$ is the center spectral projection.

Horizontal translations $T_sw(x,y)=w(x+s,y)$ form a compact group of isometries that fixes $w_*$ and leaves the equation \eqref{eq:NSUequilibrium} invariant. The graph map $h$ above can therefore be chosen on a translation-invariant neighborhood $V$ of zero in $E_c$ so that $h(T_s\xi)=T_sh(\xi)$ for all $\xi\in V$ and $s\in\mathbb R$; see \cite[Chapter~2, Theorem~3.13]{HaragusIooss}.

By Corollary~\ref{sp:full-gap}, let $\mathfrak q(y)$ be an eigenfunction of $\mathcal L_{\nu_c,U,\alpha}^{(1)}$ corresponding to its purely imaginary eigenvalue $\mathrm{i}\mathsf R_U(\alpha)$, normalized by $\|\mathfrak q\|_2=1$. Then the real center space $E_c\subset(\mathbb S_1\oplus\mathbb S_{-1})\cap H$ is parametrized by
\begin{align}\label{eq:center-coordinate}
 \xi(z)(x,y)=z\mathrm{e}^{\mathrm{i}\alpha x}\mathfrak q(y)+\bar z \mathrm{e}^{-\mathrm{i}\alpha x}\overline{\mathfrak q(y)},\qquad z\in\mathbb C.
\end{align}
Direct computation shows $T_s \xi(z)=\xi\left(\mathrm{e}^{\mathrm{i} \alpha s} z\right)$, i.e., $T_s$ acts on $E_c$ as $z\mapsto \mathrm{e}^{\mathrm{i}\alpha s}z$. The resulting $C^5$ parametrization $w=\mathbf U(z)=w_*+\xi(z)+h(\xi(z))$, with $\mathbf U(0)=w_*$, and the reduced equation $\frac{\mathrm d z}{\mathrm dt}=f(z)$ satisfy
\begin{align*}
 T_s\mathbf U(z)=\mathbf U(\mathrm{e}^{\mathrm{i}\alpha s}z),\qquad
 f(\mathrm{e}^{\mathrm{i}\alpha s}z)=\mathrm{e}^{\mathrm{i}\alpha s}f(z).
\end{align*}
The second identity permits a Taylor monomial $z^m\bar z^n$ only when $m-n=1$. Thus the $C^5$ Taylor expansion, together with the center eigenvalue $\mathrm{i}\mathsf R_U(\alpha)$ on $\mathbb S_1$, gives
\begin{align}\label{eq:reduced-proof}
 \frac{\mathrm d z}{\mathrm dt}=\mathrm{i}\mathsf R_U(\alpha)z+\ell|z|^2z+O(|z|^5)
\end{align}
as required in \eqref{eq:reduced-center-equation}.
We next compute the cubic coefficient $\ell$.

\emph{Step 2: Eigenvector expansions.}
Choose the remaining phase of $\mathfrak q$ so that $P_0\mathfrak q$ is purely imaginary with negative imaginary part, and let $\mathfrak q_{\dagger}$ be an eigenfunction of $(\mathcal L_{\nu_c,U,\alpha}^{(1)})^*$ corresponding to $-\mathrm{i}\mathsf R_U(\alpha)$, normalized by $\langle \mathfrak q,\mathfrak q_{\dagger}\rangle=1$. Since $U$ is even, reflection in $y$ commutes with the block and its adjoint. By simplicity, the reflection of $\mathfrak q$ is a scalar multiple of $\mathfrak q$. Since $P_0\mathfrak q\ne0$ and reflection preserves the mean, this multiple equals one, so $\mathfrak q$ is even. The adjoint eigenfunction $\mathfrak q_{\dagger}$ is also even by simplicity and the normalization $\langle \mathfrak q,\mathfrak q_{\dagger}\rangle=1$.

Reconstructing the eigenfunction through \eqref{sp:mean-system} and normalizing it, using \eqref{sp:profile-coefficients}, \eqref{sp:critical-curve} and \eqref{eq:AnuUepsilon-inverse}, gives
\begin{align}\label{sp:q-expansion}
 \begin{split}
  P_0\mathfrak q=-\frac{\mathrm{i}\alpha\nu_0(U)}{\|U\|_2}+O(\alpha^3),\quad \text{ and }
  P_{\neq0}\mathfrak q=\frac{U}{\|U\|_2}+\frac{\mathrm{i}\alpha \Delta_y^{-1}P_{\neq0}^{U}U}{\nu_0(U)\|U\|_2}+O_{H^3}(\alpha^2).
 \end{split}
\end{align}
Likewise, the adjoint expansion is
\begin{align}\label{sp:p-expansion}
 \begin{split}
  P_0\mathfrak q_{\dagger}&=-\frac{\mathrm{i}\|U\|_2}{\alpha\nu_0(U)}+O(\alpha),\\
  P_{\neq0}\mathfrak q_{\dagger}&=\frac{\alpha^2\|U\|_2}{\nu_0(U)^2}\Delta_y^{-2}U
  -\frac{\mathrm{i}\alpha^3\|U\|_2}{\nu_0(U)^3}\Delta_y^{-1}(P_{\neq0}^{U})^*\Delta_y^{-2}U+O_{H^3}(\alpha^4),
 \end{split}
\end{align}
where, by \eqref{eq:Pneq0U}, $(P_{\neq0}^{U})^*v=P_{\neq0}(Uv-\Delta_y^{-1}P_{\neq0}((\Delta_y U)v))$.
For \eqref{sp:p-expansion}, to make the pairing with $\mathfrak q$ equal to one at leading order, first choose an adjoint eigenfunction with mean $-\mathrm{i}\|U\|_2/(\alpha\nu_0(U))$ in view of \eqref{sp:q-expansion}. The subsequent normalization $\langle \mathfrak q,\mathfrak q_{\dagger}\rangle=1$ multiplies the eigenfunction by $1+O(\alpha^2)$ and therefore changes its nonmean part only by $O_{H^3}(\alpha^4)$. The expansion for \eqref{eq:AnuUepsilon-inverse} also applies to the adjoint inverse and gives uniform expansions from $H^1_0$ to $H^3_0$, since $\Delta_y^{-1}:H^1_0\to H^3_0$ is bounded and $P_{\neq0}^{U}$ and its adjoint are uniformly bounded on $H^1_0$. Together with \eqref{sp:critical-curve} and the above normalization, these expansions give uniform remainders in \eqref{sp:q-expansion} and \eqref{sp:p-expansion}.

\emph{Step 3: The quadratic center graph.} Since $h(0)=D h(0)=0$ in \eqref{eq:Mcloc}, the graph function has the Taylor expansion
\begin{align*}
      h(\xi(z))=z^2 \mathsf h_{20}(x, y)+z \bar{z} \mathsf h_{11}(x, y)+\bar{z}^2 \mathsf h_{02}(x, y)+O_{H^2}\left(|z|^3\right).
\end{align*}
The equivariance $T_s h(\xi(z))=h(\xi(\mathrm{e}^{\mathrm{i}\alpha s}z))$ from Step~1
gives
\begin{align*}
 \mathsf h_{20}=\mathrm{e}^{2\mathrm{i}\alpha x}h_{20}(y)\in\mathbb S_2,\qquad
 \mathsf h_{11}=h_{11}(y)\in\mathbb S_0,\qquad
 \mathsf h_{02}=\mathrm{e}^{-2\mathrm{i}\alpha x}h_{02}(y)\in\mathbb S_{-2}.
\end{align*}
Consequently,
\begin{align}\label{eq:quadratic-h}
      \begin{aligned}
            h(\xi(z))=  z^2 h_{20}(y) \mathrm{e}^{2 \mathrm{i} \alpha x}+|z|^2 h_{11}(y) +\bar{z}^2 \overline{h_{20}(y)} \mathrm{e}^{-2 \mathrm{i} \alpha x}+O_{H^2}\left(|z|^3\right),
      \end{aligned}
\end{align}
where we used the fact that $h$ is real-valued. We now determine the quadratic coefficients $h_{20}$ and $h_{11}$ needed to compute the cubic coefficient $\ell$ in \eqref{sp:cubic-expansion}.  Along the center manifold \eqref{eq:Mcloc}, $v(t)=\xi(t)+h(\xi(t))$ satisfies the perturbed equation \eqref{eq:shear-perturbation} with $P_c v(t)=\xi(t)$ and  $\quad\left(I-P_c\right) v(t)=h(\xi(t))$.  The center--stable splitting therefore yields
\begin{align}\label{eq:center-stable}
\begin{aligned}
\frac{\mathrm d \xi}{\mathrm dt}& =\mathcal{L}_{\nu_c, U, \alpha} \xi+P_c \mathscr B(\xi+h(\xi), \xi+h(\xi)), \\
\frac{\mathrm d}{\mathrm dt} h(\xi) & =\mathcal{L}_{\nu_c, U, \alpha} h(\xi)+\left(I-P_c\right) \mathscr B(\xi+h(\xi), \xi+h(\xi)) .
\end{aligned}
\end{align}
By \eqref{eq:reduced-proof},
$\frac{\mathrm d z}{\mathrm dt}=\mathrm{i}\mathsf R_U(\alpha)z+O(|z|^3)$.
Substituting \eqref{eq:center-coordinate} and \eqref{eq:quadratic-h}
into the second equation of \eqref{eq:center-stable} and comparing
the quadratic terms in $\mathbb S_2$ and $\mathbb S_0$ gives
\begin{align}\label{sp:homological}
 \begin{split}
  h_{20}&=\left(2\mathrm{i}\mathsf R_U(\alpha)-\mathcal L_{\nu_c,U,\alpha}^{(2)}\right)^{-1}\mathscr B^{1,1}(\mathfrak q,\mathfrak q),\\
  h_{11}&=-2(\nu_c\Delta_y)^{-1}\mathscr B^{1,-1}(\mathfrak q,\bar{\mathfrak q}).
 \end{split}
\end{align}
Here $\mathscr B^{k,l}(f,g)$ denotes the vertical profile of the
interaction in $\mathbb S_{k+l}$ given by \eqref{eq:horizontal-sector-interaction},
so that
\begin{align}\label{sp:bilinear-vertical}
      \mathscr B(f\mathrm{e}^{\mathrm{i}\alpha kx},g\mathrm{e}^{\mathrm{i}\alpha lx})=\mathrm{e}^{\mathrm{i}\alpha(k+l)x}\mathscr B^{k,l}(f,g).
\end{align}
For nonzero input wavevectors $\boldsymbol{\xi}_{(k,n)}=(\alpha k,n)$
and $\boldsymbol{\xi}_{(l,m)}=(\alpha l,m)$,
\eqref{eq:symmetrized-bilinear} and \eqref{sp:bilinear-vertical}
give the Fourier symbol
\begin{align}\label{sp:bilinear-symbol}
 \mathscr B^{k,l}_{n,m}=\frac\alpha2(km-ln)\left(\frac1{n^2+k^2\alpha^2}-\frac1{m^2+l^2\alpha^2}\right).
\end{align}
For vertically even inputs the output is vertically odd.
Thus $\mathscr B^{1,1}(\mathfrak q,\mathfrak q)$ and
$\mathscr B^{1,-1}(\mathfrak q,\bar{\mathfrak q})$ are the odd vertical
profiles of the interactions in $\mathbb S_2$ and $\mathbb S_0$,
respectively. As $\mathsf{R}_U(\alpha)=O(\alpha^3)$ by \eqref{sp:imag-expansion}, it follows from \eqref{sp:block} and \eqref{sp:critical-curve} that
\begin{align*}
 2\mathrm{i}\mathsf R_U(\alpha)-\mathcal L_{\nu_c,U,\alpha}^{(2)}
 =-\nu_0(U)\Delta_y+O_{\mathcal L(H^4_{\rm odd},H^2_{\rm odd})}(\alpha)
\end{align*}
uniformly on the chosen profile neighborhood. Since $-\nu_0(U)\Delta_y:H^4_{\rm odd}\to H^2_{\rm odd}$ has a uniformly bounded inverse, a Neumann-series expansion  gives
\begin{align}\label{sp:odd-inverse}
 \left\|(2\mathrm{i}\mathsf R_U(\alpha)-\mathcal L_{\nu_c,U,\alpha}^{(2)})^{-1}\right\|_{H^2_{\rm odd}\to H^4_{\rm odd}}\le C.
\end{align}

Set
\begin{align}\label{eq:Uflatsharphat}
      U_{\flat}=\Delta_y^{-1}U, \quad  U_{\sharp}=\Delta_y^{-1}P_{\neq0}^{U}U, \quad \widehat{U}=\Delta_y^{-1}\!\left(U_{\sharp}'+P_{\neq0}^{U}U_{\flat}'\right)
\end{align}
with $P_{\neq0}^{U}$ defined in \eqref{eq:Pneq0U}.
The identity $U_{\sharp}=(U_{\flat}')^2-U_{\flat}U-2\nu_0(U)^2$ gives $U_{\sharp}'=U_{\flat}'U-U_{\flat}U'$. Substitution of \eqref{sp:q-expansion} into \eqref{eq:symmetrized-bilinear} yields
\begin{align}\label{sp:quadratic-expansion}
 \begin{split}
  \mathscr B^{1,1}(\mathfrak q,\mathfrak q)&=-\frac{\nu_0(U)}{\|U\|_2^2}U'-\frac{2\mathrm{i}\alpha}{\|U\|_2^2}U_{\sharp}'+O_{H^2}(\alpha^2),\\
  \mathscr B^{1,-1}(\mathfrak q,\bar{\mathfrak q})&=-\frac{\nu_0(U)}{\|U\|_2^2}U'+O_{H^2}(\alpha^2).
 \end{split}
\end{align}
Substituting \eqref{sp:quadratic-expansion} into \eqref{sp:homological} and expanding the inverses, using \eqref{sp:critical-curve}, \eqref{sp:imag-expansion} and \eqref{sp:odd-inverse}, gives
\begin{align}\label{sp:graph-expansion}
 \begin{split}
  h_{20}&=\frac{1}{\|U\|_2^2}U_{\flat}'
          +\frac{2\mathrm{i}\alpha}{\nu_0(U)\|U\|_2^2}\widehat U
          +O_{H^4}(\alpha^2),\\
  h_{11}&=\frac{2}{\|U\|_2^2}U_{\flat}'
          +O_{H^4}(\alpha^2).
 \end{split}
\end{align}

\emph{Step 4: Evaluation of the cubic coefficient.}
On the center manifold, write $v=\xi(z)+h(\xi(z))$. Since $P_ch=0$ and $\langle \mathfrak q,\mathfrak q_{\dagger}\rangle=1$, we have $z=\langle v,\mathrm{e}^{\mathrm{i}\alpha x}\mathfrak q_{\dagger}\rangle_{L^2(\mathbb T_\alpha^2)}$ by \eqref{eq:center-coordinate}. Pairing \eqref{eq:shear-perturbation} with $\mathrm{e}^{\mathrm{i}\alpha x}\mathfrak q_{\dagger}$ therefore gives
\begin{align}\label{eq:cubic-z}
 \frac{\mathrm d z}{\mathrm dt}=\mathrm{i}\mathsf R_U(\alpha)z+\langle\mathscr B(v,v),\mathrm{e}^{\mathrm{i}\alpha x}\mathfrak q_{\dagger}\rangle_{L^2(\mathbb T_\alpha^2)}.
\end{align}
By symmetry and bilinearity,
\begin{align*}
 \mathscr B(v,v)=\mathscr B(\xi(z),\xi(z))+2\mathscr B(\xi(z),h(\xi(z)))+\mathscr B(h(\xi(z)),h(\xi(z))).
\end{align*}
By \eqref{eq:horizontal-sector-interaction}, the first term belongs to
$\mathbb S_{-2}\oplus\mathbb S_0\oplus\mathbb S_2$, so its center
projection vanishes. Since $h(\xi(z))=O_{H^2}(|z|^2)$ by \eqref{eq:quadratic-h}, the last term is of order four. Thus the cubic center term comes entirely from the interaction of $\xi(z)$ with the quadratic graph computed in Step~3.

Only the pairs of indices $(1,0)$ and $(-1,2)$ contribute to
$\mathbb S_1$ at cubic order. Their contributions are
\begin{align*}
 \mathscr B\bigl(z\mathrm{e}^{\mathrm{i}\alpha x}\mathfrak q,|z|^2h_{11}\bigr)
 &=z|z|^2\mathrm{e}^{\mathrm{i}\alpha x}\mathscr B^{1,0}(\mathfrak q,h_{11}),\\
 \mathscr B\bigl(\bar z \mathrm{e}^{-\mathrm{i}\alpha x}\bar{\mathfrak q},z^2\mathrm{e}^{2\mathrm{i}\alpha x}h_{20}\bigr)
 &=z|z|^2\mathrm{e}^{\mathrm{i}\alpha x}\mathscr B^{-1,2}(\bar{\mathfrak q},h_{20}).
\end{align*}
In view of \eqref{eq:cubic-z}, the coefficient of $z|z|^2$ in the reduced equation is
\begin{align}\label{sp:cubic-formula}
 \ell=\langle C_\alpha,\mathfrak q_{\dagger}\rangle,\qquad C_\alpha=2\mathscr B^{1,0}(\mathfrak q,h_{11})+2\mathscr B^{-1,2}(\bar{\mathfrak q},h_{20}),
\end{align}
where the pairing is now on $L^2(\mathbb T)$. The cubic and higher-order terms of the graph function $h$ contribute only terms of degree at least four to the reduced equation. As established in Step~1, translation equivariance excludes degree four, giving the remainder $O(|z|^5)$ in \eqref{eq:reduced-center-equation}.

With normalized integration on $\mathbb T$, put $\widetilde{U}=\Delta_y^{-2}U$, $\mathfrak A_U=\int(U_{\flat}')^2\widetilde{U}$ and $\mathfrak C_U=\int U_{\flat}^3$. Using \eqref{sp:q-expansion}, \eqref{sp:graph-expansion}, and \eqref{sp:bilinear-symbol}, a lengthy but direct computation yields
\begin{align}
 P_{\neq0}C_\alpha
 &=-\frac{3\nu_0(U)}{\|U\|_2^3}U
 +\frac{2\mathrm{i}\alpha}{\|U\|_2^3}P_{\neq0}\left[-\widehat U'-\left(U_{\flat}'\right)^2+\widetilde{U}'U'\right]
 +O_{H^2}(\alpha^2),\label{sp:C-perp}\\
 P_0C_\alpha
 &=-\frac{\mathrm{i}\|U_{\flat}\|_2^2}{\|U\|_2^3}\alpha^3
 -\frac{20\mathfrak A_U-23\mathfrak C_U}{2\nu_0(U)\|U\|_2^3}\alpha^4
 +O(\alpha^5).\label{sp:C-mean}
\end{align}
Pairing \eqref{sp:C-perp} and \eqref{sp:C-mean} with \eqref{sp:p-expansion}, and using \eqref{sp:cubic-formula}, gives \eqref{sp:cubic-expansion} with
\begin{align*}
 \Xi_U=\frac{13(\mathfrak C_U-\mathfrak A_U)}{\nu_0(U)^2\|U\|_2^2}.
\end{align*}
The identity $U_{\sharp}=(U_{\flat}')^2-U_{\flat}U-2\nu_0(U)^2$ and integration by parts give
\begin{align}\label{sp:frequency-integral}
 \nu_{\#}(U)=\langle U_{\sharp},U_{\flat}\rangle=3\int U_{\flat}\left(U_{\flat}'\right)^2.
\end{align}
Since the derivative of the linear map $U\mapsto U_{\flat}$ in the direction $U_{\flat}$ is $\widetilde{U}$, we obtain
\begin{align*}
 D\nu_{\#}(U)[U_{\flat}]
 =3\int\widetilde{U}\left(U_{\flat}'\right)^2+6\int U_{\flat}U_{\flat}'\widetilde{U}'
 =3(\mathfrak A_U-\mathfrak C_U).
\end{align*}
Substitution into the preceding formula for $\Xi_U$ proves \eqref{sp:twist-directional-identity}.

For the mean component, setting $m=-n$ in \eqref{sp:bilinear-symbol}
gives, for $n\ne0$,
\begin{align}\label{sp:mean-symbols}
 \mathscr B^{1,0}_{n,-n}=\frac{\alpha^3}{2n(n^2+\alpha^2)},\qquad
 \mathscr B^{-1,2}_{n,-n}=-\frac{3\alpha^3n}{2(n^2+\alpha^2)(n^2+4\alpha^2)}.
\end{align}
To justify the remainders, let $P_0v=0$. For either mixed interaction in \eqref{sp:cubic-formula}, suppressing its horizontal indices, \eqref{sp:bilinear-symbol} and \eqref{sp:mean-symbols} give
\begin{align*}
 |P_0\mathscr B(u,v)|
 &\le C\alpha^3\|P_{\neq0}u\|_{H^2}\|v\|_{H^2},\\
 \|P_{\neq0}\mathscr B(P_{\neq0}u,v)\|_{H^2}
 &\le C\alpha\|P_{\neq0}u\|_{H^3}\|v\|_{H^3},\\
 \|P_{\neq0}\mathscr B(P_0u,v)\|_{H^2}
 &\le C\alpha^{-1}|P_0u|\|v\|_{H^3}.
\end{align*}
The first estimate uses the exact mean symbols; the other two follow from Sobolev product estimates after separating the constant vertical input. The $O_{H^3}(\alpha^2)$ remainder in $P_{\neq0}\mathfrak q$ and the $O_{H^4}(\alpha^2)$ graph remainders therefore contribute $O_{H^2}(\alpha^2)$ to $P_{\neq0}C_\alpha$ and $O(\alpha^5)$ to $P_0C_\alpha$. The $O(\alpha^3)$ remainder in $P_0\mathfrak q$ contributes $O_{H^2}(\alpha^2)$ to the nonmean output. Together with $P_{\neq0}\mathfrak q_{\dagger}=O_{H^3}(\alpha^2)$, its $O_{H^3}(\alpha^4)$ remainder, and $P_0\mathfrak q_{\dagger}=-\mathrm{i}\|U\|_2/(\alpha\nu_0(U))+O(\alpha)$, these estimates give a uniform $O(\alpha^4)$ remainder in \eqref{sp:cubic-expansion}.

\end{proof}

We give further properties related to the shear \eqref{sp:three-harmonic} for the perturbation construction in \Cref{dt:section}. Let $\mathfrak q,\mathfrak q_{\dagger}$ be the corresponding right and adjoint eigenfunctions, with the normalization used in the  proof of \Cref{sp:cubic-coefficient}.

\begin{lemma}
 Let $U(y)=\beta\cos y-\cos2y+g\cos3y$ belong to the profile neighborhood in Proposition~\ref{sp:cubic-coefficient}, and set $\nu_c=\nu_U(\alpha)$. Set $v_2(y)=\mathrm{e}^{2\mathrm{i}y}$. Then, for all sufficiently small $\alpha>0$,
\begin{align}\label{sp:antilinear-row}
 \langle2\mathscr B^{-1,2}(\bar{\mathfrak q},v_2),\mathfrak q_{\dagger}\rangle
 =-\frac{\mathrm{i}}{8\nu_0(U)}\alpha^2+O(\alpha^3)\ne0.
\end{align}
The remainder is uniform for $(\beta,g)$ in a fixed sufficiently small neighborhood of zero.
\end{lemma}

\begin{proof}
By \eqref{sp:q-expansion}, \eqref{sp:bilinear-vertical} and \eqref{sp:bilinear-symbol}, we have
\begin{align*}
 2\mathscr B^{-1,2}(P_0\bar{\mathfrak q},v_2)
 =\left(-\frac2\alpha+\frac{2\alpha}{4+4\alpha^2}\right)(P_0\bar{\mathfrak q})v_2=-\frac{\nu_0(U)}{\|U\|_2}v_2'+O_{H^2}(\alpha^2).
\end{align*}
For the nonmean input, \eqref{sp:bilinear-vertical}, \eqref{sp:bilinear-symbol} and Sobolev product estimates give
\begin{align*}
 \|2\mathscr B^{-1,2}(P_{\neq0}\bar{\mathfrak q},v_2)\|_{H^2}
 \le C\alpha\|P_{\neq0}\mathfrak q\|_{H^3}
 \le C\alpha.
\end{align*}
Consequently,
\begin{align*}
 P_{\neq0}\bigl(2\mathscr B^{-1,2}(\bar{\mathfrak q},v_2)\bigr)
 =-\frac{\nu_0(U)}{\|U\|_2}v_2'+O_{H^2}(\alpha).
\end{align*}
Pairing this with the nonmean adjoint expansion \eqref{sp:p-expansion}, we obtain
\begin{align*}
 \left\langle P_{\neq0}\bigl(2\mathscr B^{-1,2}(\bar{\mathfrak q},v_2)\bigr),P_{\neq0}\mathfrak q_{\dagger}\right\rangle
 =-\frac{\alpha^2}{\nu_0(U)}\left\langle v_2',\Delta_y^{-2}U\right\rangle+O(\alpha^3)=\frac{\mathrm{i}}{16\nu_0(U)}\alpha^2+O(\alpha^3).
\end{align*}
For the mean component, the second identity in \eqref{sp:mean-symbols}  gives
\begin{align*}
 P_0\bigl(2\mathscr B^{-1,2}(\bar{\mathfrak q},v_2)\bigr)
 =2\mathscr B^{-1,2}_{-2,2}\widehat{\bar{\mathfrak q}}(-2)=\frac{6\alpha^3}{(4+\alpha^2)(4+4\alpha^2)}\widehat{\bar{\mathfrak q}}(-2) =-\frac{3\alpha^3}{16\|U\|_2}+O(\alpha^4).
\end{align*}
Here we used $\widehat{\bar{\mathfrak q}}(-2)=\overline{\widehat{\mathfrak q}(2)}=-1/(2\|U\|_2)+O(\alpha)$ by \eqref{sp:q-expansion} since the Fourier coefficient $\widehat U(-2)$ equals $-1/2$.
Using $P_0\mathfrak q_{\dagger}=-\mathrm{i}\|U\|_2/(\alpha\nu_0(U))+O(\alpha)$ from \eqref{sp:p-expansion}, we conclude that
\begin{align*}
 \left\langle P_0\bigl(2\mathscr B^{-1,2}(\bar{\mathfrak q},v_2)\bigr),P_0\mathfrak q_{\dagger}\right\rangle
 =P_0\bigl(2\mathscr B^{-1,2}(\bar{\mathfrak q},v_2)\bigr)\overline{P_0\mathfrak q_{\dagger}}=-\frac{3\mathrm{i}}{16\nu_0(U)}\alpha^2+O(\alpha^3).
\end{align*}
Adding the mean and nonmean pairings proves \eqref{sp:antilinear-row}. All remainder bounds are uniform by the corresponding bounds in \eqref{sp:q-expansion} and \eqref{sp:p-expansion}. Since $\nu_0(U)$ is bounded above and away from zero on the chosen neighborhood by \eqref{sp:profile-coefficients}, the pairing is nonzero for all sufficiently small $\alpha>0$.
\end{proof}

\subsubsection{Construction of the zero-frequency shear}\label{sec:zero-frequency-shear}

We now choose a three-harmonic profile for which the linear frequency vanishes, while the cubic twist from Proposition~\ref{sp:cubic-coefficient} remains positive.

\begin{proof}[Proof of Theorem~\ref{sp:zero-center}]
Consider $U_g(y)=\beta\cos y-\cos2y+g\cos3y$, with $\beta>0$ to be chosen small. For the more general profile $U_{b,g}=\beta\cos y+b\cos2y+g\cos3y$, the integral identity \eqref{sp:frequency-integral} and \eqref{eq:Uflatsharphat} give
\begin{align}\label{eq:nuUbg}
 \nu_{\#}(U_{b,g})=-\frac9{16}b\beta^2-\frac7{24}\beta bg.
\end{align}
At $b=-1$, the equation $\nu_{\#}(U_{g})=0$ has a unique solution $g_0=-27\beta/14$. The coefficients of $\Delta_y^{-1}U_{g_0}$ are
$(-\beta,1/4,-g_0/9)$ in the same cosine basis. Differentiating
\eqref{eq:nuUbg} in this direction at $(\beta,-1,g_0)$ gives
$D\nu_{\#}(U_{g_0})[\Delta_y^{-1}U_{g_0}]=-\beta^2/2$.
Hence \eqref{sp:twist-directional-identity} yields
\begin{align}\label{sp:Xi-positive}
 \Xi_{U_{g_0}}=\frac{13\beta^2}{6\nu_0(U_{g_0})^2\|U_{g_0}\|_2^2}>0.
\end{align}
Since $U_{g_0}\to-\cos2y$ in $H^m$ as $\beta\to0$, we may choose $\beta_0>0$ so that $U_{g_0}$ lies in the profile neighborhoods of Corollary~\ref{sp:full-gap} and Proposition~\ref{sp:cubic-coefficient} whenever $0<\beta<\beta_0$. Fix any such $\beta$ for the rest of the proof.

For each sufficiently small $\alpha>0$, we now choose $g$ so that the linear frequency in \eqref{eq:reduced-center-equation} vanishes.
Substituting \eqref{sp:critical-curve} into \eqref{sp:imag-expansion} gives the imaginary part of the eigenvalue
\begin{align}\label{sp:critical-frequency-expansion}
 \mathsf R_{U_g}(\alpha)= \mathrm{Im}\lambda_{\nu_{U_g}(\alpha),U_g,\alpha}^{(1)}=-\frac{\nu_{\#}(U_g)}{\nu_0(U_g)^2}\alpha^3+O(\alpha^5),
\end{align}
where the remainder and its derivative with respect to $g$ are both $O(\alpha^5)$, uniformly for $g$ near $g_0$. By Proposition~\ref{sp:long-wave}, $\alpha^{-3}\mathsf R_{U_g}(\alpha)$ extends real analytically through $\alpha=0$ and is even in $\alpha$. Its value at $\alpha=0$ vanishes at $g=g_0$ as $\nu_{\#}(U_{g_0})=0$, and its $g$-derivative there is $-7\beta/(24\nu_0(U_{g_0})^2)\ne0$ by \eqref{eq:nuUbg}. The analytic implicit-function theorem therefore gives $\alpha_0(\beta)>0$ such that for $\alpha \in\left(0, \alpha_0(\beta)\right)$, there is
\begin{align*}
 g_{\alpha,\beta}=g_0+O_\beta(\alpha^2),\quad  \text{so that }\mathsf R_{U_{g_{\alpha,\beta}}}(\alpha)=0.
\end{align*}
Set $U_{\alpha,\beta}=U_{g_{\alpha,\beta}}$ and
$\nu_{\alpha,\beta}=\nu_{U_{\alpha,\beta}}(\alpha)$.
This gives the shear in \eqref{sp:three-harmonic}. By
Corollary~\ref{sp:full-gap}, zero is semisimple with a two-dimensional
real eigenspace contained in $(\mathbb S_1\oplus\mathbb S_{-1})\cap H$, and the complementary
spectrum is strictly stable. Moreover, $U_{\alpha,\beta}\to U_{g_0}$ in $H^m$ as $\alpha\to0$, so \eqref{sp:Xi-positive} and continuity give $\Xi_{U_{\alpha,\beta}}>0$ for sufficiently small $\alpha$. Proposition~\ref{sp:cubic-coefficient} then gives the local center manifold and its reduced equation. Its linear term vanishes, and \eqref{sp:cubic-expansion} gives $\mathrm{Re}\ell<0$ and $\mathrm{Im}\ell>0$ after a further reduction of $\alpha_0(\beta)$.

It remains to prove \eqref{sp:unfolding-nondegeneracy}. Differentiating \eqref{sp:real-expansion} and using \eqref{sp:critical-curve} gives, at the selected parameters,
\begin{align*}
 \left.\partial_\nu\mathrm{Re}\lambda_{\nu,U_g,\alpha}^{(1)}\right|_{(\nu,g)=(\nu_{\alpha,\beta},g_{\alpha,\beta})}=-2\alpha^2+O(\alpha^4)\ne0.
\end{align*}
Along the critical viscosity curve \eqref{sp:critical-curve},
differentiating \eqref{sp:critical-frequency-expansion} and using
\eqref{eq:nuUbg} gives
\begin{align*}
 \left.\frac{\mathrm d}{\mathrm dg}\mathsf R_{U_g}(\alpha)\right|_{g=g_{\alpha,\beta}}
 =-\frac{7\beta}{24\nu_0(U_{\alpha,\beta})^2}\alpha^3+O_\beta(\alpha^5)\ne0.
\end{align*}
Indeed, \eqref{sp:critical-frequency-expansion} and $\mathsf R_{U_{\alpha,\beta}}(\alpha)=0$ imply $\nu_{\#}(U_{\alpha,\beta})=O_\beta(\alpha^2)$, so differentiating the denominator contributes only $O_\beta(\alpha^5)$. Since $\mathrm{Re}\lambda_{\nu_{U_g}(\alpha),U_g,\alpha}^{(1)}=0$, the chain rule yields
\begin{align*}
 \det D_{(\nu,g)}\bigl(\mathrm{Re}\lambda_{\nu,U_g,\alpha}^{(1)},\mathrm{Im}\lambda_{\nu,U_g,\alpha}^{(1)}\bigr)=\partial_\nu\mathrm{Re}\lambda_{\nu,U_g,\alpha}^{(1)}\frac{\mathrm d}{\mathrm dg}\mathsf R_{U_g}(\alpha)\ne0
\end{align*}
at $(\nu,g)=(\nu_{\alpha,\beta},g_{\alpha,\beta})$.
This proves \eqref{sp:unfolding-nondegeneracy} and completes the proof.
\end{proof}

\subsection{Parametric amplification and a uniformly attracting Hopf point}
\label{dt:section}

Fix $0<\beta<\beta_0$ and then $0<\alpha<\alpha_0(\beta)$ as in
Theorem~\ref{sp:zero-center}, reducing $\alpha$ if necessary so that
\eqref{sp:antilinear-row} is nonzero. Retain the notation
$g_{\alpha,\beta}$, $\nu_{\alpha,\beta}$, and $U$ from that theorem.
These reference data and the torus $\mathbb T_\alpha^2$ remain fixed
throughout this subsection. The reference parameter, equilibrium, and force are denoted by
\begin{align*}
 \eta_{\mathrm{ref}}
 =(\nu_{\alpha,\beta},g_{\alpha,\beta},0),\qquad
 U',\qquad -\nu_{\alpha,\beta}U'''.
\end{align*}
The aim of this subsection is to show that, in any sufficiently small neighborhood of the reference datum, there is an equilibrium point with the associated forcing that gives a two-dimensional center manifold with a cubic twist ratio exceeding any prescribed finite bound, thereby proving \Cref{dt:realization} below.

Let $\mathfrak q,\mathfrak q_{\dagger}$ be the corresponding right and
adjoint eigenfunctions, with the normalization used in
Proposition~\ref{sp:cubic-coefficient}. By Theorem~\ref{sp:zero-center}, the corresponding eigenvalue is zero, and the reference center eigenspace is
\begin{align}\label{eq:reference-center-space}
 E_{\eta_{\rm ref}}^c=\left\{z\mathfrak q(y)\mathrm{e}^{\mathrm{i}\alpha x}+\bar z\,\overline{\mathfrak q}(y)\mathrm{e}^{-\mathrm{i}\alpha x}: \, z\in\mathbb C\right\}
 \subset (\mathbb S_1\oplus\mathbb S_{-1})\cap H
\end{align}
and the cubic term in the reduced equation is
\begin{align}\label{dt:base-cubic}
 \ell_{\rm ref}|z|^2z,\qquad
 \mathrm{Re}\ell_{\rm ref}<0,\quad
 \mathrm{Im}\ell_{\rm ref}>0.
\end{align}
The coefficient $\ell_{\rm ref}$ is fixed with the reference data.
For a prescribed force $F$, the equation is
\begin{align}\label{dt:forced-equation}
 \partial_t w+(\mathcal K w)\cdot\nabla w=\nu\Delta w+F.
\end{align}
We vary $\eta=(\nu,g,r)$ near $\eta_{\mathrm{ref}}$ with precision $\varepsilon$ to unfold this zero center
into a Hopf pair near the equilibrium vorticity with force
\begin{align}\label{dt:equilibrium-family}
 w_\eta=U_g'+2r\cos(2\alpha x+2y),\qquad
 F_\eta=-\nu\Delta w_\eta+(\mathcal K w_\eta)\cdot\nabla w_\eta
\end{align}
where
\begin{align*}
 U_g=U+(g-g_{\alpha,\beta})\cos3y
 =\beta\cos y-\cos2y+g\cos3y
\end{align*}
is as in Theorem~\ref{sp:zero-center}  with $g$ varying near the fixed $g_{\alpha,\beta}$.
The nonzero coefficient $\mathrm{Im}\ell_{\rm ref}$ will then be amplified
to exceed any prescribed finite bound on the cubic twist ratio.

\begin{theorem}\label{dt:realization}
For every $R<\infty$, there exist $\varepsilon_*>0$, $r_*>0$,
and a family $(\nu_\varepsilon,w_\varepsilon,F_\varepsilon)$,
real analytic through $\varepsilon=0$, where
$w_\varepsilon,F_\varepsilon$ are real trigonometric polynomials
on the fixed torus $\mathbb T_\alpha^2$ having only even
horizontal Fourier indices, such that for every $0<\varepsilon\le\varepsilon_*$, the viscosity
$\nu_\varepsilon>0$ and $w_\varepsilon$ is an equilibrium of
\eqref{dt:forced-equation} at viscosity $\nu_\varepsilon$ and
force $F_\varepsilon$, and for every fixed finite Sobolev index $m$,
\begin{align}\label{dt:reference-convergence}
 \left\|w_\varepsilon-U'\right\|_{H^m}
 +\left\|F_\varepsilon+\nu_{\alpha,\beta}U'''\right\|_{H^m}
 +|\nu_\varepsilon-\nu_{\alpha,\beta}|
 =O_m(\varepsilon).
\end{align}
Furthermore, the following properties hold.
\begin{enumerate}[label=\textup{(\roman*)}]
\item
The linearization $\mathcal L_\varepsilon$ at $w_\varepsilon$
has algebraically simple eigenvalues $\pm \mathrm{i}\gamma_\varepsilon$,
with $\gamma_\varepsilon>0$. There exists $g_{\natural}>0$,
independent of $\varepsilon$, such that
\begin{align*}
 \operatorname{spec}(\mathcal L_\varepsilon)
 \setminus\{\pm \mathrm{i}\gamma_\varepsilon\}
 \subset\{z\in\mathbb C:\operatorname{Re}z\le-2g_{\natural}\}.
\end{align*}

\item
There is a real two-dimensional $C^5$ local center manifold
through $w_\varepsilon$. In a complex coordinate $z$ centered
at $w_\varepsilon$, its restricted dynamics  have the Hopf normal form
\begin{align}\label{dt:hopf-normal-form}
 \frac{\mathrm d z}{\mathrm dt}=\mathrm{i}\gamma_\varepsilon z
       +\ell_\varepsilon|z|^2z+O_\varepsilon(|z|^5),
 \quad \text{ where }
 \operatorname{Re}\ell_\varepsilon<0,\qquad
 \frac{|\operatorname{Im}\ell_\varepsilon|}
      {-\operatorname{Re}\ell_\varepsilon}>R.
\end{align}

\item
The ball $B_H(w_\varepsilon,r_*)$ is contained in the basin
of attraction of $w_\varepsilon$. For every $\delta_*>0$,
there is $T(\delta_*)<\infty$, independent of $\varepsilon$
and of the initial state in this ball, such that the
corresponding solution satisfies
\begin{align*}
 \|w(t)-w_\varepsilon\|_H<\delta_*,
 \qquad t\ge T(\delta_*),\quad
 0<\varepsilon\le\varepsilon_*.
\end{align*}
\end{enumerate}

\end{theorem}

\subsubsection{A scalar trace condition and a fixed-phase perturbation}
With $\mathbf U_r=2r\cos(2\alpha x+2y)$, the force in
\eqref{dt:equilibrium-family} is
\begin{align*}
 F_\eta=-\nu U_g'''+4\nu(1+\alpha^2)\mathbf U_r
 +\left(U_g+\frac{1}{4(1+\alpha^2)}\Delta_y U_g\right)\partial_x\mathbf U_r.
\end{align*}
For the perturbation $v=w-w_\eta$ near the equilibrium $w_\eta$, using $\mathscr B$ from \eqref{eq:symmetrized-bilinear}, we obtain
\begin{align}\label{dt:perturbation-equation}
 \partial_t v=\mathcal L_\eta v+\mathscr B(v,v),
 \quad \text{ where } \mathcal L_\eta v
 =\nu\Delta v+2\mathscr B(w_\eta,v)
\end{align}
At $\eta=\eta_{\mathrm{ref}}$, $\mathcal L_\eta$ coincides with
the shear linearization $\mathcal L_{\nu_{\alpha,\beta},U,\alpha}$
in \eqref{sp:full-operator}.
For $r=0$ the operator $\mathcal L_\eta$ preserves each $\mathbb S_k$.
For general $r$, \eqref{dt:equilibrium-family} and
\eqref{eq:horizontal-sector-interaction} give
\begin{align}\label{eq:sector-shifts}
 \mathcal L_\eta\bigl(D(\mathcal L_\eta)\cap\mathbb S_k\bigr)
 \subset\mathbb S_{k-2}\oplus\mathbb S_k\oplus\mathbb S_{k+2}.
\end{align}
Thus the subspaces with even and odd horizontal Fourier indices
remain invariant.

We first describe the linear dynamics associated with the two
eigenvalues near zero in the fixed coordinates of the reference
center space $E_{\eta_{\rm ref}}^c$ in \eqref{eq:reference-center-space}. Choose a positively oriented circle $\Gamma$ centered
at zero that encloses no spectrum of
$\mathcal L_{\eta_{\mathrm{ref}}}$ other than zero. For $\eta$
sufficiently close to $\eta_{\mathrm{ref}}$, the same circle lies
in the resolvent set of $\mathcal L_\eta$. On the complexification
of $L^2_0(\mathbb T_\alpha^2;\mathbb R)$, define the Riesz projection
\begin{align}\label{eq:riesz-center-projection}
 P_\eta^{\mathrm c}
 =\frac{1}{2\pi \mathrm{i}}\int_\Gamma
   (\zeta I-\mathcal L_\eta)^{-1}\,\mathrm d\zeta.
\end{align}
Since $\mathcal L_\eta$ is real and $\Gamma$ is symmetric about the
real axis, this projection preserves $L^2_0(\mathbb T_\alpha^2;\mathbb R)$. Its real range
$E_\eta^{\mathrm c}:=P_\eta^{\mathrm c}H$ is two-dimensional and
lies in $D(\mathcal L_\eta)$. Moreover,
$P_\eta^{\mathrm c}$ commutes with $\mathcal L_\eta$, so
$E_\eta^{\mathrm c}$ is invariant under the linearized evolution.

To represent these varying spaces in fixed coordinates, use the
restriction of $P_\eta^{\mathrm c}$ to the reference center space $E_{\eta_{\rm ref}}^c$.
It is an isomorphism onto $E_\eta^{\mathrm c}$ for $\eta$ close to
$\eta_{\mathrm{ref}}$, since
$P_\eta^{\mathrm c}\to P_{\eta_{\mathrm{ref}}}^{\mathrm c}$
in operator norm. By the resolvent identity and elliptic regularity,
for every fixed $s\ge0$,
\begin{align}\label{eq:converge-spectral-proj}
 \|P_\eta^c-P_{\eta_{\rm ref}}^c\|_{\mathscr L(H^s)}
 +\|(P_\eta^c)^*-(P_{\eta_{\rm ref}}^c)^*\|_{\mathscr L(H^s)}
 \longrightarrow0
 \quad\text{as }\eta\to\eta_{\rm ref}.
\end{align}
Thus the real-linear map
\begin{align}\label{eq:Jeta}
 \mathcal J_\eta z
 :=P_\eta^{\mathrm c}
 \bigl(z\mathfrak q(y)\mathrm{e}^{\mathrm{i}\alpha x}
       +\bar z\,\overline{\mathfrak q(y)}\mathrm{e}^{-\mathrm{i}\alpha x}\bigr),
 \qquad z\in\mathbb C,
\end{align}
provides coordinates on $E_\eta^{\mathrm c}$ using the fixed
reference eigenfunction $\mathfrak q$.
For each fixed $\eta$, writing $v(t)=\mathcal J_\eta z(t)$
in the linearized equation
$\partial_t v=\mathcal L_\eta v$, with
$v(t)\in E_\eta^{\mathrm c}$, gives
\begin{align}\label{eq:linear-ref-center}
 \frac{\mathrm d z}{\mathrm dt}
 =\mathcal J_\eta^{-1}\mathcal L_\eta\mathcal J_\eta z.
\end{align}
The operator on the right is a real-linear map on $\mathbb C$,
and hence has a unique representation
\begin{align}\label{dt:matrix-map}
 \frac{\mathrm d z}{\mathrm dt}=A(\nu,g,r)z+B(\nu,g,r)\bar z.
\end{align}
The common-domain analytic dependence of $\mathcal L_\eta$
implies that both $P_\eta^{\mathrm c}$ and
$\mathcal L_\eta P_\eta^{\mathrm c}$ depend real analytically on
$\eta$, by their resolvent integral formulas. The coordinate
identification above therefore makes $A$ and $B$ real-analytic
functions of $(\nu,g,r)$.

\begin{lemma}\label{dt:matrix-ift}
For each fixed $0<\rho<1$, there is a real-analytic parameter curve
$\eta_\varepsilon=(\nu_\varepsilon,g_\varepsilon,r_\varepsilon)
=\eta_{\mathrm{ref}}+O(\varepsilon)$ such that, after a real-analytic
rotation of the complex center coordinate, the linear equation \eqref{dt:matrix-map} is
\begin{align}\label{dt:target-matrix}
 \frac{\mathrm d z}{\mathrm dt}=\mathrm{i} A_\varepsilon z+B_\varepsilon\bar z,\quad \text{ where }
 A_\varepsilon=\varepsilon+O(\varepsilon^2),\qquad
 B_\varepsilon=\rho\varepsilon+O(\varepsilon^2),
\end{align}
and for all sufficiently small $\varepsilon>0$, we have
$0<B_\varepsilon<A_\varepsilon$ and
$\rho_\varepsilon:=B_\varepsilon/A_\varepsilon
=\rho+O(\varepsilon)$.
\end{lemma}

\begin{proof}
By Theorem~\ref{sp:zero-center}, zero is a semisimple eigenvalue
at $\eta_{\mathrm{ref}}$. Hence
\begin{align*}
 A(\eta_{\mathrm{ref}})=B(\eta_{\mathrm{ref}})=0,
 \qquad
 P_{\eta_{\mathrm{ref}}}^{\mathrm c}
 \mathcal L_{\eta_{\mathrm{ref}}}=0
\end{align*}
on the common operator domain.
Comparing \eqref{eq:linear-ref-center} and \eqref{dt:matrix-map} gives
\begin{align*}
 \mathcal L_\eta\mathcal J_\eta z
 =\mathcal J_\eta\bigl(A(\eta)z+B(\eta)\bar z\bigr).
\end{align*}
Differentiating with respect to $r$ at $\eta_{\mathrm{ref}}$
and applying $P_{\eta_{\mathrm{ref}}}^{\mathrm c}$ eliminates
the terms involving $\partial_r\mathcal J_\eta$ and gives
\begin{align}\label{eq:differentiation-at-ref}
 \mathcal J_{\eta_{\mathrm{ref}}}
 \bigl(
 \partial_r A(\eta_{\mathrm{ref}})z
 +\partial_r B(\eta_{\mathrm{ref}})\bar z
 \bigr)=
 P_{\eta_{\mathrm{ref}}}^{\mathrm c}
 \left.\partial_r\mathcal L_\eta
 \right|_{\eta=\eta_{\mathrm{ref}}}
 \mathcal J_{\eta_{\mathrm{ref}}}z.
\end{align}
By \eqref{eq:horizontal-sector-interaction}, the interaction before
projection lies in $\mathbb S_{-3}\oplus\mathbb S_{-1}\oplus\mathbb S_1\oplus\mathbb S_3$.
The projection $P_{\eta_{\rm ref}}^c$ annihilates
$\mathbb S_{-3}\oplus\mathbb S_3$.
Using \eqref{eq:reference-center-space}, \eqref{dt:equilibrium-family},
\eqref{dt:perturbation-equation} and the normalization
$\langle\mathfrak q,\mathfrak q_{\dagger}\rangle=1$, we obtain
\begin{align*}
 P_{\eta_{\mathrm{ref}}}^{\mathrm c}\left.\partial_r\mathcal L_\eta
 \right|_{\eta=\eta_{\mathrm{ref}}}\mathcal{J}_{\eta_{\rm ref }} z
 &=
 2P_{\eta_{\mathrm{ref}}}^{\mathrm c}\mathscr B\bigl(
 \mathrm{e}^{2\mathrm{i}\alpha x+2\mathrm{i}y}+\mathrm{e}^{-2\mathrm{i}\alpha x-2\mathrm{i}y},z \mathfrak q(y) \mathrm{e}^{\mathrm{i} \alpha x}+\bar{z} \bar{\mathfrak q}(y) \mathrm{e}^{-\mathrm{i} \alpha x}
 \bigr)\\
 & = P_{\eta_{\mathrm{ref}}}^{\mathrm c}\left(2 \bar{z} \mathscr B^{-1,2}\left(\bar{\mathfrak q}, \mathrm{e}^{2 \mathrm{i} y}\right) \mathrm{e}^{\mathrm{i} \alpha x}+ 2 z \mathscr B^{1,-2}\left(\mathfrak q, \mathrm{e}^{-2 \mathrm{i} y}\right) \mathrm{e}^{-\mathrm{i} \alpha x}\right)\\
 &=\mathcal{J}_{\eta_{\rm ref }}\left(\left\langle 2 \mathscr B^{-1,2}\left(\bar{\mathfrak q}, \mathrm{e}^{2 \mathrm{i} y}\right), \mathfrak q_{\dagger}\right\rangle \bar{z}\right).
\end{align*}
Comparing this with \eqref{eq:differentiation-at-ref} and using injectivity of $\mathcal{J}_{\eta_{\rm ref }}$ gives
\begin{align}\label{dt:matrix-derivatives}
 \partial_r A(\eta_{\mathrm{ref}})=0,\qquad
 \partial_r B(\eta_{\mathrm{ref}})
 =\langle2\mathscr B^{-1,2}(\bar{\mathfrak q},\mathrm{e}^{2\mathrm{i}y}),\mathfrak q_{\dagger}\rangle\ne0,
\end{align}
where the nonvanishing follows from
\eqref{sp:antilinear-row}.

For $r=0$, the Riesz projection $P_\eta^{\mathrm c}$ preserves each
$\mathbb S_k$, and $\mathcal L_\eta$ acts on the complex line
$P_\eta^{\mathrm c}\mathbb S_1$ by multiplication by
$\lambda_{\nu,U_g,\alpha}^{(1)}$. Thus
\eqref{dt:matrix-map} gives
\begin{align}\label{eq:AB-at-r0}
 B(\nu,g,0)=0,\qquad
 A(\nu,g,0)=\lambda_{\nu,U_g,\alpha}^{(1)}.
\end{align}
Consequently, \eqref{eq:viscosity-derivative} and
\eqref{sp:critical-curve} give
\begin{align*}
 \partial_\nu\operatorname{Re}A(\eta_{\mathrm{ref}})
 =-2\alpha^2+O(\alpha^4)<0.
\end{align*}
The analytic implicit-function theorem therefore supplies
a real-analytic function $\nu=\mathsf v(g,r)$ near
$(g_{\alpha,\beta},0)$ such that
\begin{align*}
 \operatorname{Re}A(\mathsf v(g,r),g,r)=0,\qquad
 \mathsf v(g_{\alpha,\beta},0)=\nu_{\alpha,\beta}.
\end{align*}
Differentiating this identity with respect to $r$ and using
\eqref{dt:matrix-derivatives}, we obtain
\begin{align*}
 \partial_r\mathsf v(g_{\alpha,\beta},0)
 =
 -\frac{\partial_r\operatorname{Re}A(\eta_{\mathrm{ref}})}
        {\partial_\nu\operatorname{Re}A(\eta_{\mathrm{ref}})}
 =0.
\end{align*}
By \eqref{sp:critical-curve}  and uniqueness, $\mathsf v(g,0)=\nu_{U_g}(\alpha)$, and hence
\begin{align*}
 \operatorname{Im}A(\mathsf v(g,0),g,0)
 =\mathsf R_{U_g}(\alpha).
\end{align*}
The nondegeneracy \eqref{sp:unfolding-nondegeneracy} and \eqref{eq:AB-at-r0} give
\begin{align*}
 \mathsf R_g
 :=
 \left.\frac{\mathrm d}{\mathrm dg}
 \mathsf R_{U_g}(\alpha)\right|_{g=g_{\alpha,\beta}}
 =
 \left.\frac{\mathrm d}{\mathrm dg}
 \operatorname{Im}A(\mathsf v(g,0),g,0)
 \right|_{g=g_{\alpha,\beta}}=
 \left.
 \frac{\det D_{(\nu,g)}
       (\operatorname{Re}A,\operatorname{Im}A)}
      {\partial_\nu\operatorname{Re}A}
 \right|_{\eta=\eta_{\mathrm{ref}}}\ne0.
\end{align*}
Choose
\begin{align}\label{dt:parameter-path}
 g_\varepsilon
 =g_{\alpha,\beta}+\frac{\varepsilon}{\mathsf R_g},
 \qquad
 r_\varepsilon
 =\frac{\rho}{|\partial_r B(\eta_{\mathrm{ref}})|}\varepsilon,
 \qquad
 \nu_\varepsilon=\mathsf v(g_\varepsilon,r_\varepsilon).
\end{align}
This defines a real-analytic curve
$\eta_\varepsilon=(\nu_\varepsilon,g_\varepsilon,r_\varepsilon)
=\eta_{\mathrm{ref}}+O(\varepsilon)$ through $\varepsilon=0$.
By the defining property of $\mathsf v$,
$\operatorname{Re}A(\eta_\varepsilon)=0$.
Using \eqref{dt:matrix-derivatives},
$\partial_r\mathsf v(g_{\alpha,\beta},0)=0$,
and $B(\nu,g,0)=0$, Taylor's formula gives
\begin{align*}
 A(\eta_\varepsilon)=\mathrm{i}A_\varepsilon,\quad \text{ where }
 A_\varepsilon
 :=\operatorname{Im}A(\eta_\varepsilon)
 =\varepsilon+O(\varepsilon^2),\quad \text{ and }
 B(\eta_\varepsilon)
 =\frac{\rho\partial_r B(\eta_{\mathrm{ref}})}
       {|\partial_r B(\eta_{\mathrm{ref}})|}\varepsilon
   +O(\varepsilon^2).
\end{align*}
Set
\begin{align}\label{eq:phi_varepsilon}
 \phi_\varepsilon
 :=\frac12\operatorname{Arg}
 \left(\frac{B(\eta_\varepsilon)}{\varepsilon}\right),
 \qquad
 z_{\mathrm{old}}=\mathrm{e}^{\mathrm{i}\phi_\varepsilon}z,
\end{align}
where $\operatorname{Arg}$ denotes the principal argument.
By \eqref{dt:matrix-derivatives} and \eqref{sp:antilinear-row},
the analytic extension of $B(\eta_\varepsilon)/\varepsilon$ has
negative imaginary part at zero. Hence $\phi_\varepsilon$ is
real analytic near zero.
This rotation leaves $A(\eta_\varepsilon)$ unchanged and transforms
\eqref{dt:matrix-map} into
\begin{align*}
 \frac{\mathrm d z}{\mathrm dt}=\mathrm{i}A_\varepsilon z+B_\varepsilon\bar z,
 \qquad
 B_\varepsilon
 :=\mathrm{e}^{-2\mathrm{i}\phi_\varepsilon}B(\eta_\varepsilon)
 =\varepsilon|B(\eta_\varepsilon)/\varepsilon|
 =\rho\varepsilon+O(\varepsilon^2).
\end{align*}
Thus \eqref{dt:target-matrix} holds, with both coefficients
real analytic through $\varepsilon=0$.
Since $0<\rho<1$, for all sufficiently small $\varepsilon>0$,
\begin{align*}
 B_\varepsilon
 =\varepsilon\bigl(\rho+O(\varepsilon)\bigr)>0,\quad \text{ and }
 A_\varepsilon-B_\varepsilon
 =\varepsilon\bigl(1-\rho+O(\varepsilon)\bigr)>0.
\end{align*}
Hence $0<B_\varepsilon<A_\varepsilon$, and
\begin{align*}
 \rho_\varepsilon
 :=\frac{B_\varepsilon}{A_\varepsilon}
 =\frac{\rho+O(\varepsilon)}{1+O(\varepsilon)}
 =\rho+O(\varepsilon).
\end{align*}
This proves the lemma.
\end{proof}

By \Cref{sp:zero-center}, choose $g_{\natural}>0$ so that the
nonzero spectrum of $\mathcal L_{\eta_{\rm ref}}$ lies in
$\{\operatorname{Re}z<-3g_{\natural}\}$. For $\eta$ close to
$\eta_{\rm ref}$, the restriction of $\mathcal L_\eta$ to the kernel of the Riesz projection
\eqref{eq:riesz-center-projection} satisfies
\begin{align}\label{dt:stable-spectral-bound}
 \operatorname{spec}\bigl(\mathcal L_\eta|_{\ker P_\eta^c}\bigr)
 \subset\{z\in\mathbb C:\operatorname{Re}z\le-2g_{\natural}\}.
\end{align}
Indeed, uniform sectoriality excludes large $|z|$ in
$\{\operatorname{Re}z\ge-2g_{\natural}\}$, since the viscosity
stays bounded away from zero and the coefficients are uniformly
smooth. On the remaining compact set outside the interior of
$\Gamma$, use the resolvent identity and convergence in the
common graph norm.

\subsubsection{The nonlinear realization}

\begin{proof}[Proof of Theorem~\ref{dt:realization}]
Fix $R<\infty$. In view of \eqref{dt:base-cubic}, choose
$\rho\in(0,1)$ so that
\begin{align}\label{eq:choice-rho}
 \frac{\operatorname{Im}\ell_{\rm ref}}
      {-\operatorname{Re}\ell_{\rm ref}}
 \frac{2+\rho^2}{2\sqrt{1-\rho^2}}>R+1.
\end{align}
Let $\eta_\varepsilon=(\nu_\varepsilon,g_\varepsilon,r_\varepsilon)$
be the curve supplied by Lemma~\ref{dt:matrix-ift}, and set
$w_\varepsilon=w_{\eta_\varepsilon}$ and
$F_\varepsilon=F_{\eta_\varepsilon}$.
By \eqref{dt:equilibrium-family}, these are equilibria and
associated forces with only even horizontal Fourier indices.
Their real-analytic dependence and
\eqref{dt:reference-convergence} follow from
\eqref{dt:parameter-path} and \eqref{dt:equilibrium-family}.
We work with $0<\varepsilon\le\varepsilon_*$, decreasing
$\varepsilon_*>0$ as needed below while keeping $\rho$ fixed.

\medskip
\noindent\emph{Step 1. Uniform reduction and stable tracking.} We now extend the preceding linear construction to a nonlinear
center reduction with uniform
remainder estimates and exponential tracking along
stable fibers. To place the parameter family in the fixed-operator setting
of Theorem~\ref{app:parabolic-center-manifold}, we rescale
time by $\tau=\nu t$ and adjoin the frozen equation
$\frac{\mathrm d \eta}{\mathrm d \tau}=0$, so that \eqref{dt:perturbation-equation}
becomes
\begin{align*}
 \partial_\tau v
 =\nu_{\alpha,\beta}^{-1}
   \mathcal L_{\eta_{\mathrm{ref}}}v+\mathbb B(v,\eta), \qquad 
 \frac{\mathrm d \eta}{\mathrm d \tau}=0,
\end{align*}
where
\begin{align*}
 \mathbb B(v,\eta)
 &=2\mathscr B\left(
     \nu^{-1}w_\eta-\nu_{\alpha,\beta}^{-1}U',v
   \right)+\nu^{-1}\mathscr B(v,v).
\end{align*}
Fix integers $s\ge3$ and $N\ge6$.  Since $w_\eta$
depends smoothly on $\eta$ and $w_{\eta_{\mathrm{ref}}}=U'$, we have
\begin{align*}
 \|\mathbb B(v,\eta)\|_{H^{s-1}}
 \le C\bigl(
   |\eta-\eta_{\mathrm{ref}}|\,\|v\|_{H^s}
   +\|v\|_{H^s}^2
 \bigr).
\end{align*}
Consequently the extended remainder $(\mathbb B,0)$ is smooth
from $H^s_0\times\mathbb R^3$ to
$H^{s-1}_0\times\mathbb R^3$ and vanishes to first order at
$(0,\eta_{\mathrm{ref}})$. The extended linearization has center
space $E_{\eta_{\mathrm{ref}}}^{\mathrm c}\times\mathbb R^3$,
on which it is zero, and a strictly stable complement by \Cref{sp:zero-center}. After centering the parameter by
$\widehat{\eta}=\eta-\eta_{\mathrm{ref}}$, we apply
Theorem~\ref{app:parabolic-center-manifold} with
$r=N$ and $\vartheta=1/2$ on
\begin{align*}
 X=H^{s-1}_0\times\mathbb R^3,\qquad
 X^{1/2}=H^s_0\times\mathbb R^3.
\end{align*}
The analytic-semigroup and fractional-domain properties follow
from standard elliptic perturbation results.
Thus Theorem~\ref{app:parabolic-center-manifold} and
Remark~\ref{app:parameter-slices}, applied with a fixed smooth
cutoff, give a jointly $C^N$ invariant graph containing the equilibria $(0,\widehat{\eta})$  for all sufficiently small $\widehat{\eta}$ and a $C^N$ stable
foliation in a fixed neighborhood $\mathcal N_0$ of $(v,\widehat{\eta})=(0,0)$
in $H^s_0\times\mathbb R^3$.
Fixed-parameter slices of the graph  are tangent at zero to $E_{\eta}^{\mathrm c}$ and, using the Riesz
identification $\mathcal J_\eta$ from \eqref{eq:Jeta}, can be written as
\begin{align}\label{dt:center-graphs}
 v=\Phi_\eta(z):=\mathcal J_\eta z+h_\eta(z),\qquad
 h_\eta(z)\in (I-P_\eta^{\mathrm c})H^s_0,\qquad
 h_\eta(0)=D_zh_\eta(0)=0,
\end{align}
on a fixed disk $\mathcal D_0$, with uniform bounds on derivatives through order
$N$. Along the curve of Lemma~\ref{dt:matrix-ift}, these slices
are two-dimensional center manifolds.

We now return to the original time variable $t$.
Let $S_\eta(t)$ denote the local solution map of
\eqref{dt:perturbation-equation}, and let $\Pi_\eta$ be the stable
phase projection onto the graph \eqref{dt:center-graphs}. Then \eqref{app:exponential-tracking} and Remark~\ref{app:parameter-slices} give the stable tracking estimate
\begin{align}\label{dt:uniform-tracking}
 \|S_\eta(t)v-S_\eta(t)\Pi_\eta v\|_{H^s}
 \le C \mathrm{e}^{-\mathsf{c}t}\|v-\Pi_\eta v\|_{H^s},
\end{align}
for $v$ in a fixed sufficiently small
$H^s_0$-neighborhood of zero, as long as both
$(S_\eta(t)v,\widehat{\eta})$ and
$(S_\eta(t)\Pi_\eta v,\widehat{\eta})$ remain in $\mathcal N_0$.
The constants $C,\mathsf{c}>0$ are independent of $\eta$ and we have used the positive
lower bound on $\nu$ to convert the tracking rate in $\tau$
to a uniform rate in $t$.

The half-period translation $T_{\pi/\alpha}$ acts on $\mathbb S_k$
as $(-1)^k I$. By \eqref{dt:equilibrium-family} and
\eqref{eq:sector-shifts}, it fixes $w_\eta$ and $F_\eta$ and
commutes with $P_\eta^{\mathrm c}$. It acts as $-I$ on the
reference center space \eqref{eq:reference-center-space}.
By \eqref{eq:Jeta} it also acts as $-I$
on $E_\eta^{\mathrm c}$. We may choose the cutoff
as a smooth function of
$\|v\|_{H^s}^2+|\eta-\eta_{\mathrm{ref}}|^2$ so that the center manifold construction in \Cref{app:parabolic-center-manifold}
is equivariant under this symmetry, and hence
the reduced vector field is odd. It follows from \Cref{sp:cubic-coefficient}, \eqref{dt:base-cubic}, \eqref{dt:matrix-map} and Taylor's formula that
\begin{align}\label{dt:parameter-reduction}
 \frac{\mathrm d z}{\mathrm dt}
 =A(\eta)z+B(\eta)\bar z+\ell_{\rm ref}|z|^2z
   +\widetilde{\mathcal R}_\eta(z),
\end{align}
on the fixed disk $\mathcal D_0$, where
\begin{align}\label{dt:parameter-remainder}
 \|D_z^j\widetilde{\mathcal R}_\eta(z)\|
 \le C\bigl(
 |\eta-\eta_{\mathrm{ref}}|\,|z|^{3-j}+|z|^{5-j}
 \bigr),\qquad 0\le j\le3.
\end{align}

Along the parameter curve of \Cref{dt:matrix-ift},
apply the rotation \eqref{eq:phi_varepsilon} and retain the real
coefficients $A_\varepsilon,B_\varepsilon$ from \eqref{dt:target-matrix}.
Since this rotation preserves $\ell_{\rm ref}|z|^2z$ and
$\eta_\varepsilon=\eta_{\mathrm{ref}}+O(\varepsilon)$,
\eqref{dt:parameter-reduction} and
\eqref{dt:parameter-remainder} give
\begin{align}\label{dt:uniform-center}
 \frac{\mathrm d z}{\mathrm dt}=\mathrm{i}A_\varepsilon z+B_\varepsilon\bar z
 +\ell_{\rm ref}|z|^2z+\mathcal R_\varepsilon(z),
\end{align}
where
\begin{align}\label{dt:remainder}
 \|D_z^j\mathcal R_\varepsilon(z)\|
 \le C\bigl(\varepsilon|z|^{3-j}+|z|^{5-j}\bigr),
 \qquad 0\le j\le3.
\end{align}
The disk and constants may depend on the fixed reference data,
$s,N$, and $\rho$, but not on $\varepsilon$.

\medskip
\noindent\emph{Step 2. Proof of items \textup{(i)} and \textup{(ii)}.} In this step, we reduce \eqref{dt:uniform-center} to a Hopf normal form with a prescribed cubic twist threshold.
For real constants $A,B$ with $0\le B<A$, consider the cubic
vector field
\begin{align*}
 \frac{\mathrm d z}{\mathrm dt}=\mathrm{i}Az+B\bar z+\ell_{\rm ref}|z|^2z.
\end{align*}
Put $\gamma=\sqrt{A^2-B^2}$ and write $z=u+\mathrm{i}v$.
Then the change of coordinates
\begin{align}\label{dt:linear-coordinates}
 X=u,\qquad Y=\frac{Av-Bu}{\gamma},
 \qquad \zeta=X+\mathrm{i}Y
\end{align}
transforms the equation into
\begin{align}\label{eq:cubic-VF}
 \frac{\mathrm d \zeta}{\mathrm dt}
 =\mathrm{i}\gamma\zeta
 +\sum_{j+k=3}c_{jk}\zeta^j\bar\zeta^k.
\end{align}
Under a further cubic change
\begin{align}\label{eq:cubic-change}
 \zeta=\xi+\sum_{j+k=3}h_{jk}\xi^j\bar\xi^k,
\end{align}
the transformed equation is
\begin{align*}
 \frac{\mathrm d \xi}{\mathrm dt}
 =\mathrm{i}\gamma\xi
 +\sum_{j+k=3}
 \bigl(c_{jk}-\mathrm{i}\gamma(j-k-1)h_{jk}\bigr)
 \xi^j\bar\xi^k
 +O(|\xi|^5).
\end{align*}
For $j+k=3$, the factor $j-k-1$ vanishes only when
$(j,k)=(2,1)$. Thus $\xi^2\bar\xi$ is the unique resonant
cubic monomial. Choosing
\begin{align}\label{eq:cubic-change-coefficient}
 h_{21}=0,\qquad
 h_{jk}=\frac{c_{jk}}{\mathrm{i}\gamma(j-k-1)}
 \quad\text{for }(j,k)\ne(2,1)
\end{align}
removes the other cubic terms and gives the Hopf normal form
\begin{align*}
 \frac{\mathrm d \xi}{\mathrm dt}=\mathrm{i}\gamma\xi+c_{21}|\xi|^2\xi+O(|\xi|^5).
\end{align*}
To compute $c_{21}$, note that
\eqref{dt:linear-coordinates} gives
\begin{align*}
 |z|^2
 =|\zeta|^2
 +\frac{B(B-\mathrm{i}\gamma)}{2A^2}\zeta^2
 +\frac{B(B+\mathrm{i}\gamma)}{2A^2}\bar\zeta^2
\end{align*}
and direct substitution into the cubic vector field \eqref{eq:cubic-VF} yields
\begin{align}\label{dt:cubic-coefficient}
c_{21}
 =\mathrm{Re}\ell_{\rm ref}
   +\mathrm{i}\mathrm{Im}\ell_{\rm ref}
     \frac{2\gamma^2+3B^2}{2\gamma A}
\end{align}
after collecting the coefficient of $\zeta^2\bar\zeta$.
Substituting $\varrho=B/A$ and
$\gamma=A\sqrt{1-\varrho^2}$ in \eqref{dt:cubic-coefficient} gives
\begin{align}\label{dt:twist}
 \frac{|\operatorname{Im}c_{21}|}
      {-\operatorname{Re}c_{21}}
 =\frac{\mathrm{Im}\ell_{\rm ref}}
       {-\mathrm{Re}\ell_{\rm ref}}
   \frac{2+\varrho^2}{2\sqrt{1-\varrho^2}}
 \longrightarrow\infty
 \qquad\text{as }\varrho\uparrow1.
\end{align}

We now apply this computation to \eqref{dt:uniform-center}. By
\Cref{dt:matrix-ift},
\begin{align*}
 \gamma_\varepsilon
 =\sqrt{A_\varepsilon^2-B_\varepsilon^2}
 =\varepsilon\sqrt{1-\rho^2}
   +O_\rho(\varepsilon^2)>0.
\end{align*}
Identifying $\mathbb C$ with $\mathbb R^2$, we write the change
of coordinates \eqref{dt:linear-coordinates} as $\zeta=T_\varepsilon z$, where
\begin{align}\label{eq:linear-change-ABepsilon}
 T_\varepsilon
 =\begin{pmatrix}
  1&0\\
  -B_\varepsilon/\gamma_\varepsilon&A_\varepsilon/\gamma_\varepsilon
 \end{pmatrix},
 \qquad
 T_\varepsilon^{-1}
 =\begin{pmatrix}
  1&0\\
  \rho_\varepsilon&\sqrt{1-\rho_\varepsilon^2}
 \end{pmatrix}.
\end{align}
Since $\rho_\varepsilon=\rho+O(\varepsilon)$ with $0<\rho<1$,
both $T_\varepsilon$ and $T_\varepsilon^{-1}$ are uniformly bounded
for small $\varepsilon>0$, with bounds depending on $\rho$.
The linear part of \eqref{dt:uniform-center} then satisfies
\begin{align}\label{eq:center-linear-conjugacy}
 T_\varepsilon
 \begin{pmatrix}
  B_\varepsilon&-A_\varepsilon\\
  A_\varepsilon&-B_\varepsilon
 \end{pmatrix}
 T_\varepsilon^{-1}
 =\gamma_\varepsilon\mathbb J,
 \qquad
 \mathbb J=\begin{pmatrix}0&-1\\1&0\end{pmatrix}.
\end{align}
The remainder becomes $\widehat{\mathcal{R}}_{\varepsilon}(\zeta)=T_{\varepsilon} \mathcal{R}_{\varepsilon}\left(T_{\varepsilon}^{-1} \zeta\right)$ with
$$\left\|D^j \widehat{\mathcal{R}}_{\varepsilon}(\zeta)\right\| \leq C_\rho\left(\varepsilon|\zeta|^{3-j}+|\zeta|^{5-j}\right), \quad 0 \leq j \leq 3$$
by \eqref{dt:remainder}. In particular, the homogeneous cubic part of the remainder is
\begin{align*}
      \frac{1}{6} D^3 \widehat{\mathcal{R}}_{\varepsilon}(0)[\zeta, \zeta, \zeta]=\sum_{j+k=3} d_{j k, \varepsilon} \zeta^j \bar{\zeta}^k, \quad \text{ where }\left\|D^3 \widehat{\mathcal{R}}_{\varepsilon}(0)\right\| \leq C_\rho \varepsilon, \quad d_{j k, \varepsilon}=O_\rho(\varepsilon).
\end{align*}
Therefore, by the uniform $C^5$ bounds and oddness established in Step~1, the equation after the linear transformation $T_{\varepsilon}$ is
\begin{align}\label{dt:linear-center-expansion}
\frac{\mathrm d \zeta}{\mathrm dt}=\mathrm{i} \gamma_{\varepsilon} \zeta+\sum_{j+k=3}\left(c_{j k}\left(A_{\varepsilon}, B_{\varepsilon}\right)+d_{j k, \varepsilon}\right) \zeta^j \bar{\zeta}^k+O_\rho\left(|\zeta|^5\right).
\end{align}
Its resonant cubic coefficient is therefore
\begin{align}\label{dt:resonant-coefficient}
 \ell_\varepsilon
 :=c_{21}(A_\varepsilon,B_\varepsilon)+d_{21,\varepsilon}
 =c_{21}(A_\varepsilon,B_\varepsilon)+O_\rho(\varepsilon).
\end{align}
For each fixed sufficiently small $\varepsilon>0$, apply
\eqref{eq:cubic-change-coefficient} to these coefficients and set
\begin{align*}
 h_{21,\varepsilon}=0,\qquad
 h_{jk,\varepsilon}
 =\frac{c_{jk}(A_\varepsilon,B_\varepsilon)+d_{jk,\varepsilon}}
        {\mathrm{i}\gamma_\varepsilon(j-k-1)},
 \qquad (j,k)\ne(2,1).
\end{align*}
The cubic change
$\zeta=\xi+\sum_{j+k=3}h_{jk,\varepsilon}\xi^j\bar\xi^k$
then gives
\begin{align*}
 \frac{\mathrm d \xi}{\mathrm dt}=\mathrm{i}\gamma_\varepsilon\xi
 +\ell_\varepsilon|\xi|^2\xi+O_\varepsilon(|\xi|^5)
\end{align*}
for $|\xi|<\mathsf{c}_\rho \sqrt{\varepsilon}$ with some constant  $\mathsf{c}_\rho>0$.
By the choice of $\rho$ in \eqref{eq:choice-rho} and
\eqref{dt:twist}, decreasing $\varepsilon_*$ ensures
\begin{align*}
 \operatorname{Re}\ell_\varepsilon<0,\qquad
 \frac{|\operatorname{Im}\ell_\varepsilon|}
      {-\operatorname{Re}\ell_\varepsilon}>R.
\end{align*}
By \eqref{eq:center-linear-conjugacy}, the center eigenvalues are
$\pm \mathrm{i}\gamma_\varepsilon$. Since $\eta_\varepsilon\to\eta_{\rm ref}$,
\eqref{dt:stable-spectral-bound} applies to the remaining spectrum.
This proves assertions \textup{(i)} and \textup{(ii)} of \Cref{dt:realization}
along the family.

\medskip
\noindent\emph{Step 3. Proof of item \textup{(iii)}.}
We return to the uniform coordinates \eqref{dt:uniform-center} of Step~1, before any
nonlinear normal-form transformation.
By \eqref{dt:base-cubic} and \eqref{dt:target-matrix},
$(\mathrm{Im}\ell_{\rm ref})A_\varepsilon>0$.
We may therefore choose $0<\kappa<K$ such that,
for all sufficiently small $\varepsilon>0$,
\begin{align}\label{dt:frequency-bounds}
 \kappa\varepsilon
 \le A_\varepsilon-B_\varepsilon,\qquad
 A_\varepsilon+B_\varepsilon\le K\varepsilon.
\end{align}
For example, $\kappa=(1-\rho)/4$ and $K=4$ suffice.
For $z=u+\mathrm{i}v$, define
\begin{align}\label{dt:lyapunov}
 \mathcal H_\varepsilon(z)
 =\frac{A_\varepsilon}{2}|z|^2
   -B_\varepsilon uv
   +\frac{\mathrm{Im}\ell_{\rm ref}}{4}|z|^4.
\end{align}
Then the linear and imaginary cubic terms in \eqref{dt:uniform-center}
equal $\mathbb J\nabla\mathcal H_\varepsilon$ where $\mathbb J(u,v)=(-v,u)$, and the remaining exact cubic
term is $\mathrm{Re}\ell_{\rm ref}\,|z|^2(u,v)$. Hence
\begin{align}\label{dt:exact-drift}
 D\mathcal H_\varepsilon
 \bigl[\mathrm{i}A_\varepsilon z+B_\varepsilon\bar z
       +\ell_{\rm ref}|z|^2z\bigr]
\le\mathrm{Re}\ell_{\rm ref}\,\bigl(
 \kappa\varepsilon|z|^4+\mathrm{Im}\ell_{\rm ref}|z|^6
 \bigr).
\end{align}
It also follows from \eqref{dt:remainder} that
\begin{align}\label{eq:Lyapunov-along-remainder}
 |D\mathcal H_\varepsilon\mathcal R_\varepsilon|
 \le C\bigl(
 \varepsilon^2|z|^4+\varepsilon|z|^6+|z|^8
 \bigr).
\end{align}
Now choose $r_0>0$ and  decrease $\varepsilon_*$
such that
\begin{align*}
 \{|z|\le r_0\}\subset\mathcal D_0,\qquad
 Cr_0^2\le
 \frac{(-\mathrm{Re}\ell_{\rm ref})
              \mathrm{Im}\ell_{\rm ref}}4, \qquad C\varepsilon_*
              \le\frac{-\mathrm{Re}\ell_{\rm ref}}4
                    \min\{\kappa,\mathrm{Im}\ell_{\rm ref}\}.
\end{align*}
Then by  \eqref{dt:exact-drift} and \eqref{eq:Lyapunov-along-remainder}, one has
\begin{align}\label{dt:perturbed-drift}
 \frac{\mathrm d}{\mathrm dt}\mathcal H_\varepsilon(z(t))
 \le\frac{\mathrm{Re}\ell_{\rm ref}}2
 \bigl(\kappa\varepsilon|z|^4
       +\mathrm{Im}\ell_{\rm ref}|z|^6\bigr),
 \qquad |z|\le r_0.
\end{align}
Moreover, \eqref{dt:frequency-bounds} and \eqref{dt:lyapunov} imply
\begin{align}\label{dt:lyapunov-comparison}
 \frac\kappa2\varepsilon|z|^2
 +\frac{\mathrm{Im}\ell_{\rm ref}}4|z|^4
 \le\mathcal H_\varepsilon(z)
 \le\frac K2\varepsilon|z|^2
 +\frac{\mathrm{Im}\ell_{\rm ref}}4|z|^4.
\end{align}
By \eqref{dt:perturbed-drift} and
\eqref{dt:lyapunov-comparison}, standard Lyapunov comparison
gives $r_1\in(0,r_0)$ and $C>0$, independent of $\varepsilon$,
such that every reduced trajectory with $|z(0)|\le r_1$
remains in $|z|<r_0$ for all $t\ge0$ and satisfies
\begin{align}\label{eq:center-estimate}
 \sup_{t\ge0}|z(t)|\le C|z(0)|,\qquad
 |z(t)|\le C(1+t)^{-1/2},
\end{align}
uniformly for $0<\varepsilon\le\varepsilon_*$.

We next transfer these estimates to the full equation in $H^s$.
Use the center parametrizations in the rotated coordinate of
\eqref{dt:uniform-center}, retaining the notation
$\Phi_{\eta_\varepsilon}$ in \eqref{dt:center-graphs}.
Choose $\delta>0$ so that
\begin{align*}
 \overline B_{H^s_0}(0,4\delta)
 \times\overline B_{\mathbb R^3}(0,4\delta)
 \subset\mathcal N_0,
\end{align*}
where the second coordinate is $\eta-\eta_{\mathrm{ref}}$,
and so that the phase projections $\Pi_{\eta}$ in \eqref{dt:uniform-tracking} are defined there.
Decrease $\varepsilon_*$ further to ensure
$|\eta_\varepsilon-\eta_{\mathrm{ref}}|\le\delta$.
The uniform $C^1$ bounds from Step~1 and the Riesz identification \eqref{eq:Jeta}
give
\begin{align}\label{dt:phase-projection-bounds}
 \bigl|\Phi_{\eta_\varepsilon}^{-1}
       (\Pi_{\eta_\varepsilon}v)\bigr|
 +\|v-\Pi_{\eta_\varepsilon}v\|_{H^s}
 \le C_0\|v\|_{H^s},
 \qquad \|v\|_{H^s}\le2\delta,
\end{align}
where $\delta$ is small enough that
$\Pi_{\eta_\varepsilon}v\in
\Phi_{\eta_\varepsilon}(\mathcal D_0)$.
Choose $C_0\ge1$ large enough also to bound the tracking
prefactor in \eqref{dt:uniform-tracking} and, by the preceding
center estimates \eqref{eq:center-estimate}, to satisfy
\begin{align*}
 \sup_{t\ge0}
 \|\Phi_{\eta_\varepsilon}(z(t))\|_{H^s}
 \le C_0|z(0)|,\qquad |z(0)|\le r_1.
\end{align*}
Choose $0<r_s<\min\left\{\frac{r_1}{2C_0},\frac{\delta}{2C_0^2}\right\}$. For $\|v_0\|_{H^s}<r_s$, set $z_0=\Phi_{\eta_\varepsilon}^{-1}\left(\Pi_{\eta_\varepsilon}v_0\right)$.
Equation~\eqref{dt:phase-projection-bounds} gives
$|z_0|<r_1$, so the center trajectory is defined for all $t\ge0$.
As long as the full trajectory remains in
$B_{H^s_0}(0,2\delta)$, the tracking estimate  \eqref{dt:uniform-tracking} applies and gives
\begin{align*}
 \|S_{\eta_\varepsilon}(t)v_0\|_{H^s}
 \le
 \|\Phi_{\eta_\varepsilon}(z(t))\|_{H^s}
 +C_0\mathrm{e}^{-\mathsf{c}t}\|v_0-\Pi_{\eta_\varepsilon}v_0\|_{H^s}\le2C_0^2\|v_0\|_{H^s}<\delta.
\end{align*}
This excludes a first exit from $B_{H^s_0}(0,2\delta)$ so that tracking holds for all $t\ge0$, and the center decay estimate \eqref{eq:center-estimate}
also gives
\begin{align*}
 \|S_{\eta_\varepsilon}(t)v_0\|_{H^s}
 \le C(1+t)^{-1/2},
 \qquad \|v_0\|_{H^s}<r_s
\end{align*}
uniformly in $\varepsilon$. Since the viscosities have a common positive lower bound
and the equilibria are uniformly smooth, \eqref{co:local-smoothing}
with $z=0$ and the finite-time energy estimate give $r_*\leq r_s$ such that
\begin{align*}
 \sup_{t\ge0}\|S_{\eta_\varepsilon}(t)v_0\|_H
 \le C\|v_0\|_H,\quad \text{ and }
 \|S_{\eta_\varepsilon}(t)v_0\|_H
 \le Ct^{-1/2},\qquad t\ge1,
\end{align*}
uniformly for $\|v_0\|_H<r_*$ and
$0<\varepsilon\le\varepsilon_*$. As $S_\eta(t)$ is  the local solution map of
\eqref{dt:perturbation-equation}, assertion \textup{(iii)}  of \Cref{dt:realization} follows by taking
$T(\delta_*)=1+(C/\delta_*)^2$.
\end{proof}

\section{Concentration of the stationary measure near the Hopf equilibrium}
\label{sec:selection-covariance}
In this section we prove that, for the noise operator $Q$ in
\eqref{frc:noise} with sufficiently large relative amplitude
$\sigma_{\rm ret}$, the stationary measure $\mu_\sigma$
concentrates exponentially near the Hopf equilibrium
$w_\varepsilon$ constructed in Theorem~\ref{dt:realization}
as $\sigma\downarrow0$.
The key is to show that the action cost of returning to
the attracting region is strictly smaller than that of
exiting it.

Fix the reference shear data from Theorem~\ref{sp:zero-center}, and write
\begin{align}\label{eq:shear-reference}
 (\nu_c,w_c,f_c)
 :=\left(\nu_{\alpha,\beta},U',-\nu_{\alpha,\beta}U'''\right).
\end{align}
By choosing $\beta$ and then $\alpha$ sufficiently small, we may assume
\begin{align}\label{co:shear-bounds}
 0<\alpha<1,\qquad \left\|\Delta_y U\right\|_\infty\le8,\qquad
 \nu_c\ge\frac1{4\sqrt2}.
\end{align}
For a nearby member of the family in Theorem~\ref{dt:realization}, we retain the notation
\begin{align}\label{eq:selected-equilibrium}
 (\nu_\varepsilon,w_\varepsilon,F_\varepsilon),
 \quad \gamma_\varepsilon,
 \quad \ell_\varepsilon.
\end{align}
Fix any integer $m$ with $\alpha m\ge5$. By \eqref{co:shear-bounds},
$m\ge6$ and
\begin{align}\label{eq:choice-return-mode}
 (\alpha m)^3\ge 2\left\|\Delta_y U\right\|_\infty/\nu_c .
\end{align}
We consider the Navier--Stokes equation
\begin{align}\label{co:selected-equation}
 \mathrm dw
 =\bigl(\nu_\varepsilon\Delta w+\mathscr B(w,w)+ F_\varepsilon\bigr)\,\mathrm dt
   +\sigma Q\,\mathrm dW_t,
\end{align}
where $W$ is a standard Brownian motion in $\mathbb R^6$ and $Q$
is given by \eqref{co:return-wavevectors} and \eqref{frc:noise}.
The main conclusion of the section is the following concentration estimate.

\begin{theorem}\label{co:stationary-selection}
There is $L_{\rm ret}\ge1$, depending only on the reference shear data
and $m$, with the following property. For each prescribed twist
bound $R>0$, take the family in Theorem~\ref{dt:realization}.
There is $\varepsilon_{\rm ret}>0$ such that the following
conclusions hold for every fixed $\sigma_{\rm ret}\ge L_{\rm ret}$
and $0<\varepsilon\le\varepsilon_{\rm ret}$.

For every $\sigma>0$, equation~\eqref{co:selected-equation}
has a unique stationary measure $\mu_\sigma$, with
$\operatorname{supp}_H\mu_\sigma=H$.
Moreover, for every fixed finite Sobolev index $s\ge2$
and every $r>0$, there are constants $C,\mathsf{c},\sigma_0>0$ such that
\begin{align}\label{co:selection-main}
 \mathbb P_{\mu_\sigma}
 \left\{\sup_{0\le t\le T}
   \|w_t-w_\varepsilon\|_{H^s}>r\right\}
 \le C(1+T)\mathrm{e}^{-\mathsf{c}/\sigma^2},
 \qquad T\ge0,\quad 0<\sigma\le\sigma_0.
\end{align}
The constants may depend on $s,r$ and the selected configuration
and noise operator, but not on $T$ or $\sigma$.
\end{theorem}

For each admissible $\varepsilon>0$ and all $\sigma_{\rm ret},\sigma>0$,
uniqueness and full support follow from \cite{HM06,HM11,GHM18}.
Indeed, for the complex Fourier modes on $\mathbb T_\alpha^2$,
\eqref{sp:bilinear-symbol} gives
\begin{align}\label{eq:quadratic-interaction}
\begin{split}
 2\mathscr B(e_{\boldsymbol{k}},e_{\boldsymbol{\ell}})
 =\Gamma_\alpha(\boldsymbol{k},\boldsymbol{\ell})
      e_{\boldsymbol{k}+\boldsymbol{\ell}},\quad \text{ where }
 \Gamma_\alpha(\boldsymbol{k},\boldsymbol{\ell})
=\det(\boldsymbol{\xi}_{\boldsymbol{k}},\boldsymbol{\xi}_{\boldsymbol{\ell}})
 \bigl(|\boldsymbol{\xi}_{\boldsymbol{k}}|^{-2}
       -|\boldsymbol{\xi}_{\boldsymbol{\ell}}|^{-2}\bigr).
\end{split}
\end{align}
Thus the same interaction rule as on the square torus holds with
physical wavevectors $\boldsymbol{\xi}_{\boldsymbol{k}}=(\alpha k_1,k_2)$.
Both phases are forced at each of the three indices in \eqref{co:return-wavevectors}.
Starting from $(m,1)$, successive additions or subtractions of
$(1,0)$ generate every $(j,1)$, $j\in\mathbb Z$, since
$|\boldsymbol{\xi}_{(1,0)}|=\alpha<1$.
In particular, we obtain $(0,1)$. For $j\ne0$ and $n\ge1$, the interactions
\begin{align}\label{co:saturation}
\begin{gathered}
 (j,n)+(0,1)=(j,n+1),\qquad (j,1)-(0,1)=(j,0),\\
 (1,n)-(1,0)=(0,n)
\end{gathered}
\end{align}
all involve nonparallel physical wavevectors of unequal lengths.
Together with their negatives, these generate every nonzero index in
$\mathbb Z^2$. The Fourier criterion in \cite[Theorem~5.46(i)]{GHM18}
therefore gives uniqueness of $\mu_\sigma$, and approximate
controllability gives full support in $H$.

It remains to prove \eqref{co:selection-main}. In
\Cref{sec:return-probability} we bound the return probability from
bounded sets below, and in \Cref{co:section} we bound the exit
probability above. We compare the two bounds in \Cref{co:completion}.
For a viscosity--force pair $(\nu,f)$, write
\begin{align*}
 \mathcal F_{\nu,f}(w)=\nu\Delta w+\mathscr B(w,w)+f.
\end{align*}

\subsection{A lower bound for the return probability}
\label{sec:return-probability}

The return estimate must retain the action of a control using only
$Q_m$, since the cost of this control is divided by $\sigma_{\rm ret}^2$.
We construct this control at the reference shear and use finite-time
continuity to obtain the bound for the selected equation.

\begin{proposition}\label{co:return}
There are $R_0,A_{\rm ret}>0$, independent of $\sigma_{\rm ret}\ge1$, with
the following property.
For every open neighborhood $\mathcal O_c$ of $w_c$, there are
$T_{\rm ret}, \varepsilon_c>0$ such that, for every fixed
$\sigma_{\rm ret}\ge1$,
\begin{align}\label{co:return-probability}
 \inf_{w\in\overline B_H(0,R_0)}P_{T_{\rm ret}}^{\varepsilon}(w,\mathcal O_c)
 \ge q_\sigma:=\frac12
       \exp\!\left[-\frac{A_{\rm ret}}{\sigma_{\rm ret}^2\sigma^2}\right]
\end{align}
for all sufficiently small $\sigma>0$ and  $0<\varepsilon\le\varepsilon_c$.
Here $P_t^{\varepsilon}$ denotes the transition kernel  for
\eqref{co:selected-equation}.
\end{proposition}
We emphasize here that the action $A_{\rm ret}$ is independent of $\mathcal O_c$, while  shrinking
$\mathcal O_c$ may increase $T_{\rm ret}$ and decrease
$\varepsilon_c$.

\begin{proof}
\noindent\emph{Step 1. A common energy ball.}
Fix $\varepsilon_0>0$ such that
$(\nu_\varepsilon,F_\varepsilon)$, $0\le\varepsilon\le\varepsilon_0$,
lie in a fixed bounded neighborhood of $(\nu_c,f_c)$ with
$\nu_\varepsilon\ge\nu_c/2$.
Choose $R_0\ge2$ sufficiently large with $w_c\in B_H(0,R_0)$.
Since $\sigma_{\rm ret}^{-1}Q$ is uniformly bounded in Hilbert--Schmidt norm
for $\sigma_{\rm ret}\ge1$, the standard exponential
energy calculation gives, after increasing $R_0$ if necessary, constants
$\sigma_0,C_0,\mathsf{c}_0>0$ such that, for
$0<\sigma_{\rm ret}\sigma<\sigma_0$,
\begin{align}\label{co:exponential-energy}
\begin{split}
 \mathrm d\exp\!\left(
   \frac{\mathsf{c}_0\|w_t\|_H^2}{\sigma_{\rm ret}^2\sigma^2}\right)
 \le{}&
 \frac{1}{\sigma_{\rm ret}^2\sigma^2}
 \left[
 C_0\exp\!\left(
   \frac{\mathsf{c}_0R_0^2}{2\sigma_{\rm ret}^2\sigma^2}\right)
 -
 \exp\!\left(
   \frac{\mathsf{c}_0\|w_t\|_H^2}{\sigma_{\rm ret}^2\sigma^2}\right)
 \right]\mathrm dt
 +\mathrm dM_t,
\end{split}
\end{align}
where $M_t$ is the continuous local martingale defined by
\begin{align*}
 \mathrm dM_t
 =\frac{2\mathsf{c}_0}{\sigma_{\rm ret}^2\sigma}
 \exp\!\left(
   \frac{\mathsf{c}_0\|w_t\|_H^2}{\sigma_{\rm ret}^2\sigma^2}\right)
 \langle Q^*w_t,\mathrm dW_t\rangle.
\end{align*}
Stationarity, applied through bounded truncations, and Markov's
inequality give
\begin{align}\label{co:K-tail}
 \mu_\sigma\bigl(H\setminus\overline B_H(0,R_0)\bigr)
 \le C_0\exp\!\left(
 -\frac{\mathsf{c}_0}{\sigma_{\rm ret}^2\sigma^2}\right)
\end{align}
for the stationary law of \eqref{co:selected-equation}.
Moreover, setting
$\tau_R=\inf\{t\ge0:\|w_t\|_H\ge R\}$,
discarding the negative drift in \eqref{co:exponential-energy}
and stopping at $T\wedge\tau_R$ give
\begin{align*}
 \sup_{\|w_0\|_H\le R_0}
 \mathbb P_{w_0}^{\varepsilon}\{\tau_R\le T\}
 \le
 \left(1+\frac{C_0T}{\sigma_{\rm ret}^2\sigma^2}\right)
 \exp\!\left[-\frac{\mathsf{c}_0(R^2-R_0^2)}
                   {\sigma_{\rm ret}^2\sigma^2}\right],
 \qquad R>R_0,\quad T\ge0.
\end{align*}
The constants $R_0,\sigma_0,C_0,\mathsf{c}_0$ are independent of
$0\le\varepsilon\le\varepsilon_0$, $\sigma_{\rm ret}\ge1$,
and $\sigma$.

\medskip
\noindent\emph{Step 2. A fixed return action using $Q_m$.}
Throughout this step we consider the controlled reference equation
\begin{align}\label{eq:controlled-reference}
 \partial_t v
 =\nu_c\Delta v+\mathscr B(v,v)+f_c+Q_m u(t),
 \qquad v(0)=w_0,
\end{align}
where $u$ takes values in $\mathbb R^4$ and our aim is to show that the ball $\overline B_H(0,R_0)$ can be sent into a fixed neighborhood of $w_c$.  First note that the negative real part of the reference cubic coefficient in
\eqref{dt:base-cubic}, together with \eqref{dt:uniform-tracking}
at $\eta=\eta_{\rm ref}$ and parabolic smoothing, gives $r>0$ such that the uncontrolled
reference flow attracts $\overline B_H(w_c,r)$ uniformly to $w_c$.
If we set $u=0$ on $[0,1]$, then parabolic smoothing sends
$\overline B_H(0,R_0)$ into a set whose closure $K$ is compact in
every fixed Sobolev space.
Starting from $K$, temporarily replace $Q_m u$
by the auxiliary shear-valued forcing
\begin{align*}
 \varphi(t)=
 \begin{cases}
  -f_c,
     &0\le t<T_0,\\
  \frac{\mathrm d}{\mathrm dt}a(t-T_0)w_c
    +\bigl(a(t-T_0)-1\bigr)f_c,
     &T_0\le t\le T_0+1,
 \end{cases}
\end{align*}
where $a:[0,1]\to[0,1]$ is smooth, with $a(0)=0$ and $a(1)=1$.
The first segment cancels $f_c$, so the unforced energy estimate
brings all trajectories uniformly close to zero as
$T_0$ increases. A direct computation using $\nu_c\Delta w_c=-f_c$ and
$\mathscr B(w_c,w_c)=0$ shows that the second segment steers zero to $w_c$ along the solution path $v(t)=a(t-T_0)w_c$.
Finite-time continuous dependence therefore allows us to fix
$T_0$ so that the auxiliary endpoints all lie in
$B_H(w_c,r/4)$.

By \eqref{sp:three-harmonic} and \eqref{eq:shear-reference}, the forcing $\varphi$ takes values in the span of $\sin y,\sin 2y,\sin 3y$.
Starting from the two sine--cosine pairs in $\operatorname{Ran}Q_m$,
we generate the following pairs in order by \eqref{eq:quadratic-interaction},
\begin{align}\label{eq:vertical-pairs}
 \begin{aligned}
 (0,1)&=(m,1)-(m,0), & (m,2)&=(m,1)+(0,1),\\
 (0,2)&=(m,2)-(m,0), & (m,3)&=(m,2)+(0,1),\\
 (0,3)&=(m,3)-(m,0).
 \end{aligned}
\end{align}
Indeed, each interaction uses nonparallel physical wavevectors
of unequal lengths since $\alpha m\ge5$. Polarizing the two
phases gives both phases at the indicated output.
Consequently, the compact-uniform control-extension construction of
\cite[Sections~3.3 and~5.2]{GHM18} applied to \eqref{eq:controlled-reference} gives a time $T_1>0$ and a piecewise
constant control
$\widetilde u:[0,T_1]\to\mathbb R^4$ such that the corresponding solution endpoints approximate
those obtained with $\varphi$ within $r/4$, uniformly over the compact
initial set $K$.
Thus the control $Q_m\widetilde u$ sends the compact set $K$
into $B_H(w_c,r/2)$.
We then fix $A_{\rm ret}>0$ such that
\begin{align*}
 \frac12\int_0^{T_1}|\widetilde u(t)|^2\,\mathrm dt
 \le A_{\rm ret},
\end{align*}
where the upper bound is independent of $\sigma,\sigma_{\rm ret}$.

For the prescribed neighborhood $\mathcal O_c$, choose $d>0$
such that $B_H(w_c,3d)\subset\mathcal O_c$.
Uniform attraction gives $T_{\rm ret}>1+T_1$ such that the
uncontrolled reference evolution over time
$T_{\rm ret}-1-T_1$ sends $\overline B_H(w_c,r/2)$ into
$B_H(w_c,d)$.
Define the complete  control  on $[0,T_{\rm ret}]$ by
\begin{align*}
 u(t)=
 \begin{cases}
  \widetilde u(t-1),&1\le t<1+T_1,\\
  0,&\text{ otherwise}.
 \end{cases}
\end{align*}
The corresponding controlled reference solutions to \eqref{eq:controlled-reference} satisfy
\begin{align*}
 \sup_{\|w_0\|_H\le R_0}
 \|v(T_{\rm ret};w_0)-w_c\|_H<d,\, \text{ and }
 \frac12\int_0^{T_{\rm ret}}|u(t)|^2\,\mathrm dt
 =\frac12\int_0^{T_1}|\widetilde u(t)|^2\,\mathrm dt
 \le A_{\rm ret}.
\end{align*}
Consequently the endpoints have a uniform positive margin inside
$\mathcal O_c$ by our choice of $d$. Shrinking $\mathcal O_c$ only changes the final
zero-control waiting time, without increasing the action.

\medskip
\noindent\emph{Step 3. Uniform comparison and the return probability.}
Let $v_\varepsilon(t;w_0)$ solve
\eqref{co:selected-equation} with the additional drift $Q_m u$
and initial state $w_0$, and set
\begin{align}\label{co:heat-convolution}
 z_\varepsilon(t)
 =\sigma\int_0^t
 \mathrm{e}^{\nu_\varepsilon(t-s)\Delta}Q\,\mathrm dW_s.
\end{align}
The controlled reference trajectories from
$\overline B_H(0,R_0)$ have uniformly bounded
$C([0,T_{\rm ret}];H)\cap L^2(0,T_{\rm ret};V)$ norms.
The standard finite-time energy comparison therefore gives
\begin{align}\label{co:path-comparison}
\begin{split}
 &\sup_{\|w_0\|_H\le R_0}
 \|v_\varepsilon(\cdot;w_0)-v(\cdot;w_0)\|_
       {C([0,T_{\rm ret}];H)}\\
 &\qquad\le C\left(
 \|z_\varepsilon\|_{C([0,T_{\rm ret}];H^3)}
 +\|F_\varepsilon-f_c\|_{V'}
 +|\nu_\varepsilon-\nu_c|
 \right),
\end{split}
\end{align}
whenever the sum on the right is at most one. Here the constant $C$ depends only  on the reference energy bounds,
$T_{\rm ret}$, and the fixed deterministic parameter neighborhood.
By \eqref{dt:reference-convergence} and  Step~2, we may choose $a>0$ and
$0<\varepsilon_c\le\varepsilon_0$ such that
\begin{align}\label{eq:target-neighborhood}
 \|z_\varepsilon\|_{C([0,T_{\rm ret}];H^3)}<a
 \quad\Longrightarrow\quad
 \sup_{\|w_0\|_H\le R_0}
 \|v_\varepsilon(T_{\rm ret};w_0)-w_c\|_H<2d,
 \qquad 0<\varepsilon\le\varepsilon_c.
\end{align}
Thus all these endpoints lie in $\mathcal O_c$.
In particular, both $a$ and $\varepsilon_c$ are independent of
$\sigma_{\rm ret}$ and $\sigma$.

Setting $S_3=\|Q\|_{\mathscr L_2(\mathbb R^6,H^3)}^2$, we obtain from a
standard estimate for the stochastic heat convolution that
\begin{align}\label{co:Gaussian-tube}
 \mathbb P\left\{
 \|z_\varepsilon\|_{C([0,T];H^3)}\ge a
 \right\}
 \le
 \exp\!\left[-\frac{a^2}{32S_3T\sigma^2}\right],
 \qquad \sigma^2S_3T\le a^2/2,
\end{align}
uniformly for $0<\varepsilon\le\varepsilon_c$.
Consequently, for each fixed $\sigma_{\rm ret}\ge1$ and all
sufficiently small $\sigma>0$, the symmetric event
\begin{align*}
 \Omega_{\varepsilon}
 :=\left\{
 \|z_\varepsilon\|_{C([0,T_{\rm ret}];H^3)}<a
 \right\}
\end{align*}
has probability at least $1/2$, uniformly in $\varepsilon$.
Define the Cameron--Martin path
\begin{align*}
 h(t)
 =\left(0,\frac1{\sigma\sigma_{\rm ret}}
              \int_0^t u(s)\,\mathrm ds\right)
 \in\mathbb R^2\times\mathbb R^4.
\end{align*}
Its Cameron--Martin norm satisfies
\begin{align*}
 \frac12\left\|\frac{\mathrm d h}{\mathrm dt}\right\|_{L^2(0,T_{\rm ret})}^2
 \le\frac{A_{\rm ret}}{\sigma_{\rm ret}^2\sigma^2}.
\end{align*}
By \eqref{frc:noise}, $\sigma Q\,\frac{\mathrm d h}{\mathrm dt}=Q_m u$,
so replacing $W$ by $W+h$ adds precisely $Q_m u$ to the drift.
Hence every path in $\Omega_{\varepsilon}+h$ sends every
$w_0\in\overline B_H(0,R_0)$ into $\mathcal O_c$ at time
$T_{\rm ret}$.
Since $\Omega_{\varepsilon}$ is invariant under $W\mapsto-W$, \eqref{eq:target-neighborhood} and
the Cameron--Martin formula give
\begin{align*}
 \inf_{\|w_0\|_H\le R_0}
 P_{T_{\rm ret}}^\varepsilon(w_0,\mathcal O_c)
 \ge\mathbb P(\Omega_{\varepsilon}+h)
 \ge\frac12
   \exp\!\left[-\frac{A_{\rm ret}}
                    {\sigma_{\rm ret}^2\sigma^2}\right].
\end{align*}
This proves \eqref{co:return-probability}, with a smallness
threshold for $\sigma$ uniform over
$0<\varepsilon\le\varepsilon_c$ for each fixed
$\sigma_{\rm ret}\ge1$.
\end{proof}

\subsection{The exit probability}
\label{co:section}

We construct an exit barrier whose cost exceeds the return action
$A_{\rm ret}$ fixed in Section~\ref{sec:return-probability}. The main input
is a Lyapunov function that is constant along the return directions.
This allows $\sigma_{\rm ret}$ to be enlarged while retaining a
sufficiently strong transverse exit estimate.

\subsubsection{Transverse dissipation at the reference shear}\label{sec:transverse-dissipation}

The return directions lie in the stable Fourier space $E_m$ defined
in \eqref{eq:Em}.
The required Lyapunov function controls the center directions and the
remaining stable directions while remaining constant along a
codimension-at-most-one subspace of $E_m$.
The following stable energy lemma supplies the metric on the stable
transverse subspace used in this construction.

\begin{lemma}
\label{det:stable-energy}
Let $w\in H\cap C^\infty$ be fixed and set
$\mathcal L=\nu\Delta+2\mathscr B(w,\cdot)$.
Let $E\subset H$ be a closed Fourier subspace whose orthogonal
projection commutes with $\mathcal L$, and let $Y\subset E$ be a
closed invariant subspace of finite codimension in $E$ such that $E\cap Y^\perp$ consists of smooth functions.

Assume that the restriction $\mathcal L_Y$ of $\mathcal L$ to $Y$ generates an exponentially stable semigroup.
Then there is a bounded self-adjoint operator $K_Y\ge I$ on $Y$ such that $K_Y-I\in\mathscr L(Y,H^\vartheta_0)$ for $0\le\vartheta<2$ and
\begin{align}\label{det:stable-metric}
 \langle K_Yv,\mathcal L_Yv\rangle
 \le-\nu\|v\|_V^2,
 \qquad v\in D(\mathcal L_Y).
\end{align}

\end{lemma}

\begin{proof}
Transport cancellation, \eqref{eq:symmetrized-bilinear} and the smoothness of $w$ give
\begin{align}\label{eq:coerciveL}
 \langle v,\mathcal Lv\rangle
 \le-\nu\|v\|_V^2+C\|v\|_H^2,\qquad
 \|\mathcal Lv-\nu\Delta v\|_H\le C\|v\|_V.
\end{align}
For $M>0$, define
\begin{align*}
 \mathsf L_Y
 :=\int_0^\infty
 \mathrm{e}^{t\mathcal L_Y^*}\mathrm{e}^{t\mathcal L_Y}\,\mathrm dt,
 \qquad
 K_Y:=I+M\mathsf L_Y,
\end{align*}
where $\mathcal L_Y^*$ denotes the adjoint in $Y$ with its
inherited $H$ inner product. Exponential stability makes
$\mathsf L_Y$ bounded, self-adjoint, and nonnegative. Integrating
the derivative of $\|\mathrm{e}^{t\mathcal L_Y}v\|_H^2$ gives
\begin{align*}
 2\langle\mathsf L_Yv,\mathcal L_Yv\rangle
 =-\|v\|_H^2,\qquad v\in D(\mathcal L_Y).
\end{align*}
Therefore, by \eqref{eq:coerciveL},
\begin{align*}
 \langle K_Yv,\mathcal L_Yv\rangle
 \le-\nu\|v\|_V^2+(C-M/2)\|v\|_H^2,
\end{align*}
and taking $M\ge2C$ proves
\eqref{det:stable-metric}.  Let $\Pi_Y$ be the orthogonal projection from $H$ onto $Y$.
It differs from the Fourier projection onto $E$ by a finite-rank
operator with smooth range, and is therefore bounded on
$H^\vartheta_0$. For $u,v\in Y$, invariance of $Y$ gives
\begin{align*}
 \langle \mathrm{e}^{t\mathcal L_Y}u,v\rangle
 =\langle \mathrm{e}^{t\mathcal L}u,v\rangle
 =\langle u,\Pi_Y\mathrm{e}^{t\mathcal L^*}v\rangle.
\end{align*}
Thus $ \mathrm{e}^{t\mathcal L_Y^*}
=\Pi_Y\mathrm{e}^{t\mathcal L^*}|_Y$.
Standard parabolic smoothing for $\mathrm{e}^{t\mathcal L^*}$ consequently gives
\begin{align*}
 \|\mathrm{e}^{t\mathcal L_Y^*}\mathrm{e}^{t\mathcal L_Y}\|_{Y\to H^\vartheta}
 \le C_\vartheta t^{-\vartheta/2},
 \qquad 0<t\le1.
\end{align*}
For $t\ge1$, we obtain
\begin{align*}
\begin{aligned}
\left\|\mathrm{e}^{t \mathcal{L}_Y^*} \mathrm{e}^{t \mathcal{L}_Y}\right\|_{Y \rightarrow H^{\vartheta}} & \leq\left\|\mathrm{e}^{\mathcal{L}_Y^*}\right\|_{Y \rightarrow H^{\vartheta}}\left\|\mathrm{e}^{(t-1) \mathcal{L}_Y^*}\mathrm{e}^{t \mathcal{L}_Y}\right\|_{Y \rightarrow Y} \leq C_{\vartheta} \mathrm{e}^{-2 \mathsf{c} t}
\end{aligned}
\end{align*}
by exponential stability. Therefore,
\begin{align*}
\begin{aligned}
\left\|\mathsf{L}_Y v\right\|_{H^{\vartheta}}  \leq C_{\vartheta}\left(\int_0^1 t^{-\vartheta / 2} \mathrm{~d} t+\int_1^{\infty} \mathrm{e}^{-2 \mathsf{c} t} \mathrm{~d} t\right)\|v\|_H \leq C_{\vartheta}^{\prime}\|v\|_H, \quad 0 \leq \vartheta<2,
\end{aligned}
\end{align*}
proving the smoothing property $K_Y-I=M\mathsf L_Y\in\mathscr L(Y,H^\vartheta_0)$.

\end{proof}
\begin{remark}\label{det:stable-energy-hopf}
At the Hopf equilibrium $w_\varepsilon$ in \eqref{dt:reference-convergence}, set
\begin{align}\label{eq:mathcal-L-epsilon}
 \mathcal L_\varepsilon
 =\nu_\varepsilon\Delta+2\mathscr B(w_\varepsilon,\cdot),
 \qquad
 \mathcal L_\varepsilon^s=\mathcal L_\varepsilon|_{E_\varepsilon^s},
\end{align}
where $E_\varepsilon^s$ is the stable spectral subspace.
Its orthogonal complement is spanned by smooth adjoint
eigenfunctions. Thus Lemma~\ref{det:stable-energy}, applied with
$E=H$ and $Y=E_\varepsilon^s$, gives a bounded self-adjoint
operator $K_s\ge I$ such that
\begin{align*}
 \langle K_sv,\mathcal L_\varepsilon^s v\rangle
 \le-\nu_\varepsilon\|v\|_V^2,
 \qquad v\in H^2_0\cap E_\varepsilon^s.
\end{align*}

For sufficiently large $\kappa_s>0$, the energy
\begin{align}\label{det:stable-energy-form}
 \mathsf E_s(v)
 :=\|v\|_V^2+\kappa_s\langle K_sv,v\rangle
\end{align}
satisfies, for some $C,\mathsf{c}>0$,
\begin{align}
 \|v\|_V^2
 &\le\mathsf E_s(v)\le C\|v\|_V^2,
 &&v\in V\cap E_\varepsilon^s,
 \notag\\
 D\mathsf E_s(v)\mathcal L_\varepsilon^s v
 &\le-\nu_\varepsilon\|\Delta v\|_H^2-\mathsf{c}\|v\|_V^2,
 &&v\in H^2_0\cap E_\varepsilon^s.
 \label{det:stable-dissipation}
\end{align}
Here, for $v\in H^2_0\cap E_\varepsilon^s$ and
$n\in E_\varepsilon^s$, we use the form pairing
\begin{align*}
 D\mathsf E_s(v)n
 :=2\langle-\Delta v+\kappa_sK_sv,n\rangle.
\end{align*}
In particular, \eqref{det:stable-dissipation} does not require
$\mathcal L_\varepsilon^s v\in V$.

Indeed, \eqref{eq:coerciveL} and Young's inequality give
\begin{align*}
 -2\langle\Delta v,\mathcal L_\varepsilon^s v\rangle
 \le-\nu_\varepsilon\|\Delta v\|_H^2+C_1\|v\|_V^2.
\end{align*}
Adding the preceding metric inequality multiplied by
$2\kappa_s$ yields
\begin{align*}
 D\mathsf E_s(v)\mathcal L_\varepsilon^s v
 \le-\nu_\varepsilon\|\Delta v\|_H^2
      -(2\kappa_s\nu_\varepsilon-C_1)\|v\|_V^2.
\end{align*}
Choose $2\kappa_s\nu_\varepsilon>C_1$.
The norm equivalence follows from $K_s\ge I$, its boundedness,
and Poincar\'e's inequality.
\end{remark}

The following proposition constructs a transverse Lyapunov
function invariant under translations in the return noise
directions in \eqref{frc:noise}. Fix the reference shear data
$(\nu_c,w_c,f_c)$ in \eqref{eq:shear-reference}, supplied by
Theorem~\ref{sp:zero-center}, and write
\begin{align}\label{eq:reference-linearization}
 \mathcal L_{\rm ref}=\mathcal L_{\eta_{\rm ref}}
 =\nu_c\Delta+2\mathscr B(w_c,\cdot).
\end{align}
Let $E_{\rm ref}^c=E_{\eta_{\rm ref}}^c$ as in \eqref{eq:reference-center-space}.
Write $P_{\rm ref}^c=P_{\eta_{\rm ref}}^c$ for the center spectral
projection \eqref{eq:riesz-center-projection} of $\mathcal L_{\rm ref}$ and set $P_{\rm ref}^s=I-P_{\rm ref}^c$.
For each integer $m\ge1$, define
\begin{align}\label{eq:Em}
 E_m:=H\cap\left(\bigoplus_{k\in m\mathbb Z}\mathbb S_k\right)
\end{align}
and let $\Pi_{E_m}$ be the orthogonal Fourier projection onto $E_m$.
Set $\Pi_{E_m}^{\perp}=I-\Pi_{E_m}$ and denote
\begin{align}\label{eq:Lyapunov-functions}
\begin{split}
 V_c(w)&=\|P_{\rm ref}^c(w-w_c)\|_H^2,\qquad
 V_{m^\parallel}(w)=\|\Pi_{E_m}(w-w_c)\|_H^2,\\
 \mathcal V_{m^\perp}(w)
 &=V_c(w)+\|\Pi_{E_m}^{\perp}P_{\rm ref}^s(w-w_c)\|_H^2,\qquad
 V_{m^\perp,s}(w)=\|\Pi_{E_m}^{\perp}P_{\rm ref}^s(w-w_c)\|_{H^1}^2.
\end{split}
\end{align}

\begin{proposition}
\label{co:structure}
For every integer $m$ with $\alpha m\ge5$, there exists a
function $\mathcal V\in C^\infty(H;\mathbb R)$ depending on a bounded
real linear functional $\mathscr F$ represented by a smooth shear
function, such that the following properties hold.
\begin{enumerate}
 \item The closed subspace $\mathcal E:=E_m\cap\ker\mathscr F$
 has codimension at most one in $E_m$ and
 \begin{align}\label{co:blind}
  \mathcal V(w+v)=\mathcal V(w),
  \qquad w\in H,\quad v\in\mathcal E.
 \end{align}
 \item For every $R>0$ there are $\delta_R>0$ and positive
 constants $\mathsf{c}_R,C_R,d_R^{\perp},d_R^{\parallel}$ such that, on
 \begin{align*}
  V_{m^\parallel}(w)\le R,\qquad
  \mathcal V_{m^\perp}(w)\le\delta_R,
 \end{align*}
 one has
 \begin{gather}
  \mathsf{c}_R\mathcal V_{m^\perp}\le\mathcal V\le C_R\mathcal V_{m^\perp},
  \label{co:coercive}\\
 \begin{aligned}
  D\mathcal V \mathcal F_{\nu_c,f_c}
  &\le-d_R^{\perp}\bigl(V_c^2+V_{m^\perp,s}\bigr)
       +C_RV_{m^\parallel}\mathcal V,
  \\
  D V_{m^\parallel}\mathcal F_{\nu_c,f_c}
  &\le-d_R^{\parallel}V_{m^\parallel}
       +C_R\bigl(V_c^2+V_{m^\perp,s}\bigr),
 \end{aligned}\label{co:drifts}\\
  V_c^2+V_{m^\perp,s}\ge \mathsf{c}_R\mathcal V^2,\qquad
  \|D\mathcal V(w)\|_H\le C_R\sqrt{\mathcal V}.
  \label{co:noisecore}
 \end{gather}
 The drift inequalities are understood for $w-w_c\in H^2_0$
 and in integrated form along solutions with initial data in $H$
 while they remain in this neighborhood.
 \item There exist $\delta,a_0>0$ such that, for $0<a<a_0$,
 writing $\mathcal U_a$ for the connected component containing
 $w_c$ of $\{\mathcal V+\delta V_{m^\parallel}<a\}$, one has
 $S_c(t)\mathcal U_a\subset\mathcal U_a$ for all $t\ge0$, and
 \begin{align*}
  \lim_{t\to\infty}\sup_{w_0\in\overline{\mathcal U_a}}
  \|S_c(t)w_0-w_c\|_H=0,
 \end{align*}
 where $S_c(t)$ is the deterministic solution map at $(\nu_c,f_c)$.
\end{enumerate}
\end{proposition}

\begin{remark}
Estimate~\eqref{co:coercive} makes $\mathcal V$ comparable to the
transverse $H$-energy. In \eqref{co:drifts}, the first inequality
gives transverse dissipation, consisting of quartic center
damping and viscous stable dissipation, up to coupling with the
parallel component; the second gives linear damping of the
parallel energy, up to a transverse input.
The first bound in \eqref{co:noisecore} controls $\mathcal V^2$ by the
dissipation. The second bounds the gradient of $\mathcal V$ and hence
the quadratic variation of the martingale driven by $Q_0$.
Finally, \eqref{co:blind} ensures that the return noise contributes
neither a martingale term nor an It\^o correction to $\mathcal V$.
\end{remark}

\begin{proof}
Set $v:=w-w_c$ and
\begin{align}\label{eq:vc-vpara-vperp}
 v_c=P_{\rm ref}^cv,\qquad v_s=P_{\rm ref}^sv,\qquad
 v_{\parallel}=\Pi_{E_m}v,\qquad
 v_{\perp}=\Pi_{E_m}^{\perp}v_s.
\end{align}
The orthogonal projections onto the sectors $\mathbb S_k$ commute with
$\mathcal L_{\rm ref}$ and hence with $P_{\rm ref}^c$.
Since $E_{\rm ref}^c\subset(\mathbb S_1\oplus\mathbb S_{-1})\cap H$
by \eqref{eq:reference-center-space}, for $m\ge4$ we have
\begin{align*}
 P_{\rm ref}^c\Pi_{E_m}&=\Pi_{E_m}P_{\rm ref}^c=0,\qquad
 \Pi_{E_m}P_{\rm ref}^s=\Pi_{E_m},\\
 P_{\rm ref}^c\Pi_{E_m}^{\perp}&=\Pi_{E_m}^{\perp}P_{\rm ref}^c=P_{\rm ref}^c,
\end{align*}
and hence $v_s=v_{\parallel}+v_{\perp}$.
Note that  by \eqref{eq:Lyapunov-functions},
\begin{align*}
 V_c=\|v_c\|_H^2,\quad
 V_{m^\parallel}=\|v_{\parallel}\|_H^2,\quad
 \mathcal V_{m^\perp}
 =\|v_c\|_H^2+\|v_{\perp}\|_H^2,\quad
 V_{m^\perp,s}=\|v_{\perp}\|_{H^1}^2.
\end{align*}

\medskip
\noindent\emph{Step 1. Construction and translation invariance.}
We first construct a quadratic correction to the center radial
energy which will cancel the mixed contribution from the stable
variable. Its restriction to $E_m$ will depend on the parallel
component through a single smooth shear functional, giving the
desired $\mathscr F$ in item \textup{(1)}. By \eqref{dt:perturbation-equation} and \eqref{eq:reference-linearization},
\begin{align}\label{eq:perturbation-w_c}
 \partial_t v=\mathcal L_{\rm ref} v+\mathscr B(v,v),\qquad v=v_c+v_s.
\end{align}
By \Cref{sp:zero-center}, $P_{\rm ref}^c\mathcal L_{\rm ref}=0$.
Moreover, \eqref{eq:horizontal-sector-interaction} gives
$\mathscr B(v_c,v_c)\in\mathbb S_{-2}\oplus\mathbb S_0\oplus\mathbb S_2$,
so $P_{\rm ref}^c\mathscr B(v_c,v_c)=0$.
Applying $P_{\rm ref}^c$ and $P_{\rm ref}^s$ to \eqref{eq:perturbation-w_c} gives
\begin{align}\label{eq:splitting}
\begin{split}
 \frac{\mathrm d v_c}{\mathrm dt}
 &=2P_{\rm ref}^c\mathscr B(v_c,v_s)+P_{\rm ref}^c\mathscr B(v_s,v_s),\\
 \frac{\mathrm d v_s}{\mathrm dt}
 &=\mathcal L_{\rm ref}^s v_s+P_{\rm ref}^s\mathscr B(v,v),
\end{split}
\end{align}
where $\mathcal L_{\rm ref}^s$ is the restriction of
$\mathcal L_{\rm ref}$ to $\operatorname{Ran}P_{\rm ref}^s$. This restriction is invertible
by \eqref{dt:stable-spectral-bound} at $\eta=\eta_{\rm ref}$. It follows that
\begin{align}\label{eq:radial-energy}
 \frac12\frac{\mathrm d}{\mathrm dt}\|v_c\|_H^2
 =2\langle v_c,P_{\rm ref}^c\mathscr B(v_c,v_s)\rangle
  +\langle v_c,P_{\rm ref}^c\mathscr B(v_s,v_s)\rangle.
\end{align}
To cancel the first mixed term on the right-hand side of
\eqref{eq:radial-energy}, define the quadratic correction $k(v_c)$ by
\begin{align}\label{co:k}
 \langle k(v_c),u\rangle
 :=-2\left\langle v_c,
 P_{\rm ref}^c\mathscr B\left(v_c,
   (\mathcal L_{\rm ref}^s)^{-1}u\right)\right\rangle,
 \qquad u\in\operatorname{Ran}P_{\rm ref}^s;
\end{align}
that is, $k(v_c)$ is the $H$-Riesz representative of this functional
in $\operatorname{Ran}P_{\rm ref}^s$.
The inverse $(\mathcal L_{\rm ref}^s)^{-1}$ preserves the stable part
of each $\mathbb S_k$. Since $v_c\in\mathbb S_1\oplus\mathbb S_{-1}$,
\eqref{eq:horizontal-sector-interaction} shows that the right-hand side
of \eqref{co:k} depends only on the orthogonal projection of $u$ onto
$\mathbb S_{-2}\oplus\mathbb S_0\oplus\mathbb S_2$. Thus $k(v_c)$
belongs to this sum and is smooth by elliptic regularity.

Let $T_h$ denote horizontal translation by $h$ and let $k_0(v_c)$
be the orthogonal projection of $k(v_c)$ onto $\mathbb S_0$.
The operators in \eqref{co:k} commute with horizontal translations,
and $\mathscr B$ is translation equivariant. Since $T_h$ is an
$H$-isometry, \eqref{co:k} gives
\begin{align*}
 k(T_hv_c)=T_hk(v_c),\qquad k_0(T_hv_c)=k_0(v_c).
\end{align*}
Horizontal translations act as all rotations on the real
two-dimensional space $E_{\rm ref}^c$. Fix $e\in E_{\rm ref}^c$ with $\|e\|_H=1$.
The quadratic homogeneity of $k$ therefore implies
$k_0(v_c)=\|v_c\|_H^2k_0(e)$.
As $m\ge4$, \eqref{eq:Em} gives $\Pi_{E_m}k(v_c)=k_0(v_c)$, and hence
\begin{align}\label{eq:k1}
 \langle k(v_c),u\rangle
 =\|v_c\|_H^2\langle k_0(e),u\rangle,
 \qquad u\in E_m.
\end{align}
Define
\begin{align*}
 \mathscr F(u):=\langle k_0(e),u\rangle,\qquad u\in H.
\end{align*}
This is a bounded real linear functional represented by the smooth
shear function $k_0(e)$, independent of the choice of the unit vector
$e$. By \eqref{eq:vc-vpara-vperp} and \eqref{eq:k1},
\begin{align*}
 \langle k(v_c),v_{\parallel}\rangle
 =\|v_c\|_H^2\mathscr F(v_{\parallel}).
\end{align*}
The restriction of $\mathcal L_{\rm ref}$ to $\mathbb S_0$ is
$\nu_c\Delta_y$, so
\begin{align*}
 \mathscr F(u)
 =-\frac2{\nu_c}
  \langle e,P_{\rm ref}^c\mathscr B(e,\Delta_y^{-1}u_0)\rangle,
 \qquad
 u_0(y)=\frac{\alpha}{2\pi}
        \int_0^{2\pi/\alpha}u(x,y)\,\mathrm dx.
\end{align*}

We next construct the Lyapunov function $\mathcal V$.
By \eqref{eq:splitting},
\begin{align*}
 \frac{\mathrm d}{\mathrm dt}\langle k(v_c),v_s\rangle
 =\left\langle Dk(v_c)\!\left[\frac{\mathrm d v_c}{\mathrm dt}\right],v_s\right\rangle
  +\langle k(v_c),\mathcal L_{\rm ref}^s v_s\rangle
  +\langle k(v_c),P_{\rm ref}^s\mathscr B(v,v)\rangle.
\end{align*}
Therefore, for the corrected radial energy
\begin{align*}
 \mathcal V_0(v)
 :=\frac12\|v_c\|_H^2+\langle k(v_c),v_s\rangle=\left(\frac12+\mathscr F(v_{\parallel})\right)\|v_c\|_H^2
   +\langle k(v_c),v_{\perp}\rangle,
\end{align*}
\eqref{eq:radial-energy} and \eqref{co:k} give
\begin{align}\label{co:corrected-radial-identity}
 \frac{\mathrm d}{\mathrm dt}\mathcal V_0(v)
 =\langle v_c,P_{\rm ref}^c\mathscr B(v_s,v_s)\rangle
  +\left\langle Dk(v_c)\!\left[\frac{\mathrm d v_c}{\mathrm dt}\right],v_s\right\rangle
  +\langle k(v_c),\mathscr B(v,v)\rangle,
\end{align}
as $k(v_c)$ annihilates the center space.
To identify the quartic term in this identity, set
\begin{align}\label{co:h2}
 h_2(v_c):=-(\mathcal L_{\rm ref}^s)^{-1}
               \mathscr B(v_c,v_c).
\end{align}
The source $\mathscr B(v_c,v_c)$ belongs to $\operatorname{Ran}P_{\rm ref}^s$.
Since the stable inverse preserves the stable part of each sector,
$h_2(v_c)\in\mathbb S_{-2}\oplus\mathbb S_0\oplus\mathbb S_2$.
Since the reference center linearization vanishes, the second
equation in \eqref{eq:center-stable} identifies $h_2$ in \eqref{co:h2}
as the quadratic term of the reference center graph.
Proposition~\ref{sp:cubic-coefficient} and \eqref{dt:base-cubic}
give
\begin{align*}
 2\langle v_c,P_{\rm ref}^c\mathscr B(v_c,h_2(v_c))\rangle
 =-a_{\rm ref}\|v_c\|_H^4,\qquad a_{\rm ref}>0.
\end{align*}
Here the inherited $H$-norm on $E_{\rm ref}^c$ differs from the reference
complex-coordinate norm by a fixed factor, which is included in
$a_{\rm ref}$. By \eqref{co:k} and \eqref{co:h2},
\begin{align}\label{co:quarticidentity}
 \langle k(v_c),\mathscr B(v_c,v_c)\rangle
 =2\langle v_c,P_{\rm ref}^c\mathscr B(v_c,h_2(v_c))\rangle
 =-a_{\rm ref}\|v_c\|_H^4.
\end{align}

For $Y:=E_m^\perp\cap\operatorname{Ran}P_{\rm ref}^s$, set
$\mathcal L_Y=\mathcal L_{\rm ref}|_Y$ and
$\mathcal P_Y=\Pi_{E_m}^{\perp}P_{\rm ref}^s$.
The space $E_m^\perp$ is reducing for $\mathcal L_{\rm ref}$, and $Y$
is its stable spectral complement to the two center directions.
The orthogonal complement of this stable subspace in $E_m^\perp$ consists of smooth
adjoint center vectors.
Lemma~\ref{det:stable-energy}, applied with $E=E_m^\perp$ and
$Y$, gives a bounded self-adjoint operator $K_Y$ such that $I\le K_Y\le CI$ and
\begin{align}\label{co:metric}
 \langle K_Yv_{\perp},\mathcal L_Yv_{\perp}\rangle
 \le-\nu_c\|v_{\perp}\|_V^2,\qquad
 K_Y-I\in\mathscr L(Y,H^\vartheta_0),\quad 1<\vartheta<2.
\end{align}
Since $\mathcal P_Y-\Pi_{E_m}^{\perp}=-P_{\rm ref}^c$, the map
$v_{\perp}\mapsto\mathcal P_Y^*K_Yv_{\perp}-v_{\perp}$
is bounded from $Y$ to $H^\vartheta_0$. Thus
\eqref{in:weak-product} gives
\begin{align}\label{co:metric-correction}
 \bigl|\langle\mathcal P_Y^*K_Yv_{\perp}-v_{\perp},
                 \mathscr B(u_1,u_2)\rangle\bigr|
 \le C\|v_{\perp}\|_H\|u_1\|_H\|u_2\|_H.
\end{align}
The finite-dimensionality and smoothness of $E_{\rm ref}^c$ also give
\begin{align}\label{co:center-forcing}
 \bigl|\langle K_Yv_{\perp},
       \mathcal P_Y\mathscr B(v_c,v_c)\rangle\bigr|
 \le\frac{\nu_c}{4}\|v_{\perp}\|_V^2
      +C_1\|v_c\|_H^4.
\end{align}
Fix $\eta_s>0$ so small that $C_1\eta_s\le a_{\rm ref}/4$, and set
\begin{align}\label{co:V}
\begin{split}
 \mathcal V(w)
 &:=\mathcal V_0(v)+\mathscr F(v_{\parallel})^2\|v_c\|_H^2
                 +\frac{\eta_s}{2}\langle K_Yv_{\perp},v_{\perp}\rangle\\
 &=\left(\frac12+\mathscr F(v_{\parallel})
                  +\mathscr F(v_{\parallel})^2\right)\|v_c\|_H^2
   +\langle k(v_c),v_{\perp}\rangle
   +\frac{\eta_s}{2}\langle K_Yv_{\perp},v_{\perp}\rangle.
\end{split}
\end{align}
This is a smooth polynomial on $H$, independent of $R$.
Let $\mathcal E=E_m\cap\ker\mathscr F$.
It is closed and has codimension at most one in $E_m$.
For $h\in\mathcal E$, replacing $w$ by $w+h$ changes only
$v_{\parallel}$, replacing it by $v_{\parallel}+h$, and leaves
$\mathscr F(v_{\parallel})$ unchanged. Every term in \eqref{co:V}
is therefore unchanged. This proves \eqref{co:blind} and
item \textup{(1)}.

\medskip
\noindent\emph{Step 2. Local estimates.}
On $\mathbb S_0$ we have $\mathcal L_{\rm ref}=\nu_c\Delta_y$.
Let $u$ be the component of $v_\parallel\in E_m\cap H^2_0$
orthogonal to $\mathbb S_0$. By \eqref{eq:Em}, every horizontal
frequency $\alpha k$ of $u$ satisfies $|\alpha k|\ge\alpha m$.
In \eqref{sp:full-operator}, transport by $U$ is skew-adjoint
and the remaining perturbation of $\nu_c\Delta$ satisfies
\begin{align*}
 \big|\langle u,(\mathcal K u)\cdot\nabla w_c\rangle\big|
 &\le\left\|\Delta_y U\right\|_\infty\|u\|_H\|\mathcal K u\|_H
 \le\frac{1}{(\alpha m)^3}\left\|\Delta_y U\right\|_\infty\|u\|_V^2 .
\end{align*}
Since $\mathcal L_{\rm ref}$ preserves each $\mathbb S_k$,
\eqref{eq:choice-return-mode} gives
\begin{align}\label{co:parallel-dissipation}
 \langle v_{\parallel},\mathcal L_{\rm ref} v_{\parallel}\rangle
 \le-\frac{\nu_c}{2}\|v_{\parallel}\|_V^2,
 \qquad v_{\parallel}\in E_m\cap H^2_0 .
\end{align}
Only the separation of $m\mathbb Z$ from the indices $\pm1,\pm2$
and the bound \eqref{eq:choice-return-mode} enter these estimates.

Fix $R>0$ and work on
$\|v_{\parallel}\|_H^2\le R$,
$\|v_c\|_H^2+\|v_{\perp}\|_H^2\le\delta_R$.
Since $1/2+t+t^2\ge1/4$ and
\begin{align*}
 |\langle k(v_c),v_{\perp}\rangle|
 \le C\|v_c\|_H^2\|v_{\perp}\|_H,
\end{align*}
choosing $\delta_R$ sufficiently small gives \eqref{co:coercive}.
Differentiating \eqref{co:V} gives
\begin{align*}
 \|D\mathcal V(w)\|_H
 \le C_R\bigl(\|v_c\|_H+\|v_{\perp}\|_H\bigr).
\end{align*}
This and \eqref{co:coercive} imply the gradient bound in
\eqref{co:noisecore}. Decreasing $\delta_R$ to be at most one,
we obtain by the same comparison
\begin{align*}
 \mathcal V^2
 \le C_R\bigl(\|v_c\|_H^4+\|v_{\perp}\|_H^4\bigr)
 \le C_R\bigl(\|v_c\|_H^4+\|v_{\perp}\|_{H^1}^2\bigr),
\end{align*}
which proves the other bound in \eqref{co:noisecore}.

For the drift estimates, \eqref{eq:Em} and
\eqref{eq:horizontal-sector-interaction} give, for smooth arguments,
\begin{align*}
 \mathscr B(E_m,E_m)&\subset E_m,\qquad
 \Pi_{E_m}\mathscr B(v_{\parallel},u)=0
       \quad(u\in E_m^\perp),\\
 P_{\rm ref}^c\mathscr B(v_{\parallel},v_{\parallel})&=0,
 \qquad \mathcal P_Y\mathscr B(v_{\parallel},v_{\parallel})=0.
\end{align*}
Together with \eqref{eq:splitting}, these identities give
\begin{align*}
 \frac{\mathrm d v_{\perp}}{\mathrm dt}
 &=\mathcal L_Yv_{\perp}
   +\mathcal P_Y\bigl\{
       \mathscr B(v_c,v_c)
       +2\mathscr B(v_c,v_{\parallel}+v_{\perp})
       +\mathscr B(v_{\parallel}+v_{\perp},
                  v_{\parallel}+v_{\perp})\bigr\},\\
 \frac{\mathrm d v_{\parallel}}{\mathrm dt}
 &=\mathcal L_{\rm ref} v_{\parallel}
   +\mathscr B(v_{\parallel},v_{\parallel})
   +\Pi_{E_m}\mathscr B(v_c+v_{\perp},v_c+v_{\perp}).
\end{align*}
Substituting \eqref{co:quarticidentity} and
$v_s=v_{\parallel}+v_{\perp}$ into \eqref{co:corrected-radial-identity} gives
\begin{align*}
 \frac{\mathrm d}{\mathrm dt}\mathcal V_0(v(t))
 ={}&-a_{\rm ref}\|v_c\|_H^4
     +\langle v_c,P_{\rm ref}^c\mathscr B(v_{\parallel}+v_{\perp},
                                  v_{\parallel}+v_{\perp})\rangle\\
 &+\left\langle Dk(v_c)\!\left[\frac{\mathrm d v_c}{\mathrm dt}\right],v_{\parallel}+v_{\perp}\right\rangle
   +2\langle k(v_c),\mathscr B(v_c,v_{\parallel}+v_{\perp})\rangle\\
 &+\langle k(v_c),\mathscr B(v_{\parallel}+v_{\perp},
                             v_{\parallel}+v_{\perp})\rangle.
\end{align*}
All the testing profiles here are smooth, and every fixed Sobolev
norm on $E_{\rm ref}^c$ is bounded by a constant times the $H$-norm.
At $v_{\parallel}=0$, the terms other than the negative quartic
term are bounded in absolute value by
\begin{align*}
 C\Bigl\{\|v_c\|_H^3\|v_{\perp}\|_H
  +\bigl(\|v_c\|_H+\|v_c\|_H^2
                +\|v_c\|_H\|v_{\perp}\|_H\bigr)
                 \|v_{\perp}\|_H^2\Bigr\}.
\end{align*}
The additional terms for $\|v_{\parallel}\|_H^2\le R$ are bounded by
\begin{align*}
 C_R\Bigl\{&\|v_c\|_H\|v_{\parallel}\|_H\|v_{\perp}\|_H
       +\|v_c\|_H^3\|v_{\parallel}\|_H
       +\|v_{\parallel}\|_H^2
           (\|v_c\|_H^2+\|v_{\perp}\|_H^2)\\
       &+\|v_c\|_H^2\|v_{\parallel}\|_H\|v_{\perp}\|_H
       +\|v_c\|_H\|v_{\parallel}\|_H\|v_{\perp}\|_H^2\Bigr\}.
\end{align*}
For example, Young's and Poincar\'e's inequalities give
\begin{align*}
 \|v_c\|_H\|v_{\parallel}\|_H\|v_{\perp}\|_H
 &\le\epsilon\|v_{\perp}\|_V^2
       +C_\epsilon\|v_{\parallel}\|_H^2\|v_c\|_H^2,\\
 \|v_c\|_H^3\|v_{\parallel}\|_H
 &\le\epsilon\|v_c\|_H^4
       +C_\epsilon\|v_{\parallel}\|_H^2\|v_c\|_H^2,\\
 \|v_c\|_H^3\|v_{\perp}\|_H
 &\le\epsilon\|v_{\perp}\|_V^2
       +C_\epsilon\|v_c\|_H^6.
\end{align*}
Thus, for every $\epsilon>0$, decreasing $\delta_R$ gives
\begin{align*}
 \left|\frac{\mathrm d}{\mathrm dt}\mathcal V_0(v(t))+a_{\rm ref}\|v_c\|_H^4\right|
 \le\epsilon\bigl(\|v_c\|_H^4+\|v_{\perp}\|_V^2\bigr)
   +C_{R,\epsilon}\|v_{\parallel}\|_H^2
                      (\|v_c\|_H^2+\|v_{\perp}\|_H^2).
\end{align*}
The positivity correction in \eqref{co:V} satisfies the same
estimate. Indeed, the projected equations and smoothness of
$\mathscr F$ give
\begin{align*}
 \left|\left\langle v_c,\frac{\mathrm d v_c}{\mathrm dt}\right\rangle\right|
 &\le C_R(\|v_c\|_H^2+\|v_{\perp}\|_H^2),\\
 \left|\mathscr F\!\left(\frac{\mathrm d v_{\parallel}}{\mathrm dt}\right)\right|
 &\le C_R\|v_{\parallel}\|_H
       +C(\|v_c\|_H^2+\|v_{\perp}\|_H^2).
\end{align*}
Differentiating $\mathscr F(v_{\parallel})^2\|v_c\|_H^2$
and applying Young's inequality therefore shows, after a further
decrease of $\delta_R$, that
\begin{align}\label{co:radial-drift}
\begin{split}
 \frac{\mathrm d}{\mathrm dt}
  \bigl(\mathcal V_0+\mathscr F(v_{\parallel})^2\|v_c\|_H^2\bigr)
 &\le-(a_{\rm ref}-\epsilon)\|v_c\|_H^4
          +\epsilon\|v_{\perp}\|_V^2\\
 &\quad+C_{R,\epsilon}\|v_{\parallel}\|_H^2
                      (\|v_c\|_H^2+\|v_{\perp}\|_H^2).
\end{split}
\end{align}

For the stable energy, \eqref{co:metric} and \eqref{co:center-forcing} give
\begin{align*}
 \frac{\mathrm d}{\mathrm dt}
      \frac{\eta_s}{2}\langle K_Yv_{\perp},v_{\perp}\rangle
 \le{}&-\frac{3\eta_s\nu_c}{4}\|v_{\perp}\|_V^2
       +C_1\eta_s\|v_c\|_H^4\\
 &+\eta_s\Bigl|\Bigl\langle K_Yv_{\perp},\mathcal P_Y\bigl\{
       2\mathscr B(v_c,v_{\parallel}+v_{\perp})
       +\mathscr B(v_{\parallel}+v_{\perp},
                  v_{\parallel}+v_{\perp})\bigr\}\Bigr\rangle\Bigr|.
\end{align*}
At $v_{\parallel}=0$, the last line is bounded by
$C\eta_s(\|v_c\|_H+\|v_{\perp}\|_H)\|v_{\perp}\|_V^2$.
For the terms involving $v_{\parallel}$, the ordinary energy
pairings satisfy
\begin{align*}
 2|\langle v_{\perp},\mathscr B(v_{\parallel},v_{\perp})\rangle|
 &\le C\|v_{\parallel}\|_H
          \|v_{\perp}\|_H^{1/2}\|v_{\perp}\|_V^{3/2},\\
 2|\langle v_{\perp},\mathscr B(v_{\parallel},v_c)\rangle|
 &\le C\|v_{\parallel}\|_H\|v_c\|_H\|v_{\perp}\|_V.
\end{align*}
The metric corrections are controlled by \eqref{co:metric-correction}.
In particular,
\begin{align*}
 \|v_{\parallel}\|_H
       \|v_{\perp}\|_H^{1/2}\|v_{\perp}\|_V^{3/2}
 &\le\epsilon\|v_{\perp}\|_V^2
      +C_\epsilon\|v_{\parallel}\|_H^4\|v_{\perp}\|_H^2\\
 &\le\epsilon\|v_{\perp}\|_V^2
      +C_{R,\epsilon}\|v_{\parallel}\|_H^2\|v_{\perp}\|_H^2.
\end{align*}
Choosing the Young constants small and then decreasing $\delta_R$
therefore gives
\begin{align*}
 \frac{\mathrm d}{\mathrm dt}
      \frac{\eta_s}{2}\langle K_Yv_{\perp},v_{\perp}\rangle
 \le-\frac{\eta_s\nu_c}{2}\|v_{\perp}\|_V^2
       +C_1\eta_s\|v_c\|_H^4
       +C_R\|v_{\parallel}\|_H^2
                    (\|v_c\|_H^2+\|v_{\perp}\|_H^2).
\end{align*}
Recall that $C_1\eta_s\le a_{\rm ref}/4$.
Taking $\epsilon\le\min\{a_{\rm ref}/4,\eta_s\nu_c/4\}$ in
\eqref{co:radial-drift} and decreasing $\delta_R$ accordingly yields
\begin{align*}
 D\mathcal V \mathcal F_{\nu_c,f_c}
 \le-\frac{a_{\rm ref}}2\|v_c\|_H^4
      -\frac{\eta_s\nu_c}{4}\|v_{\perp}\|_V^2
      +C_R\|v_{\parallel}\|_H^2
                 (\|v_c\|_H^2+\|v_{\perp}\|_H^2).
\end{align*}
By \eqref{co:coercive} and the equivalence of the $V$- and
$H^1$-norms on mean-zero functions, this is the first inequality
in \eqref{co:drifts}.

For the parallel energy, transport cancellation gives
\begin{align*}
 D V_{m^\parallel}\mathcal F_{\nu_c,f_c}
 =2\langle v_{\parallel},\mathcal L_{\rm ref} v_{\parallel}\rangle
   +2\langle v_{\parallel},
                \mathscr B(v_c+v_{\perp},v_c+v_{\perp})\rangle.
\end{align*}
The standard $V'$ estimate and Young's inequality give
\begin{align*}
 2|\langle v_{\parallel},
              \mathscr B(v_c+v_{\perp},v_c+v_{\perp})\rangle|
 &\le\epsilon\|v_{\parallel}\|_V^2
       +C_\epsilon\|v_c+v_{\perp}\|_H^2
                        \|v_c+v_{\perp}\|_V^2\\
 &\le\epsilon\|v_{\parallel}\|_V^2
       +C_\epsilon(\|v_c\|_H^4+\|v_{\perp}\|_V^2)
\end{align*}
in the chosen transverse neighborhood.
Taking $\epsilon<\nu_c$ and using \eqref{co:parallel-dissipation}
and Poincar\'e's inequality proves the second inequality in
\eqref{co:drifts}. This completes item \textup{(2)}.

\medskip
\noindent\emph{Step 3. Invariant attracting sublevels.}
Fix $R>0$ and the constants from item \textup{(2)}.
Choose $\delta>0$ and then $a_0>0$ so that
\begin{align*}
 \delta C_R\le\frac{d_R^\perp}{2},\qquad
 a_0<\min\left\{\mathsf{c}_R\delta_R,\ \delta R,
                 \frac{\delta d_R^\parallel}{2C_R}\right\}.
\end{align*}
Write $\mathcal W=\mathcal V+\delta V_{m^\parallel}$.
On the boundary of
$\{V_{m^\parallel}<R,\ \mathcal V_{m^\perp}<\delta_R\}$,
\eqref{co:coercive} gives
$\mathcal W\ge\min\{\mathsf{c}_R\delta_R,\delta R\}>a_0$.
Hence, for $0<a<a_0$, the component $\mathcal U_a$ and its
closure lie inside this neighborhood. There,
\begin{align*}
 \mathsf{c}\|w-w_c\|_H^2\le\mathcal W(w)\le C\|w-w_c\|_H^2,
\end{align*}
because the projections in \eqref{eq:vc-vpara-vperp} are bounded.
As long as $\mathcal W\le a_0$, we have $0\le\mathcal V\le a_0$,
and \eqref{co:drifts} gives
\begin{align*}
 D\mathcal W \mathcal F_{\nu_c,f_c}
 \le-\frac{d_R^\perp}{2}\bigl(V_c^2+V_{m^\perp,s}\bigr)
       -\frac{\delta d_R^\parallel}{2}V_{m^\parallel}\le-b\mathcal W^2
\end{align*}
for some $b>0$, using \eqref{co:noisecore} and
$V_{m^\parallel}^2\le R V_{m^\parallel}$.
A first-exit argument proves positive invariance of each
$\mathcal U_a$. Scalar comparison further gives
\begin{align*}
 \sup_{w_0\in\overline{\mathcal U_a}}
 \|S_c(t)w_0-w_c\|_H^2
 \le\frac{Ca}{1+bat},\qquad t\ge0.
\end{align*}
The differential estimates are initially computed for smooth
solutions; parabolic smoothing and continuous dependence in $H$
extend their integrated forms to all initial states in
$\overline{\mathcal U_a}$.
This proves item \textup{(3)} and completes the proof.
\end{proof}

The return directions satisfy the invariance required for the exit
estimate. Indeed, $\mathscr F$ is represented by a function in
$\mathbb S_0$, whereas $\operatorname{Ran}Q_m\subset
(\mathbb S_m\oplus\mathbb S_{-m})\cap H$ by \eqref{co:return-wavevectors}.
Hence \eqref{eq:Em} and \eqref{co:blind} give
\begin{align}\label{co:return-invariance}
 \operatorname{Ran}Q_m\subset\mathcal E=E_m\cap\ker\mathscr F,
 \qquad \mathcal V(w+Q_mh)=\mathcal V(w),\quad h\in\mathbb R^4.
\end{align}
Thus the return noise contributes neither a martingale term nor an
It\^o correction to $\mathcal V$. Its effect on the parallel energy
is retained in the barrier below.

\subsubsection{The exit barrier and the choice of $\sigma_{\rm ret}$}
We first provide two consequences of the preceding construction.
Taking the Young constant to be $\nu_c/2$ in the parallel-energy
estimate and using \eqref{co:parallel-dissipation} gives
\begin{align}\label{co:parallel-full-dissipation}
 D V_{m^\parallel}\mathcal F_{\nu_c,f_c}
 \le-\lambda\|v_\parallel\|_V^2
      +C_R\bigl(V_c^2+V_{m^\perp,s}\bigr),
 \qquad \lambda=\nu_c/2,
\end{align}
where $\lambda$ is independent of $R$. Moreover, \eqref{co:V},
the smoothness of its finite-dimensional profiles, and
\eqref{co:metric} imply
\begin{align}\label{co:lyapunov-gradient-V}
 \|D\mathcal V(w)\|_V
 \le C_R\bigl(1+\|v_\perp\|_V\bigr).
\end{align}
Indeed, the only gradient term not already given by smooth profiles
is $\eta_s\mathcal P_Y^*K_Yv_\perp$, and
$\mathcal P_Y^*K_Yv_\perp-v_\perp$ is bounded in $V$ by
$C\|v_\perp\|_H$. These estimates hold on the neighborhood in
Proposition~\ref{co:structure}; the $H$-Hessian of $\mathcal V$
is bounded there as well.

\begin{lemma}\label{co:holding}
Let $A_{\rm ret}$ be the action bound in
Proposition~\ref{co:return}. There exist $L_{\rm ret}\ge1$,
bounded open neighborhoods $\mathcal U\subset\mathcal O$ of $w_c$
and $\varepsilon_{\rm h}>0$ such that, for every fixed
$\sigma_{\rm ret}\ge L_{\rm ret}$ and all sufficiently small $\sigma>0$,
\begin{align}\label{co:holding-bound}
 \sup_{w_0\in\mathcal U}\mathbb P_{w_0}^{\varepsilon}
       \{\tau_{\mathcal O}\le T\}
 \le C\left[1+\left(1+
       \frac1{\sigma_{\rm ret}^2\sigma^2}\right)T\right]
       \exp\!\left[-\frac{A_{\rm ret}+2}
                         {\sigma_{\rm ret}^2\sigma^2}\right],
 \qquad T\ge0,\quad 0<\varepsilon\le\varepsilon_{\rm h},
\end{align}
where $\tau_{\mathcal O}=\inf\{t\ge0:w_t\notin\mathcal O\}$.
For each fixed $\sigma_{\rm ret}$ the constant and the smallness
threshold are uniform in $\varepsilon$. The reference deterministic flow preserves
$\mathcal O$ and attracts it uniformly to $w_c$.
\end{lemma}

\begin{proof}
\noindent\emph{Step 1. The holding neighborhoods.}
Put $B_0=A_{\rm ret}+3$. Since $m\alpha\ge5$, the Fourier
support of $v_\parallel$ gives
$\|v_\parallel\|_V^2\ge V_{m^\parallel}$.
First choose $0<\kappa<1/2$ so that
$2\kappa^2\le\kappa\lambda/4$, and then choose $R>B_0/\kappa$.
Use the constants of Proposition~\ref{co:structure} for this $R$,
enlarging $C_R$ to cover \eqref{co:parallel-full-dissipation}
and the squared gradient bound in \eqref{co:noisecore}.
Choose $0<a_{\rm h}<1/2$ and $z_0>0$ such that
\begin{align*}
 a_{\rm h}C_R\le\frac{\kappa\lambda}{4},\qquad
 z_0<\mathsf{c}_R\delta_R,\qquad
 2z_0\kappa C_R\le\frac{a_{\rm h}d_R^\perp}{2}.
\end{align*}
Finally choose $0<\delta<z_0$ with
$a_{\rm h}\log(1+z_0/\delta)>B_0$, and set
\begin{align}\label{co:log-barrier}
 \phi(w)=a_{\rm h}\log\!\left(1+\frac{\mathcal V(w)}{\delta}\right)
             +\kappa V_{m^\parallel}(w).
\end{align}
This function is evaluated on the region where
$V_{m^\parallel}\le R$ and $\mathcal V_{m^\perp}\le\delta_R$,
on which $\mathcal V\ge0$. Define
\begin{align*}
 \mathcal O
 &=\{V_{m^\parallel}<R,\ \mathcal V_{m^\perp}<\delta_R,
                                      \ \phi<B_0\},
 &\mathcal U&=\mathcal O\cap\{\phi<1\}.
\end{align*}
On $\overline{\mathcal O}$, \eqref{co:log-barrier} and \eqref{co:coercive} give
\begin{align*}
 V_{m^\parallel}\le B_0/\kappa<R,\qquad
 \mathcal V\le z_0,\qquad
 \mathcal V_{m^\perp}\le z_0/\mathsf{c}_R<\delta_R.
\end{align*}
Thus $\mathcal U$ and $\mathcal O$ are bounded neighborhoods of
$w_c$, and every point of $\partial\mathcal O$ satisfies
$\phi=B_0$.

By \eqref{co:drifts} and \eqref{co:parallel-full-dissipation},
\begin{align*}
 D\phi \mathcal F_{\nu_c,f_c}
 &\le\left(-\frac{a_{\rm h}d_R^\perp}{\mathcal V+\delta}
                    +\kappa C_R\right)
                    \bigl(V_c^2+V_{m^\perp,s}\bigr)
       +a_{\rm h}C_RV_{m^\parallel}
       -\kappa\lambda\|v_\parallel\|_V^2.
\end{align*}
Since $\mathcal V+\delta\le2z_0$, the parameter choices imply
\begin{align}\label{co:log-drift}
 D\phi \mathcal F_{\nu_c,f_c}
 \le-\frac{a_{\rm h}d_R^\perp}{2}
        \frac{V_c^2+V_{m^\perp,s}}{\mathcal V+\delta}
       -\frac{3\kappa\lambda}{4}\|v_\parallel\|_V^2.
\end{align}
For the fixed parameters, $\phi\asymp\|w-w_c\|_H^2$ on
$\overline{\mathcal O}$. By \eqref{co:noisecore} and
$V_{m^\parallel}\le R$, this yields
$D\phi \mathcal F_{\nu_c,f_c}\le-\mathsf{c}\phi^2$. A first-exit argument and scalar
comparison give
\begin{align*}
 S_c(t)\mathcal O\subset\mathcal O,\qquad
 \sup_{w_0\in\mathcal O}\|S_c(t)w_0-w_c\|_H^2
 \le\frac{CB_0}{1+\mathsf{c}B_0t},\qquad t\ge0.
\end{align*}

\medskip
\noindent\emph{Step 2. The noise amplitude and parameter perturbation.}
By \eqref{co:return-invariance}, $Q_m^*D\mathcal V=0$.
Since $\Pi_{E_m}Q_0=0$ and $\|Q_0^*\|=1$, the noise decomposition
\eqref{frc:noise}, the formula \eqref{co:log-barrier} and the
gradient bound in \eqref{co:noisecore} give
\begin{align*}
 \frac1{2\sigma_{\rm ret}^2}\|Q^*D\phi\|^2
 \le2\kappa^2V_{m^\parallel}
     +\frac{C_Ra_{\rm h}^2}{\sigma_{\rm ret}^2}
                  \frac{\mathcal V}{(\mathcal V+\delta)^2}.
\end{align*}
The first term is absorbed by the parallel dissipation in
\eqref{co:log-drift}. On
$\overline{\mathcal O}\cap
 \{\mathcal V\ge\delta\text{ or }V_{m^\parallel}\ge1\}$,
the remaining dissipation controls a positive constant and both
$\|v_\perp\|_V^2$ and $\|v_\parallel\|_V^2$.
The second noise term is at most
$C_Ra_{\rm h}^2/(4\sigma_{\rm ret}^2\delta)$.
We may therefore choose $L_{\rm ret}\ge1$ so that, for every
$\sigma_{\rm ret}\ge L_{\rm ret}$, on this region
\begin{align}\label{co:strict-HJ}
 D\phi \mathcal F_{\nu_c,f_c}
 +\frac1{2\sigma_{\rm ret}^2}\|Q^*D\phi\|^2
 \le-\mathsf{c}\bigl(1+\|v_\perp\|_V^2+\|v_\parallel\|_V^2\bigr).
\end{align}
The constant $\mathsf{c}$ is uniform for $\sigma_{\rm ret}\ge L_{\rm ret}$.
All choices through $L_{\rm ret}$ use only $m$ and the reference data.
Indeed, the common energy ball of Proposition~\ref{co:return}
can be chosen using $\nu_\varepsilon\ge\nu_c/2$ and
$\|F_\varepsilon-f_c\|_H\le1$. The action $A_{\rm ret}$ is
then obtained entirely at the reference shear. In particular,
$L_{\rm ret}$ is independent of the prescribed twist bound.

By \eqref{co:lyapunov-gradient-V},
\begin{align*}
 \|D\phi(w)\|_V
 &\le C\bigl(1+\|v_\perp\|_V+\|v_\parallel\|_V\bigr),\\
 \bigl|D\phi(w)[(\nu_\varepsilon-\nu_c)\Delta w
                         +F_\varepsilon-f_c]\bigr|
 &\le C\bigl(|\nu_\varepsilon-\nu_c|
                   +\|F_\varepsilon-f_c\|_{V'}\bigr)
       \bigl(1+\|v_\perp\|_V^2+\|v_\parallel\|_V^2\bigr).
\end{align*}
By \eqref{dt:reference-convergence}, choosing
$\varepsilon_{\rm h}>0$ sufficiently small preserves
\eqref{co:strict-HJ}, with a smaller $\mathsf{c}$, for
$\mathcal F_{\nu_\varepsilon,F_\varepsilon}$ whenever
$0<\varepsilon\le\varepsilon_{\rm h}$.
On the remaining region
$\mathcal V<\delta$, $V_{m^\parallel}<1$, the same estimates
and \eqref{co:log-drift} absorb the two $V$-norms and give a
constant upper bound for the left-hand side. On that region,
$\phi\le a_{\rm h}\log2+\kappa<1$.

\medskip
\noindent\emph{Step 3. The stopped exponential estimate.}
Set
\begin{align*}
 \mathbf U_\sigma(w)
 =\exp\!\left(\frac{\phi(w)}{\sigma_{\rm ret}^2\sigma^2}\right).
\end{align*}
The $H$-Hessian of $\phi$ is bounded on $\overline{\mathcal O}$.
It\^o's formula gives, before $\tau_{\mathcal O}$,
\begin{align*}
 \mathrm d\mathbf U_\sigma(w_t)
 =\mathbf U_\sigma(w_t)\left[
 \frac{D\phi \mathcal F_{\nu_\varepsilon,F_\varepsilon}
          +(2\sigma_{\rm ret}^2)^{-1}\|Q^*D\phi\|^2}
      {\sigma_{\rm ret}^2\sigma^2}
 +\frac1{2\sigma_{\rm ret}^2}
       \operatorname{Tr}(Q^*D^2\phi Q)
 \right]\mathrm dt+\mathrm dM_t,
\end{align*}
where $M_t$ is a continuous local martingale.
For small $\sigma$, the expression in brackets is nonpositive on the region
of \eqref{co:strict-HJ}; on its complement $\phi<1$.
Consequently,
\begin{align}\label{co:barrier-Ito}
 \mathrm d\mathbf U_\sigma(w_t)
 \le C\left(1+\frac1{\sigma_{\rm ret}^2\sigma^2}\right)
       \exp\!\left(\frac1{\sigma_{\rm ret}^2\sigma^2}\right)
       \mathrm dt+\mathrm dM_t,
 \qquad t<\tau_{\mathcal O}.
\end{align}
Initially $\mathbf U_\sigma\le
\mathrm{e}^{1/(\sigma_{\rm ret}^2\sigma^2)}$ on $\mathcal U$, whereas
at exit it equals $\mathrm{e}^{B_0/(\sigma_{\rm ret}^2\sigma^2)}$.
Stopping \eqref{co:barrier-Ito} at $T\wedge\tau_{\mathcal O}$, taking expectations,
and using $B_0-1=A_{\rm ret}+2$ prove
\eqref{co:holding-bound}.

The differential estimates are first justified for smooth data.
For initial data in $H$, parabolic smoothing and the variational
It\^o formula apply after localization by the integrated $V$-energy.
The gradient bounds above make the drift integrable, while the
stopped function and its noise derivative are bounded. Localization
and continuity therefore give the same stopped estimate for all
$w_0\in\mathcal U$.
\end{proof}

\subsection{Proof of stationary selection}
\label{co:completion}

\begin{proof}[Proof of Theorem~\ref{co:stationary-selection}]
Fix the prescribed lower bound $R$ for the twist ratio and the family
in Theorem~\ref{dt:realization}. Uniqueness and full support for
every $\sigma>0$ were established following
\eqref{co:saturation}. It remains to prove \eqref{co:selection-main} for the stated
range of relative amplitudes and Hopf parameters.

\noindent\emph{Step 1. Comparison of return and exit probabilities.}
Let $A_{\rm ret}$ and $R_0$ be supplied by
Proposition~\ref{co:return}. Take $L_{\rm ret}$ and the neighborhoods
$\mathcal U\subset\mathcal O$ from Lemma~\ref{co:holding}.
Fix any $\sigma_{\rm ret}\ge L_{\rm ret}$ and apply Proposition~\ref{co:return}
with target $\mathcal U$. This order is possible because
$A_{\rm ret}$ is independent of the target neighborhood.
Restrict $\varepsilon$ to a common interval on which both the
return and exit estimates hold.

Start the equation under its stationary law and put
\begin{align*}
 p_0=1,\qquad
 p_j=\mathbb P_{\mu_\sigma}
 \{w_{kT_{\rm ret}}\notin\mathcal U
       \text{ for }1\le k\le j\},\qquad j\ge1.
\end{align*}
The Markov property and \eqref{co:return-probability} with
$\mathcal O_c=\mathcal U$ give
\begin{align*}
 p_{j+1}
 &\le(1-q_\sigma)p_j
    +q_\sigma\mu_\sigma
       \bigl(H\setminus\overline B_H(0,R_0)\bigr),\\
 p_n
 &\le \mathrm{e}^{-nq_\sigma}
    +\mu_\sigma\bigl(H\setminus\overline B_H(0,R_0)\bigr).
\end{align*}
If the first grid-time visit to $\mathcal U$ occurs by time
$nT_{\rm ret}$ but $w_{nT_{\rm ret}}\notin\mathcal O$, the
trajectory exits $\mathcal O$ after that visit. Conditioning on
this first visit and using \eqref{co:holding-bound}, we obtain
\begin{align*}
 \mu_\sigma(\mathcal O^c)
 &\le \mathrm{e}^{-nq_\sigma}
   +\mu_\sigma\bigl(H\setminus\overline B_H(0,R_0)\bigr)\\
 &\quad+C\left[1+
   \left(1+\frac1{\sigma_{\rm ret}^2\sigma^2}\right)
       nT_{\rm ret}\right]
   \exp\!\left[-\frac{A_{\rm ret}+2}
                     {\sigma_{\rm ret}^2\sigma^2}\right].
\end{align*}
The first-entrance events are disjoint, so the last term is not
multiplied by the number of possible entrance times. Choose
\begin{align*}
 n=\left\lceil
       \exp\!\left(\frac{A_{\rm ret}+1}
                        {\sigma_{\rm ret}^2\sigma^2}\right)
     \right\rceil.
\end{align*}
Since $q_\sigma=\frac12
\mathrm{e}^{-A_{\rm ret}/(\sigma_{\rm ret}^2\sigma^2)}$,
\eqref{co:K-tail} and absorption of the polynomial prefactor give
\begin{align}\label{co:selection-bound}
 \mu_\sigma(\mathcal O^c)\le C\mathrm{e}^{-\mathsf{c}/\sigma^2}.
\end{align}
Here $\sigma_{\rm ret}$ is fixed, and the constants are uniform
over the chosen sufficiently small interval of $\varepsilon$.

\medskip
\noindent\emph{Step 2. Selection of the Hopf equilibrium.}
Let $r_*>0$ be the uniform attraction radius in
Theorem~\ref{dt:realization}\textup{(iii)}. By Lemma~\ref{co:holding}, the
reference deterministic flow sends the bounded set $\mathcal O$
into $B_H(w_c,r_*/4)$ at a common finite time $T_*>0$.
The same finite-time energy comparison as in
\eqref{co:path-comparison}, applied to this bounded family of
reference trajectories, and \eqref{dt:reference-convergence}
give, after decreasing the admissible upper bound on
$\varepsilon$,
\begin{align*}
 \sup_{w_0\in\mathcal O}
 P_{T_*}^{\varepsilon}
 \bigl(w_0,B_H(w_\varepsilon,r_*)^c\bigr)
 \le C\mathrm{e}^{-\mathsf{c}/\sigma^2}.
\end{align*}
Indeed, the parameter error and $\|w_\varepsilon-w_c\|_H$
are each smaller than $r_*/4$, and
\eqref{co:Gaussian-tube} controls the remaining stochastic error.
Integrating against $\mu_\sigma$ and using
\eqref{co:selection-bound} yields
\begin{align*}
 \mu_\sigma\bigl(B_H(w_\varepsilon,r_*)^c\bigr)
 \le C\mathrm{e}^{-\mathsf{c}/\sigma^2}.
\end{align*}
Denote the resulting upper bound on $\varepsilon$ by
$\varepsilon_{\rm ret}>0$. This bound is common to all
$\sigma_{\rm ret}\ge L_{\rm ret}$. Indeed, the neighborhoods in
Lemma~\ref{co:holding}, the deterministic comparison and the
choice of $\varepsilon_c$ in \eqref{eq:target-neighborhood}
are independent of this amplitude. Its effect on the Gaussian
estimate is absorbed by decreasing the threshold for $\sigma$.
Fix any $0<\varepsilon\le\varepsilon_{\rm ret}$ and keep the configuration
\eqref{eq:selected-equilibrium} fixed from now on. In particular,
this choice is independent of the Sobolev index and target radius
in \eqref{co:selection-main}, as well as of $\sigma$.

\medskip
\noindent\emph{Step 3. Concentration in arbitrary Sobolev neighborhoods.}
For every $b>0$, Theorem~\ref{dt:realization}\textup{(iii)} gives a common finite
time at which the selected deterministic flow sends
$B_H(w_\varepsilon,r_*)$ into $B_H(w_\varepsilon,b/2)$.
Applying the same finite-time comparison at the fixed parameters
$(\nu_\varepsilon,F_\varepsilon)$, with
\eqref{co:Gaussian-tube}, and then using stationarity gives
\begin{align}\label{co:final-H-concentration}
 \mu_\sigma\{\|w-w_\varepsilon\|_H>b\}
 \le C_b \mathrm{e}^{-\mathsf{c}_b/\sigma^2}.
\end{align}
No further change of $\varepsilon$ is made when $b$ decreases.

Fix $s\ge2$ and $r>0$. Applying \eqref{co:local-smoothing} with
$w_*=w_\varepsilon$ and $z=z_\varepsilon$ from \eqref{co:heat-convolution}
on $[0,2]$, we obtain $b,a>0$ such that
\begin{align*}
 \|w_0-w_\varepsilon\|_H\le b,\qquad
 \|z_\varepsilon\|_{C([0,2];H^{s+2})}\le a
 \quad\Longrightarrow\quad
 \sup_{1\le t\le2}\|w_t-w_\varepsilon\|_{H^s}<r.
\end{align*}
The estimate \eqref{co:Gaussian-tube} holds also at Sobolev
index $s+2$, since $Q$ has smooth finite-dimensional range.
Together with \eqref{co:final-H-concentration} and stationarity,
this implies
\begin{align*}
 \mathbb P_{\mu_\sigma}
 \left\{\sup_{0\le t\le1}\|w_t-w_\varepsilon\|_{H^s}>r\right\}
 &=\mathbb P_{\mu_\sigma}
 \left\{\sup_{1\le t\le2}\|w_t-w_\varepsilon\|_{H^s}>r\right\}\\
 &\le C\mathrm{e}^{-\mathsf{c}/\sigma^2}.
\end{align*}
Covering $[0,T]$ by at most $1+T$ unit intervals gives
\begin{align*}
 \mathbb P_{\mu_\sigma}
 \left\{\sup_{0\le t\le T}
       \|w_t-w_\varepsilon\|_{H^s}>r\right\}
 \le C(1+T)\mathrm{e}^{-\mathsf{c}/\sigma^2},\qquad T\ge0.
\end{align*}
This proves \eqref{co:selection-main}. Once the equation is
fixed, only the constants and the smallness threshold for
$\sigma$ depend on $s$ and $r$.
\end{proof}

\section{Preparation of the actual tangent direction}
\label{sec:tangent-preparation}

Even when $w_0$ is close to $w_\varepsilon$, the initial tangent vector
may lie entirely in the stable subspace. We prove that the noise
brings this vector into a center cone with probability bounded below
uniformly in its initial direction.

Fix $\beta$ and then choose $\alpha$ sufficiently small as in
Theorem~\ref{dt:realization}. Let $Q$ be given by \eqref{frc:noise},
let $\varepsilon_{\rm ret}$ and $L_{\rm ret}$ be as in
Theorem~\ref{co:stationary-selection}, and take $0<\sigma\le1$.
By \eqref{dt:perturbation-equation} and \eqref{eq:mathcal-L-epsilon},
$\mathcal L_\varepsilon=\mathcal L_{\eta_\varepsilon}$. With $P_\eta^c$ as in
\eqref{eq:riesz-center-projection}, set $P_\varepsilon^c:=P_{\eta_\varepsilon}^c$
and $P_\varepsilon^s:=I-P_\varepsilon^c$.
Applying the rotation \eqref{eq:phi_varepsilon} and the conjugacy
\eqref{eq:center-linear-conjugacy} in the coordinates \eqref{eq:Jeta},
we obtain
\begin{align}\label{eq:final-center-identification}
 \begin{gathered}
      \mathcal L_\varepsilon\mathcal J_\varepsilon
      =\gamma_\varepsilon\mathcal J_\varepsilon\mathbb J, \text{ where }
 \mathcal J_\varepsilon\zeta
 :=\mathcal J_{\eta_\varepsilon}
      \bigl(\mathrm{e}^{\mathrm{i}\phi_\varepsilon}T_\varepsilon^{-1}\zeta\bigr). 
 \end{gathered}
\end{align}
For a bounded real-linear map $\mathbb L:H\to\mathbb R^2$ we use
the same symbol for its componentwise complexification with values
in $\mathbb C^2$. We use the Euclidean norm on both output spaces and set
\begin{align}\label{eq:sobolev-row-norm}
 \|\mathbb L\|_{H^s}^2
 :=\sum_{\boldsymbol k\ne0}
 (1+|\boldsymbol{\xi}_{\boldsymbol k}|^2)^s
 |\mathbb L(e_{\boldsymbol k})|^2 .
\end{align}
This is the sum of the squared Sobolev norms of the two Riesz
representatives. For real inputs we also identify $(a,b)$ with $a+\mathrm{i}b$.

With $\mathsf E_s$ as in \eqref{det:stable-energy-form}, define
the center cone of opening $\kappa>0$ by
\begin{align}\label{lgx:rcr:cone-definition}
 \mathscr C_\kappa
 =\left\{
 v\in V\setminus\{0\}:
 \mathsf E_s(P_\varepsilon^sv)
 \le\kappa^2
       |\mathcal J_\varepsilon^{-1}P_\varepsilon^cv|^2
 \right\}.
\end{align}

\begin{theorem}
\label{thm:finite-palette-center-preparation}
There is $\varepsilon_0\in(0,\varepsilon_{\rm ret})$ independent
of $\sigma_{\rm ret}\ge L_{\rm ret}$ with the following property.
For every fixed $0<\varepsilon<\varepsilon_0$,
$\sigma_{\rm ret}\ge L_{\rm ret}$ and $\kappa>0$, there exist $d,C>0$ and
$\sigma_*, p_*\in(0,1)$ such that, for every
$0<\sigma<\sigma_*$, there is a deterministic time
\begin{align}\label{eq:ellsigma}
 0<t_\sigma\le C\ell_\sigma^2,
 \qquad \ell_\sigma=1+\log(1/\sigma),
\end{align}
for which
\begin{align*}
 \inf_{\substack{
       \|w_0-w_\varepsilon\|_{H^4}\le d\sigma^{1/4}\\
       \|v_0\|_H=1}}
 \mathbb P_{w_0,v_0}\left\{
   \sup_{0\le t\le t_\sigma}
      \|w_t-w_\varepsilon\|_{H^4}\le C\sigma^{1/4},
   \quad
   U(t_\sigma,0)v_0\in\mathscr C_\kappa
 \right\}
 \ge p_*.
\end{align*}
\end{theorem}

The following result applies to \eqref{co:selected-equation} since
$F_\varepsilon$ is a trigonometric polynomial and the modes in
\eqref{co:return-wavevectors} generate every nonzero Fourier index
by \eqref{eq:quadratic-interaction}--\eqref{co:saturation}.

\begin{theorem}[{\cite[Theorems~2.3--2.4]{LLL}}]
\label{lgx:frequency-moments}
Let $(w_t,[p_t])$ be the projective process associated
with \eqref{co:selected-equation}.
Then the following conclusions hold.
\begin{enumerate}
 \item There are constants $C,\eta_*>0$, independent of
 $\sigma$, such that
 \begin{align}\label{lgx:frequency-input}
  \sup_{[p]\in\mathsf P(H)}
  \mathbb E_{w,[p]}\|\nabla p_1\|_{L^2}^4
  \le C\ell_\sigma^4\mathrm{e}^{\eta_*\|w\|_H^2},
  \qquad w\in H.
 \end{align}

 \item The projective process has a unique invariant
 probability measure $\widehat\mu_\sigma$, whose first
 marginal is $\mu_\sigma$. Moreover,
 \begin{align}\label{lgx:stationary-input}
  \int \|\nabla p\|_{L^2}^4\,d\widehat\mu_\sigma
  \le C\ell_\sigma^4,\qquad
  \int\|w\|_{H^r}^q\,d\mu_\sigma
  \le C_{r,q},
  \qquad r\ge0,\quad q>0,
 \end{align}
 where $C$ and $C_{r,q}$ are independent of $\sigma$.
\end{enumerate}

\end{theorem}

For $M=C_M\ell_\sigma$ with $C_M$ sufficiently large,
\eqref{lgx:frequency-input} and the Markov property at time one
reduce the proof of Theorem~\ref{thm:finite-palette-center-preparation}
to initial directions with $\|\Pi_Mv_0\|_H^2\ge1/2$.
For these directions, we estimate the Malliavin matrix of the
two center coordinates of $v_T$ at $T=A_0M^2$. A deterministic
observation inequality and a quantitative H\"ormander estimate
give a lower bound on its trace. Rotating the Brownian increments
on a short interval against an independent copy then gives
\begin{align*}
 |\mathcal J_\varepsilon^{-1}P_\varepsilon^c v_T|\ge \mathrm{e}^{-C_1M^2}
\end{align*}
with probability bounded away from zero. We can fix $C_1$ before
choosing $A_0$ so that the error in the cone estimate is smaller
than the squared center component.

\subsection{The center projection and the center cone}\label{sec:terminal-coordinate}

\begin{proposition}\label{frc:center-rank}
The linear map
$\mathcal J_{\eta_{\rm ref}}^{-1}P_{\rm ref}^cQ_0:
\mathbb R^2\to\mathbb R^2$
is invertible. Moreover, there exists an invertible real
matrix $\mathbf M_{\rm out}$ such that, in every fixed Sobolev norm,
\begin{align*}
 \mathcal J_\varepsilon^{-1}P_\varepsilon^c
 \longrightarrow \mathbf M_{\rm out}
 \mathcal J_{\eta_{\rm ref}}^{-1}P_{\rm ref}^c
 \qquad\text{as }\varepsilon\downarrow0.
\end{align*}
In particular, for all sufficiently small $\varepsilon>0$,
\begin{align}\label{frc:center-covariance}
 (\mathcal J_\varepsilon^{-1}P_\varepsilon^c Q)
 (\mathcal J_\varepsilon^{-1}P_\varepsilon^c Q)^*
 \ge
 (\mathcal J_\varepsilon^{-1}P_\varepsilon^c Q_0)
 (\mathcal J_\varepsilon^{-1}P_\varepsilon^c Q_0)^*>0.
\end{align}
\end{proposition}

\begin{proof}
Since $\mathrm{e}^{\mathrm{i}\alpha x}\mathfrak q_{\dagger}\in\mathbb S_1$ and
$\langle\mathfrak q,\mathfrak q_{\dagger}\rangle=1$,
\eqref{eq:reference-center-space} and \eqref{eq:Jeta} give, for real $v\in H$,
\begin{align}\label{eq:reference-center-row}
 \mathcal J_{\eta_{\rm ref}}^{-1}P_{\rm ref}^c v
 =\langle v,\mathrm{e}^{\mathrm{i}\alpha x}\mathfrak q_{\dagger}\rangle
 =\sum_{r\in\mathbb Z}\widehat v(1,r)\,
                      \overline{\widehat{\mathfrak q}_{\dagger}(r)}.
\end{align}
It then follows from \eqref{co:return-wavevectors} and \eqref{sp:p-expansion} that 
\begin{align*}
 \mathcal J_{\eta_{\rm ref}}^{-1}P_{\rm ref}^c Q_0(a,b)
 &=\tfrac{1}{\sqrt2}\overline{\widehat{\mathfrak q}_{\dagger}(0)}(a-\mathrm{i}b),
 \qquad (a,b)\in\mathbb R^2,\\
 \big|\det(\mathcal J_{\eta_{\rm ref}}^{-1}P_{\rm ref}^c Q_0)\big|
 &=\tfrac12|\widehat{\mathfrak q}_{\dagger}(0)|^2
 =\frac{\|U\|_2^2}{2\alpha^2\nu_0(U)^2}+O(1)>0
\end{align*}
for sufficiently small $\alpha>0$. 
By \eqref{eq:converge-spectral-proj} and \eqref{eq:Jeta}, we have 
\begin{align*}
 \mathcal J_{\eta_\varepsilon}^{-1}P_\varepsilon^c
 \longrightarrow
 \mathcal J_{\eta_{\rm ref}}^{-1}P_{\rm ref}^c
\end{align*}
in every fixed Sobolev norm. In view of  \eqref{eq:final-center-identification},
\begin{align*}
 \mathcal J_\varepsilon^{-1}P_\varepsilon^c
 =T_\varepsilon \mathrm{e}^{-\phi_\varepsilon\mathbb J}
  \mathcal J_{\eta_\varepsilon}^{-1}P_\varepsilon^c.
\end{align*}
Since $\rho_\varepsilon\to\rho\in(0,1)$ in \Cref{dt:matrix-ift},
\eqref{eq:phi_varepsilon} and
\eqref{eq:linear-change-ABepsilon} imply that
\begin{align*}
 T_\varepsilon \mathrm{e}^{-\phi_\varepsilon\mathbb J}
 \longrightarrow
 \mathbf M_{\rm out}:=
 \begin{pmatrix}
  1&0\\
  -\dfrac{\rho}{\sqrt{1-\rho^2}}
  &\dfrac{1}{\sqrt{1-\rho^2}}
 \end{pmatrix}
 \mathrm{e}^{-\phi_0\mathbb J},
\end{align*}
where $\phi_0=\lim_{\varepsilon\downarrow0}\phi_\varepsilon$.
As $\det \mathbf M_{\rm out}=(1-\rho^2)^{-1/2}>0$,
the desired convergence follows.
Finally, \eqref{frc:noise} gives
$QQ^*-Q_0Q_0^*=\sigma_{\rm ret}^2Q_mQ_m^*\ge0$,
which proves \eqref{frc:center-covariance}.

\end{proof}

We record a differential inequality for arbitrary tangent vectors.
It gives both persistence of the cone and a criterion for entrance
at a later time.

\begin{lemma}\label{lgx:rcr:cone}
For every $\kappa>0$ there are $\mathsf{c},\delta>0$ such that, whenever
$\sup_{0\le t\le T}\|w_t-w_\varepsilon\|_V\le\delta$, every solution
of \eqref{eq:tangent} with $v_0\in V$ satisfies
\begin{align}\label{eq:cone-excess}
 \frac{\mathrm d}{\mathrm dt}
 \bigl(\mathsf E_s(v^{\mathrm s})-\kappa^2|\zeta|^2\bigr)
 \le -\mathsf{c}\bigl(\mathsf E_s(v^{\mathrm s})-\kappa^2|\zeta|^2\bigr)
 \quad\text{for a.e. }t\in[0,T],
\end{align}
where $\zeta=\mathcal J_\varepsilon^{-1}P_\varepsilon^c v$ and
$v^{\mathrm s}=P_\varepsilon^s v$. In particular, if
$v_0\in\mathscr C_\kappa$, then $v_t\in\mathscr C_\kappa$ for $0\le t\le T$.
\end{lemma}

\begin{proof}
By \eqref{eq:tangent} and \eqref{eq:mathcal-L-epsilon},
\begin{align}\label{eq:tangent-perturbation}
 \frac{\mathrm dv}{\mathrm dt}
 &=\nu_\varepsilon\Delta v+2\mathscr B(w,v)
 =\mathcal L_\varepsilon v+2\mathscr B(w-w_\varepsilon,v).
\end{align}
Substituting $v=\mathcal J_\varepsilon\zeta+v^{\mathrm s}$ and using
the commutation of the projections with $\mathcal L_\varepsilon$,
we obtain from \eqref{eq:final-center-identification}
\begin{align*}
 \frac{\mathrm d\zeta}{\mathrm dt}
 &=\gamma_\varepsilon\mathbb J\zeta
   +2\mathcal J_\varepsilon^{-1}P_\varepsilon^c
     \mathscr B(w-w_\varepsilon,v),\\
 \frac{\mathrm dv^{\mathrm s}}{\mathrm dt}
 &=\mathcal L_\varepsilon^s v^{\mathrm s}
   +2P_\varepsilon^s\mathscr B(w-w_\varepsilon,v).
\end{align*}
At the equilibrium $w=w_\varepsilon$, the equations reduce to the decoupled system
\begin{align*}
 \frac{\mathrm d\zeta}{\mathrm dt}
 =\gamma_\varepsilon\mathbb J\zeta,\qquad
 \frac{\mathrm dv^{\mathrm s}}{\mathrm dt}
 =\mathcal L_\varepsilon^s v^{\mathrm s}.
\end{align*}
Thus $|\zeta|$ is constant, whereas $\mathsf E_s(v^{\mathrm s})$
decays exponentially by \eqref{det:stable-dissipation}.

By \eqref{in:strong-product} and the hypothesis on $w$,
\begin{align*}
 \|\mathscr B(w-w_\varepsilon,v)\|_H
 \le C\delta\|v\|_V
 \le C\delta\bigl(|\zeta|+\|v^{\mathrm s}\|_V\bigr).
\end{align*}
Since $v\in C([0,T];V)\cap L^2(0,T;H^2)$,
\eqref{det:stable-dissipation} and Young's inequality give
\begin{align*}
 \frac{\mathrm d}{\mathrm dt}\mathsf E_s(v^{\mathrm s})
 &\le -\nu_\varepsilon\|\Delta v^{\mathrm s}\|_H^2
       -\mathsf{c}\|v^{\mathrm s}\|_V^2
       +C\delta\|\Delta v^{\mathrm s}\|_H
           \bigl(|\zeta|+\|v^{\mathrm s}\|_V\bigr)\\
 &\le -\mathsf{c}\mathsf E_s(v^{\mathrm s})+C\delta^2|\zeta|^2
\end{align*}
for sufficiently small $\delta$. 
Moreover, $\langle\mathbb J\zeta,\zeta\rangle=0$ gives
\begin{align*}
 \left|\frac{\mathrm d}{\mathrm dt}|\zeta|^2\right|
 &\le C\delta|\zeta|\bigl(|\zeta|+\|v^{\mathrm s}\|_V\bigr)
 \le C\delta\bigl(|\zeta|^2+\mathsf E_s(v^{\mathrm s})\bigr).
\end{align*}
Choose $\delta>0$ so small that
$C\kappa^2\delta\le \mathsf{c}/2$ and
$C(\delta^2+\kappa^2\delta)\le \mathsf{c}\kappa^2/2$.
It follows that
\begin{align*}
 \frac{\mathrm d}{\mathrm dt}
 \bigl(\mathsf E_s(v^{\mathrm s})-\kappa^2|\zeta|^2\bigr)
 &\le -(\mathsf{c}-C\kappa^2\delta)\mathsf E_s(v^{\mathrm s})
       +C(\delta^2+\kappa^2\delta)|\zeta|^2\\
 &\le -\frac{\mathsf{c}}{2}
 \bigl(\mathsf E_s(v^{\mathrm s})-\kappa^2|\zeta|^2\bigr).
\end{align*}
This proves \eqref{eq:cone-excess} after decreasing $\mathsf{c}$.
Integration and the injectivity of $U(t,0)$ give the last assertion.
\end{proof}

\subsection{Observation of the tangent vector}
\label{sec:bracket-observation}

Recall that our aim is to show that the tangent direction enters
the center cone with uniformly positive probability.
As long as the base flow remains sufficiently close to
$w_\varepsilon$, applying \Cref{lgx:rcr:cone} with cone opening
$\kappa/2$ gives
\begin{align*}
 \mathsf E_s(P_\varepsilon^s v_T)
 \le \frac{\kappa^2}{4}
      |\mathcal J_\varepsilon^{-1}P_\varepsilon^c v_T|^2
      +\mathrm{e}^{-\mathsf{c}(T-1)}\mathsf E_s(P_\varepsilon^s v_1),
 \qquad T\ge1.
\end{align*}
It therefore suffices to obtain, with uniformly positive probability,
a lower bound on the center component
$|\mathcal J_\varepsilon^{-1}P_\varepsilon^c v_T|$
whose square dominates the exponentially decaying remainder.

To this end, we first establish a deterministic observation
inequality for the Lie brackets generated by the noise directions
and the drift of the coupled state--tangent system.
Combined with the quantitative H\"ormander estimate in the next
subsection, this inequality will yield a lower bound on the trace
of the Malliavin matrix of
$\mathcal J_\varepsilon^{-1}P_\varepsilon^c v_T$ that implies the required lower bound on the center component.

Since the reference center projection in
\eqref{eq:reference-center-row} sums over all vertical frequencies
in $\mathbb S_1$, cancellations may occur among the corresponding
Fourier coefficients. To avoid these cancellations, we separate
the contributions of the two modes $(1,1)$ and $(1,2)$
using the diagonal commutator method of Bedrossian and
Punshon-Smith~\cite[Section~4]{BP}, subsequently developed
for the infinite-dimensional equation in
\cite[proof of Lemma~3.6]{LLL26} and
\cite[Section~6.3]{LLL}.

Write $\wp_t=(w_t,v_t)\in H\times H$, where
$v_t=U(t,0)v_0$ is the unnormalized tangent vector. Let
$(e_i)_{i=1}^6$ be the standard basis of $\mathbb R^6$.
By \eqref{co:selected-equation} and \eqref{eq:tangent},
\begin{align}\label{eq:lifted-fields-equation}
 \mathrm d\wp_t=\mathcal F(\wp_t)\,\mathrm dt
                 +\sum_{i=1}^6\mathcal Q_i\,\mathrm dW_t^i,
\end{align}
where $\mathcal Q_i=(\sigma Qe_i,0)$ for $1\le i\le6$ and 
\begin{align}\label{sat:eq:lifted-fields}
\begin{aligned}
 \mathcal F(w,v)=\bigl(\nu_\varepsilon\Delta w+\mathscr B(w,w)+F_\varepsilon,
                   \nu_\varepsilon\Delta v+2\mathscr B(w,v)\bigr). 
\end{aligned}
\end{align}
We use the convention $[X,Y]=DY\,X-DX\,Y$ and compute brackets
on smooth pairs. 
For $\boldsymbol q\ne0$ put
$H_{\boldsymbol q}v=2\mathscr B(e_{\boldsymbol q},v)$. Then
\eqref{eq:mathcal-L-epsilon} gives
\begin{align}\label{sat:eq:vertical-field}
 \begin{aligned}
 \mathbf F_{\boldsymbol q}(w,v)
 :=[(e_{\boldsymbol q},0),\mathcal F](w,v)
      -(\mathcal L_\varepsilon e_{\boldsymbol q},0)=\bigl(H_{\boldsymbol q}(w-w_\varepsilon),H_{\boldsymbol q}v\bigr).
 \end{aligned}
\end{align}
Subtracting the constant field thus removes the variation of the
state at $w=w_\varepsilon$ and leaves the tangent variation unchanged.
By \eqref{eq:quadratic-interaction},
$H_{\boldsymbol q}e_{\boldsymbol j}
=\Gamma_\alpha(\boldsymbol q,\boldsymbol j)e_{\boldsymbol q+\boldsymbol j}$,
with zero output omitted. In this section lengths and scalar products
of Fourier indices are computed using the physical wavevectors
$\boldsymbol{\xi}_{\boldsymbol k}=(\alpha k_1,k_2)$.
For $\boldsymbol p\ne0$, \eqref{sat:eq:vertical-field} gives
\begin{align*}
 [\mathbf F_{-\boldsymbol p},\mathbf F_{\boldsymbol p}](w,v)
 =\bigl(D^{\boldsymbol p}(w-w_\varepsilon),D^{\boldsymbol p}v\bigr),
 \quad \text{where } D^{\boldsymbol p}:=H_{\boldsymbol p}H_{-\boldsymbol p}
                          -H_{-\boldsymbol p}H_{\boldsymbol p}.
\end{align*}
The same calculation as in  \cite[Lemma~4.3 and Remark~4.4]{BP}
(see also \cite[Eq.~(3.23)]{LLL26} and
\cite[Eq.~(6.4)]{LLL}) yields 
\begin{align}\label{eq:diagonal-symbol}
 D^{\boldsymbol p}e_{\boldsymbol k}
 =d_{\boldsymbol k}^{\boldsymbol p}e_{\boldsymbol k},\quad \text{ where }
 d_{-\boldsymbol k}^{\boldsymbol p}=-d_{\boldsymbol k}^{\boldsymbol p},\qquad
 d_{\boldsymbol k}^{\boldsymbol p}=O_{\boldsymbol p}(|\boldsymbol k|^{-1})
 \quad\text{as }|\boldsymbol k|\to\infty .
\end{align}

To compute iterated brackets, let $A$ be a linear operator
mapping mean-zero complex trigonometric polynomials into themselves
and set
\begin{align*}
 \mathbf F(w,v)=(A(w-w_\varepsilon),Av).
\end{align*}
In particular, $A=H_{\boldsymbol q}$ gives
$\mathbf F=\mathbf F_{\boldsymbol q}$.
A direct calculation yields
\begin{align}\label{eq:diagonal-commutator}
 [\mathbf F,[\mathbf F_{-\boldsymbol p},\mathbf F_{\boldsymbol p}]](w,v)
 =\bigl(
 (\operatorname{ad}_{D^{\boldsymbol p}}A)(w-w_\varepsilon),
 (\operatorname{ad}_{D^{\boldsymbol p}}A)v
 \bigr),
\end{align}
where $\operatorname{ad}_{D^{\boldsymbol p}}A
:=D^{\boldsymbol p}A-AD^{\boldsymbol p}$.
Writing
$A_{\boldsymbol k,\boldsymbol j}
=\widehat{Ae_{\boldsymbol j}}(\boldsymbol k)$,
we obtain from \eqref{eq:diagonal-symbol}
\begin{align*}
 (\operatorname{ad}_{D^{\boldsymbol p}}A)_{\boldsymbol k,\boldsymbol j}
 =(d_{\boldsymbol k}^{\boldsymbol p}
   -d_{\boldsymbol j}^{\boldsymbol p})
 A_{\boldsymbol k,\boldsymbol j}.
\end{align*}
The maps $\operatorname{ad}_{D^{\boldsymbol p}}$ therefore commute.
For any nonzero Fourier indices $\boldsymbol p_1,\ldots,\boldsymbol p_N$
and any real polynomial $P$ in $N$ variables, we have
\begin{align}\label{eq:poly-liebracket}
 \bigl(P(\operatorname{ad}_{D^{\boldsymbol p_1}},\ldots,
          \operatorname{ad}_{D^{\boldsymbol p_N}})A
 \bigr)_{\boldsymbol k,\boldsymbol j}
 =
 P\bigl(d_{\boldsymbol k}^{\boldsymbol p_1}
       -d_{\boldsymbol j}^{\boldsymbol p_1},\ldots,
        d_{\boldsymbol k}^{\boldsymbol p_N}
       -d_{\boldsymbol j}^{\boldsymbol p_N}\bigr)
 A_{\boldsymbol k,\boldsymbol j}.
\end{align}
Thus, to isolate a prescribed output frequency
$\boldsymbol k_a=(1,a)$ in the reference center projection
\eqref{eq:reference-center-row}, it suffices to approximate
$\mathbf 1_{\{\boldsymbol k=\boldsymbol k_a\}}$
by such a polynomial uniformly over the relevant input
frequencies. We restrict to $j_1\ge0$ to exclude the reversal
symmetry
\begin{align*}
 d_{\boldsymbol k}^{\boldsymbol p}
 -d_{\boldsymbol j}^{\boldsymbol p}
 =
 d_{-\boldsymbol j}^{\boldsymbol p}
 -d_{-\boldsymbol k}^{\boldsymbol p}.
\end{align*}

\begin{lemma}\label{lem:uniform-separation}
Let $\boldsymbol k_a=(1,a)$ for $a=1,2$.
For every $\eta>0$, there exist an integer $N\ge1$, nonzero Fourier
indices $\boldsymbol p_1,\ldots,\boldsymbol p_N$ and real polynomials
$P_1,P_2$ in $N$ variables such that
\begin{align}\label{eq:uniform-separation}
 \left|P_a\left(
 \left(d_{\boldsymbol k}^{\boldsymbol p_\ell}
      -d_{\boldsymbol j}^{\boldsymbol p_\ell}\right)_{\ell=1}^N
 \right)-\mathbf 1_{\{\boldsymbol k=\boldsymbol k_a\}}\right|
 \le\eta
\end{align}
for $a=1,2$, $k_1=1$, $j_1\ge0$,
$\boldsymbol j\ne0$ and $\boldsymbol j\ne\boldsymbol k$.
\end{lemma}

\begin{proof}
The proof is based on a Stone–Weierstrass argument. 
For each $\boldsymbol k\ne0$, define $g_{\boldsymbol k}\colon\mathbb Z^2\setminus\{0\}
\longrightarrow\mathbb R$ by $ g_{\boldsymbol k}(\boldsymbol p)
=d_{\boldsymbol k}^{\boldsymbol p}$ and let 
\begin{align*}
 K:=\overline{\bigl\{
 g_{\boldsymbol k}-g_{\boldsymbol j}:
 k_1=1,\ j_1\ge0,\ \boldsymbol j\ne0,\
 \boldsymbol j\ne\boldsymbol k
 \bigr\}}
 \subset\mathbb R^{\mathbb Z^2\setminus\{0\}},
\end{align*}
where the closure is taken in the topology of pointwise
convergence. By \eqref{eq:diagonal-symbol}, the functions in
$K$ are pointwise bounded. Since $\mathbb Z^2\setminus\{0\}$
is countable, a diagonal argument yields the compactness of $K$.
Fix $a\in\{1,2\}$. With the same restrictions on
$\boldsymbol k,\boldsymbol j$ as above, set
\begin{align*}
 K_{a,1}
 =\overline{\{g_{\boldsymbol k}-g_{\boldsymbol j}:
                 \boldsymbol k=\boldsymbol k_a\}},\quad \text{ and } 
 K_{a,0}
 =\overline{\{g_{\boldsymbol k}-g_{\boldsymbol j}:
                 \boldsymbol k\ne\boldsymbol k_a\}}.
\end{align*}
Clearly $K=K_{a,1}\cup K_{a,0}$. We claim that $K_{a,1}\cap K_{a,0}=\varnothing$.  Suppose otherwise. Then there exist two sequences of
admissible pairs $(\boldsymbol k_a,\boldsymbol j_n)$
and $(\boldsymbol k_n,\boldsymbol\ell_n)$, with
$\boldsymbol k_n\ne\boldsymbol k_a$, such that
\begin{align*}
 g_{\boldsymbol k_a}-g_{\boldsymbol j_n}
 \longrightarrow g,\qquad
 g_{\boldsymbol k_n}-g_{\boldsymbol\ell_n}
 \longrightarrow g
\end{align*}
pointwise for some $g\in K$. Consequently,
\begin{align*}
 g_{\boldsymbol k_a}+g_{\boldsymbol\ell_n}
 -g_{\boldsymbol k_n}-g_{\boldsymbol j_n}
 \longrightarrow0.
\end{align*}
Passing to a subsequence, we may assume that each of
$\boldsymbol j_n,\boldsymbol k_n,\boldsymbol\ell_n$
is either constant or tends to infinity in modulus.
By \eqref{eq:diagonal-symbol}, the terms corresponding
to unbounded indices vanish in the limit. Since $\boldsymbol j_n,\boldsymbol k_n\ne\boldsymbol k_a$
and all indices have nonnegative horizontal components,
the resulting linear relation contains $g_{\boldsymbol k_a}$
with coefficient either one or two.
This contradicts the linear independence of the functions
$g_{\boldsymbol k}$ with $k_1>0$ or $k_1=0,\ k_2>0$ 
proved in \cite[proof of Lemma~6.4]{LLL}. 

Consequently, $F_a:=\mathbf 1_{K_{a,1}}$ belongs to
$C(K;\mathbb R)$ and satisfies $F_a(g_{\boldsymbol k}-g_{\boldsymbol j})
=\mathbf 1_{\{\boldsymbol k=\boldsymbol k_a\}}$. 
The coordinate maps $g\mapsto g(\boldsymbol p)$,
$\boldsymbol p\ne0$, are continuous on $K$ and separate
its points. By the Stone--Weierstrass theorem, real
polynomials in finitely many of these coordinates are
uniformly dense in $C(K;\mathbb R)$.
Taking the union of the coordinate indices used to approximate
$F_1$ and $F_2$, we obtain
$\boldsymbol p_1,\ldots,\boldsymbol p_N$
and real polynomials $P_1,P_2$ such that
\begin{align*}
 \sup_{g\in K}
 \left|P_a\bigl(g(\boldsymbol p_1),\ldots,
                    g(\boldsymbol p_N)\bigr)-F_a(g)\right|
 \le\eta,\qquad a=1,2.
\end{align*}
Taking $g=g_{\boldsymbol k}-g_{\boldsymbol j}$ gives
\eqref{eq:uniform-separation}.
\end{proof}

For the indices and polynomials of Lemma~\ref{lem:uniform-separation}, set
\begin{align}\label{eq:filtered-fields}
 \begin{aligned}
 A_{a,\boldsymbol q}=P_a\bigl(\operatorname{ad}_{D^{\boldsymbol p_1}},\ldots,
                 \operatorname{ad}_{D^{\boldsymbol p_N}}\bigr)H_{\boldsymbol q},\quad
 \mathbf V_{a,\boldsymbol q}(w,v)=\bigl(A_{a,\boldsymbol q}(w-w_\varepsilon),
                                 A_{a,\boldsymbol q}v\bigr).
 \end{aligned}
\end{align}
Each monomial in $V_{a,\boldsymbol q}$ is an iterated bracket with
one occurrence of $\mathbf F_{\boldsymbol q}$ and a fixed number of fields
$\mathbf F_{\pm\boldsymbol p_\ell}$, $1\le\ell\le N$. The next lemma provides a quantitative observation estimate for the center projections of these Lie brackets.

\begin{lemma}\label{lgx:lg:bracket-observation}
There exist polynomials $P_1,P_2$ as in \Cref{lem:uniform-separation}
and a constant $\mathsf{c}>0$ such that, for all sufficiently small
$\varepsilon>0$ and every $v\in H$,
\begin{align}\label{eq:bracket-observation}
 \sum_{a=1}^2\sum_{\boldsymbol q\ne0}
 |\mathcal J_\varepsilon^{-1}P_\varepsilon^c A_{a,\boldsymbol q}v|^2
 \ge \mathsf{c}\|v\|_{H^{-2}}^2 .
\end{align}
\end{lemma}

\begin{proof}
We first expand the left-hand side of \eqref{eq:bracket-observation}
for a real trigonometric polynomial $v\in H$.
For $\boldsymbol q\ne0$ and $\boldsymbol j\ne0,-\boldsymbol q$,
\eqref{eq:quadratic-interaction}, \eqref{eq:poly-liebracket} and \eqref{eq:filtered-fields} give
\begin{align*}
 A_{a,\boldsymbol q}e_{\boldsymbol j}
 =\mathfrak m_a(\boldsymbol q,\boldsymbol j)
   \Gamma_\alpha(\boldsymbol q,\boldsymbol j)e_{\boldsymbol q+\boldsymbol j},\quad \text{ where }
 \mathfrak m_a(\boldsymbol q,\boldsymbol j)
 :=P_a\left(\left(d_{\boldsymbol q+\boldsymbol j}^{\boldsymbol p_\ell}
           -d_{\boldsymbol j}^{\boldsymbol p_\ell}\right)_{\ell=1}^N\right).
\end{align*}
Hence
\begin{align}\label{eq:bracket-observation-expansion}
 \begin{aligned}
 \sum_{a=1}^2\sum_{\boldsymbol q\ne0}
 |\mathcal J_\varepsilon^{-1}P_\varepsilon^c A_{a,\boldsymbol q}v|^2=\sum_{a=1}^2\sum_{\boldsymbol q\ne0}
 \left|\sum_{\boldsymbol j\ne0,-\boldsymbol q}
 \mathcal J_\varepsilon^{-1}P_\varepsilon^c(e_{\boldsymbol q+\boldsymbol j})
 \mathfrak m_a(\boldsymbol q,\boldsymbol j)
 \Gamma_\alpha(\boldsymbol q,\boldsymbol j)\widehat v(\boldsymbol j)\right|^2 .
 \end{aligned}
\end{align}
Replacing $\mathfrak m_a$ by
$\mathbf 1_{\{\boldsymbol q+\boldsymbol j=\boldsymbol k_a\}}$
leaves at most one term in each inner sum.
We first estimate the effect of varying the multiplier and the
center projection, then prove the lower bound for these two
output modes at the reference shear and transfer it to
\eqref{eq:bracket-observation-expansion}.

\emph{Step 1. Upper bounds for the Fourier sums.}
For a scalar or vector row $\mathbb L$ with finite $H^5$ norm
and a bounded multiplier $\mathfrak m$, set
\begin{align}\label{eq:Fq}
 F_{\boldsymbol q}(\mathbb L,\mathfrak m)
 :=\sum_{\boldsymbol j\ne0,-\boldsymbol q}
 \mathbb L(e_{\boldsymbol q+\boldsymbol j})\mathfrak m(\boldsymbol q,\boldsymbol j)
 \Gamma_\alpha(\boldsymbol q,\boldsymbol j)\widehat v(\boldsymbol j).
\end{align}
In particular,
$F_{\boldsymbol q}(\mathbb L,\mathfrak m_a)=\mathbb L A_{a,\boldsymbol q}v$.
For $\boldsymbol k=\boldsymbol q+\boldsymbol j$,
\eqref{eq:quadratic-interaction} gives
\begin{align*}
 |\Gamma_\alpha(\boldsymbol q,\boldsymbol j)|
 &\le\frac{|\boldsymbol k|^2\min(|\boldsymbol q|,|\boldsymbol j|)
                    (|\boldsymbol q|+|\boldsymbol j|)}
              {|\boldsymbol q|^2|\boldsymbol j|^2}
 \le\frac{2|\boldsymbol k|^2}{|\boldsymbol q||\boldsymbol j|}.
\end{align*}
Since $\bigl||\boldsymbol q|-|\boldsymbol j|\bigr|\le|\boldsymbol k|$
and nonzero frequencies have length at least $\min(\alpha,1)$,
\begin{align*}
 (2+|\boldsymbol q|^2+|\boldsymbol j|^2)
 |\Gamma_\alpha(\boldsymbol q,\boldsymbol j)|
 \le C_\alpha(1+|\boldsymbol k|^2)^{3/2}.
\end{align*}
Thus \eqref{eq:sobolev-row-norm}, the Cauchy--Schwarz and Minkowski inequalities give 
\begin{align}\label{lgx:lg:observation-upper}
 \begin{aligned}
 \|(F_{\boldsymbol q}(\mathbb L,\mathfrak m))\|_{\ell^2}
 &\le C\|\mathfrak m\|_\infty\|\mathbb L\|_{H^5}\|v\|_{H^{-2}},\\
 \|((1+|\boldsymbol q|^2)F_{\boldsymbol q}(\mathbb L,\mathfrak m))\|_{\ell^2}
 &\le C\|\mathfrak m\|_\infty\|\mathbb L\|_{H^5}\|v\|_H .
 \end{aligned}
\end{align}

\emph{Step 2. Lower bound for the two reference modes.}
On the complexification of $H$, consider the scalar functional
$\mathbb L=(1,\mathrm{i})\mathcal J_{\eta_{\rm ref}}^{-1}P_{\rm ref}^c$,
where the two real components are complexified as in
\eqref{eq:sobolev-row-norm}. By \eqref{eq:reference-center-row}
and complex linearity,
\begin{align*}
 \mathbb L v=\sum_{r\in\mathbb Z}
 \overline{\widehat{\mathfrak q}_{\dagger}(r)}\,\widehat v(1,r).
\end{align*}
For $a=1,2$, \eqref{sp:p-expansion} gives
\begin{align*}
 \widehat{\mathfrak q}_{\dagger}(a)
 =\frac{\alpha^2\|U\|_2}{\nu_0(U)^2a^4}\widehat U(a)+O(\alpha^3).
\end{align*}
Since $\widehat U(1)=\beta/2$ and $\widehat U(2)=-1/2$
by \eqref{sp:three-harmonic}, both coefficients are nonzero
for sufficiently small $\alpha>0$, chosen after $\beta$ and before $m$.
Set $\mathfrak m_a^0(\boldsymbol q,\boldsymbol j)
=\mathbf 1_{\{\boldsymbol q+\boldsymbol j=\boldsymbol k_a\}}$.
For $\boldsymbol q\ne0,\boldsymbol k_a$, we have
\begin{align*}
 F_{\boldsymbol q}(\mathbb L,\mathfrak m_a^0)
 =\overline{\widehat{\mathfrak q}_{\dagger}(a)}
 \Gamma_\alpha(\boldsymbol q,\boldsymbol k_a-\boldsymbol q)
 \widehat v(\boldsymbol k_a-\boldsymbol q),
\end{align*}
while $F_{\boldsymbol k_a}(\mathbb L,\mathfrak m_a^0)=0$.
Restricting to $q_1\le1$ ensures that $j_1=1-q_1\ge0$,
as required in \Cref{lem:uniform-separation}.
Changing variables to $\boldsymbol j=\boldsymbol k_a-\boldsymbol q$,
we obtain
\begin{align}\label{eq:two-outputs}
 \begin{aligned}
 \sum_{a=1}^2\sum_{\substack{\boldsymbol q\ne0\\q_1\le1}}
 |F_{\boldsymbol q}(\mathbb L,\mathfrak m_a^0)|^2
 =\sum_{\substack{\boldsymbol j\ne0\\j_1\ge0}}
 |\widehat v(\boldsymbol j)|^2
 \sum_{\substack{1\le a\le2\\\boldsymbol k_a\ne\boldsymbol j}}
 |\widehat{\mathfrak q}_{\dagger}(a)|^2
 |\Gamma_\alpha(\boldsymbol k_a-\boldsymbol j,\boldsymbol j)|^2
 \ge \mathsf{c}_*^2\|v\|_{H^{-2}}^2 .
 \end{aligned}
\end{align}
To verify the inequality, note that \eqref{eq:quadratic-interaction} gives
\begin{align*}
 \Gamma_\alpha(\boldsymbol k_a-\boldsymbol j,\boldsymbol j)
 =\frac{\det(\boldsymbol\xi_{\boldsymbol k_a},\boldsymbol\xi_{\boldsymbol j})
          (2\boldsymbol\xi_{\boldsymbol k_a}\cdot\boldsymbol\xi_{\boldsymbol j}
           -|\boldsymbol k_a|^2)}
         {|\boldsymbol k_a-\boldsymbol j|^2|\boldsymbol j|^2}=\frac{\alpha(j_2-aj_1)\bigl[\alpha^2(2j_1-1)+2aj_2-a^2\bigr]}
       {|\boldsymbol k_a-\boldsymbol j|^2|\boldsymbol j|^2}.
\end{align*}
Since $(\alpha,1)$ and $(\alpha,2)$ are neither parallel nor
orthogonal, one has 
\begin{align*}
 \min_{|u|=1}\max_{a=1,2}
 \bigl|\det(\boldsymbol\xi_{\boldsymbol k_a},u)
       (\boldsymbol\xi_{\boldsymbol k_a}\cdot u)\bigr|>0.
\end{align*}
Taking $u=\boldsymbol\xi_{\boldsymbol j}/|\boldsymbol j|$,
we see that for all sufficiently large $|\boldsymbol j|$ the
numerator has modulus at least $\mathsf{c}|\boldsymbol j|^2$ for some $a$, while 
the corresponding denominator is at most $C|\boldsymbol j|^4$.
For the finitely many remaining indices, it is straightforward to check that 
$\Gamma_\alpha(\boldsymbol k_a-\boldsymbol j,\boldsymbol j)
\ne0$ for some $a\in\{1,2\}$.
Combining this with the high-frequency estimate and the
nonvanishing of $\widehat{\mathfrak q}_{\dagger}(1)$ and
$\widehat{\mathfrak q}_{\dagger}(2)$, we obtain
\begin{align*}
 \sum_{\substack{1\le a\le2\\
                  \boldsymbol k_a\ne\boldsymbol j}}
 |\widehat{\mathfrak q}_{\dagger}(a)|^2
 |\Gamma_\alpha(\boldsymbol k_a-\boldsymbol j,\boldsymbol j)|^2
 \ge \frac{\mathsf{c}}{(1+|\boldsymbol j|^2)^2}
\end{align*}
for all $\boldsymbol j\ne0$ with $j_1\ge0$, which implies   \eqref{eq:two-outputs} as $v$ is real.

\emph{Step 3. Passage to the Lie brackets and to the Hopf family.}
By Step~2, $\mathbb L(e_{\boldsymbol q+\boldsymbol j})=0$
unless $q_1+j_1=1$. Thus, for $q_1\le1$, every contributing
term in \eqref{eq:Fq} satisfies $j_1=1-q_1\ge0$ and
$\boldsymbol q+\boldsymbol j\ne\boldsymbol j$. Hence
\eqref{eq:uniform-separation} gives
\begin{align*}
 |\mathfrak m_a(\boldsymbol q,\boldsymbol j)
   -\mathfrak m_a^0(\boldsymbol q,\boldsymbol j)|\le\eta.
\end{align*}
Extending this multiplier difference by zero outside the indicated
set, we obtain from \eqref{lgx:lg:observation-upper}
\begin{align*}
 \left(\sum_{a=1}^2\sum_{\substack{\boldsymbol q\ne0\\q_1\le1}}
 \bigl|\mathbb L A_{a,\boldsymbol q}v
 -F_{\boldsymbol q}(\mathbb L,\mathfrak m_a^0)\bigr|^2\right)^{1/2}
 \le C\eta\|v\|_{H^{-2}} .
\end{align*}
Fix $\eta$ so that $C\eta\le \mathsf{c}_*/2$ and choose $P_1,P_2$
accordingly. By \eqref{eq:two-outputs} and the reverse triangle
inequality,
\begin{align*}
 \left(\sum_{a=1}^2\sum_{\substack{\boldsymbol q\ne0\\q_1\le1}}
 |\mathbb L A_{a,\boldsymbol q}v|^2\right)^{1/2}
 \ge \tfrac12 \mathsf{c}_*\|v\|_{H^{-2}} .
\end{align*}

For every $x$ in the complexification of $H$, the definition of
$\mathbb L$ and the invertibility of $\mathbf M_{\rm out}$ give
\begin{align*}
 |\mathbb L x|
 \le\sqrt2\,|\mathcal J_{\eta_{\rm ref}}^{-1}P_{\rm ref}^c x|
 \le\sqrt2\,\|\mathbf M_{\rm out}^{-1}\|\,
 |\mathbf M_{\rm out}\mathcal J_{\eta_{\rm ref}}^{-1}P_{\rm ref}^c x|.
\end{align*}
Taking $x=A_{a,\boldsymbol q}v$ and extending the sum to all
$\boldsymbol q\ne0$ gives the preceding lower bound, up to a constant,
for $\mathbf M_{\rm out}\mathcal J_{\eta_{\rm ref}}^{-1}P_{\rm ref}^c$
in place of $\mathbb L$.
With $P_1,P_2$ now fixed, \eqref{eq:diagonal-symbol} implies that
both multipliers $\mathfrak m_a$ are bounded on the full index set.
Applying \eqref{lgx:lg:observation-upper} to the difference of
the two rows in \Cref{frc:center-rank}, we conclude that
\begin{align*}
 \left(\sum_{a=1}^2\sum_{\boldsymbol q\ne0}
 |\mathcal J_\varepsilon^{-1}P_\varepsilon^c A_{a,\boldsymbol q}v|^2
 \right)^{1/2}\ge\left(\mathsf{c}-C\|\mathcal J_\varepsilon^{-1}P_\varepsilon^c
    -\mathbf M_{\rm out}\mathcal J_{\eta_{\rm ref}}^{-1}P_{\rm ref}^c\|_{H^5}
          \right)\|v\|_{H^{-2}} .
\end{align*}
By \Cref{frc:center-rank}, the expression in parentheses is at
least $\mathsf{c}/2$ for all sufficiently small $\varepsilon>0$.
Squaring and using \eqref{lgx:lg:observation-upper} to extend
the observations by density to $v\in H$ proves
\eqref{eq:bracket-observation}.
\end{proof}

The quantitative H\"ormander estimate in the next subsection
involves only finitely many Lie brackets. We therefore provide
a finite-frequency consequence of \eqref{eq:bracket-observation}.
Since
$\|v\|_{H^{-2}}\ge(1+M^2)^{-1}\|\Pi_Mv\|_H$,
the second estimate in \eqref{lgx:lg:observation-upper}
and \eqref{eq:bracket-observation} give, for $M,L\ge1$,
\begin{align*}
 \sum_{a=1}^2\sum_{0<|\boldsymbol q|\le LM}
 |\mathcal J_\varepsilon^{-1}P_\varepsilon^c
 A_{a,\boldsymbol q}v|^2\ge M^{-4}
 \left(\frac{\mathsf{c}}{4}\|\Pi_Mv\|_H^2-CL^{-4}\|v\|_H^2\right).
\end{align*}
Consequently, for every $C_0,\mathsf{c}_0>0$, choosing $L_0$ (independent of $M$)
sufficiently large yields
\begin{align}\label{eq:forced-low-modes}
 \sum_{a=1}^2\sum_{0<|\boldsymbol q|\le L_0M}
 |\mathcal J_\varepsilon^{-1}P_\varepsilon^c
 A_{a,\boldsymbol q}v|^2
 \ge \frac{\mathsf{c}\mathsf{c}_0^2}{8} M^{-4}
\end{align}
whenever $M\ge1$, $\|v\|_H\le C_0$ and
$\|\Pi_Mv\|_H\ge \mathsf{c}_0$.

\subsection{A quantitative H\"ormander estimate}
The previous subsection gives an observation inequality for the center projection of the Lie brackets in \eqref{eq:filtered-fields}. However, as the noise only acts through the state equation and is degenerate, we need to show that such brackets can be observed through the noise directions. To this end,  we estimate in this subsection the Malliavin covariance of the lifted process $\wp_t$
in terms of the brackets in \eqref{eq:filtered-fields}. Only the
noise on a short interval near the initial time will be used.

We first control the distance from $w_\varepsilon$ over the longer
interval needed for the cone estimate.
By Theorem~\ref{dt:realization}\textup{(i)}, \eqref{eq:final-center-identification}
and parabolic smoothing, for $t>0$,
\begin{align}
 \|\mathrm{e}^{t\mathcal L_\varepsilon}P_\varepsilon^s\|_{H^j\to H^j}
 &\le C\mathrm{e}^{-g_{\natural}t},\quad
 \|\mathrm{e}^{t\mathcal L_\varepsilon}\|_{H^j\to H^j}\le C,\qquad j=0,4,
 \label{eq:ktau}\\
 \|\mathrm{e}^{t\mathcal L_\varepsilon}\|_{H^3\to H^4}
 &\le C(1+t^{-1/2}),\quad
 \|\mathrm{e}^{t\mathcal L_\varepsilon}\|_{H^{-3/2}\to H}\le C(1+t^{-3/4}).
 \label{eq:full-semigroup-smoothing}
\end{align}
For $W\in C([0,T];\mathbb R^6)$ with $W_0=0$, set
\begin{align}\label{eq:pathwise-convolution}
 Z(W)(t)
 :=QW_t+\int_0^t \mathrm{e}^{(t-s)\mathcal L_\varepsilon}
                   \mathcal L_\varepsilon QW_s\,\mathrm ds .
\end{align}
Since the columns of $Q$ are smooth, $W\mapsto Z(W)$ is continuous
and linear into $C([0,T];H^4)$. For Brownian motion, integration by
parts gives $Z(W)(t)=\int_0^t \mathrm{e}^{(t-s)\mathcal L_\varepsilon}Q\,\mathrm dW_s$.

For a solution of \eqref{co:selected-equation} the perturbation
$\Psi_t=w_t-w_\varepsilon$ satisfies
\begin{align}\label{eq:mild-input}
 \Psi_t=\mathrm{e}^{t\mathcal L_\varepsilon}(w_0-w_\varepsilon)
      +\sigma Z(W)(t)+\int_0^t \mathrm{e}^{(t-r)\mathcal L_\varepsilon}
                         \mathscr B(\Psi_r,\Psi_r)\,\mathrm dr .
\end{align}

\begin{lemma}\label{lem:short-time-concentration}
There exists $\mathsf{c}\in(0,1)$ such that, for any
$\delta,\sigma,T>0$ satisfying
\begin{align*}
 \|w_0-w_\varepsilon\|_{H^4}\le \mathsf{c}\delta,
 \qquad \delta(T+\sqrt T)\le \mathsf{c},
\end{align*}
we have
\begin{align*}
 \mathbb P\left\{
 \sup_{0\le t\le T}\|w_t-w_\varepsilon\|_{H^4}>\delta
 \right\}
 \le 2\exp\left(-\frac{\mathsf{c}\delta^2}{\sigma^2T}\right). 
\end{align*}
\end{lemma}

\begin{proof}
We first estimate the stochastic convolution $Z(W)$.
Since $P_\varepsilon^c$ commutes with $\mathcal L_\varepsilon$,
\eqref{eq:final-center-identification} gives
\begin{align*}
 \mathrm{e}^{-t\gamma_\varepsilon\mathbb J}
 \mathcal J_\varepsilon^{-1}P_\varepsilon^c Z(W)(t)=\int_0^t \mathrm{e}^{-s\gamma_\varepsilon\mathbb J}
 \mathcal J_\varepsilon^{-1}P_\varepsilon^c Q\,\mathrm dW_s .
\end{align*}
As $\mathrm{e}^{-s\gamma_\varepsilon\mathbb J}$ is orthogonal,
each component of the right-hand side is a continuous martingale
with quadratic variation bounded by $CT$ on $[0,T]$.
For the stable component, \eqref{eq:pathwise-convolution}
and \eqref{eq:ktau} give
\begin{align*}
 \sup_{t\le T}\|P_\varepsilon^s Z(W)(t)\|_{H^4}\le\left(
 \|P_\varepsilon^s Q\|_{\mathbb R^6\to H^4}
 +\int_0^\infty
 \|\mathrm{e}^{s\mathcal L_\varepsilon}P_\varepsilon^s
   \mathcal L_\varepsilon Q\|_{\mathbb R^6\to H^4}
 \,\mathrm ds\right)\sup_{t\le T}|W_t|
 \le C\sup_{t\le T}|W_t|,
\end{align*}
where we used the smoothness of the columns of $Q$.
Applying the exponential martingale inequality, we obtain
\begin{align}\label{eq:hopf-convolution-tail}
 \mathbb P\left\{
 \sup_{t\le T}\|Z(W)(t)\|_{H^4}>a
 \right\}
 \le C\mathrm{e}^{-\mathsf{c}a^2/T},\qquad a,T>0.
\end{align}

Suppose that $\|w_0-w_\varepsilon\|_{H^4}\le b$ and
$\sigma\sup_{t\le T}\|Z(W)(t)\|_{H^4}\le b$ for some $b>0$.
By \eqref{eq:mild-input}, \eqref{eq:ktau},
\eqref{eq:full-semigroup-smoothing} and \eqref{in:sobolev-product},
for $0\le t\le T$,
\begin{align*}
 \sup_{s\le t}\|\Psi_s\|_{H^4}
 &\le C_0b+C\int_0^t(1+(t-r)^{-1/2})
                  \sup_{s\le t}\|\Psi_s\|_{H^4}^2\,\mathrm dr\\
 &\le C_0b+C_0(T+\sqrt T)
                  \sup_{s\le t}\|\Psi_s\|_{H^4}^2,
\end{align*}
where $C_0\ge1$ is independent of $b,\sigma$ and $T$.
If $4C_0^2b(T+\sqrt T)<1$,
a standard continuity argument yields
\begin{align}\label{eq:perturbation-bootstrap}
 \sup_{t\le T}\|\Psi_t\|_{H^4}\le2C_0b.
\end{align}

Now take $b=\delta/(2C_0)$ and $\mathsf{c}<(2C_0)^{-1}$.
The hypotheses of the lemma imply
$\|w_0-w_\varepsilon\|_{H^4}\le b$ and $4C_0^2b(T+\sqrt T)<1$.
Thus \eqref{eq:perturbation-bootstrap} and \eqref{eq:hopf-convolution-tail} give
\begin{align*}
 \mathbb P\left\{\sup_{t\le T}\|\Psi_t\|_{H^4}>\delta\right\}
 \le\mathbb P\left\{\sup_{t\le T}\|Z(W)(t)\|_{H^4}>b/\sigma\right\}
 \le\min\left\{1,C\mathrm{e}^{-\mathsf{c}_1\delta^2/(\sigma^2T)}\right\}
\end{align*}
for some $C\ge2$ and $\mathsf{c}_1>0$.
Since $\min\{1,x\}\le x^{\log 2/\log C}$ for $x\ge0$, the assertion
follows by decreasing $\mathsf{c}$ so that
$\mathsf{c}\le\mathsf{c}_1\log 2/\log C$.
\end{proof}

Recall from \eqref{eq:ellsigma} that
$\ell_\sigma=1+\log(1/\sigma)$.
For $M\ge\max\{2,\ell_\sigma\}$, set
\begin{align}\label{sat:eq:short-interval}
 s=\mathsf{c}_sM^{-2},\qquad \tau=\mathrm{e}^{-A_1 M},\qquad
 s_+=s+\tau,\qquad I=[s,s_+],
\end{align}
where $\mathsf{c}_s>0$ is sufficiently small and $A_1>3$ is
sufficiently large.
We next recall some basic notions of Malliavin calculus and refer the reader to Nualart~\cite{Nualart} for the general theory. 
Let $\mathbb U(t,r)$ denote the linearized flow along
$\wp_t=(w_t,v_t)$ with respect to the initial pair at time $r$.
By \eqref{eq:lifted-fields-equation} it satisfies
\begin{align}\label{eq:lifted-linearization}
      \partial_t\mathbb U(t,r)
 &=D\mathcal F(\wp_t)\mathbb U(t,r),\qquad
 \mathbb U(r,r)=\operatorname{Id},\\
 \text{ where }   D\mathcal F(\wp_t)
 &=
 \begin{pmatrix}
  \nu_\varepsilon\Delta+2\mathscr B(w_t,\cdot) & 0\\
  2\mathscr B(v_t,\cdot) &
  \nu_\varepsilon\Delta+2\mathscr B(w_t,\cdot)
 \end{pmatrix}.
 \notag
\end{align}
We write $\mathcal D_r^i$ for the Malliavin derivative
with respect to the $i$th Brownian coordinate at time $r$. To compute
it on $I$, let $h$ be a Cameron--Martin path with
$\mathrm dh/\mathrm dr$ supported in $I$. Then  the Malliavin derivative of $\wp_t$ along the direction $h$ is 
\begin{align*}
      \left.\frac{\mathrm d}{\mathrm d\varepsilon}
      \wp_t(W+\varepsilon h)\right|_{\varepsilon=0}
 =\sum_{i=1}^6\int_I\mathbb U(t,r)\mathcal Q_i
                 \frac{\mathrm dh^i}{\mathrm dr}(r)\,\mathrm dr 
\end{align*}
where $\mathcal Q_i=(\sigma Qe_i,0)$ as in \eqref{sat:eq:lifted-fields}. 
Thus the Malliavin derivative with respect to the $i$th Brownian coordinate at time $r$ is 
\begin{align}\label{eq:lifted-malliavin-derivative}
 \mathcal D_r^i\wp_t=\mathbb U(t,r)\mathcal Q_i,\qquad 1\le i\le6 .
\end{align}
For a Malliavin differentiable random variable $X$ with
values in a real Hilbert space, let
\begin{align}\label{eq:malliavin-covariance}
 \mathcal M_I(X)=\sum_{i=1}^6\int_I
       \mathcal D_r^iX\otimes\mathcal D_r^iX\,\mathrm dr
\end{align}
be its Malliavin covariance matrix restricted to $I$.  For $\xi\in H\times H$ and a vector field $\mathbf V$, set
\begin{align}\label{sat:eq:probe}
 \zeta_r=\mathbb U(s_+,r)^*\xi,\qquad
 f_{\mathbf V}(r)=\langle \mathbf V(\wp_r),\zeta_r\rangle_{H\times H},\qquad r\in I 
\end{align}
so that $\zeta_r$ solves 
the backward adjoint equation
\begin{align}\label{sat:eq:adjoint-bound}
      \partial_r\zeta_r
 =-D\mathcal F(\wp_r)^*\zeta_r,\qquad
 \zeta_{s_+}=\xi. 
\end{align}
By
\eqref{eq:lifted-malliavin-derivative} and \eqref{eq:malliavin-covariance},
\begin{align}\label{eq:malliavin-quadratic-form}
 \langle\mathcal M_I(\wp_{s_+})\xi,\xi\rangle
 &=\sum_{i=1}^6\int_I|\langle\mathcal D_r^i\wp_{s_+},\xi\rangle|^2\,\mathrm dr
 =\sum_{i=1}^6\int_I|f_{\mathcal Q_i}(r)|^2\,\mathrm dr .
\end{align}
The next lemma shows how these six functions control the values at
$s$ of $f_{\mathbf V_{a,\boldsymbol q}}$ for the fields in
\eqref{eq:filtered-fields}. The key estimate to prove is \eqref{sat:eq:scaled-frame} below, which is equivalent to 
\begin{align}\label{eq:obser-inequality}
\begin{aligned}
\sum_{a=1}^2 \sum_{0<|\boldsymbol{q}| \leq L_0 M}\left|f_{\mathbf{V}_{a, q}}(s)\right|^2 \leq \mathrm{e}^{C M^2} \sum_{i=1}^6 \int_I\left|f_{\mathcal{Q}_i}(r)\right|^2 \mathrm{~d} r+\mathrm{e}^{-M^2}\|\xi\|^2. 
\end{aligned}
\end{align}

\begin{lemma}\label{sat:lem:scaled-frame}
Fix $L_0>0$. Suppose
\begin{align}\label{eq:entrance-data}
 \|w_0-w_\varepsilon\|_{H^4}\le\sigma^{1/4},\qquad
 \|v_0\|_H=1,\qquad \|\Pi_M v_0\|_H^2\ge1/2 .
\end{align}
One can choose $\mathsf{c}_s,A_1$ in \eqref{sat:eq:short-interval} and constants
$\mathsf{c},C>0$ such that, for all sufficiently large $M$, there is an event $\Omega_*$
of probability at least $3/4$ on which
\begin{align}\label{sat:eq:tangent-bounds}
 \|\Pi_M v_s\|_H\ge \mathsf{c},\qquad \|v_s\|_H+M^{-1}\|v_s\|_V\le C
\end{align}
and, simultaneously for all $\xi\in H\times H$,
\begin{align}\label{sat:eq:scaled-frame}
 \begin{aligned}
 \sum_{a=1}^2\sum_{0<|\boldsymbol q|\le L_0M}
   \big|\langle\mathbb U(s_+,s)V_{a,\boldsymbol q}(\wp_s),\xi\rangle\big|^2\le \mathrm{e}^{CM^2}\langle\mathcal M_I(\wp_{s_+})\xi,\xi\rangle
             +\mathrm{e}^{-M^2}\|\xi\|^2 .
 \end{aligned}
\end{align}
The bounds in \eqref{sat:eq:tangent-bounds} are independent of $L_0$.
\end{lemma}
\begin{proof}
For the fields in \eqref{eq:filtered-fields}, \eqref{sat:eq:probe} gives
\begin{align*}
 \langle\mathbb U(s_+,s)\mathbf V_{a,\boldsymbol q}(\wp_s),\xi\rangle =f_{\mathbf V_{a,\boldsymbol q}}(s).
\end{align*}
We shall express these values as linear combinations of coefficients
in the stochastic Taylor expansions of the $f_{\mathcal Q_i}$.
We then estimate the coefficients by the $L^2(I)$ norms in
\eqref{eq:malliavin-quadratic-form}. Following
\cite[Section~4.2]{LLLPE}, we keep track of the order of the
brackets, which grows with $M$, and the factors of $\sigma$
in the noise fields.

\medskip
\emph{Step 1. Short-time bounds for the lifted flow and its adjoint.}
The choice $s=\mathsf{c}_sM^{-2}$ allows us to retain a fixed fraction
of the low modes of $v_0$ while gaining a spatial radius of
analyticity of order $M^{-1}$.
Choose $C$ so that
\begin{align}\label{eq:omega1}
 \mathbb P(\Omega_1)\ge15/16 \quad \text{ where }\Omega_1=\{\sup_{t\le1}|W_t|\le C\}.
\end{align}
On this event, the standard Gevrey estimate gives, for all
sufficiently large $M$,
\begin{align}\label{sat:eq:analytic-lift}
 \sup_{0<t\le2s} \bigl(\|\mathrm{e}^{\sqrt t|\nabla|}w_t\|_H +\|\mathrm{e}^{\sqrt t|\nabla|}v_t\|_H\bigr)\le C .
\end{align}
Indeed, by the submultiplicativity of the exponential weight,
\eqref{eq:quadratic-interaction} and \eqref{in:weak-product}, we have
\begin{align*}
 \|\mathrm{e}^{\sqrt t|\nabla|} \mathrm{e}^{\nu_\varepsilon(t-r)\Delta}\mathscr B(f,g)\|_H\le C(t-r)^{-3/4} \|\mathrm{e}^{\sqrt r|\nabla|}f\|_H \|\mathrm{e}^{\sqrt r|\nabla|}g\|_H .
\end{align*}
The free terms in the mild equations are uniformly bounded
in the norm of \eqref{sat:eq:analytic-lift} by
\eqref{eq:entrance-data}, \eqref{eq:pathwise-convolution}
and the finite Fourier support of $F_\varepsilon$ and $Q$.
Since the bilinear integral terms have norm at most
$Cs^{1/4}$, the contraction mapping theorem gives
\eqref{sat:eq:analytic-lift}.
In particular, the mild equation for $v$ gives $\|v_s\|_H+s^{1/2}\|v_s\|_V\le C$ and
\begin{align*}
 \|\Pi_Mv_s\|_H \ge \mathrm{e}^{-\nu_\varepsilon sM^2}\|\Pi_Mv_0\|_H-Cs^{1/4} \ge 2^{-1/2}\mathrm{e}^{-\nu_\varepsilon \mathsf{c}_s}-Cs^{1/4}.
\end{align*}
This proves \eqref{sat:eq:tangent-bounds} with constants
independent of $L_0$.
Put $\rho=\sqrt s/2$. Since $s_+\le2s$, Cauchy--Schwarz
and \eqref{sat:eq:analytic-lift} give, for $t\in I$,
\begin{align}\label{sat:eq:analytic-sum}
 |\wp_t|_\rho :=\sum_{\boldsymbol k\ne0}\mathrm{e}^{\rho|\boldsymbol k|} \bigl(|\widehat w_t(\boldsymbol k)| +|\widehat v_t(\boldsymbol k)|\bigr)\le C\left(\sum_{\boldsymbol k\ne0} \mathrm{e}^{-2\rho|\boldsymbol k|}\right)^{1/2} \le C\rho^{-1}\le CM .
\end{align}
Similarly, \eqref{in:weak-product} and
\eqref{eq:lifted-linearization} give
\begin{align}\label{eq:mathbbU-Hnorm}
 \sup_{s\le r\le t\le s_+} \|\mathbb U(t,r)\|_{\mathscr L(H\times H)}\le C .
\end{align}

\medskip
\emph{Step 2. Stochastic Taylor expansion.}
Formally, \eqref{eq:lifted-fields-equation}, \eqref{sat:eq:adjoint-bound} and the Stratonovich product rule give
\begin{align*}
 \mathrm d f_{\mathbf V}(r)=f_{[\mathcal F,\mathbf V]}(r)\,\mathrm dr
 +\sum_{j=1}^6 f_{[\mathcal Q_j,\mathbf V]}(r)\circ\mathrm dW_r^j .
\end{align*}
Since $[\mathcal Q_j,\mathcal Q_i]=0$, iteration yields
\begin{align*}
 f_{\mathcal Q_i}(t) =f_{\mathcal Q_i}(s)+(t-s)f_{[\mathcal F,\mathcal Q_i]}(s)+\sum_{j=1}^6 f_{[\mathcal Q_j,[\mathcal F,\mathcal Q_i]]}(s) \int_s^t(W_r^j-W_s^j)\,\mathrm dr+\cdots .
\end{align*}
Thus, by recovering the coefficients of this stochastic Taylor
expansion, we can estimate the observations of the iterated Lie
brackets in terms of those of the original noise directions.
We now make the expansion rigorous and
estimate the remainder uniformly in $\xi$.
Following \cite[(4.30)--(4.31), (4.42)]{LLLPE}, for a word
$\mathsf u=(i_1,\ldots,i_n)$ with $i_j\in \{0,\ldots,6\}$, write
\begin{align*}
 |\mathsf u|_{\rm deg} =\sum_{\ell=1}^n\deg(i_\ell),\quad\text{ where } \deg(0)=2,\quad \deg(i)=1\quad(1\le i\le6),
\end{align*}
and
\begin{align*}
 \operatorname{ad}_{\mathsf u}\mathbf V =\operatorname{ad}_{i_1}\cdots\operatorname{ad}_{i_n}\mathbf V,\quad\text{ where } \operatorname{ad}_0 \mathbf V=[\mathcal F,\mathbf V],\quad \operatorname{ad}_i \mathbf V=[\mathcal Q_i,\mathbf V]\quad(1\le i\le6).
\end{align*}
With $Z_t^0=t$ and $Z_t^i=W_t^i$ for $1\le i\le6$, define the iterated Stratonovich integral by
\begin{align*}
 S_{\mathsf u}(s,t) =\int_{s<r_1<\cdots<r_n<t} \circ\mathrm dZ_{r_1}^{i_1}\cdots\circ\mathrm dZ_{r_n}^{i_n}.
\end{align*}
Set $|\varnothing|_{\rm deg}=0$, $\operatorname{ad}_{\varnothing}\mathbf V=\mathbf V$
and $S_{\varnothing}=1$. Thus the double bracket $[\mathcal Q_j,[\mathcal F,\mathcal Q_i]]$ above is
$\operatorname{ad}_{j0}\mathcal Q_i$ and the associated integral
is $S_{j0}(s,t)$.

By Brownian scaling,
\begin{align}\label{eq:omega2}
 \mathbb P(\Omega_2)\geq 15/16 \quad \text{ where }\Omega_2=\left\{\sup_{t\in I}|W_t-W_s|\le C\sqrt\tau\right\}.
\end{align}
On $\Omega_1\cap\Omega_2$ we claim that, for $\mathbf V=\mathcal Q_i$,
$1\le i\le6$, every integer $K\ge1$ and $t\in I$,
\begin{align}\label{sat:eq:weighted-Taylor}
\begin{aligned}
 &f_{\mathbf V}(t) =\sum_{|\mathsf u|_{\rm deg}\le K} f_{\operatorname{ad}_{\mathsf u}\mathbf V}(s)S_{\mathsf u}(s,t) +\mathcal R_{\mathbf V,K}(s,t),\\
 &\text{ where } |\mathcal R_{\mathbf V,K}(s,t)|\le \mathrm{e}^{CK\log(KM+2)}\tau^{(K+1)/2}\|\xi\| 
\end{aligned}
\end{align}
Since $\zeta_r$ need not be adapted, we first eliminate the additive noise to obtain a pathwise identity.
For fixed $t\in I$ and $s\le r\le t$, set
$h_{r,t}=\sum_{i=1}^6\mathcal Q_i(W_t^i-W_r^i)$. For any iterated bracket $Y$, \eqref{eq:lifted-fields-equation}
and \eqref{sat:eq:adjoint-bound} give
\begin{align}\label{eq:Yzetaevolution}
 \frac{\mathrm d}{\mathrm dr} \langle Y(\wp_r+h_{r,t}),\zeta_r\rangle =\langle[\mathcal F,Y(\cdot+h_{r,t})](\wp_r),\zeta_r\rangle .
\end{align}
Here $h_{r,t}$ is held fixed in the bracket, and
\eqref{sat:eq:analytic-lift} ensures that the test functions
are smooth in space.
For a word $\mathsf u=(i_1,\ldots,i_n)$ without time letters, put
\begin{align*}
 \mathbb W_{\mathsf u}(r,t) =\frac1{n!}\prod_{\ell=1}^n(W_t^{i_\ell}-W_r^{i_\ell}), \qquad \mathbb W_{\varnothing}=1.
\end{align*}
Since $Y$ is polynomial and $D^n Y(\cdot)\left[\mathcal{Q}_{i_1}, \ldots, \mathcal{Q}_{i_n}\right] = \operatorname{ad}_{\mathsf u}Y$,
Taylor's formula gives the finite sum
\begin{align*}
 Y(\cdot+h_{r,t}) =\sum_{\mathsf u}\mathbb W_{\mathsf u}(r,t) \operatorname{ad}_{\mathsf u}Y .
\end{align*}
Integrating \eqref{eq:Yzetaevolution} and using $h_{t,t}=0$ with $f_Y(r)=\left\langle Y\left(\wp_r\right), \zeta_r\right\rangle$, we obtain
\begin{align}\label{eq:shift-expansion}
 f_Y(t) =\sum_{\mathsf u} f_{\operatorname{ad}_{\mathsf u}Y}(s) \mathbb W_{\mathsf u}(s,t) +\sum_{\mathsf u}\int_s^t f_{\operatorname{ad}_{0\mathsf u}Y}(r) \mathbb W_{\mathsf u}(r,t)\,\mathrm dr ,
\end{align}
where we used $\operatorname{ad}_{0 \mathsf{u}} Y=\operatorname{ad}_0 \operatorname{ad}_{\mathsf{u}} Y=\left[\mathcal{F}, \operatorname{ad}_{\mathsf{u}} Y\right]$, and both sums run over words without time letters, including
the empty word.

Starting with $Y=\mathbf V=\mathcal Q_i$, we repeatedly apply
\eqref{eq:shift-expansion} to the integrands, collecting in
$\mathcal R_{\mathbf V,K}$ every term as soon as its word has degree
greater than the threshold $K$ in \eqref{sat:eq:weighted-Taylor}. Each integration introduces a time letter of
degree two, so at most $\lfloor K/2\rfloor+1$ iterations are needed.
To identify the terms of degree at most $K$, we use the symmetry of
$D^nY$ and the Stratonovich shuffle identity to obtain
\begin{align*}
 \sum_{\mathsf u\in\{1,\ldots,6\}^n}\mathbb W_{\mathsf u}(r,t)\operatorname{ad}_{\mathsf u}Y
 =\frac1{n!}D^nY[h_{r,t},\ldots,h_{r,t}]
 =\sum_{\mathsf u\in\{1,\ldots,6\}^n}S_{\mathsf u}(r,t)\operatorname{ad}_{\mathsf u}Y .
\end{align*}
Thus we may replace $\mathbb W_{\mathsf u}$ by $S_{\mathsf u}$
after summing over all Brownian words of each fixed length.
Since every word containing a time letter splits uniquely at its
last zero as $\mathsf w0\mathsf u$, repeated use of
\begin{align*}
 \int_s^t S_{\mathsf w}(s,r)S_{\mathsf u}(r,t)\,\mathrm dr=S_{\mathsf w0\mathsf u}(s,t)
\end{align*}
gives the expansion in \eqref{sat:eq:weighted-Taylor}.

For the remainder, we retain the products $\mathbb W_{\mathsf u}$
to track the growth in $K$. Since $\mathcal F$ is quadratic and
the $\mathcal Q_i$ are constant, the polynomial degrees of the
nonzero brackets satisfy
\begin{align*}
 \deg[\mathcal F,Y]\le\deg Y+1,\qquad \deg[\mathcal Q_i,Y]\le\deg Y-1 .
\end{align*}
If $\mathsf w$ contains $m$ time letters and $b$ Brownian letters,
then $0\le\deg(\operatorname{ad}_{\mathsf w}\mathbf V)\le m-b$
whenever $\operatorname{ad}_{\mathsf w}\mathbf V\ne0$, since $\deg\mathbf V=0$.
Thus $b\le m$ and every nonzero term in the remainder satisfies
\begin{align}\label{eq:remainder-deg}
 K+1\le|\mathsf w|_{\rm deg}=2m+b\le3m\le3(\lfloor K/2\rfloor+1)\le2K+2 .
\end{align}
We claim that on $\Omega_1$, for $|\mathsf w|_{\rm deg}\le2K+2$,
\begin{align}\label{eq:word-cost}
 \sup_{r\in I}\|(\operatorname{ad}_{\mathsf w}\mathbf V)(\wp_r)\|_{H\times H}
 \le \mathrm{e}^{CK\log(KM+2)} .
\end{align}
Indeed, since $\mathcal F$ is quadratic and the noise fields are constant,
the counting argument in
\cite[proof of Lemma~4.8, (4.34)--(4.35)]{LLLPE} gives
\begin{align*}
 (\operatorname{ad}_{\mathsf w}\mathbf V)(w,v)
 =\sum_{\ell=1}^N c_\ell M_\ell(w,v),\qquad
 N+\sum_{\ell=1}^N|c_\ell|\le(CK)^{CK},
\end{align*}
where each $M_\ell$ is obtained from $w,v,F_\varepsilon$ and
$\sigma Qe_i$ by applications of $\Delta$ and $\mathscr B$,
with at most $CK$ factors and $CK$ spatial derivatives. Here and in \eqref{eq:word-cost}, $C$ is independent of
$K,M,\sigma,A_1$ and $\mathsf w$. 
By \eqref{sat:eq:analytic-sum} and the finite Fourier support of
$F_\varepsilon$ and $Q$, each factor has weighted Fourier $\ell^1$
norm at most $CM$ at radius $\rho$.
Allocating a radius loss of $\rho/(CK)$ to each spatial derivative
in $M_\ell$, we obtain from the standard Cauchy estimates
\begin{align*}
 \sup_{r\in I}\|M_\ell(\wp_r)\|_{H\times H}
 \le (CK/\rho)^{CK}(CM)^{CK}.
\end{align*}
Since $\rho\asymp M^{-1}$, summing over $\ell$ gives
\begin{align*}
 \sup_{r\in I}\|(\operatorname{ad}_{\mathsf w}\mathbf V)(\wp_r)\|_{H\times H}
 \le (CK)^{CK}(CKM)^{CK}(CM)^{CK}
 \le \mathrm{e}^{CK\log(KM+2)} ,
\end{align*}
which proves \eqref{eq:word-cost}.

Note that iteration of \eqref{eq:shift-expansion} shows that each word $\mathsf w$ occurring
in the remainder contributes an $m$-fold time integral involving
$b$ Brownian increments, where $m$ and $b$ denote the numbers
of time and Brownian letters in $\mathsf w$, respectively.
Since $\sup_{r,t\in I}|W_t-W_r|\le2C\sqrt\tau$ on $\Omega_2$,
we obtain by \eqref{eq:remainder-deg} that, on $\Omega_1\cap\Omega_2$, 
\begin{align*}
 |\mathcal R_{\mathbf V,K}(s,t)|
 &\le\sum_{K<|\mathsf w|_{\rm deg}\le2K+2}
 \sup_{r\in I}|f_{\operatorname{ad}_{\mathsf w}\mathbf V}(r)|
 (2C\sqrt\tau)^b
 \int_{s<r_1<\cdots<r_m<t}\mathrm dr_1\cdots\mathrm dr_m\\
 &\le\sum_{K<|\mathsf w|_{\rm deg}\le2K+2}
 \sup_{r\in I}|f_{\operatorname{ad}_{\mathsf w}\mathbf V}(r)|
 (2C\sqrt\tau)^b\frac{\tau^m}{m!}.
\end{align*}
Since $|\mathsf w|_{\rm deg}=2m+b$ and there are at most
$\sum_{n=0}^d7^n\le7^{d+1}$ words of degree $d$, \eqref{eq:mathbbU-Hnorm} and \eqref{eq:word-cost} give
\begin{align*}
 \sup_{t\in I}|\mathcal R_{\mathbf V,K}(s,t)|
 &\le \mathrm{e}^{CK\log(KM+2)}\|\xi\|
       \sum_{d=K+1}^{2K+2}7^{d+1}C^d\tau^{d/2}\\
 &\le \mathrm{e}^{C'K\log(KM+2)}\tau^{(K+1)/2}\|\xi\|.
\end{align*}
This proves \eqref{sat:eq:weighted-Taylor}.

\medskip
\emph{Step 3. Representation by iterated Lie brackets.}
We now represent the observations $f_{\mathbf V_{a,\boldsymbol q}}(s)$
in \eqref{sat:eq:scaled-frame} as linear combinations of the
coefficients in \eqref{sat:eq:weighted-Taylor}. We claim that for
$L=\lceil C_LM\rceil$ with $C_L\ge1$ sufficiently large, each
$\mathbf V=\mathbf V_{a,\boldsymbol q}$, $a=1,2$,
$0<|\boldsymbol q|\le L_0M$, satisfies
\begin{align}\label{sat:eq:bracket-synthesis}
 \mathbf V=\sum_{i=1}^6\sum_{|\mathsf u|_{\rm deg}\le L}
 G_{\mathbf V,i,\mathsf u}\operatorname{ad}_{\mathsf u}\mathcal Q_i,
 \qquad \sum_{i,\mathsf u}|G_{\mathbf V,i,\mathsf u}|\le \mathrm{e}^{CL\ell_\sigma}.
\end{align}

We first work with the normalized noise fields
$\widetilde{\mathcal Q}_i=\sigma^{-1}\mathcal Q_i=(Qe_i,0)$.
Following \cite[(4.82)]{LLLPE}, let $B$ denote a Lie monomial
in $\mathcal F,\widetilde{\mathcal Q}_1,\ldots,
\widetilde{\mathcal Q}_6$ with arbitrary bracketing.
Extending the convention in Step~2, we define its parabolic
degree recursively by
\begin{align*}
 |\mathcal F|_{\rm deg}=2,\qquad
 |\widetilde{\mathcal Q}_i|_{\rm deg}=1,\qquad
 |[B_1,B_2]|_{\rm deg}
 =|B_1|_{\rm deg}+|B_2|_{\rm deg}.
\end{align*}
By \eqref{sat:eq:lifted-fields} and \eqref{eq:quadratic-interaction},
for $\boldsymbol k+\boldsymbol j\ne0$,
\begin{align}\label{eq:generation-ek}
 [(e_{\boldsymbol j},0),[(e_{\boldsymbol k},0),\mathcal F]]
 =\Gamma_\alpha(\boldsymbol k,\boldsymbol j)(e_{\boldsymbol k+\boldsymbol j},0).
\end{align}
The interaction coefficients used in \eqref{co:saturation} are
uniformly bounded away from zero. Indeed, for $j\in\mathbb Z$ and $n\ge1$,
\begin{align*}
 |\Gamma_\alpha((j,n),\pm(1,0))|
 &=\alpha n\bigl(\alpha^{-2}-(\alpha^2j^2+n^2)^{-1}\bigr)
 \ge\alpha^{-1}-\alpha,\\
 |\Gamma_\alpha((j,n),\pm(0,1))|
 &=\alpha|j|\bigl(1-(\alpha^2j^2+n^2)^{-1}\bigr)
 \ge\frac{\alpha^3}{1+\alpha^2},\qquad j\ne0 .
\end{align*}

Let $N_{\boldsymbol k}$ count the occurrences of forced modes in the
construction of $(e_{\boldsymbol k},0)$ by the preceding double bracket \eqref{eq:generation-ek}.
Starting from $(m,1)$, we reach $(j,1)$ by $|j-m|$ additions of
$\pm(1,0)$. In this construction $N_{(0,1)}=m+1$. Adding
$(0,1)$ to $(j,1)$ successively $n-1$ times gives
\begin{align*}
 N_{(j,n)}=1+|j-m|+(n-1)(m+1),\qquad j\ne0,\quad n\ge1.
\end{align*}
Using $(j,0)=(j,1)-(0,1)$, $(0,n)=(1,n)-(1,0)$ for $n\ge2$,
and reflection, we obtain $N_{\boldsymbol k}\le C(1+|\boldsymbol k|)$ for all
$\boldsymbol k\ne0$.

By \eqref{eq:real-mode-pair}, \eqref{co:return-wavevectors} and
\eqref{frc:noise}, the sum of the absolute coefficients of each
forced complex mode in the normalized fields is at most
$\sqrt2\max\{1,\sigma_{\rm ret}^{-1}\}$. Each of the
$N_{\boldsymbol k}-1$ interactions adds one drift field and a bounded
factor $\Gamma_\alpha^{-1}$. Applying the degree and coefficient
estimates in \cite[proof of Proposition~4.19, (4.84)--(4.86)]{LLLPE}
at each interaction gives, for $0<|\boldsymbol k|\le L_0M+C$,
\begin{align}\label{sat:eq:constant-bracket-expansion}
 \begin{aligned}
 (e_{\boldsymbol k},0)&=\sum_B c_{\boldsymbol k,B}B,\qquad
 \max_{c_{\boldsymbol k,B}\ne0}|B|_{\rm deg}
 \le N_{\boldsymbol k}+2(N_{\boldsymbol k}-1)\le CM,\\
 \sum_B|c_{\boldsymbol k,B}|&\le C^{2N_{\boldsymbol k}-1}\le \mathrm{e}^{CM}.
 \end{aligned}
\end{align}

We next expand $\mathbf F_{\boldsymbol q}$ by estimating the Fourier
coefficients of the correction term in \eqref{sat:eq:vertical-field}.
By \eqref{eq:mathcal-L-epsilon} and \eqref{eq:quadratic-interaction},
\begin{align*}
 \mathcal L_\varepsilon e_{\boldsymbol q}
 =-\nu_\varepsilon|\boldsymbol q|^2 e_{\boldsymbol q}
 +\sum_{\boldsymbol k\in\operatorname{supp}\widehat w_\varepsilon}
 \widehat w_\varepsilon(\boldsymbol k)
 \Gamma_\alpha(\boldsymbol k,\boldsymbol q)e_{\boldsymbol k+\boldsymbol q},
\end{align*}
with the zero mode omitted. Since $w_\varepsilon$ is a fixed
trigonometric polynomial, all output frequencies have length at most
$|\boldsymbol q|+C$. By \eqref{eq:quadratic-interaction},
$|\Gamma_\alpha(\boldsymbol k,\boldsymbol q)|\le
|\boldsymbol q|/|\boldsymbol k|+|\boldsymbol k|/|\boldsymbol q|$, so
\begin{align*}
 \sum_{\boldsymbol j\ne0}|\widehat{\mathcal L_\varepsilon e_{\boldsymbol q}}(\boldsymbol j)|
 &\le \nu_\varepsilon|\boldsymbol q|^2+
 \sum_{\boldsymbol k\in\operatorname{supp}\widehat w_\varepsilon}
 |\widehat w_\varepsilon(\boldsymbol k)|
 \left(\frac{|\boldsymbol q|}{|\boldsymbol k|}+\frac{|\boldsymbol k|}{|\boldsymbol q|}\right)
 \le C(1+|\boldsymbol q|^2).
\end{align*}
Substituting \eqref{sat:eq:constant-bracket-expansion} into both
terms of \eqref{sat:eq:vertical-field} gives
\begin{align*}
 \mathbf F_{\boldsymbol q}
 =\sum_B c_{\boldsymbol q,B}[B,\mathcal F]
 -\sum_{\boldsymbol j\ne0}\sum_B
 \widehat{\mathcal L_\varepsilon e_{\boldsymbol q}}(\boldsymbol j)c_{\boldsymbol j,B}B
 =:\sum_B b_{\boldsymbol q,B}B .
\end{align*}
Only the first sum adds a drift field. Thus
$\max_{b_{\boldsymbol q,B}\ne0}|B|_{\rm deg}\le CM+2$ and
\begin{align*}
 \|b_{\boldsymbol q}\|_{\ell^1}:=\sum_B|b_{\boldsymbol q,B}|
 \le \left(1+\sum_{\boldsymbol j\ne0}|\widehat{\mathcal L_\varepsilon e_{\boldsymbol q}}(\boldsymbol j)|\right)\mathrm{e}^{CM}
 \le C(1+M^2)\mathrm{e}^{CM}\le \mathrm{e}^{C'M}.
\end{align*}
These estimates also hold for the fixed indices $\pm\boldsymbol p_\ell$.

It remains to obtain the Lie polynomial representation of
$\mathbf V_{a,\boldsymbol q}$ from those of
$\mathbf F_{\boldsymbol q}$ and
$\mathbf F_{\pm\boldsymbol p_\ell}$.
Recall from \eqref{eq:filtered-fields} that
\begin{align*}
 A_{a,\boldsymbol q}
 =P_a\bigl(\operatorname{ad}_{D^{\boldsymbol p_1}},\ldots,
           \operatorname{ad}_{D^{\boldsymbol p_N}}\bigr)
           H_{\boldsymbol q},
\end{align*}
where $P_a$ is the polynomial obtained in
Lemma~\ref{lem:uniform-separation}.
Write
\begin{align*}
 P_a(x)=\sum_{\lambda\in\mathbb N_0^N}p_{a,\lambda}x^\lambda,
 \qquad |\lambda|=\sum_{\ell=1}^N\lambda_\ell .
\end{align*}
By \eqref{eq:diagonal-commutator}, each application of
$\operatorname{ad}_{D^{\boldsymbol p_\ell}}$ corresponds to
taking the Lie bracket with
$[\mathbf F_{-\boldsymbol p_\ell},\mathbf F_{\boldsymbol p_\ell}]$.
Thus the monomial $x^\lambda$ involves one occurrence of
$\mathbf F_{\boldsymbol q}$ and $\lambda_\ell$ occurrences
of each of $\mathbf F_{-\boldsymbol p_\ell}$ and
$\mathbf F_{\boldsymbol p_\ell}$, $1\le\ell\le N$. Since $L=\lceil C_LM\rceil$,  by multilinearity, $\mathbf V=\mathbf V_{a,\boldsymbol q}=\sum_B c_{\mathbf V,B}B$ with
\begin{align*}
 \max_{c_{\mathbf V,B}\ne0}|B|_{\rm deg}
 &\le (1+2\deg P_a)(CM+2)\le L,\\
 \sum_B|c_{\mathbf V,B}|
 &\le \sum_\lambda |p_{a,\lambda}|\,\|b_{\boldsymbol q}\|_{\ell^1}
 \prod_{\ell=1}^N
 \bigl(\|b_{-\boldsymbol p_\ell}\|_{\ell^1}\|b_{\boldsymbol p_\ell}\|_{\ell^1}\bigr)^{\lambda_\ell}\\
 &\le\sum_\lambda |p_{a,\lambda}|\mathrm{e}^{C(1+2|\lambda|)M}\le \mathrm{e}^{CM},
\end{align*}
where $C_L$ can be chosen independently of $M$ and $\sigma$
since $P_1,P_2$ are fixed.

Let $\widetilde{\operatorname{ad}}_{\mathsf u}$ denote the iterated
brackets with $\mathcal Q_j$ replaced by $\widetilde{\mathcal Q}_j$.
Since each monomial above contains a noise field, the right-nesting
argument of \cite[Lemma~4.20]{LLLPE} gives
\begin{align*}
 \mathbf V=\sum_{i=1}^6\sum_{|\mathsf u|_{\rm deg}+1\le L}
 \widetilde G_{\mathbf V,i,\mathsf u}
 \widetilde{\operatorname{ad}}_{\mathsf u}\widetilde{\mathcal Q}_i,
 \qquad \sum_{i,\mathsf u}|\widetilde G_{\mathbf V,i,\mathsf u}|
 \le 2^L\sum_B|c_{\mathbf V,B}|\le \mathrm{e}^{CL}.
\end{align*}
We now restore $\sigma$. For each word in this sum, let $b$ be
the number of its nonzero letters. Counting also the terminal field
$\widetilde{\mathcal Q}_i$, we have
\begin{align*}
 \widetilde{\operatorname{ad}}_{\mathsf u}\widetilde{\mathcal Q}_i
 =\sigma^{-(b+1)}\operatorname{ad}_{\mathsf u}\mathcal Q_i,
 \qquad b+1\le|\mathsf u|_{\rm deg}+1\le L .
\end{align*}
Thus the coefficients in \eqref{sat:eq:bracket-synthesis} are
$G_{\mathbf V,i,\mathsf u}=\sigma^{-(b+1)}\widetilde G_{\mathbf V,i,\mathsf u}$
for $|\mathsf u|_{\rm deg}<L$ and zero for $|\mathsf u|_{\rm deg}=L$.
For $0<\sigma\le1$, \eqref{eq:ellsigma} gives
\begin{align*}
 \sum_{i,\mathsf u}|G_{\mathbf V,i,\mathsf u}|
 \le \sigma^{-L}\sum_{i,\mathsf u}|\widetilde G_{\mathbf V,i,\mathsf u}|
 \le \mathrm{e}^{CL+L\log(1/\sigma)}\le \mathrm{e}^{C'L\ell_\sigma}.
\end{align*}
This proves \eqref{sat:eq:bracket-synthesis}. 

\medskip
\emph{Step 4. Recovery of the Lie coefficients.}
By \eqref{sat:eq:bracket-synthesis} we only need the coefficients
of degree at most $L$. 
Let $S_{\mathsf u}^I(0,r)$ denote the iterated Stratonovich
integral on $[0,r]$ associated with the rescaled Brownian motion
$\tau^{-1/2}(W_{s+\tau r}-W_s)$ and the time coordinate $r$.
By Brownian scaling and~\eqref{sat:eq:weighted-Taylor},
\begin{align*}
 f_{\mathcal Q_i}(s+\tau r)-\mathcal R_{\mathcal Q_i,2L}(s,s+\tau r) =\sum_{|\mathsf u|_{\rm deg}\le2L} \tau^{|\mathsf u|_{\rm deg}/2} f_{\operatorname{ad}_{\mathsf u}\mathcal Q_i}(s) S_{\mathsf u}^I(0,r).
\end{align*}
By \cite[Proposition~B.4, (B.26)]{LLLPE}, on an event $\Omega_3$ with probability at least
$15/16$, simultaneously for all real coefficients $c_{\mathsf u}$,
\begin{align}\label{sat:eq:conditional-frame}
 \sum_{|\mathsf u|_{\rm deg}\le2L}|c_{\mathsf u}|^2 \le \mathrm{e}^{CL^2}\int_0^1 \left|\sum_{|\mathsf u|_{\rm deg}\le2L} c_{\mathsf u}S_{\mathsf u}^I(0,r)\right|^2\,\mathrm dr .
\end{align}
Indeed, take $n_0=T_0=a=1$, $L_N=N$ and $\varepsilon=1/16$
in that proposition. For $N=L$, retain the first rescaled interval
and set the coefficients of degree greater than $2L$ equal to zero.
By Brownian scaling, the iterated integrals on this rescaled
interval have the same joint law as the $S_{\mathsf u}^I$.
In particular, $C$ is independent of $A_1$.

It follows that the probability
of the intersection $\Omega_*=\cap_{i=1}^3\Omega_i$ is at least $1-3/16>3/4$. Since
\eqref{sat:eq:conditional-frame} holds for every coefficient vector
on this event, we may take
$c_{\mathsf u}=\tau^{|\mathsf u|_{\rm deg}/2}
 f_{\operatorname{ad}_{\mathsf u}\mathcal Q_i}(s)$
even though these coefficients depend on the increments on $I$.
Thus, simultaneously for all $\xi$,
\begin{align*}
 \tau^L\sum_{|\mathsf u|_{\rm deg}\le L} |f_{\operatorname{ad}_{\mathsf u}\mathcal Q_i}(s)|^2 \le\sum_{|\mathsf u|_{\rm deg}\le2L} \tau^{|\mathsf u|_{\rm deg}}|f_{\operatorname{ad}_{\mathsf u}\mathcal Q_i}(s)|^2\le \mathrm{e}^{CL^2}\left(\tau^{-1}\int_I|f_{\mathcal Q_i}(t)|^2\,\mathrm dt +\tau^{2L+1}\|\xi\|^2\right),
\end{align*}
where we used \eqref{sat:eq:weighted-Taylor} and
$L\log(LM+2)\le CL^2$. Dividing by $\tau^L$, summing over $i$
and using \eqref{eq:malliavin-quadratic-form}, we obtain
\begin{align*}
 \sum_{i=1}^6\sum_{|\mathsf u|_{\rm deg}\le L} |f_{\operatorname{ad}_{\mathsf u}\mathcal Q_i}(s)|^2\le \mathrm{e}^{CL^2}\left( \tau^{-L-1}\langle\mathcal M_I(\wp_{s_+})\xi,\xi\rangle +\tau^{L+1}\|\xi\|^2\right).
\end{align*}
Pairing \eqref{sat:eq:bracket-synthesis} at $\wp_s$ with $\zeta_s$
and summing over the $O(M^2)$ pairs $(a,\boldsymbol q)$ gives
\begin{align*}
 \sum_{a=1}^2\sum_{0<|\boldsymbol q|\le L_0M} |f_{\mathbf V_{a,\boldsymbol q}}(s)|^2 &\le CM^2\mathrm{e}^{CL\ell_\sigma} \sum_{i=1}^6\sum_{|\mathsf u|_{\rm deg}\le L} |f_{\operatorname{ad}_{\mathsf u}\mathcal Q_i}(s)|^2\\
 &\le \mathrm{e}^{CLM}\left( \tau^{-L-1}\langle\mathcal M_I(\wp_{s_+})\xi,\xi\rangle +\tau^{L+1}\|\xi\|^2\right),
\end{align*}
since $\ell_\sigma\le M$ and $M\le L\le CM$.
The constant $C$ in the last line is independent of $A_1$ by \eqref{sat:eq:conditional-frame}.
Choosing $A_1>\max\{3,C+1\}$ and recalling that $\tau=\mathrm{e}^{-A_1M}$,
we have
\begin{align*}
 \mathrm{e}^{CLM}\tau^{L+1}\le \mathrm{e}^{-M^2},\qquad \mathrm{e}^{CLM}\tau^{-L-1}\le \mathrm{e}^{C'M^2}.
\end{align*}
This proves \eqref{sat:eq:scaled-frame}. Note that truncating the stochastic Taylor expansion at degree
$L$ would only yield the remainder bound
$\mathrm{e}^{CLM}\tau=\mathrm{e}^{CLM-A_1M}$ for $\|\xi\|=1$, which does not
vanish as $M\to\infty$.
\end{proof}

\subsection{Proof of the preparation theorem}

\begin{proof}[Proof of Theorem~\ref{thm:finite-palette-center-preparation}]
Choose $\varepsilon_0\in(0,\varepsilon_{\rm ret})$ so that
Proposition~\ref{frc:center-rank} and Lemma~\ref{lgx:lg:bracket-observation}
hold for $0<\varepsilon<\varepsilon_0$. This choice is independent
of $\sigma_{\rm ret}$ since the center projections in these results
and the polynomials in \eqref{eq:filtered-fields} depend only on
the deterministic data. Fix such an $\varepsilon$, $\sigma_{\rm ret}\ge L_{\rm ret}$
and $\kappa>0$.

\medskip
\noindent\emph{Step 1. Reduction to \eqref{eq:entrance-data}.}
Take $d$ to be the constant $\mathsf{c}$
in Lemma~\ref{lem:short-time-concentration}. For the initial data
in the theorem, $\|w_0-w_\varepsilon\|_{H^4}\le d\sigma^{1/4}$.
Since $2\sigma^{1/4}\le d$ for small $\sigma$, the lemma with $T=1$ gives
\begin{align*}
 \mathbb P\left\{\sup_{0\le t\le1}\|w_t-w_\varepsilon\|_{H^4}>\sigma^{1/4}\right\}
 \le\tfrac14 .
\end{align*}
Let $M=C_M\ell_\sigma$ with $C_M\ge1$.
By the injectivity of the tangent propagator $U(1,0)$, $p_1=U(1,0)v_0/\|U(1,0)v_0\|_H$
is well defined. Since $\|(I-\Pi_M)p_1\|_H^2\le M^{-2}\|\nabla p_1\|_{L^2}^2$,
Markov's inequality and \eqref{lgx:frequency-input} give
\begin{align*}
 \mathbb P\{\|\Pi_Mp_1\|_H^2<1/2\}
 \le 4M^{-4}\mathbb E\|\nabla p_1\|_{L^2}^4
 \le CC_M^{-4}\mathrm{e}^{\eta_*\|w_0\|_H^2}\le\tfrac14
\end{align*}
for $C_M$ sufficiently large, uniformly over the initial data in the theorem.
Combining the two estimates, we obtain
\begin{align*}
 \mathbb P\left\{\sup_{0\le t\le1}\|w_t-w_\varepsilon\|_{H^4}\le\sigma^{1/4},
             \quad\|\Pi_Mp_1\|_H^2\ge1/2\right\}\ge\tfrac12 .
\end{align*}
On this event $(w_1,p_1)$ satisfies \eqref{eq:entrance-data}. Moreover,
\begin{align*}
 U(1+t,0)v_0=\|U(1,0)v_0\|_H\,U(1+t,1)p_1 .
\end{align*}
Thus normalization preserves membership in the cone
\eqref{lgx:rcr:cone-definition}. By the Markov property at time one, it suffices
to prove a uniform lower bound starting from \eqref{eq:entrance-data}.
We take this time as the new time origin.

The constants in \eqref{sat:eq:tangent-bounds} are independent of $L_0$.
Using them as $\mathsf{c}_0,C_0$ in \eqref{eq:forced-low-modes}, we first
fix $L_0$ and then take $s,s_+,I$ and $\Omega_*$ as in \eqref{sat:eq:short-interval} in  Lemma~\ref{sat:lem:scaled-frame}.
Set $T=A_0M^2$, where $A_0\ge1$ will be fixed in Step~4.
For each fixed $A_0$ and $k\ge0$,
\begin{align}\label{eq:Tksigma}
      (1+T)^k\sigma^{1/4}=o(1)
\end{align}
by \eqref{eq:ellsigma} and  $M=C_M\ell_\sigma$.
By \eqref{eq:entrance-data},
$\|w_0-w_\varepsilon\|_{H^4}\le\sigma^{1/4}$.
Since $(\sigma^{1/4}/d)(T+\sqrt T)\le d$ for sufficiently
small $\sigma$, Lemma~\ref{lem:short-time-concentration}
with threshold $\sigma^{1/4}/d$ gives
\begin{align}\label{eq:quiet-final}
 \mathbb P\left\{
 \sup_{t\le T}\|\Psi_t\|_{H^4}>\sigma^{1/4}/d
 \right\}
 \le 2\exp\left(-\frac{\sigma^{-3/2}}{dT}\right)=o(1).
\end{align}

\medskip
\noindent\emph{Step 2. The Malliavin matrix of the terminal center component.}
We now  transfer the estimate at $s_+$ in \eqref{sat:eq:scaled-frame}
to the two center coordinates of $v_T$. Let $\xi_1,\xi_2\in H\times H$
be the (random) Riesz representatives of the rows of
$(0,\mathcal J_\varepsilon^{-1}P_\varepsilon^c)\mathbb U(T,s_+)$.
By \eqref{eq:lifted-malliavin-derivative} and the evolution property,  
\begin{align*}
 \mathcal D_r^i(\mathcal J_\varepsilon^{-1}P_\varepsilon^c v_T)
 =(0,\mathcal J_\varepsilon^{-1}P_\varepsilon^c)\mathbb U(T,r)\mathcal Q_i=(0,\mathcal J_\varepsilon^{-1}P_\varepsilon^c)\mathbb U(T,s_+)
        \mathcal D_r^i\wp_{s_+}.
\end{align*}
Thus \eqref{eq:malliavin-covariance} gives
\begin{align}\label{eq:center-malliavin-matrix}
 \mathcal M_I(\mathcal J_\varepsilon^{-1}P_\varepsilon^c v_T)
 =\bigl(\langle\mathcal M_I(\wp_{s_+})\xi_j,\xi_k\rangle\bigr)_{j,k=1}^2 .
\end{align}
Although $\xi_1,\xi_2$ depend on the path up to $T$, the estimate
\eqref{sat:eq:scaled-frame} applies to both on $\Omega_*$ since it
holds simultaneously for all $\xi\in H\times H$.

We estimate the two blocks of
$(0,\mathcal J_\varepsilon^{-1}P_\varepsilon^c)\mathbb U(T,r)$
under the bound $\sup_{t\le T}\|\Psi_t\|_{H^4}\le C\sigma^{1/4}$
for any fixed $C$.
For $0\le r\le t\le T$ put
\begin{align*}
 \mathcal B_r(f,h)(t)
 =\int_r^t \mathrm{e}^{(t-s)\mathcal L_\varepsilon}\mathscr B(f_s,h_s)\,\mathrm ds .
\end{align*}
By \eqref{in:weak-product},  \eqref{eq:full-semigroup-smoothing} and \eqref{eq:Tksigma},
on $C([r,T];H)$ we have
\begin{align*}
 \|\mathcal B_r\|\le C\int_0^T(1+s^{-3/4})\,\mathrm ds\le C(1+T),
 \qquad \|2\mathcal B_r(\Psi,\cdot)\|\le C(1+T)\sigma^{1/4}\le\tfrac12 .
\end{align*}
Hence $\mathscr R_r:=(\operatorname{Id}-2\mathcal B_r(\Psi,\cdot))^{-1}$ has norm
at most two. By \eqref{eq:tangent-perturbation},
$U(\cdot,r)h=\mathscr R_r\big(\mathrm{e}^{(\cdot-r)\mathcal L_\varepsilon}h\big)$,
so \eqref{eq:ktau} yields
\begin{align}\label{eq:tangent-comparison}
 \|U(t,r)\|_{H\to H}\le C,\qquad
 \|U(t,r)-\mathrm{e}^{(t-r)\mathcal L_\varepsilon}\|_{H\to H}\le C(1+T)\sigma^{1/4} .
\end{align}
Let $D_{w_r}v_T$ denote the derivative of $v_T$ with respect to $w_r$,
with $v_r$ and the noise increments on $[r,T]$ fixed.
By the triangular structure of \eqref{eq:lifted-linearization},
\begin{align*}
 \mathbb U(T,r)
 =\begin{pmatrix}
 U(T,r)&0\\
 D_{w_r}v_T&U(T,r)
 \end{pmatrix},\qquad
 D_{w_r}v_T[h]
 =2\big[\mathscr R_r\mathcal B_r(U(\cdot,r)h,v)\big](T).
\end{align*}
Since $\sup_{t\le T}\|v_t\|_H\le C$ by \eqref{eq:tangent-comparison},
we obtain
\begin{align}\label{eq:lifted-terminal-row}
 \begin{aligned}
 (0,\mathcal J_\varepsilon^{-1}P_\varepsilon^c)\mathbb U(T,r)
 &=\big(\mathcal J_\varepsilon^{-1}P_\varepsilon^c D_{w_r}v_T,
        \mathcal J_\varepsilon^{-1}P_\varepsilon^c U(T,r)\big),\\
 \|D_{w_r}v_T\|_{H\to H}
 &\le C\|\mathscr R_r\|\|\mathcal B_r\|\le C(1+T).
 \end{aligned}
\end{align}
In particular, $\sum_{j=1}^2\|\xi_j\|^2\le C(1+T)^2$.

Now restrict to the event
\begin{align}\label{eq:eventE}
 E=\Omega_*\cap\left\{\sup_{t\le T}\|\Psi_t\|_{H^4}\le\sigma^{1/4}/d\right\},
 \quad \text{where } \mathbb P(E)\ge\tfrac34-o(1)
\end{align}
by \eqref{eq:quiet-final}. For each field $\mathbf V_{a,\boldsymbol q}$
in \eqref{eq:filtered-fields}, the evolution property and
\eqref{eq:lifted-terminal-row} give
\begin{align*}
 \sum_{j=1}^2
 \big|\langle\mathbb U(s_+,s)\mathbf V_{a,\boldsymbol q}(\wp_s),\xi_j\rangle\big|^2&=\big|(0,\mathcal J_\varepsilon^{-1}P_\varepsilon^c)
             \mathbb U(T,s)\mathbf V_{a,\boldsymbol q}(\wp_s)\big|^2\\
&=\big|\mathcal J_\varepsilon^{-1}P_\varepsilon^c
 \big(D_{w_s}v_T[A_{a,\boldsymbol q}\Psi_s]
      +U(T,s)A_{a,\boldsymbol q}v_s\big)\big|^2 .
\end{align*}
The fixed multipliers $D^{\boldsymbol p_\ell}$ are bounded on both
$H$ and $V$ by \eqref{eq:diagonal-symbol}. Thus \eqref{eq:filtered-fields}
and \eqref{in:strong-product} give
$\|A_{a,\boldsymbol q}h\|_H\le C(1+|\boldsymbol q|)\|h\|_V$.
By \eqref{eq:final-center-identification},
\eqref{eq:tangent-comparison} and \eqref{eq:lifted-terminal-row},
\begin{align*}
 &\left|(0,\mathcal J_\varepsilon^{-1}P_\varepsilon^c)\mathbb U(T,s)\mathbf V_{a,\boldsymbol q}(\wp_s)
  -\mathrm{e}^{(T-s)\gamma_\varepsilon\mathbb J}
    \mathcal J_\varepsilon^{-1}P_\varepsilon^c A_{a,\boldsymbol q}v_s\right|\\*
 &\qquad\le C(1+T)(1+|\boldsymbol q|)\big(\|\Psi_s\|_V+\sigma^{1/4}\|v_s\|_V\big).
\end{align*}
By \eqref{sat:eq:tangent-bounds}, the joint $\ell^2$ norm of the
errors over $a=1,2$ and $0<|\boldsymbol q|\le L_0M$ is at most
\begin{align*}
 C(1+T)\sigma^{1/4} M\left(\sum_{0<|\boldsymbol q|\le L_0M}
       (1+|\boldsymbol q|)^2\right)^{1/2}
 \le C(1+T)\sigma^{1/4} M^3=o(M^{-2}).
\end{align*}
Since the rotation is orthogonal,
\eqref{eq:forced-low-modes} applied to $v_s$ gives a lower bound
of order $M^{-2}$ in the same norm. Summing
\eqref{sat:eq:scaled-frame} over the two covectors and using
\eqref{eq:center-malliavin-matrix}, we obtain
\begin{align*}
 \mathsf{c}M^{-4}
 &\le\sum_{a=1}^2\sum_{0<|\boldsymbol q|\le L_0M}
      |(0,\mathcal J_\varepsilon^{-1}P_\varepsilon^c)
            \mathbb U(T,s)\mathbf V_{a,\boldsymbol q}(\wp_s)|^2\\*
 &\le \mathrm{e}^{CM^2}\operatorname{tr}
       \mathcal M_I(\mathcal J_\varepsilon^{-1}P_\varepsilon^c v_T)
       +C(1+T)^2\mathrm{e}^{-M^2}.
\end{align*}
Since $(1+T)^2\mathrm{e}^{-M^2}=o(M^{-4})$ by \eqref{eq:Tksigma} for every fixed $A_0$, on $E$ we have
\begin{align}\label{eq:noise-response}
 \operatorname{tr}\mathcal M_I(\mathcal J_\varepsilon^{-1}P_\varepsilon^c v_T)
 &=\sum_{i=1}^6\int_I
    |\mathcal D_r^i(\mathcal J_\varepsilon^{-1}P_\varepsilon^c v_T)|^2\,\mathrm dr
 \ge \mathrm{e}^{-C_1 M^2}.
\end{align}
The constant $C_1$ can be fixed independently of $A_0$ since the
exponential factor in \eqref{sat:eq:scaled-frame} is independent of $T$.
The upper bound on $\sigma$ may depend on $A_0$.

\medskip
\noindent\emph{Step 3. From the trace bound to a lower bound on the center component.}
Let $\widehat W$ be an independent copy of $W$ and write
$Y_I(t)=Y(t\wedge s_+)-Y(t\wedge s)$ for $Y=W,\widehat W$. Set
\begin{align*}
 \iota=M\mathrm{e}^{-C_1M^2/2},\qquad
 W'=W+\bigl(\sqrt{1-\iota^2}-1\bigr)W_I+\iota\widehat W_I .
\end{align*}
For large $M$, $0<\iota<1/2$. On $I$ the increments of $W'$
are those of $\sqrt{1-\iota^2}\,W+\iota\widehat W$, and outside
$I$ they agree with those of $W$. Thus $W'$ has the same law as $W$.

We first estimate the error in the linear approximation.
Let $\Omega_{\rm conv}$ be the event
\begin{align}\label{eq:joint-convolutions}
 \sigma\bigl(\|Z(W)\|_{C([0,T];H^4)}+\|Z(W_I)\|_{C([0,T];H^4)}
              +\|Z(\widehat W_I)\|_{C([0,T];H^4)}\bigr)\le\sigma^{1/4} .
\end{align}
For the two restricted convolutions, \eqref{eq:hopf-convolution-tail}
applies on $I$ after a time shift, and after $s_+$ they evolve
under the bounded semigroup $\mathrm{e}^{(t-s_+)\mathcal L_\varepsilon}$.
Hence $\mathbb P(\Omega_{\rm conv}^c)=o(1)$. On $\Omega_{\rm conv}$, since
$1-\sqrt{1-\iota^2}\le\iota^2$, we have
$\sigma\|Z(W')\|_{C([0,T];H^4)}\le\sigma^{1/4}$.
Both state trajectories start within $\sigma^{1/4}$ of $w_\varepsilon$, so the
pathwise estimate \eqref{eq:perturbation-bootstrap} gives
\begin{align*}
 \max_{Y\in\{W,W'\}}\sup_{t\le T}\|w_t(Y)-w_\varepsilon\|_{H^4}\le C\sigma^{1/4} .
\end{align*}

Write $(w',v')$ for the solution driven by $W'$ and retain $(w,v)$
for the solution driven by $W$.
Subtracting the mild equations for the two paths and using
\eqref{eq:mild-input}, \eqref{eq:tangent-perturbation} and the
inverse from Step~2 along $w$, we obtain
\begin{align*}
 w'-w&=\mathscr R_0\big(\sigma Z(W'-W)+\mathcal B_0(w'-w,w'-w)\big),\\*
 v'-v&=2\mathscr R_0\mathcal B_0(w'-w,v').
\end{align*}
In the following estimates we use the norm of $C([0,T];H)$.
By \eqref{eq:joint-convolutions},
\begin{align*}
 \|\sigma Z(W'-W)-\iota\sigma Z(\widehat W_I)\|
 =(1-\sqrt{1-\iota^2})\|\sigma Z(W_I)\|\le\iota^2\sigma^{1/4} .
\end{align*}
Since $\|w'-w\|\le C\sigma^{1/4}$, $\|v'\|\le C$ by
\eqref{eq:tangent-comparison}, and $(1+T)\sigma^{1/4}=o(1)$, absorption gives
\begin{align*}
 \|w'-w\|\le C\iota\sigma^{1/4},\qquad
 \|v'-v\|\le C(1+T)\|w'-w\|\le C'(1+T)\iota\sigma^{1/4} .
\end{align*}
Differentiating the two mild equations at $\iota=0$ gives
\begin{align*}
 w^{(1)}=\mathscr R_0\sigma Z(\widehat W_I),\qquad
 v^{(1)}=2\mathscr R_0\mathcal B_0(w^{(1)},v).
\end{align*}
Subtracting the linear terms gives
\begin{align*}
 \|w'-w-\iota w^{(1)}\|
 &\le C\big(\iota^2\sigma^{1/4}+(1+T)\|w'-w\|^2\big)\le C\iota^2\sigma^{1/4},\\*
 \|v'-v-\iota v^{(1)}\|
 &\le C(1+T)\big(\|w'-w-\iota w^{(1)}\|+\|w'-w\|\|v'-v\|\big)\\*
 &\le C(1+T)\iota^2\sigma^{1/4} .
\end{align*}

For almost every $W$ with $\sup_{t\le T}\|\Psi_t\|_{H^4}\le C\sigma^{1/4}$,
the terminal center component of the first variation satisfies
\begin{align}\label{eq:conditional-gaussian}
 \mathcal J_\varepsilon^{-1}P_\varepsilon^c v^{(1)}(T)
 =G:=\sum_{i=1}^6\int_I
 \mathcal D_r^i(\mathcal J_\varepsilon^{-1}P_\varepsilon^c v_T)(W)
 \,\mathrm d\widehat W_r^i
\end{align}
almost surely in $\widehat W$. Indeed, replace $\widehat W_I$ by its
piecewise linear interpolation on a deterministic partition of $I$.
The resulting first variation is the Cameron--Martin derivative
in this direction. By \eqref{eq:lifted-malliavin-derivative}, its
terminal center component is the integral in
\eqref{eq:conditional-gaussian} with each integrand replaced by its
average on each subinterval. As the mesh tends to zero, the
It\^o isometry gives convergence to $G$ in conditional $L^2$.
The continuity in \eqref{eq:pathwise-convolution} and the boundedness
of $\mathscr R_0$ and $\mathcal B_0$ give almost sure convergence to
$\mathcal J_\varepsilon^{-1}P_\varepsilon^c v^{(1)}(T)$.

It follows that on $\Omega_{\rm conv}$,
\begin{align*}
 \left|\mathcal J_\varepsilon^{-1}P_\varepsilon^c v_T(W')
 -\bigl(\mathcal J_\varepsilon^{-1}P_\varepsilon^c v_T(W)+\iota G\bigr)\right|&\le C(1+T)\sigma^{1/4}\iota^2\\
 &=C(1+T)\sigma^{1/4} M^2\mathrm{e}^{-C_1M^2}=o(\mathrm{e}^{-C_1M^2}).
\end{align*}

Conditionally on $W$, the vector $G$ in \eqref{eq:conditional-gaussian}
is centered Gaussian with covariance
$\mathcal M_I(\mathcal J_\varepsilon^{-1}P_\varepsilon^c v_T)(W)$.
By \eqref{eq:noise-response}, on the event $E$ in \eqref{eq:eventE}
\begin{align*}
 \max_{j=1,2}\operatorname{Var}(\iota G_j\mid W)
 \ge \tfrac12\iota^2 \mathrm{e}^{-C_1M^2}=\tfrac12 M^2\mathrm{e}^{-2C_1M^2}.
\end{align*}
The one-dimensional Gaussian density bound in a coordinate of
maximal variance is uniform in the shift. Hence on $E$,
\begin{align*}
 \mathbb P\left\{\left.
 \bigl|\mathcal J_\varepsilon^{-1}P_\varepsilon^c v_T(W)+\iota G\bigr|
 \le 2\mathrm{e}^{-C_1M^2}\,\right|\,W\right\}
 \le \frac{C\mathrm{e}^{-C_1M^2}}{M\mathrm{e}^{-C_1M^2}}=\frac{C}{M}.
\end{align*}
Outside this small ball, the error estimate on $\Omega_{\rm conv}$ implies
$|\mathcal J_\varepsilon^{-1}P_\varepsilon^c v_T(W')|\ge \mathrm{e}^{-C_1M^2}$
for large $M$. Integrating the conditional bound over $E$,
discarding $\Omega_{\rm conv}^c$ under the joint law and using
$W'\overset{\rm law}=W$, we conclude that
\begin{align}\label{eq:terminal-observation-probability}
 \begin{aligned}
 &\mathbb P\left\{\sup_{t\le T}\|w_t-w_\varepsilon\|_{H^4}\le C\sigma^{1/4},
 \quad |\mathcal J_\varepsilon^{-1}P_\varepsilon^c v_T|\ge \mathrm{e}^{-C_1M^2}\right\}\\
 &\qquad\ge \mathbb P(E)-C/M-\mathbb P(\Omega_{\rm conv}^c)\ge 3/4-o(1).
 \end{aligned}
\end{align}

\medskip
\noindent\emph{Step 4. Entrance into the cone.}
On the event in \eqref{eq:terminal-observation-probability} we have
$\|v_1\|_V\le C$. Indeed, testing \eqref{eq:tangent} against $v$
and $-\Delta v$ in turn and using \eqref{in:strong-product} gives
\begin{align*}
 \frac{\mathrm d}{\mathrm dt}\|v_t\|_H^2+
 \nu_\varepsilon\|v_t\|_V^2\le C\|v_t\|_H^2,\qquad
 \frac{\mathrm d}{\mathrm dt}\|v_t\|_V^2\le C\|v_t\|_V^2 .
\end{align*}
Since $\|v_0\|_H=1$, integration of the first inequality and
Gronwall's inequality in the second give
$\|v_1\|_V^2\le C\int_0^1\|v_t\|_V^2\,\mathrm dt\le C$.
For sufficiently small $\sigma$, Lemma~\ref{lgx:rcr:cone} applies on
$[1,T]$ with opening $\kappa/2$. With $\zeta_T=\mathcal J_\varepsilon^{-1}
P_\varepsilon^c v_T$, integration of \eqref{eq:cone-excess} gives
\begin{align*}
 \mathsf E_s(P_\varepsilon^s v_T)
 &\le \tfrac{\kappa^2}{4}|\zeta_T|^2+\mathrm{e}^{-\mathsf{c}(T-1)}\mathsf E_s(P_\varepsilon^s v_1)
 \le \left(\tfrac{\kappa^2}{4}+C\mathrm{e}^{-(\mathsf{c}A_0-2C_1)M^2}\right)|\zeta_T|^2 ,
\end{align*}
where we used $|\zeta_T|\ge \mathrm{e}^{-C_1M^2}$ in the last inequality.
Fix $A_0$ so that $\mathsf{c}A_0>2C_1$. Then $v_T\in\mathscr C_\kappa$
for all sufficiently small $\sigma$.

Returning to the original time origin, set
$t_\sigma=1+A_0M^2\le C\ell_\sigma^2$. Step~1, the Markov property
and \eqref{eq:terminal-observation-probability} give
\begin{align*}
 \mathbb P_{w_0,v_0}\left\{\sup_{0\le t\le t_\sigma}
       \|w_t-w_\varepsilon\|_{H^4}\le C\sigma^{1/4},
       \quad U(t_\sigma,0)v_0\in\mathscr C_\kappa\right\}
 \ge \tfrac12\big(\tfrac34-o(1)\big)\ge\tfrac18 .
\end{align*}
This proves the theorem with $p_*=1/8$.
\end{proof}

\section{Local Hopf growth and proof of the main theorem}
\label{sec:local-growth}

Fix $0<\varepsilon<\varepsilon_0$ and $\sigma_{\rm ret}\ge L_{\rm ret}$
as in Theorem~\ref{thm:finite-palette-center-preparation}.
We work at viscosity $\nu_\varepsilon$ and keep $\varepsilon$ and
$\sigma_{\rm ret}$ fixed as $\sigma\downarrow0$.
By Theorem~\ref{lgx:frequency-moments}, the projective process
associated with \eqref{co:selected-equation} has a unique stationary
law $\widehat\mu_\sigma$ with first marginal $\mu_\sigma$.
At $\nu=\nu_\varepsilon$, \eqref{eq:g-domination} and
\eqref{lgx:stationary-input} give $\mathbf G\in L^2(\widehat\mu_\sigma)$.
For $\sigma>1$ we apply \cite[Theorems~2.3--2.4]{LLL} with noise
operator $\sigma Q$ at unit intensity, allowing the moment bounds
to depend on $\sigma$.
The argument in \cite[Section~6.3, proof of Corollary~2.2]{LLL26}
therefore gives the almost sure deterministic limit in
\eqref{eq:top-exponent} and the Furstenberg--Khasminskii formula
\eqref{eq:operator-time-average-growth} for each fixed $\sigma>0$.

Our aim is to compute the leading term of
$\int\mathbf G\,\mathrm d\widehat\mu_\sigma$ as $\sigma\downarrow0$.
On the time scale $s=\sigma t$, the center component rotates with
angular velocity $\gamma_\varepsilon/\sigma$. Removing this rotation
leads formally to the stochastic Hopf normal form studied in
\cite{ChemnitzEngel,Baxendale}. Using the estimates of
Sections~\ref{sec:selection-covariance} and~\ref{sec:tangent-preparation},
we localize the state and its tangent and average their joint
dynamics to identify the leading coefficient with the top Lyapunov
exponent of the planar equation.

\subsection{Center dynamics and the effective planar equation}\label{sec:hopf-scaling}

For a solution $w_t$ of \eqref{co:selected-equation}, let
$\Psi_t=w_t-w_\varepsilon$ as in \eqref{eq:mild-input}.
By \eqref{eq:mathcal-L-epsilon} and \eqref{eq:final-center-identification},
the linear center coordinate $z_t=\mathcal J_\varepsilon^{-1}P_\varepsilon^c\Psi_t$
satisfies
\begin{align}\label{eq:center-projected}
 \mathrm dz_t
 =\bigl(\gamma_\varepsilon\mathbb Jz_t+
 \mathcal J_\varepsilon^{-1}P_\varepsilon^c\mathscr B(\Psi_t,\Psi_t)\bigr)
 \,\mathrm dt+\sigma Q_c\,\mathrm dW_t,
\end{align}
where, by \eqref{frc:center-covariance},
\begin{align}\label{lgx:lg:effective-sigma}
 Q_c=\mathcal J_\varepsilon^{-1}P_\varepsilon^c Q,\qquad
 s_Q^2=\tfrac12\operatorname{tr}(Q_cQ_c^*)=\tfrac12\|Q_c\|_{\mathrm{HS}}^2>0.
\end{align}
To identify the cubic drift, let $\mathfrak h$ denote the
homogeneous quadratic part of the center graph
\eqref{dt:center-graphs} expressed in the coordinates
$\mathcal J_\varepsilon$, namely, of the map
\begin{align*}
 z\mapsto h_{\eta_\varepsilon}
       (\mathrm{e}^{\mathrm{i}\phi_\varepsilon}T_\varepsilon^{-1}z).
\end{align*}
Since $\mathfrak h(z)\in H^2_0\cap E_\varepsilon^s$, we write
\begin{align}\label{local:state-coordinates}
 z=\mathcal J_\varepsilon^{-1}P_\varepsilon^c\Psi,\qquad
 \psi=P_\varepsilon^s\Psi-\mathfrak h(z),\qquad
 \Psi=\mathcal J_\varepsilon z+\mathfrak h(z)+\psi .
\end{align}
By \eqref{dt:equilibrium-family}, \eqref{eq:sector-shifts} and
\eqref{eq:Jeta}, $T_{\pi/\alpha}$ commutes with $P_\varepsilon^c$
and acts as $-I$ on the center space. Equivariance of the graph gives
$T_{\pi/\alpha}\mathfrak h(z)=\mathfrak h(-z)=\mathfrak h(z)$. Thus, by \eqref{eq:Em},
\begin{align*}
 \mathscr B(\mathcal J_\varepsilon z,\mathcal J_\varepsilon z),\quad
 \mathscr B(\mathfrak h(z),\mathfrak h(z))\in E_2\subset\ker P_\varepsilon^c .
\end{align*}
Substituting \eqref{local:state-coordinates} into
\eqref{eq:center-projected} and using these cancellations, we obtain
\begin{align}\label{local:chart-SDE}
 \mathrm dz_t=F(z_t,\psi_t)\,\mathrm dt+\sigma Q_c\,\mathrm dW_t,
\end{align}
where
\begin{align}\label{local:chart-drifts}
 \begin{aligned}
 F(z,\psi)&=\gamma_\varepsilon\mathbb Jz+f_3(z)+\mathsf M(\psi)z+R(z,\psi),\\
 \mathsf M(\psi)z&=2\mathcal J_\varepsilon^{-1}P_\varepsilon^c
          \mathscr B(\mathcal J_\varepsilon z,\psi),\qquad f_3(z)=\mathsf M(\mathfrak h(z))z,\\
 R(z,\psi)&=\mathcal J_\varepsilon^{-1}P_\varepsilon^c
          \bigl(2\mathscr B(\mathfrak h(z),\psi)+\mathscr B(\psi,\psi)\bigr).
 \end{aligned}
\end{align}
On the deterministic center manifold, Taylor's formula and
\eqref{dt:center-graphs} give
\begin{align*}
 \psi=h_{\eta_\varepsilon}(\mathrm{e}^{\mathrm{i}\phi_\varepsilon}T_\varepsilon^{-1}z)
       -\mathfrak h(z)=O_{H^2}(|z|^3).
\end{align*}
Hence, by \eqref{local:chart-drifts},
\begin{align*}
 \mathsf M(\psi)z=O(|z|^4),\qquad R(z,\psi)=O(|z|^5).
\end{align*}
Thus $f_3$ is the homogeneous cubic part of the reduced vector field
in \eqref{dt:linear-center-expansion}, where the present coordinate
$z$ is denoted by $\zeta$. By \eqref{dt:resonant-coefficient}, the
coefficient of $z^2\bar z$ in $f_3$ is $\ell_\varepsilon=-a+\mathrm{i}b$,
with $a>0$ by \eqref{dt:hopf-normal-form}.

\medskip
\noindent\emph{Scaling and fast rotation.}
In It\^o's formula for $|z_t|^2$, the resonant cubic term
$\ell_\varepsilon z_t|z_t|^2$ and the noise in
\eqref{local:chart-SDE} contribute
\begin{align*}
 2\operatorname{Re}(\ell_\varepsilon)|z_t|^4
 +\sigma^2\operatorname{tr}(Q_cQ_c^*)
 =-2a|z_t|^4+2\sigma^2s_Q^2
\end{align*}
to the drift. These terms balance at $|z_t|\asymp\sqrt\sigma$.
At this scale, $|z_t|^2$ is of order $\sigma$, while both
terms in the drift are of order $\sigma^2$, suggesting a
time scale of order $\sigma^{-1}$. Moreover, the quadratic
forcing of the stable modes and the noise amplitude are both
of order $\sigma$. We therefore set
\begin{align}\label{local:scaling}
 s=\sigma t,\qquad X_s^\sigma=\frac{z_{s/\sigma}}{\sqrt\sigma},
 \qquad \eta_s=\frac{\psi_{s/\sigma}}{\sigma},\qquad
 \widetilde W_s=\sqrt\sigma W_{s/\sigma}.
\end{align}
By \eqref{local:chart-drifts}, $f_3$ is homogeneous of degree
three, $\mathsf M$ is linear and
$R(\sqrt\sigma X,\sigma\eta)=\sigma^2R(X,\eta)$.
Thus \eqref{local:chart-SDE}, \eqref{local:scaling} and Brownian scaling give
\begin{align}\label{local:scaled-center}
 \mathrm dX_s^\sigma
 =\Bigl(\frac{\gamma_\varepsilon}{\sigma}\mathbb JX_s^\sigma
 +f_3(X_s^\sigma)+\mathsf M(\eta_s)X_s^\sigma
 +\sqrt\sigma R(X_s^\sigma,\eta_s)\Bigr)\,\mathrm ds
 +Q_c\,\mathrm d\widetilde W_s.
\end{align}
Since $\gamma_\varepsilon>0$ is fixed, the angular velocity
$\gamma_\varepsilon/\sigma$ tends to infinity in the limit $\sigma\to 0$. To remove the linear
rotation, put
\begin{align}\label{eq:theta_s}
 \theta_s=\frac{\gamma_\varepsilon s}{\sigma},\qquad
 Y_s=\mathrm{e}^{-\theta_s\mathbb J}X_s^\sigma.
\end{align}
Here and below we suppress the dependence of $\theta_s$ and $Y_s$ on $\sigma$.
The derivative of $\mathrm{e}^{-\theta_s\mathbb J}$ cancels the
linear term in \eqref{local:scaled-center}. Thus
\begin{align}\label{local:rotating-center}
 \begin{aligned}
 \mathrm dY_s
 =\mathrm{e}^{-\theta_s\mathbb J}
      f_3(\mathrm{e}^{\theta_s\mathbb J}Y_s)\,\mathrm ds
   +\mathrm{e}^{-\theta_s\mathbb J}Q_c\,\mathrm d\widetilde W_s+\mathrm{e}^{-\theta_s\mathbb J}
       \bigl(\mathsf M(\eta_s)X_s^\sigma
             +\sqrt\sigma R(X_s^\sigma,\eta_s)\bigr)\,\mathrm ds .
 \end{aligned}
\end{align}

\medskip
\noindent\emph{The effective planar equation.}
We first consider the cubic drift in \eqref{local:rotating-center}.
For fixed $Y\in\mathbb C$, the rotation acts on each monomial by
\begin{align*}
 \mathrm{e}^{-\mathrm{i}\theta_s}(\mathrm{e}^{\mathrm{i}\theta_s}Y)^j
 (\mathrm{e}^{-\mathrm{i}\theta_s}\bar Y)^k
 =\mathrm{e}^{\mathrm{i}(j-k-1)\gamma_\varepsilon s/\sigma}Y^j\bar Y^k,
 \qquad j+k=3.
\end{align*}
Only $(j,k)=(2,1)$ gives a constant phase. For all other pairs,
\begin{align*}
 \left|\int_0^s \mathrm{e}^{\mathrm{i}(j-k-1)\gamma_\varepsilon r/\sigma}\,\mathrm dr\right|
 \le\frac{2\sigma}{|j-k-1|\gamma_\varepsilon}.
\end{align*}
Thus, as $\sigma\downarrow0$,
\begin{align}\label{local:rotation-average}
 \begin{aligned}
 \int_0^s \mathrm{e}^{-\theta_r\mathbb J}
      f_3(\mathrm{e}^{\theta_r\mathbb J}Y)\,\mathrm dr
 &\longrightarrow s\bar f(Y),\\
 \text{ with } \bar f(Y):=\int_0^{2\pi}\mathrm{e}^{-\theta\mathbb J}
       f_3(\mathrm{e}^{\theta\mathbb J}Y)\,\frac{\mathrm d\theta}{2\pi}
 &=(-aI+b\mathbb J)Y|Y|^2 .
 \end{aligned}
\end{align}

The quadratic variation of the stochastic integral in
\eqref{local:rotating-center} satisfies, by periodicity,
\begin{align}\label{local:rotating-covariance}
 \int_0^s \mathrm{e}^{-\theta_r\mathbb J}Q_cQ_c^*
          \mathrm{e}^{\theta_r\mathbb J}\,\mathrm dr
 \longrightarrow s\int_0^{2\pi}\mathrm{e}^{-\theta\mathbb J}Q_cQ_c^*
             \mathrm{e}^{\theta\mathbb J}\,\frac{\mathrm d\theta}{2\pi}
 =s\,s_Q^2 I .
\end{align}
Indeed, the averaged matrix is symmetric, commutes with all rotations
and has trace $2s_Q^2$ by \eqref{lgx:lg:effective-sigma}.
The stochastic integral is a centered Gaussian process with independent
increments. Its increment over $[r,s]$ has fourth moment bounded by
$C|s-r|^2$ uniformly in $\sigma$. Hence, on every fixed time interval,
\begin{align*}
 \int_0^\cdot \mathrm{e}^{-\theta_r\mathbb J}Q_c\,\mathrm d\widetilde W_r
 \ \Longrightarrow\ s_Q B
\end{align*}
in the uniform topology, where $B$ is a standard planar Brownian motion.

The two averages \eqref{local:rotation-average} and
\eqref{local:rotating-covariance} then give the candidate effective equation
\begin{align}\label{growth:limiting-hopf}
 \mathrm dX_s=\bar f(X_s)\,\mathrm ds+s_Q\,\mathrm dB_s,\qquad
 \bar f(X)=(-aI+b\mathbb J)X|X|^2 .
\end{align}
As in \cite{Baxendale}, denote the top Lyapunov exponent of \eqref{growth:limiting-hopf}
by $\Lambda_*=\lambda_{\rm pl}(0,a,b,s_Q)$, where the first
argument is the bifurcation parameter. Setting
$X_s=(s_Q/\sqrt a)^{1/2}\widetilde X_{\widetilde s}$ and
$\widetilde s=s_Q\sqrt a\,s$ gives
\begin{align*}
 \mathrm d\widetilde X
 =(-I+(b/a)\mathbb J)\widetilde X|\widetilde X|^2\,\mathrm d\widetilde s
   +\mathrm d\widetilde B_{\widetilde s}.
\end{align*}
Reflection in a coordinate axis changes the sign of $b$ and preserves
the law of the noise. Returning to time $s$, we obtain from
\cite[Proposition~3.1 and Corollary~3.2]{Baxendale}
\begin{align}\label{lgx:lg:positive-margin}
 \Lambda_*=s_Q\sqrt a\,\lambda_{\rm pl}(0,1,|b|/a,1)>0
 \qquad\text{for } |b|/a \text{ sufficiently large}.
\end{align}

The time change $s=\sigma t$ in \eqref{local:scaling} suggests that
$\lambda_{\rm top}(\sigma)=\sigma\Lambda_*+o(\sigma)$.
Two points remain to be justified. The average in
\eqref{local:rotation-average} was taken with $Y$ fixed, and the
coupling $\mathsf M(\eta_s)X_s^\sigma$ in \eqref{local:scaled-center}
has the same scaling as the cubic drift.
In Section~\ref{sec:hopf-local-estimates}, we combine local energy
estimates with Theorems~\ref{co:stationary-selection}
and~\ref{thm:finite-palette-center-preparation} to establish
stationary concentration of the state near $w_\varepsilon$
and of the tangent direction in the center cone.
In Section~\ref{sec:hopf-averaging}, we then use the stable
semigroup to control the coupling and average over the common
rotation of the state and the tangent direction directly in
the Furstenberg--Khasminskii formula.

\subsection{Local energy estimates and stationary concentration}\label{sec:hopf-local-estimates}

To estimate the coupling in \eqref{local:chart-SDE} and its
contribution to tangent growth, we first derive the equations for
$\psi$ in \eqref{local:state-coordinates} and its variation along the tangent flow.

\medskip
\noindent\emph{The state.}
Comparing quadratic terms in the invariance equation for the center
graph in \eqref{dt:center-graphs} gives
\begin{align}\label{local:graph-equation}
 D\mathfrak h(z)\gamma_\varepsilon\mathbb Jz-\mathcal L_\varepsilon^s \mathfrak h(z)
 =P_\varepsilon^s\mathscr B(\mathcal J_\varepsilon z,\mathcal J_\varepsilon z).
\end{align}
Applying It\^o's formula to $\psi=P_\varepsilon^s\Psi-\mathfrak h(z)$ and
using \eqref{local:graph-equation} to cancel the pure quadratic
term in $z$, we obtain
\begin{align}\label{local:stable-SDE}
 \mathrm d\psi=\bigl(\mathcal L_\varepsilon^s \psi+N_s(z,\psi)+\sigma^2c_{\mathfrak h}\bigr)
                \,\mathrm dt+\sigma G(z)\,\mathrm dW_t ,
\end{align}
where, with $F$ as in \eqref{local:chart-drifts} and $(e_j)_{j=1}^6$
the standard basis of $\mathbb R^6$,
\begin{align}\label{local:stable-coefficients}
 \begin{aligned}
  N_s(z,\psi)&=P_\varepsilon^s\bigl(2\mathscr B(\mathcal J_\varepsilon z,\mathfrak h(z)+\psi)
       +\mathscr B(\mathfrak h(z)+\psi,\mathfrak h(z)+\psi)\bigr)\\
  &\quad-D\mathfrak h(z)\bigl(F(z,\psi)-\gamma_\varepsilon\mathbb Jz\bigr),\\
  G(z)&=P_\varepsilon^sQ-D\mathfrak h(z)Q_c,\qquad
  c_{\mathfrak h}=-\tfrac12\sum_{j=1}^6D^2\mathfrak h[Q_c e_j,Q_c e_j].
 \end{aligned}
\end{align}
By \eqref{in:weak-product} and the smoothness of the Riesz
representatives of $\mathcal J_\varepsilon^{-1}P_\varepsilon^c$,
\eqref{local:chart-drifts} gives
\begin{align}\label{local:chart-bounds}
 \begin{aligned}
  \|\mathsf M(\psi)\|&\le C\|\psi\|_H,\qquad
  |R(z,\psi)|\le C(|z|^2+\|\psi\|_H)\|\psi\|_H,\\
  \|D_zR(z,\psi)\|&\le C|z|\|\psi\|_H,\qquad
  \|D_\psi R(z,\psi)\|_{H\to\mathbb R^2}\le C(|z|^2+\|\psi\|_H).
 \end{aligned}
\end{align}
For $|z|+\|\psi\|_V\le1$, \eqref{local:chart-drifts}, \eqref{local:stable-coefficients},
\eqref{in:strong-product} and $\|D^j \mathfrak h(z)\|_{H^2}\le C|z|^{2-j}$
for $0\le j\le2$ give
\begin{align}\label{local:graph-remainder}
 \begin{split}
 \|N_s(z,\psi)\|_H&\le C\big(|z|^3+(|z|+\|\psi\|_V)\|\psi\|_V\big),\\
 \|D_zN_s\|_{\mathbb R^2\to H}&\le C(|z|^2+\|\psi\|_V),\qquad
 \|D_\psi N_s\|_{V\to H}\le C(|z|+\|\psi\|_V).
 \end{split}
\end{align}

\medskip
\noindent\emph{The transported tangent.}
Let $v_t=U(t,0)v_0$ with $v_0\in V$. Whenever $P_\varepsilon^cv\ne0$,
set
\begin{align}\label{local:tangent-coordinates}
 \zeta=\mathcal J_\varepsilon^{-1}P_\varepsilon^c v,\qquad \xi=\zeta/|\zeta|,\qquad
 r=\frac{P_\varepsilon^sv-D\mathfrak h(z)\zeta}{|\zeta|}.
\end{align}
Thus the differential of \eqref{local:state-coordinates} applied to
$v$ is $(\zeta,|\zeta|r)$. In particular, $r$ measures the deviation
from the tangent space of the quadratic graph relative to the center
component. For $v\in\mathscr C_\kappa$, $0<\kappa\le1$, and
$\|\Psi\|_V\le\delta$, \eqref{lgx:rcr:cone-definition} and
\eqref{det:stable-dissipation} imply
\begin{align}\label{local:cone-bounds}
 |\zeta|\asymp\|v\|_H,\qquad
 \|r\|_V\le\frac{\sqrt{\mathsf E_s(P_\varepsilon^s v)}}{|\zeta|}
              +C|z|\le\kappa+C\delta .
\end{align}

Since $Q_c$ is constant, $\zeta$ has finite variation. Differentiating
\eqref{local:chart-SDE} and \eqref{local:stable-SDE} along $v$ and using
$DG(z)[\zeta]=-D^2\mathfrak h[\zeta,Q_c\,\cdot\,]$ from
\eqref{local:stable-coefficients}, we obtain, with
$\Pi_\xi^\perp=I-\xi\otimes \xi$,
\begin{align}\label{local:tangent-chart}
 \begin{split}
 \frac{\mathrm d \zeta}{\mathrm dt}&=D_zF\,\zeta+|\zeta|D_\psi F\,r,\qquad
 \frac{\mathrm d \xi}{\mathrm dt}=\Pi_\xi^\perp(D_zF\,\xi+D_\psi F\,r),\\
 \frac{\mathrm d}{\mathrm dt}\log|\zeta|&=\langle \xi,D_zF\,\xi+D_\psi F\,r\rangle=:\mathfrak g,\\
 \mathrm dr&=\big(\mathcal L_\varepsilon^s r+D_\psi N_s\,r+D_zN_s\,\xi-\mathfrak g r\big)\,\mathrm dt
       -\sigma\sum_{j=1}^6 D^2\mathfrak h[\xi,Q_c e_j]\,\mathrm dW_t^j.
 \end{split}
\end{align}

We now establish two local energy estimates. The first will give
stationary concentration near $w_\varepsilon$. The second will
control the time averages of $|z|^4/\sigma^2$, $\|\psi\|_V^2/\sigma^2$
and $\|r\|_V^2/\sigma^2$ in Section~\ref{sec:hopf-averaging}.

\medskip
\noindent\begin{minipage}{\linewidth}
\begin{lemma}\label{lem:local-energy}
There exist a real homogeneous quartic polynomial $\mathfrak p$ on $\mathbb R^2$
and constants $k_\psi,k_r,\mathsf{c},C,\delta>0$, independent of $\sigma$,
such that the following estimates hold for $w_0,v_0\in V$ whenever
$\|\Psi\|_V\le\delta$.
\begin{enumerate}[label=\textup{(\roman*)}]
\item The local energy
\begin{align}\label{local:state-energy}
 V_0=|z|^2+\mathfrak p(z)+k_\psi\mathsf E_s(\psi)
 \asymp |z|^2+\|\psi\|_V^2\asymp\|\Psi\|_V^2
\end{align}
satisfies
\begin{align}\label{local:state-drift}
 \mathrm dV_0
 \le \bigl[-\mathsf{c}(|z|^4+\|\Delta\psi\|_H^2)+C\sigma^2\bigr]\,\mathrm dt
       +\mathrm dM_t,\qquad
 \mathrm d\langle M\rangle_t\le C\sigma^2V_0\,\mathrm dt .
\end{align}
\item If, in addition, $v\in\mathscr C_\kappa$ with $0<\kappa\le1$, then
\begin{align}\label{growth:Z-energy}
 \begin{aligned}
 \mathrm d\bigl(V_0+k_r\mathsf E_s(r)\bigr)
 &\le \bigl[-\mathsf{c}(|z|^4+\|\Delta\psi\|_H^2+\|\Delta r\|_H^2)
        +C\sigma^2\bigr]\,\mathrm dt+\mathrm d\widetilde M_t,\\
 \mathrm d\langle\widetilde M\rangle_t&\le C\sigma^2\,\mathrm dt .
 \end{aligned}
\end{align}
\end{enumerate}
Here $M$ and $\widetilde M$ are continuous local martingales starting
at zero. 
\end{lemma}
\end{minipage}

\begin{proof}
\emph{Step 1. Energy estimate for the state.}
Let $(z_t,\psi_t)$ solve \eqref{local:chart-SDE} and
\eqref{local:stable-SDE}. For a homogeneous quartic polynomial
$\mathfrak p$ and $k_\psi>0$ to be chosen, It\^o's formula applied
to $V_0(z_t,\psi_t)$ in \eqref{local:state-energy} gives
\begin{align*}
 \mathrm dV_0
 &=\bigl(2\langle z,F\rangle+D\mathfrak p(z)F\bigr)\,\mathrm dt
   +k_\psi D\mathsf E_s(\psi)(\mathcal L_\varepsilon^s\psi+N_s)\,\mathrm dt\\*
 &\quad+\sigma^2 k_\psi D\mathsf E_s(\psi)c_{\mathfrak h}\,\mathrm dt
   +\frac{\sigma^2}{2}\sum_{j=1}^6
   \bigl(D_z^2V_0[Q_ce_j,Q_ce_j]+2k_\psi\mathsf E_s(G(z)e_j)\bigr)\,\mathrm dt
   +\mathrm dM_t,\\
 \mathrm dM_t
 &=\sigma\sum_{j=1}^6
   \bigl(D_zV_0\,Q_ce_j+D_\psi V_0\,G(z)e_j\bigr)\,\mathrm dW_t^j .
\end{align*}
Here and below we use the form pairing in Remark~\ref{det:stable-energy-hopf}.
For $w_0,v_0\in V$, $\psi$ and $r$ have paths in
$C(I;V)\cap L^2(I;H^2)$ on compact time intervals $I$, with
$I\subset\{t:\zeta_t\ne0\}$ for $r$.

By \eqref{local:chart-drifts}, the terms of degree four in $z$ alone
in $2\langle z,F\rangle+D\mathfrak p(z)F$ are
$2\langle z,f_3(z)\rangle+D\mathfrak p(z)\gamma_\varepsilon\mathbb Jz$.
To replace $2\langle z,f_3(z)\rangle$ by its angular mean $-2a|z|^4$, set
\begin{align*}
 \mathfrak p(z)=-\frac{1}{\pi\gamma_\varepsilon}
 \int_0^{2\pi}\theta\langle \mathrm{e}^{\theta\mathbb J}z,
                   f_3(\mathrm{e}^{\theta\mathbb J}z)\rangle\,\mathrm d\theta .
\end{align*}
Differentiating along the rotation and integrating by parts in
$\theta$, we obtain
\begin{align*}
 D\mathfrak p(z)\gamma_\varepsilon\mathbb Jz
 &=\left.\frac{\mathrm d}{\mathrm dt}
   \mathfrak p(\mathrm{e}^{t\gamma_\varepsilon\mathbb J}z)
   \right|_{t=0}=-\frac1\pi\int_0^{2\pi}\theta
   \frac{\mathrm d}{\mathrm d\theta}
   \langle \mathrm{e}^{\theta\mathbb J}z,
           f_3(\mathrm{e}^{\theta\mathbb J}z)\rangle\,\mathrm d\theta\\
 &=-2\langle z,f_3(z)\rangle
   +2\left\langle z,\int_0^{2\pi}\mathrm{e}^{-\theta\mathbb J}
     f_3(\mathrm{e}^{\theta\mathbb J}z)
     \frac{\mathrm d\theta}{2\pi}\right\rangle .
\end{align*}
Consequently, by \eqref{local:rotation-average},
\begin{align*}
 2\langle z,f_3(z)\rangle
 +D\mathfrak p(z)\gamma_\varepsilon\mathbb Jz
 =2\langle z,\bar f(z)\rangle=-2a|z|^4 .
\end{align*}
Since $|z|+\|\psi\|_V\le C\delta$ by \eqref{local:state-coordinates}
and $\|D\mathfrak p(z)\|\le C|z|^3$, \eqref{local:chart-drifts}
and Young's inequality give
\begin{align*}
 2\langle z,F\rangle+D\mathfrak p(z)F
 &\le -2a|z|^4+C\bigl(|z|^6+|z|^2\|\psi\|_V+|z|\|\psi\|_V^2\bigr)\\*
 &\le -a|z|^4+C\|\psi\|_V^2+C|z|^6 .
\end{align*}
For the stable component, \eqref{det:stable-dissipation} and
\eqref{local:graph-remainder} yield
\begin{align*}
 D\mathsf E_s(\psi)(\mathcal L_\varepsilon^s\psi+N_s)
 &\le -\nu_\varepsilon\|\Delta\psi\|_H^2
       +C\|\Delta\psi\|_H(|z|^3+\delta\|\psi\|_V)\\*
 &\le -\tfrac12\nu_\varepsilon\|\Delta\psi\|_H^2+C|z|^6 .
\end{align*}
Choose $k_\psi$ large enough that
$C\|\psi\|_V^2\le k_\psi\nu_\varepsilon\|\Delta\psi\|_H^2/4$ by
Poincar\'e's inequality. Since $|z|\le C\delta$ by
\eqref{local:state-coordinates}, we may decrease $\delta$ so that
$C(1+k_\psi)|z|^6\le a|z|^4/2$.
As $\mathfrak p(z)=O(|z|^4)$ and $\|\mathfrak h(z)\|_V\le C|z|^2$,
\eqref{local:state-coordinates} and \eqref{det:stable-dissipation}
give the norm equivalences in \eqref{local:state-energy}.

Finally, since $\mathfrak p$ and $\mathfrak h$ are homogeneous
polynomials of degrees four and two, respectively,
\eqref{local:state-energy} and \eqref{local:stable-coefficients} give
\begin{align}\label{local:diffusion-bounds}
 \|D_z^2V_0\|+\|c_{\mathfrak h}\|_V
 +\sum_{j=1}^6\|G(z)e_j\|_V\le C .
\end{align}
Thus the It\^o corrections are bounded by $C\sigma^2$.
Moreover, by \eqref{det:stable-energy-form} and
\eqref{local:state-energy},
\begin{align*}
 \mathrm d\langle M\rangle_t
 =\sigma^2\sum_{j=1}^6
 \bigl|D_zV_0\,Q_ce_j+D_\psi V_0\,G(z)e_j\bigr|^2\,\mathrm dt\le C\sigma^2(|z|^2+\|\psi\|_V^2)\,\mathrm dt
 \le C\sigma^2V_0\,\mathrm dt .
\end{align*}
Combining the preceding estimates in the It\^o identity
gives \eqref{local:state-drift}.

\medskip
\noindent\emph{Step 2. Energy estimate for the tangent direction.}
Suppose $v\in\mathscr C_\kappa$ with $0<\kappa\le1$.
Applying It\^o's formula to $\mathsf E_s(r_t)$ along the last
equation in \eqref{local:tangent-chart}, we obtain
\begin{align*}
 \mathrm d\mathsf E_s(r)
 &=D\mathsf E_s(r)(\mathcal L_\varepsilon^s r+D_\psi N_s\,r
                              +D_zN_s\,\xi-\mathfrak g r)\,\mathrm dt\\*
 &\quad+\sigma^2\sum_{j=1}^6\mathsf E_s\bigl(D^2\mathfrak h[\xi,Q_ce_j]\bigr)\,\mathrm dt
       -\sigma\sum_{j=1}^6D\mathsf E_s(r)D^2\mathfrak h[\xi,Q_ce_j]\,\mathrm dW_t^j .
\end{align*}
Since $\langle \xi,\mathbb J\xi\rangle=0$, \eqref{local:chart-drifts},
\eqref{local:chart-bounds} and \eqref{local:cone-bounds} give
\begin{align*}
 |\mathfrak g|
 \le C\bigl(|z|^2+\|\psi\|_V+(|z|+\|\psi\|_V)\|r\|_V\bigr)\le C\delta .
\end{align*}
Thus \eqref{local:graph-remainder} yields
\begin{align*}
 \|D_\psi N_s\,r-\mathfrak g r\|_H\le C\delta\|r\|_V,\qquad
 \|D_zN_s\,\xi\|_H\le C(|z|^2+\|\psi\|_V).
\end{align*}
By \eqref{det:stable-dissipation} and Young's inequality,
\begin{align*}
 D\mathsf E_s(r)(\mathcal L_\varepsilon^s r+D_\psi N_s\,r+D_zN_s\,\xi-\mathfrak g r)
 &\le -\nu_\varepsilon\|\Delta r\|_H^2
      +C\|\Delta r\|_H\bigl(\delta\|r\|_V+|z|^2+\|\psi\|_V\bigr)\\*
 &\le -\mathsf{c}\|\Delta r\|_H^2+C\bigl(|z|^4+\|\psi\|_V^2\bigr)
\end{align*}
for $\delta$ sufficiently small. Since $|\xi|=1$ and $D^2\mathfrak h$
is constant, the It\^o correction is bounded by $C\sigma^2$.
As $\|\psi\|_V^2\le C\|\Delta\psi\|_H^2$, we may choose $k_r>0$
small enough to absorb $Ck_r(|z|^4+\|\psi\|_V^2)$ into the dissipation
in \eqref{local:state-drift}. Adding $k_r$ times the It\^o identity for
$\mathsf E_s(r)$ to \eqref{local:state-drift} then gives the first inequality in
\eqref{growth:Z-energy} with
\begin{align*}
 \mathrm d\widetilde M_t
 =\mathrm dM_t-\sigma k_r\sum_{j=1}^6
 D\mathsf E_s(r)D^2\mathfrak h[\xi,Q_ce_j]\,\mathrm dW_t^j .
\end{align*}
By \eqref{local:state-drift} and \eqref{local:cone-bounds},
\begin{equation*}
 \mathrm d\langle\widetilde M\rangle_t
 \le 2\,\mathrm d\langle M\rangle_t+C\sigma^2\|r\|_V^2\,\mathrm dt
 \le C\sigma^2\,\mathrm dt .\qedhere
\end{equation*}
\end{proof}

\medskip
Theorem~\ref{co:stationary-selection} gives stationary
concentration in every fixed neighborhood of $w_\varepsilon$.
However, the entrance estimate in
Theorem~\ref{thm:finite-palette-center-preparation} requires
initial states in a shrinking neighborhood of radius
$d\sigma^{1/4}$. We first use the local quartic dissipation
in \eqref{local:state-drift} to establish stationary
concentration at this scale. We then combine the entrance
estimate with the persistence of the center cone in
Lemma~\ref{lgx:rcr:cone} to prove concentration of the
stationary tangent direction.

\begin{proposition}\label{prop:stationary-concentration}
Let $\widehat\mu_\sigma$ be the invariant measure of the
projective process in Theorem~\ref{lgx:frequency-moments}
and let $\mu_\sigma$ be its first marginal.
Then the following estimates hold.
\begin{enumerate}[label=\textup{(\roman*)}]
\item
For every $d>0$ and $0<\eta<1/2$, there exist $\mathsf{c},C>0$ such that,
for all sufficiently small $\sigma>0$,
\begin{align}\label{lgx:lg:fixed-shrink}
 \mu_\sigma\{\|w-w_\varepsilon\|_{H^4}>d\sigma^\eta\}
 \le C\exp(-\mathsf{c}/\sigma^{2-4\eta}).
\end{align}
\item
For each fixed $\kappa>0$ there exist $\mathsf{c},C>0$ such that, for all
sufficiently small $\sigma>0$,
\begin{align}\label{eq:stationary-cone-tail}
 \widehat\mu_\sigma\{(w,[p]):p\notin\mathscr C_\kappa\}
 \le C\mathrm{e}^{-\mathsf{c}/\sigma}.
\end{align}
\end{enumerate}
\end{proposition}

\begin{proof}
\emph{Step 1. Concentration of the state on shrinking neighborhoods.}
Let $\mathbb V(x)=\exp(\theta x^2/\sigma^2)$ with $\theta>0$
to be chosen. Applying It\^o's formula to $\mathbb V(V_0)$,
with $M_t$ as in \eqref{local:state-drift}, we obtain
\begin{align*}
 \frac{\mathrm d\mathbb V(V_0)}{\mathbb V(V_0)}
 =\frac{2\theta V_0}{\sigma^2}\,\mathrm dV_0+
 \left(\frac{\theta}{\sigma^2}
       +\frac{2\theta^2V_0^2}{\sigma^4}\right)
 \mathrm d\langle M\rangle_t .
\end{align*}
On a small $V$-ball about $w_\varepsilon$, \eqref{local:state-energy}
and Poincar\'e's inequality give
\begin{align*}
 V_0^2\le C(|z|^4+\|\psi\|_V^4)\le C(|z|^4+\|\Delta\psi\|_H^2).
\end{align*}
Hence \eqref{local:state-drift} yields
\begin{align*}
 \frac{\mathrm d\mathbb V(V_0)}{\mathbb V(V_0)}
 \le \left[-\theta(\mathsf{c}-C\theta)\frac{V_0^3}{\sigma^2}+C\theta V_0\right]\mathrm dt
      +\frac{2\theta V_0}{\sigma^2}\,\mathrm dM_t .
\end{align*}
Fix $\theta>0$ so that $C\theta\le \mathsf{c}/2$. Since
$\sup_{x\ge0}(1+C\theta x-\mathsf{c}\theta x^3/2)\mathrm{e}^{\theta x^2}<\infty$,
taking $x=V_0/\sigma$ gives
\begin{align}\label{eq:dvv0}
 \mathrm d\mathbb V(V_0)
 \le \bigl(C\sigma-\sigma\mathbb V(V_0)\bigr)\,\mathrm dt
     +\mathbb V'(V_0)\,\mathrm dM_t .
\end{align}
Take $w_0\sim\mu_\sigma$ independently of the future noise.
Since $\mu_\sigma(V)=1$ by \eqref{lgx:stationary-input}, the paths
are almost surely continuous in $V$. Write $V_0(w)=V_0(z,\psi)$
in the coordinates \eqref{local:state-coordinates}. With $\delta$
as in Lemma~\ref{lem:local-energy}, set
\begin{align*}
 \mathcal O_{\mathfrak a}
 =\{w\in V:\|w-w_\varepsilon\|_V<\delta,\ V_0(w)<\mathfrak a\},
 \qquad \tau=\inf\{t\ge0:w_t\notin\mathcal O_{\mathfrak a}\}.
\end{align*}
By \eqref{local:state-energy}, we may fix $\mathfrak a>0$
sufficiently small so that
\begin{align*}
 \overline{\mathcal O_{\mathfrak a}}^{\,V}
 \subset\{w\in V:\|w-w_\varepsilon\|_V<\delta\}.
\end{align*}
Consequently, $V_0(w_\tau)=\mathfrak a$ on
$\{0<\tau<\infty\}$.

To use stationarity, subtract the boundary value $\mathbb V(\mathfrak a)$.
Since $\{\tau>t\}\subset\{w_t\in\mathcal O_{\mathfrak a}\}$ and
$\mathbb V(V_0)\le\mathbb V(\mathfrak a)$ on $\mathcal O_{\mathfrak a}$,
\begin{align*}
 \mathbf 1_{\{w_0\in\mathcal O_{\mathfrak a}\}}
 \bigl(\mathbb V(V_0(w_{t\wedge\tau}))-\mathbb V(\mathfrak a)\bigr)&=\mathbf 1_{\{\tau>t\}}
 \bigl(\mathbb V(V_0(w_t))-\mathbb V(\mathfrak a)\bigr)\\*
 &\ge\mathbf 1_{\{w_t\in\mathcal O_{\mathfrak a}\}}
 \bigl(\mathbb V(V_0(w_t))-\mathbb V(\mathfrak a)\bigr).
\end{align*}
Since $\tau=0$ for $w_0\notin\mathcal O_{\mathfrak a}$, integrating \eqref{eq:dvv0} 
up to $t\wedge\tau$ gives the upper bound.
\begin{align*}
 0&\le\mathbb E_{\mu_\sigma}\!\left[
 \mathbf 1_{\{w_0\in\mathcal O_{\mathfrak a}\}}
 \bigl(\mathbb V(V_0(w_{t\wedge\tau}))-\mathbb V(V_0(w_0))\bigr)\right]\le C\sigma t-\sigma\mathbb E_{\mu_\sigma}
 \int_0^{t\wedge\tau}\mathbb V(V_0(w_s))\,\mathrm ds .
\end{align*}
Dividing by $\sigma t$ and letting
$t\downarrow0$, we obtain by dominated convergence
\begin{align*}
 \int_{\mathcal O_{\mathfrak a}}\mathbb V(V_0(w))\,\mathrm d\mu_\sigma(w)
 =\lim_{t\downarrow0}\mathbb E_{\mu_\sigma}
 \frac1t\int_0^{t\wedge\tau}\mathbb V(V_0(w_s))\,\mathrm ds\le C,
\end{align*}
since the time average is bounded by $\mathbb V(\mathfrak a)$
and converges almost surely to
$\mathbf 1_{\{w_0\in\mathcal O_{\mathfrak a}\}}\mathbb V(V_0(w_0))$.

The set $\mathcal O_{\mathfrak a}$ contains a fixed $V$-neighborhood
of $w_\varepsilon$. By \eqref{co:selection-main} with $T=0$ and $s=2$,
$\mu_\sigma(\mathcal O_{\mathfrak a}^c)\le C\mathrm{e}^{-\mathsf{c}/\sigma^2}$.
On $\mathcal O_{\mathfrak a}$, \eqref{local:state-energy} gives
$V_0^2\ge \mathsf{c}\|w-w_\varepsilon\|_V^4$. Thus for every $d>0$,
\begin{align*}
 \mu_\sigma\{\|w-w_\varepsilon\|_V>d\sigma^\eta\}
 \le C\mathrm{e}^{-\mathsf{c}/\sigma^2}+C\mathrm{e}^{-\mathsf{c} d^4/\sigma^{2-4\eta}} .
\end{align*}
Applying \eqref{co:local-smoothing} with $s=4$,
$w_*=w_\varepsilon$ and $z=z_\varepsilon$ from
\eqref{co:heat-convolution}, we obtain
\begin{align*}
\begin{aligned}
\left\|w_1-w_{\varepsilon}\right\|_{H^4} \leq C\left(\left\|w_0-w_{\varepsilon}\right\|_V+\left\|z_{\varepsilon}\right\|_{C\left([0,2] ; H^6\right)}\right) .
\end{aligned}
\end{align*}
By stationarity at time one and
$V\hookrightarrow H$, for some $\mathsf{c}_d>0$,
\begin{align*}
 \mu_\sigma\{\|w-w_\varepsilon\|_{H^4}>d\sigma^\eta\}
 &\le \mu_\sigma\{\|w-w_\varepsilon\|_V>\mathsf{c}_d\sigma^\eta\}+\mathbb P\{\|z_\varepsilon\|_{C([0,2];H^6)}>\mathsf{c}_d\sigma^\eta\}\\*
 &\le C\mathrm{e}^{-\mathsf{c}/\sigma^{2-4\eta}}+C\mathrm{e}^{-\mathsf{c}/\sigma^{2-2\eta}} .
\end{align*}
Indeed, the $H^6$ and $H^3$ norms are equivalent on the fixed
Fourier support of $z_\varepsilon$, and
$\sigma^2=o(\sigma^{2\eta})$ allows us to apply
\eqref{co:Gaussian-tube}. This proves \eqref{lgx:lg:fixed-shrink}.

\medskip
\noindent\emph{Step 2. Concentration of the tangent direction in the center cone.}
By \eqref{lgx:rcr:cone-definition}, membership in $\mathscr C_\kappa$
depends only on the projective class of a nonzero vector.
Take $(w_0,[p_0])\sim\widehat\mu_\sigma$ independently of the future
noise and let $d,p_*,t_\sigma$ be as in
Theorem~\ref{thm:finite-palette-center-preparation}. By stationarity,
\begin{align*}
 \mathbb P\{p_0\notin\mathscr C_\kappa,\ p_{t_\sigma}\in\mathscr C_\kappa\}
 =\mathbb P\{p_0\in\mathscr C_\kappa,\ p_{t_\sigma}\notin\mathscr C_\kappa\}.
\end{align*}
Conditioning on $(w_0,[p_0])$ and using the uniformity in the
initial direction in Theorem~\ref{thm:finite-palette-center-preparation},
we obtain
\begin{align*}
 \mathbb P\{p_0\notin\mathscr C_\kappa,\ p_{t_\sigma}\in\mathscr C_\kappa\}
 &\quad\ge p_*\mathbb P\{p_0\notin\mathscr C_\kappa,\,
                  \|w_0-w_\varepsilon\|_{H^4}\le d\sigma^{1/4}\}\\*
 &\quad\ge p_*\bigl(\mathbb P\{p_0\notin\mathscr C_\kappa\}-C\mathrm{e}^{-\mathsf{c}/\sigma}\bigr)
\end{align*}
by \eqref{lgx:lg:fixed-shrink} from Step~1 with $\eta=1/4$, since the first
marginal of $\widehat\mu_\sigma$ is $\mu_\sigma$ by
Theorem~\ref{lgx:frequency-moments}.
Let $\delta>0$ be as in Lemma~\ref{lgx:rcr:cone}. By that lemma
and \eqref{co:selection-main} with $s=2$,
\begin{align*}
 \mathbb P\{p_0\in\mathscr C_\kappa,\ p_{t_\sigma}\notin\mathscr C_\kappa\}
 &\le\mathbb P_{\mu_\sigma}\left\{\sup_{0\le t\le t_\sigma}
              \|w_t-w_\varepsilon\|_V>\delta\right\}\\*
 &\le C(1+t_\sigma)\mathrm{e}^{-\mathsf{c}/\sigma^2}.
\end{align*}
Combining these bounds and using $t_\sigma\le C\ell_\sigma^2$ yields
\begin{align*}
 \widehat\mu_\sigma\{p\notin\mathscr C_\kappa\}
 \le C\mathrm{e}^{-\mathsf{c}/\sigma}+Cp_*^{-1}(1+t_\sigma)\mathrm{e}^{-\mathsf{c}/\sigma^2}
 \le C'\mathrm{e}^{-\mathsf{c}'/\sigma}.
\end{align*}
\end{proof}

\subsection{Averaging of the stationary growth rate}\label{sec:hopf-averaging}

We now justify the averaging in Section~\ref{sec:hopf-scaling}
for the stationary growth rate. The linear center dynamics induce the same
fast rotation on the rescaled state and the tangent direction.
This rotation preserves their relative angle, so we can work
directly with the joint occupation measures of the unrotated
center coordinate $X^\sigma$ in \eqref{local:scaling} and the
direction $[\xi]$ in \eqref{local:tangent-coordinates}.

\begin{theorem}\label{lgx:lg:local-growth}
Let $\mathbf G$ be given by \eqref{eq:g-vorticity} at $\nu=\nu_\varepsilon$
and let $\Lambda_*$ be as in \eqref{lgx:lg:positive-margin}. If $|b|/a$ is
sufficiently large, then
\begin{align}\label{lgx:lg:local-conclusion}
 \lim_{\sigma\downarrow0}\frac1\sigma\int\mathbf G\,\mathrm d\widehat\mu_\sigma
 =\Lambda_*>0.
\end{align}
\end{theorem}

\begin{proof}
The proof is divided into five steps.

\emph{Step 1. Reduction to the growth of the center component.}
Take $(w_0,[p_0])\sim\widehat\mu_\sigma$ independently of the future
noise, choose a measurable unit representative $p_0$ and set
$v_t=U(t,0)p_0$, $p_t=v_t/\|v_t\|_H$. By stationarity,
\begin{align}\label{local:stationary-average}
 \frac1\sigma\int\mathbf G\,\mathrm d\widehat\mu_\sigma
 =\frac1{\sigma T}\mathbb E\int_0^T \mathbf G(w_t,p_t)\,\mathrm dt .
\end{align}
We take $T=\sigma^{-2}$ so that 
\begin{align}\label{eq:sigmaT}
      (\sigma T)^{-1}=\sigma \quad \text{ and } \sigma^2T=1.
\end{align}
The first identity makes bounded endpoint terms
negligible, and the second gives a uniform bound in the rescaled
energy estimate below.

Fix $0<\kappa\le1$ and choose $\delta>0$ so that
Lemma~\ref{lgx:rcr:cone} and \eqref{growth:Z-energy} apply whenever
$\|w-w_\varepsilon\|_V\le\delta$. Set
$\tau=\inf\{t\ge0:\|w_t-w_\varepsilon\|_V\ge\delta\}$ if
$p_0\in\mathscr C_\kappa$ and $\tau=0$ otherwise.
By \eqref{eq:stationary-cone-tail},
\eqref{co:selection-main} and the embedding $H^2\hookrightarrow V$,
\begin{align}\label{local:exit-probability}
 \mathbb P\{\tau\le T\}\le C\mathrm{e}^{-\mathsf{c}/\sigma}
       +C(1+T)\mathrm{e}^{-\mathsf{c}/\sigma^2}\le C\mathrm{e}^{-\mathsf{c}'/\sigma}.
\end{align}
Besides,
$\|\mathbf G\|_{L^2(\widehat\mu_\sigma)}\le C\ell_\sigma^2$ by \eqref{eq:g-domination} and \eqref{lgx:stationary-input}. Hence, by \eqref{local:exit-probability},
\begin{align}\label{local:post-exit-growth}
 \mathbb E\int_{T\wedge\tau}^T |\mathbf G(w_t,p_t)|\,\mathrm dt
 \le T\|\mathbf G\|_{L^2(\widehat\mu_\sigma)}
       \mathbb P\{\tau\le T\}^{1/2}=o(\sigma T).
\end{align}
All stopped identities below are taken on $\{\tau>0\}$, an event
determined by the initial pair, and extended by zero elsewhere.
By Lemma~\ref{lgx:rcr:cone}, $v_t\in\mathscr C_\kappa$ up to
$T\wedge\tau$. Thus \eqref{eq:additive-log},
\eqref{local:tangent-chart} and \eqref{local:cone-bounds} give
\begin{align*}
 \left|\int_0^{T\wedge\tau}
     \big(\mathbf G(w_t,p_t)-\mathfrak g_t\big)\,\mathrm dt\right|
 =\left|\left.\log\frac{\|v_t\|_H}{|\zeta_t|}\right|_{t=0}^{T\wedge\tau}\right|
 \le C .
\end{align*}
Combining this bound with \eqref{local:stationary-average} and
\eqref{local:post-exit-growth} gives
\begin{align}\label{local:signed-growth}
 \frac1\sigma\int\mathbf G\,\mathrm d\widehat\mu_\sigma
 =\frac1{\sigma T}\mathbb E\int_0^{T\wedge\tau}\mathfrak g_t\,\mathrm dt+o(1).
\end{align}

By \eqref{local:state-energy} and \eqref{local:cone-bounds},
$V_0+k_r\mathsf E_s(r)$ is bounded initially and remains nonnegative
up to $T\wedge\tau$ on $\{\tau>0\}$. By \eqref{growth:Z-energy},
\begin{align*}
 \mathbb E\langle\widetilde M\rangle_{T\wedge\tau}
 \le C\sigma^2T,\qquad \mathbb E\widetilde M_{T\wedge\tau}=0 .
\end{align*}
Integrating \eqref{growth:Z-energy} up to $T\wedge\tau$ and taking
expectations therefore yields
\begin{align}\label{local:stopped-dissipation}
 \mathbb E\int_0^{T\wedge\tau}
  (|z_t|^4+\|\Delta \psi_t\|_H^2+\|\Delta r_t\|_H^2)\,\mathrm dt
 \le C(1+\sigma^2T).
\end{align}
For $(z,\psi)$ in \eqref{local:state-coordinates} and $r$ in
\eqref{local:tangent-coordinates}, we use the scaling
\eqref{local:scaling} and suppress the superscript in $X^\sigma$.
In these coordinates,
\begin{align}\label{local:slow-variables}
 X_s=\frac{z_{s/\sigma}}{\sqrt\sigma},\qquad
 \eta_s=\frac{\psi_{s/\sigma}}{\sigma},\qquad
 \widetilde r_s=\frac{r_{s/\sigma}}{\sigma}.
\end{align}
For the stopped time average, write
\begin{align}\label{local:stopped-average}
 [h]_\sigma=\frac1{\sigma T}\mathbb E\int_0^{\sigma(T\wedge\tau)}h_s\,\mathrm ds
 =\frac1T\mathbb E\int_0^{T\wedge\tau}h_{\sigma t}\,\mathrm dt .
\end{align}
Dividing \eqref{local:stopped-dissipation} by $\sigma^2T$, using
\eqref{local:slow-variables}--\eqref{local:stopped-average} and
applying Poincar\'e's inequality and \eqref{eq:sigmaT} give
\begin{align}\label{local:scaled-energy}
 [|X|^4+\|\eta\|_V^2+\|\widetilde r\|_V^2]_\sigma
 \le C\Big(1+\frac1{\sigma^2T}\Big)\le C.
\end{align}

\medskip
\noindent\emph{Step 2. Simultaneous rotation of the state and the tangent.}
Below, $X,\eta,\widetilde r$ denote the variables in
\eqref{local:slow-variables} at time $s$, while $z,\psi,r,\xi,\mathfrak g$
are evaluated at time $s/\sigma$. Applying \eqref{local:scaling} to
\eqref{local:stable-SDE} and \eqref{local:tangent-chart} and using
\eqref{local:scaled-center}, we obtain
\begin{align}\label{local:raw-slow}
 \begin{split}
 \mathrm dX&=\big(\sigma^{-1}\gamma_\varepsilon\mathbb JX+f_3(X)+\mathsf M(\eta)X+e_X\big)\,\mathrm ds
           +Q_c\,\mathrm d\widetilde W_s,\\
 \mathrm d\xi&=\big(\sigma^{-1}\gamma_\varepsilon\mathbb J\xi+
       \Pi_\xi^{\perp}(Df_3(X)\xi+\mathsf M(\eta)\xi+e_\xi)\big)\,\mathrm ds,\\
 \mathrm d\eta&=(\sigma^{-1}\mathcal L_\varepsilon^s\eta+e_\eta)\,\mathrm ds
                  +\sigma^{-1/2}G(z)\,\mathrm d\widetilde W_s,\\
 \mathfrak g/\sigma&=\langle \xi,Df_3(X)\xi+\mathsf M(\eta)\xi+e_\xi\rangle.
 \end{split}
\end{align}
Here $G,N_s,c_{\mathfrak h}$ are given by \eqref{local:stable-coefficients} and
\begin{align}\label{local:scaled-errors}
 e_X=\sqrt\sigma R(X,\eta),\qquad
 e_\xi=\sigma^{-1}(D_zR\,\xi+D_\psi F\,r),\qquad
 e_\eta=\sigma^{-2}N_s(z,\psi)+c_{\mathfrak h}.
\end{align}
Applying \eqref{local:chart-bounds} and \eqref{local:graph-remainder}
to \eqref{local:scaled-errors} with $z=\sqrt\sigma X$, $\psi=\sigma\eta$
and $r=\sigma\widetilde r$ gives
\begin{align*}
 |e_X|&\le C\sqrt\sigma(|X|^2\|\eta\|_V+\|\eta\|_V^2),\\*
 |e_\xi|&\le C\sqrt\sigma|X|(\|\eta\|_V+\|\widetilde r\|_V)
                +C\sigma(|X|^2+\|\eta\|_V)\|\widetilde r\|_V,\\*
 \|e_\eta\|_H&\le C\sigma^{-1/2}(|X|^3+|X|\|\eta\|_V)
                           +C(1+\|\eta\|_V^2).
\end{align*}
H\"older's inequality and \eqref{local:scaled-energy} thus give
\begin{align}\label{local:matrix-error}
 [|e_X|+|e_\xi|+\sigma\|e_\eta\|_H]_\sigma\le C\sqrt\sigma .
\end{align}
Hence $e_X$ and $e_\xi$ vanish in absolute mean, while $\mathsf M(\eta)$
enters both equations at order one.

The fast rotation in \eqref{local:raw-slow} acts on the pair by
$(X,\xi)\mapsto(\mathrm{e}^{\theta_s\mathbb J}X,\mathrm{e}^{\theta_s\mathbb J}\xi)$, where $\theta_s=\frac{\gamma_\varepsilon s}{\sigma}$ as in \eqref{eq:theta_s}.
We prove that this rotation preserves every limiting occupation measure.
Using \eqref{local:stopped-average}, define the occupation measure
$\mathbb M_\sigma$ on $\mathbb R^2\times\mathsf P(\mathbb R^2)$ by
\begin{align}\label{local:occupation-measure}
 \mathbb M_\sigma(\varphi)=[\varphi(X,[\xi])]_\sigma. 
\end{align}
By \eqref{local:exit-probability} and \eqref{local:scaled-energy},
\begin{align*}
 0\le1-\mathbb M_\sigma(1)
  =T^{-1}\mathbb E(T-\tau)^+\le C\mathrm{e}^{-\mathsf{c}/\sigma},\qquad
 \mathbb M_\sigma\{|X|>R\}\le CR^{-4}.
\end{align*}
Thus $\{\mathbb M_\sigma\}$ is tight and we fix a subsequence along which $\mathbb M_\sigma\Rightarrow\mathbb M$.
For $\varphi\in C_c^\infty(\mathbb R^2\times\mathsf P(\mathbb R^2))$,
we use its even lift to unit vectors $\xi$. Applying It\^o's formula
to $\sigma\varphi(X,\xi)$ in \eqref{local:raw-slow}, taking expectations
and dividing by $\sigma T$, we obtain
\begin{align*}
 \gamma_\varepsilon
 \left|[(\mathbb JX\cdot D_X+\mathbb J\xi\cdot D_\xi)\varphi]_\sigma\right|
 &\le 2\sigma^2\|\varphi\|_\infty+
 C_\varphi\sigma[1+\|\eta\|_V+|e_X|+|e_\xi|]_\sigma\le C_\varphi\sigma
\end{align*}
by \eqref{local:scaled-energy} and \eqref{local:matrix-error}.
As $\gamma_\varepsilon>0$ is fixed, passage to the limit gives
\begin{align*}
 \int(\mathbb JX\cdot D_X+\mathbb J\xi\cdot D_\xi)\varphi\,\mathrm d\mathbb M=0 .
\end{align*}
Applying this identity to $(X,\xi)\mapsto
\varphi(\mathrm{e}^{\theta\mathbb J}X,\mathrm{e}^{\theta\mathbb J}\xi)$ yields
\begin{align}\label{local:rotation-invariance}
 \frac{\mathrm d}{\mathrm d\theta}
 \int\varphi(\mathrm{e}^{\theta\mathbb J}X,\mathrm{e}^{\theta\mathbb J}\xi)\,\mathrm d\mathbb M=0 .
\end{align}

\medskip
\noindent\emph{Step 3. Averaging the stable fluctuation.}
Recall the rescaled stable component $\eta_s=\psi_{s/\sigma}/\sigma$
from \eqref{local:slow-variables} and the matrix $\mathsf M(\eta_s)$
from \eqref{local:chart-drifts}. For each test function $\varphi$
as in Step~2 invariant under simultaneous rotations, we claim that
\begin{align}\label{local:stable-zero}
 \begin{aligned}
 [\mathsf M(\eta)X\cdot D_X\varphi+
   \Pi_\xi^\perp\mathsf M(\eta)\xi\cdot D_\xi\varphi]_\sigma
   &=O_\varphi(\sqrt\sigma),\\
 [\langle \xi,\mathsf M(\eta)\xi\rangle]_\sigma&=O(\sqrt\sigma).
 \end{aligned}
\end{align}
The moment estimate \eqref{local:scaled-energy} alone gives an
$O(1)$ bound. To estimate the signed averages in
\eqref{local:stable-zero}, we integrate along the fast linear flow
in \eqref{local:raw-slow}.
For $\mathbf A\in\mathbb R^{2\times2}$, let $L(X,\xi,\mathbf A)$ denote either
of the expressions
\begin{align}\label{local:coupling-observables}
 \mathbf A X\cdot D_X\varphi+\Pi_\xi^\perp\mathbf A \xi\cdot D_\xi\varphi,
 \qquad \langle \xi,\mathbf A \xi\rangle .
\end{align}
Both expressions are linear in $\mathbf A$ and satisfy
\begin{align}\label{local:rotation-identity}
 L(\mathrm{e}^{\theta\mathbb J}X,\mathrm{e}^{\theta\mathbb J}\xi,\mathbf A)
 =L(X,\xi,\mathrm{e}^{-\theta\mathbb J}\mathbf A \mathrm{e}^{\theta\mathbb J}).
\end{align}
Define
\begin{align}\label{local:stable-corrector}
 \mathsf K h=\int_0^\infty \mathrm{e}^{-\gamma_\varepsilon t\mathbb J}
      \mathsf M(\mathrm{e}^{t\mathcal L_\varepsilon^s}h)\mathrm{e}^{\gamma_\varepsilon t\mathbb J}\,\mathrm dt,
 \qquad h\in E_\varepsilon^s.
\end{align}
Since $\|\mathsf M(h)\|\le C\|h\|_H$ by \eqref{local:chart-bounds},
exponential decay in \eqref{eq:ktau} gives
$\|\mathsf K h\|\le C\|h\|_H$. By \eqref{local:rotation-identity}
and \eqref{local:stable-corrector},
\begin{align*}
 L(\mathrm{e}^{\gamma_\varepsilon t\mathbb J}X,\mathrm{e}^{\gamma_\varepsilon t\mathbb J}\xi,
              \mathsf K \mathrm{e}^{t\mathcal L_\varepsilon^s}h)=\int_t^\infty
 L(X,\xi,\mathrm{e}^{-\gamma_\varepsilon u\mathbb J}
           \mathsf M(\mathrm{e}^{u\mathcal L_\varepsilon^s}h)\mathrm{e}^{\gamma_\varepsilon u\mathbb J})\,\mathrm du .
\end{align*}
Differentiating at $t=0$ for $h\in D(\mathcal L_\varepsilon^s)$ gives
\begin{align}\label{local:corrector-identity}
 \gamma_\varepsilon(\mathbb JX\cdot D_X+\mathbb J\xi\cdot D_\xi)
        L(X,\xi,\mathsf K h)
       +L(X,\xi,\mathsf K\mathcal L_\varepsilon^s h)
       =-L(X,\xi,\mathsf M(h)).
\end{align}

In view of \eqref{local:slow-variables} and \eqref{local:stopped-dissipation},
\begin{align*}
 \mathbb E\int_0^{\sigma(T\wedge\tau)}\|\Delta\eta_s\|_H^2\,\mathrm ds
 =\frac1\sigma\mathbb E\int_0^{T\wedge\tau}\|\Delta\psi_t\|_H^2\,\mathrm dt
 \le\frac C\sigma(1+\sigma^2T)<\infty .
\end{align*}
Applying It\^o's formula to $\sigma L(X,\xi,\mathsf K\eta)$
along \eqref{local:raw-slow} and using \eqref{local:corrector-identity}
and the linearity of $L$ in its third argument, we obtain
\begin{align}\label{local:corrector-ito}
 \begin{aligned}
  \mathrm d(\sigma L)
  &=\big(-L(X,\xi,\mathsf M(\eta))
     +\sigma D_XL[f_3(X)+\mathsf M(\eta)X+e_X]\big)\,\mathrm ds\\
  &\quad+\sigma\big(D_\xi L[\Pi_\xi^\perp(Df_3(X)\xi+\mathsf M(\eta)\xi+e_\xi)]
     +L(X,\xi,\mathsf K e_\eta)\big)\,\mathrm ds\\
  &\quad+\left(\tfrac{\sigma}{2}Q_cQ_c^*:D_X^2L
     +\sqrt\sigma\sum_{j=1}^6 D_XL(X,\xi,\mathsf K G(z)e_j)[Q_c e_j]\right)\mathrm ds\\
  &\quad+\sum_{j=1}^6\big(\sigma D_XL[Q_c e_j]
     +\sqrt\sigma L(X,\xi,\mathsf K G(z)e_j)\big)\,\mathrm d\widetilde W_s^j,
 \end{aligned}
\end{align}
where $L$ and its derivatives are evaluated at $(X,\xi,\mathsf K\eta)$
unless otherwise indicated.
By \eqref{local:coupling-observables} and the compact support of $\varphi$,
\begin{align*}
 |L(X,\xi,\mathbf A)|+\|D_\xi L(X,\xi,\mathbf A)\|
 +(1+|X|)\|D_XL(X,\xi,\mathbf A)\|+\|D_X^2L(X,\xi,\mathbf A)\|
 \le C\|\mathbf A\|.
\end{align*}
By \eqref{local:state-energy}, \eqref{local:diffusion-bounds} and
\eqref{local:slow-variables}, for $0\le s\le\sigma(T\wedge\tau)$,
\begin{align*}
 \sum_{j=1}^6\|G(z)e_j\|_H\le C,\qquad
 \sigma\|\eta_s\|_V=\|\psi_{s/\sigma}\|_V\le C .
\end{align*}
Together with $\|\mathsf K h\|+\|\mathsf M(h)\|\le C\|h\|_H$, this gives
\begin{align*}
 &\sigma\big|D_XL[f_3(X)+\mathsf M(\eta)X+e_X]\big|
 +\sigma\big|D_\xi L[\Pi_\xi^\perp(Df_3(X)\xi+\mathsf M(\eta)\xi+e_\xi)]\big|\\
 &\qquad\le C\sigma\|\eta\|_V(|X|^2+\|\eta\|_V)+C(|e_X|+|e_\xi|),\\
 &\sigma|L(X,\xi,\mathsf K e_\eta)|
 +\sigma|Q_cQ_c^*:D_X^2L|
 \le C\sigma(\|e_\eta\|_H+\|\eta\|_V),\\
 &\sqrt\sigma\sum_{j=1}^6
 |D_XL(X,\xi,\mathsf K G(z)e_j)[Q_c e_j]|\le C\sqrt\sigma .
\end{align*}
Moreover,
\begin{align*}
 \sigma|L|+\sum_{j=1}^6
 \big|\sigma D_XL[Q_c e_j]+\sqrt\sigma L(X,\xi,\mathsf K G(z)e_j)\big|
 \le C(\sigma\|\eta\|_V+\sqrt\sigma)\le C .
\end{align*}
Thus the stopped stochastic integral has zero expectation and
the endpoint contribution divided by $\sigma T$ is $O(\sigma)$ by
\eqref{eq:sigmaT}. Integrating \eqref{local:corrector-ito} up to
$\sigma(T\wedge\tau)$, taking expectations and dividing by $\sigma T$
as in \eqref{local:stopped-average}, we obtain
\begin{align*}
 \big|[L(X,\xi,\mathsf M(\eta))]_\sigma\big|
 &\le C\sqrt\sigma+C[|e_X|+|e_\xi|+\sigma\|e_\eta\|_H]_\sigma
      +C\sigma[\|\eta\|_V(1+|X|^2+\|\eta\|_V)]_\sigma\\
 &\le C\sqrt\sigma+C\sigma[1+|X|^4+\|\eta\|_V^2]_\sigma
 \le C\sqrt\sigma
\end{align*}
by \eqref{local:scaled-energy} and \eqref{local:matrix-error}.
This proves \eqref{local:stable-zero}.

\medskip
\noindent\emph{Step 4. Averaging the generator and the growth rate.}
For a rotation-invariant $\varphi$ as in Step~3,
$(\mathbb JX\cdot D_X+\mathbb J\xi\cdot D_\xi)\varphi=0$.
Applying It\^o's formula to $\varphi(X,\xi)$ in \eqref{local:raw-slow}
and dividing the expected
increment by $\sigma T$ gives a boundary term of order $O_\varphi(\sigma)$.
By \eqref{local:matrix-error} and \eqref{local:stable-zero},
\begin{align}\label{growth:unaveraged-balance}
 \left[f_3(X)\cdot D_X\varphi+
 \Pi_\xi^\perp Df_3(X)\xi\cdot D_\xi\varphi+
 \tfrac12 Q_cQ_c^*:D_X^2\varphi\right]_\sigma
 =O_\varphi(\sqrt\sigma).
\end{align}
The integrand is continuous and compactly supported, so by
\eqref{local:occupation-measure} we may pass
to the weak limit. By \eqref{local:rotation-invariance} we may then
replace $(X,\xi)$ by $(\mathrm{e}^{\theta\mathbb J}X,\mathrm{e}^{\theta\mathbb J}\xi)$.
Since $\varphi$ is invariant under this rotation, the drift and
covariance acting on its $X$ variable become
\begin{align*}
 \mathrm{e}^{-\theta\mathbb J}f_3(\mathrm{e}^{\theta\mathbb J}X),\qquad
 \mathrm{e}^{-\theta\mathbb J}Q_cQ_c^*\mathrm{e}^{\theta\mathbb J}.
\end{align*}
These are precisely the coefficients averaged in
\eqref{local:rotation-average} and \eqref{local:rotating-covariance}.
For the tangent term, differentiating \eqref{local:rotation-average} gives
\begin{align}\label{growth:averaged-jacobian}
 \int_0^{2\pi} \mathrm{e}^{-\theta\mathbb J}Df_3(\mathrm{e}^{\theta\mathbb J}X)
            \mathrm{e}^{\theta\mathbb J}\,\frac{\mathrm d\theta}{2\pi}=D\bar f(X).
\end{align}
Averaging the limit of \eqref{growth:unaveraged-balance} in $\theta$
therefore yields
\begin{align}\label{growth:planar-generator}
 \int\left(\bar f(X)\cdot D_X\varphi+\Pi_\xi^{\perp}D\bar f(X)\xi\cdot D_\xi\varphi+
                  \tfrac12s_Q^2\Delta_X\varphi\right)\,\mathrm d\mathbb M=0, 
\end{align}
where $\Delta_X=\partial_{X_1}^2+\partial_{X_2}^2$ denotes
the Laplacian in the center variable $X=(X_1,X_2)$,
with $\xi$ held fixed.

For the growth rate, \eqref{local:signed-growth},
\eqref{local:stopped-average} and \eqref{local:raw-slow} give
\begin{align*}
 \frac1\sigma\int\mathbf G\,\mathrm d\widehat\mu_\sigma
 =\big[\langle \xi,Df_3(X)\xi+\mathsf M(\eta)\xi+e_\xi\rangle\big]_\sigma+o(1)=\big[\langle \xi,Df_3(X)\xi\rangle\big]_\sigma+o(1)
\end{align*}
by \eqref{local:matrix-error} and \eqref{local:stable-zero}.
Since $\|Df_3(X)\|\le C|X|^2$, the estimate
$[|X|^2\mathbf 1_{\{|X|>R\}}]_\sigma\le CR^{-2}$ from
\eqref{local:scaled-energy} gives uniform integrability. Passing to
the limit along the same subsequence and using
\eqref{local:rotation-invariance} and \eqref{growth:averaged-jacobian}
to average over rotations, we obtain
\begin{align}\label{growth:stationary-planar-mean}
 \lim_{\sigma\downarrow0}\frac1\sigma\int\mathbf G\,\mathrm d\widehat\mu_\sigma
 =\int\langle \xi,Df_3(X)\xi\rangle\,\mathrm d\mathbb M
 =\int\langle \xi,D\bar f(X)\xi\rangle\,\mathrm d\mathbb M.
\end{align}

\noindent\emph{Step 5. The radius and the relative angle.}
Since $\bar f$ commutes with rotations, the last integrand in
\eqref{growth:stationary-planar-mean} depends only on the radius
and the relative angle. We first show that $\mathbb M\{X=0\}=0$.
Take $\varphi(X,\xi)=|X|^2\chi(|X|^2/R^2)$ in
\eqref{growth:planar-generator}, with $\chi\in C_c^\infty(\mathbb R)$
equal to one near zero. As $R\downarrow0$,
\begin{align*}
 \|\bar f\cdot D_X\varphi\|_\infty\le CR^4,\qquad
 \|\Delta_X\varphi\|_\infty\le C,\qquad
 \Delta_X\varphi\longrightarrow4\mathbf 1_{\{X=0\}} .
\end{align*}
Dominated convergence gives $2s_Q^2\mathbb M\{X=0\}=0$, whence
$\mathbb M\{X=0\}=0$ by \eqref{lgx:lg:effective-sigma}.

For $X\ne0$, put $u=|X|$ and $\phi=\arg \xi-\arg X\bmod\pi$.
Every smooth compactly supported function on the cylinder
$(0,\infty)\times(\mathbb R/\pi\mathbb Z)$ lifts to an admissible
rotation-invariant test function of $(X,[\xi])$. On these functions,
\begin{align*}
 \Delta_X=\partial_u^2+u^{-1}\partial_u+u^{-2}\partial_\phi^2,\qquad
 \bar f(X)\cdot D_X=-au^3\partial_u-bu^2\partial_\phi.
\end{align*}
By the formula for $\bar f$ in \eqref{growth:limiting-hopf},
\begin{align}\label{growth:polar-jacobian}
 \begin{aligned}
  D\bar f(X)\xi&=(-aI+b\mathbb J)
             \big(u^2\xi+2\langle X,\xi\rangle X\big),\\
  \langle\mathbb J\xi,D\bar f(X)\xi\rangle-bu^2
  &=2u^2(a\sin\phi\cos\phi+b\cos^2\phi).
 \end{aligned}
\end{align}
Thus \eqref{growth:planar-generator} becomes the stationary equation for
\begin{align}\label{growth:polar-diffusion}
 \begin{aligned}
  \mathrm du&=\big(-a u^3+s_Q^2/(2u)\big)\,\mathrm ds+s_Q\,\mathrm dB_s^1,\\
  \mathrm d\phi&=2u^2(a\sin\phi\cos\phi+b\cos^2\phi)\,\mathrm ds
                                     -s_Q u^{-1}\,\mathrm dB_s^2,
 \end{aligned}
\end{align}
where $B^1,B^2$ are independent standard Brownian motions.

The coefficients of \eqref{growth:polar-diffusion} are smooth
on the cylinder. Moreover, It\^o's formula gives
\begin{align*}
 \mathrm d(u^2-\log u)
 =(-2au^4+au^2+2s_Q^2)\,\mathrm ds
   +s_Q(2u-u^{-1})\,\mathrm dB_s^1 .
\end{align*}
Since $u^2-\log u$ tends to infinity at both endpoints
and its drift is bounded above, the diffusion is nonexplosive.
Consequently, the associated martingale problem is well posed.

Let $\widetilde\nu$ be the image of $\mathbb M$ under
$(X,[\xi])\mapsto(u,\phi)$. By \eqref{growth:planar-generator},
$\widetilde\nu$ satisfies the stationary equation for
\eqref{growth:polar-diffusion} on smooth compactly supported test
functions. By $C^2$ approximation with supports in a common compact
set and addition of constants, the identity extends to all $C^2$
functions constant outside a compact set. This class is closed
under $C^2$ compositions and is uniformly dense among continuous
functions with a limit at infinity. The diffusion operator satisfies
the minimum principle. Hence Echeverr\'ia's criterion
\cite[Section~1]{Echeverria} implies that $\widetilde\nu$ is invariant.

By \cite[(8)--(9)]{Baxendale}, $\widetilde\nu$ is the unique invariant
probability measure for the planar radius and relative angle at
zero bifurcation parameter and noise amplitude $s_Q$.
It follows from \eqref{growth:polar-jacobian} and the
Furstenberg--Khasminskii formula \cite[(6)--(7)]{Baxendale} that
\begin{align*}
 \int\langle \xi,D\bar f(X)\xi\rangle\,\mathrm d\mathbb M
 =\int u^2\big[-a(1+2\cos^2\phi)+b\sin(2\phi)\big]\,\mathrm d\widetilde\nu
 =\Lambda_* .
\end{align*}
Since every subsequential limit in \eqref{growth:stationary-planar-mean}
has this value, \eqref{lgx:lg:positive-margin} proves
\eqref{lgx:lg:local-conclusion}.
\end{proof}

\subsection{Proof of the main results}\label{sec:main-proof}

\begin{proof}[Proof of Theorem~\ref{main:positivity}]
We divide the proof into two steps. 

\emph{Step 1. The exponent at viscosity $\nu_\varepsilon$.}
Choose $\beta>0$ and then $\alpha_0\in(0,1)$ sufficiently small
as in Theorems~\ref{dt:realization}, \ref{co:stationary-selection}
and~\ref{thm:finite-palette-center-preparation}.
Fix $0<\alpha<\alpha_0$ and an integer $m$ with $\alpha m\ge5$,
and let $Q$ be given by \eqref{frc:noise}.
Take $L_{\rm ret}=L_{\rm ret}(\alpha,m)$ from
Theorem~\ref{co:stationary-selection}.
Choose the family $(\nu_\varepsilon,w_\varepsilon,F_\varepsilon)$
in Theorem~\ref{dt:realization} with $R$ large enough to apply
Theorem~\ref{lgx:lg:local-growth}.
Theorems~\ref{co:stationary-selection} and
\ref{thm:finite-palette-center-preparation} give a common
$\varepsilon_0>0$ independent of $\sigma_{\rm ret}\ge L_{\rm ret}$.
Fix $0<\varepsilon<\varepsilon_0$ and $\sigma_{\rm ret}\ge L_{\rm ret}$.
By Theorem~\ref{co:stationary-selection}, for every $\sigma>0$,
\eqref{co:selected-equation} has a unique stationary probability
measure with full support in $H$.

We now show the dependence of the exponents on the viscosity.
As shown at the beginning of Section~\ref{sec:local-growth}, for each
$\sigma>0$ the limit in \eqref{eq:top-exponent} exists
$\mu_\sigma\otimes\mathbb P$-almost surely and is deterministic.
Combining \eqref{eq:operator-time-average-growth} with
Theorem~\ref{lgx:lg:local-growth}, we obtain
\begin{align}\label{eq:actual-time-average-growth}
 \lambda_{\rm top}(\nu_\varepsilon,\sigma)
 =\int\mathbf G\,\mathrm d\widehat\mu_\sigma
 =\sigma\Lambda_*(\nu_\varepsilon)+o(\sigma),
 \qquad \Lambda_*(\nu_\varepsilon)>0 .
\end{align}

\medskip
\noindent\emph{Step 2. Prescribing the viscosity.}
Fix $\nu>0$ and put $k=\nu/\nu_\varepsilon$. Let $w$ solve
\eqref{co:selected-equation} with noise amplitude $\sigma$.
Then $\widetilde W_t=k^{-1/2}W_{kt}$ is a standard Brownian motion
and $\widetilde w_t=kw_{kt}$ satisfies
\begin{align*}
 \mathrm d\widetilde w_t
 &=k^2\bigl(\nu_\varepsilon\Delta w_{kt}
            +\mathscr B(w_{kt},w_{kt})+F_\varepsilon\bigr)\,\mathrm dt
           +k^{3/2}\sigma Q\,\mathrm d\widetilde W_t\\*
 &=\bigl(\nu\Delta\widetilde w_t
          +\mathscr B(\widetilde w_t,\widetilde w_t)
          +k^2F_\varepsilon\bigr)\,\mathrm dt
           +k^{3/2}\sigma Q\,\mathrm d\widetilde W_t.
\end{align*}
Thus $\widetilde w$ solves \eqref{eq:proposed-ns} with noise amplitude
$k^{3/2}\sigma$. The rescaled equilibrium and force are
\begin{align}\label{eq:prescribed-viscosity}
 w_*(\varepsilon)=k w_\varepsilon,\qquad
 f_*(\varepsilon)=k^2 F_\varepsilon .
\end{align}
Since $\nu_\varepsilon>0$, Theorem~\ref{dt:realization} gives the
real analyticity of $\varepsilon\mapsto f_*(\varepsilon)$.
The homeomorphism $w\mapsto kw$ gives a bijection between the
stationary laws at $(\nu_\varepsilon,F_\varepsilon,\sigma)$
and at $(\nu,f_*,k^{3/2}\sigma)$, preserving full support.
Differentiating the rescaled flow with respect to its initial state gives
\begin{align*}
 D_{\widetilde w_0}\widetilde w_t
 =D_{\widetilde w_0}\bigl[k w_{kt}(\widetilde w_0/k)\bigr]
 =D_{w_0}w_{kt},\qquad w_0=\widetilde w_0/k.
\end{align*}
Hence the limit in \eqref{eq:top-exponent} at viscosity $\nu$
exists almost surely, is deterministic and satisfies
\begin{align*}
 \lambda_{\rm top}(\nu,k^{3/2}\sigma)
 =k\lambda_{\rm top}(\nu_\varepsilon,\sigma)
 \qquad\text{for every }\sigma>0.
\end{align*}
Replacing $\sigma$ by $k^{-3/2}\sigma$ and using
\eqref{eq:actual-time-average-growth}, we obtain
\begin{align*}
 \lambda_{\rm top}(\nu,\sigma)
 &=k\lambda_{\rm top}(\nu_\varepsilon,k^{-3/2}\sigma)\\
 &=\sigma\,\frac{\Lambda_*(\nu_\varepsilon)}{\sqrt k}+o(\sigma)
 \qquad\text{as }\sigma\downarrow0.
\end{align*}

The map $(w,[p])\mapsto(kw,[p])$ transports the stationary projective
law to viscosity $\nu$. Both terms in \eqref{eq:g-vorticity} scale by
$k$, so \eqref{eq:operator-time-average-growth} holds at viscosity~$\nu$.
To identify the coefficient at viscosity $\nu$, note that the
linearization at $w_*(\varepsilon)$ is $k\mathcal L_\varepsilon$.
Thus the center projection and coordinates are unchanged, as is
$s_Q$ in \eqref{lgx:lg:effective-sigma}.
Under $\widetilde z(t)=kz(kt)$ the cubic coefficient $-a+\mathrm{i}b$
in \eqref{dt:hopf-normal-form} becomes
$-\widetilde a+\mathrm{i}\widetilde b=(-a+\mathrm{i}b)/k$.
It follows from \eqref{lgx:lg:positive-margin} that
\begin{align*}
 \Lambda_*(\nu)
 =s_Q\sqrt{\widetilde a}\,
   \lambda_{\rm pl}(0,1,|\widetilde b|/\widetilde a,1)
 =\frac{\Lambda_*(\nu_\varepsilon)}{\sqrt k}>0 .
\end{align*}
This proves \eqref{eq:target}. 

To check the saturation condition of Part~I on $\mathbb T_\alpha^2$,
we add indices in $\mathbb Z^2$ whenever the corresponding physical
wavevectors $\boldsymbol\xi_{\boldsymbol k}=(\alpha k_1,k_2)$
are nonparallel and have unequal lengths, by \eqref{eq:quadratic-interaction}.
Both phases are forced at each index in \eqref{co:return-wavevectors},
and the construction in \eqref{co:saturation} generates every nonzero
Fourier index.
Since $\lambda_{\rm top}(\sigma)>0$ for all sufficiently small
$\sigma>0$, the SRB property and Pesin's entropy formula
follow from \cite[Theorem~A and Section~5.1]{PartI}.

\end{proof}

\begin{proof}[Proof of Corollary~\ref{main:uniform-viscosity}]
By \eqref{eq:prescribed-viscosity}, the force at unit viscosity is
$f_*(\varepsilon)=\nu_\varepsilon^{-2}F_\varepsilon$.
Thus the force at viscosity $\nu$ is $\nu^2 f_*(\varepsilon)$.
The scaling in Step~2 of the proof of Theorem~\ref{main:positivity}
gives $\lambda_{\rm top}(\nu,\sigma)=\nu\lambda_{\rm top}(1,\sigma/\nu^{3/2})$.
Hence, by \eqref{eq:target} at unit viscosity,
\begin{align*}
 \frac{\sqrt\nu}{\sigma}\lambda_{\rm top}(\nu,\sigma)
 =\frac{\lambda_{\rm top}(1,\sigma/\nu^{3/2})}{\sigma/\nu^{3/2}}
 \longrightarrow\Lambda_*(1)>0
 \qquad\text{as }\frac{\sigma}{\nu^{3/2}}\downarrow0 .
\end{align*}
Since the quotient depends only on $\sigma/\nu^{3/2}$,
\eqref{eq:uniform-viscosity-bound} follows with
$\mathsf c=\Lambda_*(1)/2$ and $\sigma_0>0$ sufficiently small.
The SRB property and Pesin's entropy formula now follow from
\cite[Theorem~A and Section~5.1]{PartI}. The sum of the positive
Lyapunov exponents, counted with multiplicity, is at least
$\lambda_{\rm top}(\nu,\sigma)$, which gives the entropy bound.
\end{proof}

\appendix

\section{Bilinear estimates and local smoothing}\label{hf:app:standard-estimates}

By the Biot--Savart estimate, the Sobolev product estimates and
$\operatorname{div}\mathcal K f=0$, the bilinear form
\eqref{eq:symmetrized-bilinear} satisfies
\begin{align}
 \|\mathscr B(f,g)\|_{H^{-r}}
 &\le C_r\|f\|_H\|g\|_H,\qquad 1<r<2,
 \label{in:weak-product}\\
 \|\mathscr B(f,g)\|_H
 &\le C\|f\|_{H^1}\|g\|_{H^1},\qquad
 \langle\mathscr B(f,f),f\rangle_H=0,
 \label{in:strong-product}\\
 \|\mathscr B(f,g)\|_{H^{a-1}}
 &\le C_a\|f\|_{H^a}\|g\|_{H^a},\qquad a>0.
 \label{in:sobolev-product}
\end{align}

\begin{lemma}[Local smoothing near an equilibrium]\label{in:local-smoothing}
Let $s\ge2$, let $w_*$ be a smooth equilibrium, and let
$z\in C([0,2];H^{s+2})$ with $z(0)=0$. Suppose $w=w_*+e+z$, where
\begin{align*}
 \partial_t e-\nu\Delta e
 =2\mathscr B(w_*,e+z)+\mathscr B(e+z,e+z).
\end{align*}
For sufficiently small $\epsilon=\|w_0-w_*\|_H+\|z\|_{C([0,2];H^{s+2})}$,
\begin{align}\label{co:local-smoothing}
 \sup_{1\le t\le2}\|w_t-w_*\|_{H^s}\le C_s\epsilon .
\end{align}
The threshold and $C_s$ are uniform for $\nu$ bounded away from zero
and $\|w_*\|_{H^{s+2}}$ bounded.
\end{lemma}

\begin{proof}
Testing the equation against $e$ and using incompressibility, we obtain
\begin{align*}
 \frac12\frac{\mathrm d}{\mathrm dt}\|e\|_H^2+\nu\|e\|_V^2
 \le C\bigl(\|e\|_H^2+\epsilon^2\bigr).
\end{align*}
Hence $\sup_{t\le2}\|e_t\|_H\le C\epsilon$ by Gronwall's inequality.
By \eqref{in:weak-product} with $r=3/2$ and heat smoothing,
\begin{align*}
 \|e_t\|_{H^{1/4}}
 \le C\epsilon\left(t^{-1/8}+\int_0^t(t-u)^{-7/8}\,\mathrm du\right),
 \qquad 0<t\le2 .
\end{align*}
If $\sup_{\tau\le t\le2}\|e_t\|_{H^a}\le C_{a,\tau}\epsilon$
for some $0<a<s$, then \eqref{in:sobolev-product} and the mild equation give
\begin{align*}
 \|e_t\|_{H^{a+1/2}}
 \le C_{a,\tau}\epsilon\left((t-\tau)^{-1/4}
      +\int_\tau^t(t-u)^{-3/4}\,\mathrm du\right),\qquad \tau<t\le2 .
\end{align*}
Iterating on successively shorter intervals ending at $2$, with total
delay one, gives \eqref{co:local-smoothing} since $w-w_*=e+z$.
\end{proof}

\section{Center manifolds and stable foliations}

The following local form of \cite[Theorems~6.2.1 and~6.1.7]{Henry}
and \cite[Theorems~4.2--4.3]{ChowLinLu1991} is used in
Sections~\ref{sp:cubic-section} and~\ref{dt:section}.

\begin{theorem}[Center manifold and stable foliation]
\label{app:parabolic-center-manifold}
Let $X$ be a real Hilbert space and let
$L:D(L)\subset X\to X$ generate an analytic $C_0$-semigroup.
Choose $\rho>0$ so that $\rho I-L$ is invertible and sectorial,
and set
\begin{align*}
 X^\vartheta=D((\rho I-L)^\vartheta),
 \qquad 0\le\vartheta<1,
\end{align*}
equipped with its graph norm. Let $\mathcal U$ be an open
neighborhood of zero in $X^\vartheta$, and let
$N:\mathcal U\to X$ be $C^\infty$, with
$N(0)=DN(0)=0$. Consider the semilinear evolution equation
\begin{align}\label{app:semilinear-equation}
 \frac{\mathrm d u}{\mathrm dt}=Lu+N(u),\qquad u(0)=u_0\in\mathcal U,
\end{align}
and denote by $S(t)$ its local mild-solution semiflow on
$X^\vartheta$.

Assume, after complexification, that
\begin{align*}
 \sigma(L)=\sigma_c\cup\sigma_s,\qquad
 \sigma_c\subset \mathrm{i}\mathbb R,\qquad
 \sigma_s\subset\{\operatorname{Re}z\le-\eta\},
 \qquad \eta>0,
\end{align*}
where $\sigma_c$ consists of finitely many isolated eigenvalues
of finite algebraic multiplicity. Write $P_c$ for the
corresponding real spectral projection and $E_c=P_cX$.

For every fixed integer $r\ge2$, there are a neighborhood
$V\subset E_c$ of zero and a map
\begin{align*}
 h\in C^r\bigl(V,(I-P_c)X^\vartheta\bigr),
 \qquad h(0)=Dh(0)=0,
\end{align*}
such that
\begin{align*}
 \mathcal M^c_{\mathrm{loc}}
 =\{\xi+h(\xi):\xi\in V\}
\end{align*}
is locally invariant under the semiflow of
\eqref{app:semilinear-equation} and tangent to $E_c$ at zero.
In the coordinate $\xi=P_cu$, its reduced equation is
\begin{align*}
 \frac{\mathrm d \xi}{\mathrm dt}=L|_{E_c}\xi+P_cN(\xi+h(\xi)).
\end{align*}

There are also neighborhoods
$W\subset\mathcal U_0\subset\mathcal U$ of zero,
constants $C,\kappa>0$, and a $C^r$ local phase map
\begin{align*}
 \Pi:W\to\mathcal M^c_{\mathrm{loc}},
 \qquad
 \Pi|_{\mathcal M^c_{\mathrm{loc}}\cap W}=\mathrm{id},
 \qquad D\Pi(0)=P_c.
\end{align*}
Its level sets form a locally invariant $C^r$ stable foliation.
Moreover,
\begin{align}\label{app:exponential-tracking}
 \|S(t)u-S(t)\Pi u\|_{X^\vartheta}
 \le C\mathrm{e}^{-\kappa t}\|u-\Pi u\|_{X^\vartheta}
\end{align}
for $u\in W$ and every $t\ge0$ for which both trajectories
remain in $\mathcal U_0$. The phase map commutes with the
semiflow whenever both sides are defined locally.
After shrinking the neighborhoods, the graph, phase map,
and local foliation charts have bounded derivatives through
order $r$. The neighborhoods may depend on $r$.
\end{theorem}

In \cite[Theorems~4.2--4.3]{ChowLinLu1991} one takes $k=r+1$
and applies a smooth cutoff near zero to make the Lipschitz constant
of $N$ sufficiently small. If a compact group of linear isometries
on $X$ and $X^\vartheta$ commutes with $L$ and $N$, the cutoff can be
chosen invariant and both $h$ and $\Pi$ equivariant.

\begin{remark}[Frozen parameters]
\label{app:parameter-slices}
Suppose that $N(u,\mu)$ is jointly $C^\infty$ near
$(0,0)$ in $X^\vartheta\times\mathbb R^p$, with
\begin{align*}
 N(0,\mu)=0,\qquad D_uN(0,0)=0.
\end{align*}
Consider the extended system
\begin{align}\label{app:frozen-parameter-system}
 \frac{\mathrm d u}{\mathrm dt}=Lu+N(u,\mu),\qquad \frac{\mathrm d \mu}{\mathrm dt}=0.
\end{align}
Since $N(0,\mu)=0$, we have $D_\mu N(0,0)=0$.
Thus the extended linearization is $\operatorname{diag}(L,0)$
with center projection $\operatorname{diag}(P_c,I)$ and fractional
domain $X^\vartheta\times\mathbb R^p$.
Theorem~\ref{app:parabolic-center-manifold} gives a jointly $C^r$
graph $\{(\xi+h(\xi,\mu),\mu):(\xi,\mu)\in V\times V_\mu\}$.
For the extended system with a smooth cutoff, the constant orbit
$(0,\mu)$ satisfies the integral equation in \cite[(4.13)]{ChowLinLu1991},
so $h(0,\mu)=0$. If $(u_2,\mu_2)=\Pi(u_1,\mu_1)$, the two parameter
components remain constant under the cutoff flow. Exponential tracking
for this flow holds for all $t\ge0$ by \cite[proof of Theorem~4.3, (4.19)]{ChowLinLu1991}.
In particular,
\begin{align*}
 |\mu_1-\mu_2|\le C\mathrm{e}^{-\kappa t}
 \bigl(\|u_1-u_2\|_{X^\vartheta}+|\mu_1-\mu_2|\bigr)
 \longrightarrow0\qquad(t\to\infty).
\end{align*}
Hence $\Pi$ preserves each parameter slice. The radii, tracking
constants and $C^r$ bounds are uniform on a smaller product neighborhood.

Let $P_\mu$ be the continuation of $P_c$ for $L+D_uN(0,\mu)$.
Since $D_uN(0,\mu)\to0$ in $\mathscr L(X^\vartheta,X)$, the
resolvent identity on a fixed contour enclosing $\sigma_c$ gives
$P_\mu\to P_c$ in $\mathscr L(X^\vartheta)$.
Differentiating the invariance of the graph at $(0,\mu)$ within
the parameter slice shows that $(I+D_\xi h(0,\mu))E_c$ is invariant
under the linearized semigroup. On this finite-dimensional space
the restricted semigroup has a bounded generator, so the space is
invariant under the resolvent and hence under $P_\mu$. Moreover,
\begin{align*}
 P_\mu(I+D_\xi h(0,\mu))|_{E_c}\longrightarrow I|_{E_c}.
\end{align*}
Thus $P_\mu$ is injective on the tangent space for small $\mu$.
Since $\operatorname{rank}P_\mu=\dim E_c$, it follows that
$(I+D_\xi h(0,\mu))E_c=\operatorname{Ran}P_\mu$.
Applying the inverse function theorem to
$\xi\mapsto P_\mu(\xi+h(\xi,\mu))$ gives a graph over
$\operatorname{Ran}P_\mu$. It is a center manifold if the
corresponding spectrum lies on $\mathrm{i}\mathbb R$.
These uniform estimates precede the nonlinear normal-form transformation.
\end{remark}

\textbf{Use of generative artificial intelligence}.
OpenAI ChatGPT  was used to assist with proof auditing and manuscript preparation. The authors take full responsibility for the mathematical content.


\begin{thebibliography}{99}

\bibitem{AS06}
A.~A.~Agrachev and A.~V.~Sarychev,
\emph{Controllability of 2D Euler and Navier--Stokes equations by degenerate forcing},
Comm. Math. Phys. \textbf{265} (2006), 673--697,
\href{https://doi.org/10.1007/s00220-006-0002-8}{doi:10.1007/s00220-006-0002-8}.

\bibitem{Baxendale}
P.~H.~Baxendale,
\emph{Lyapunov exponents and shear-induced chaos for a Hopf bifurcation with additive noise},
Probab. Theory Relat. Fields \textbf{193} (2025), 375--425,
\href{https://doi.org/10.1007/s00440-024-01301-4}{doi:10.1007/s00440-024-01301-4}.

\bibitem{BBPS}
J.~Bedrossian, A.~Blumenthal and S.~Punshon-Smith,
\emph{Lagrangian chaos and scalar advection in stochastic fluid mechanics},
J. Eur. Math. Soc. \textbf{24} (2022), no.~6, 1893--1990,
\href{https://doi.org/10.4171/JEMS/1140}{doi:10.4171/JEMS/1140}.

\bibitem{BBPS22}
J.~Bedrossian, A.~Blumenthal and S.~Punshon-Smith,
\emph{The Batchelor spectrum of passive scalar turbulence in stochastic fluid mechanics at fixed Reynolds number},
Comm. Pure Appl. Math. \textbf{75} (2022), no.~6, 1237--1291,
\href{https://doi.org/10.1002/cpa.22022}{doi:10.1002/cpa.22022}.

\bibitem{BP}
J.~Bedrossian and S.~Punshon-Smith,
\emph{Chaos in stochastic 2d Galerkin--Navier--Stokes},
Comm. Math. Phys. \textbf{405} (2024), Article~107,
\href{https://doi.org/10.1007/s00220-024-04949-0}{doi:10.1007/s00220-024-04949-0}.

\bibitem{BB26}
A.~Blessing Neam\c{t}u and D.~Bl\"omker,
\emph{Convergence of the laws of finite-time Lyapunov exponents for stochastic
partial differential equations in truncated Wasserstein distances},
preprint, 2026,
\href{https://arxiv.org/abs/2612.07717}{arXiv:2612.07717}.

\bibitem{BN23}
D.~Bl\"omker and A.~Neam\c{t}u,
\emph{Bifurcation theory for SPDEs: finite-time Lyapunov exponents and amplitude equations},
SIAM J. Appl. Dyn. Syst. \textbf{22} (2023), no.~3, 2150--2179,
\href{https://doi.org/10.1137/23M1549638}{doi:10.1137/23M1549638}.

\bibitem{BM01}
G.~Boffetta and S.~Musacchio,
\emph{Predictability of the inverse energy cascade in 2D turbulence},
Phys. Fluids \textbf{13} (2001), no.~4, 1060--1062,
\href{https://doi.org/10.1063/1.1350877}{doi:10.1063/1.1350877}.

\bibitem{ChemnitzEngel}
D.~Chemnitz and M.~Engel,
\emph{Positive Lyapunov exponent in the Hopf normal form with additive noise},
Comm. Math. Phys. \textbf{402} (2023), 1807--1843,
\href{https://doi.org/10.1007/s00220-023-04764-z}{doi:10.1007/s00220-023-04764-z}.

\bibitem{CZ26}
D.~Chen and Y.~Zheng,
\emph{Lagrangian chaos for the 2D Navier--Stokes equations driven by mildly degenerate noise},
J. Math. Phys. \textbf{67} (2026), 102703,
\href{https://doi.org/10.1063/5.0346248}{doi:10.1063/5.0346248}.

\bibitem{ChowLinLu1991}
S.-N.~Chow, X.-B.~Lin and K.~Lu,
\emph{Smooth invariant foliations in infinite dimensional spaces},
J. Differential Equations \textbf{94} (1991), no.~2, 266--291,
\href{https://doi.org/10.1016/0022-0396(91)90093-O}{doi:10.1016/0022-0396(91)90093-O}.

\bibitem{CTB20}
D.~Clark, L.~Tarra and A.~Berera,
\emph{Chaos and information in two-dimensional turbulence},
Phys. Rev. Fluids \textbf{5} (2020), no.~6, 064608,
\href{https://doi.org/10.1103/PhysRevFluids.5.064608}{doi:10.1103/PhysRevFluids.5.064608}.

\bibitem{CR26}
W.~Cooperman and K.~Rowan,
\emph{Exponential scalar mixing for the 2D Navier--Stokes equations with degenerate stochastic forcing},
Invent. Math. \textbf{243} (2026), 863--959,
\href{https://doi.org/10.1007/s00222-025-01384-3}{doi:10.1007/s00222-025-01384-3}.

\bibitem{Echeverria}
P.~Echeverr\'ia,
\emph{A criterion for invariant measures of Markov processes},
Z. Wahrscheinlichkeitstheorie verw. Gebiete \textbf{61} (1982), 1--16,
\href{https://doi.org/10.1007/BF00537221}{doi:10.1007/BF00537221}.

\bibitem{ER85}
J.-P.~Eckmann and D.~Ruelle,
\emph{Ergodic theory of chaos and strange attractors},
Rev. Mod. Phys. \textbf{57} (1985), 617--656,
\href{https://doi.org/10.1103/RevModPhys.57.617}{doi:10.1103/RevModPhys.57.617}.

\bibitem{GHM18}
N.~E.~Glatt-Holtz, D.~P.~Herzog, and J.~C.~Mattingly,
\emph{Scaling and saturation in infinite-dimensional control problems
with applications to stochastic partial differential equations},
Ann. PDE \textbf{4} (2018), Article~16,
\href{https://doi.org/10.1007/s40818-018-0052-1}{doi:10.1007/s40818-018-0052-1}.

\bibitem{HM06}
M.~Hairer and J.~C.~Mattingly,
\emph{Ergodicity of the 2D Navier--Stokes equations with degenerate stochastic forcing},
Ann. of Math. (2) \textbf{164} (2006), 993--1032,
\href{https://doi.org/10.4007/annals.2006.164.993}{doi:10.4007/annals.2006.164.993}.

\bibitem{HM11}
M. Hairer and J. C. Mattingly,
\emph{A theory of hypoellipticity and unique ergodicity for semilinear
stochastic PDEs}, Electron. J. Probab. \textbf{16} (2011), 658--738.
\href{https://doi.org/10.1214/EJP.v16-875}{doi:10.1214/EJP.v16-875}.

\bibitem{HPRY24}
M.~Hairer, S.~Punshon-Smith, T.~Rosati and J.~Yi,
\emph{Lower bounds on the top Lyapunov exponent for linear PDEs driven by the 2D stochastic Navier--Stokes equations},
Duke Math. J., to appear, 2026,
\href{https://arxiv.org/abs/2411.10419}{arXiv:2411.10419}.

\bibitem{HS26}
M.~Hairer and D.~Stacy,
\emph{Asymptotics of Lyapunov exponents and phase transitions for fluids with degenerate forcing},
preprint, 2026,
\href{https://arxiv.org/abs/2607.05097}{arXiv:2607.05097}.

\bibitem{HaragusIooss}
M.~Haragus and G.~Iooss,
\emph{Local Bifurcations, Center Manifolds, and Normal Forms in Infinite-Dimensional Dynamical Systems},
Universitext,
Springer, London, 2011.

\bibitem{Henry}
D.~Henry,
\emph{Geometric Theory of Semilinear Parabolic Equations},
Lecture Notes in Mathematics, vol.~840, Springer, Berlin, 1981,
\href{https://doi.org/10.1007/BFb0089647}{doi:10.1007/BFb0089647}.

\bibitem{KP26}
K.~Kalgi and S.~Punshon-Smith,
\emph{Exact small-noise asymptotics of the top Lyapunov exponent for a stochastic Euler triad},
preprint, 2026,
\href{https://arxiv.org/abs/2612.22883}{arXiv:2612.22883}.

\bibitem{Kato}
T.~Kato, \emph{Perturbation Theory for Linear Operators},
Classics in Mathematics, Springer-Verlag, Berlin, 1995.
Reprint of the 1980 edition.

\bibitem{Kolmogorov04}
A.~N.~Kolmogorov,
\emph{Mathematical models of turbulent motion of an incompressible viscous fluid},
Russian Math. Surveys \textbf{59} (2004), no.~1, 3--9,
\href{https://doi.org/10.1070/RM2004v059n01ABEH000697}{doi:10.1070/RM2004v059n01ABEH000697}.

\bibitem{KS12}
S.~Kuksin and A.~Shirikyan,
\emph{Mathematics of Two-Dimensional Turbulence},
Cambridge Tracts in Mathematics, vol.~194,
Cambridge University Press, Cambridge, 2012.

\bibitem{LS82}
F.~Ledrappier and J.-M.~Strelcyn,
\emph{A proof of the estimation from below in Pesin's entropy formula},
Ergodic Theory Dynam. Systems \textbf{2} (1982), 203--219,
\href{https://doi.org/10.1017/S0143385700001528}{doi:10.1017/S0143385700001528}.

\bibitem{LY85}
F.~Ledrappier and L.-S.~Young,
\emph{The metric entropy of diffeomorphisms. Part I. Characterization
of measures satisfying Pesin's entropy formula},
Ann. of Math. (2) \textbf{122} (1985), no.~3, 509--539,
\href{https://doi.org/10.2307/1971328}{doi:10.2307/1971328}.

\bibitem{LeithKraichnan72}
C.~E.~Leith and R.~H.~Kraichnan,
\href{https://journals.ametsoc.org/view/journals/atsc/29/6/1520-0469_1972_029_1041_potf_2_0_co_2.xml}{\emph{Predictability of turbulent flows}},
J. Atmos. Sci. \textbf{29} (1972), no.~6, 1041--1058.

\bibitem{LiShu13}
Z.~Li and L.~Shu,
\emph{The metric entropy of random dynamical systems in a Hilbert space:
Characterization of invariant measures satisfying Pesin's entropy formula},
Discrete Contin. Dyn. Syst. \textbf{33} (2013), no.~9, 4123--4155,
\href{https://doi.org/10.3934/dcds.2013.33.4123}{doi:10.3934/dcds.2013.33.4123}.

\bibitem{LLL26}
Z.~Lian, R.~Liu and K.~Lu,
\emph{Unique ergodicity for the projective process of the 2D Navier--Stokes equation with nondegenerate noise},
Preprint, August 2026, \href{https://arxiv.org/abs/2608.18075}{arXiv:2608.18075}.

\bibitem{LLL}
Z.~Lian, R.~Liu and K.~Lu,
\emph{Invariant Measures and a Spectral Gap for the Projective
Navier--Stokes Process under Saturating Noise},
preprint.

\bibitem{PartI}
Z.~Lian, R.~Liu, K.~Lu and J.~Zhang,
\emph{Strange attractors in 2D stochastic Navier--Stokes equations.
Part I: SRB measure and entropy formula},
companion manuscript.

\bibitem{LY08}
K.~K.~Lin and L.-S.~Young,
\emph{Shear-induced chaos},
Nonlinearity \textbf{21} (2008), no.~5, 899--922,
\href{https://doi.org/10.1088/0951-7715/21/5/002}{doi:10.1088/0951-7715/21/5/002}.

\bibitem{LLLPE}
Q.~Lin, R.~Liu and K.~Lu,
\emph{Spectral gap for the stochastic primitive equations under degenerate Brownian forcing},
preprint, 2026, \href{https://arxiv.org/abs/2610.05814v1}{arXiv:2610.05814v1}.

\bibitem{Lorenz69}
E.~N.~Lorenz,
\emph{The predictability of a flow which possesses many scales of motion},
Tellus \textbf{21} (1969), no.~3, 289--307,
\href{https://doi.org/10.3402/tellusa.v21i3.10086}{doi:10.3402/tellusa.v21i3.10086}.

\bibitem{LWY}
K.~Lu, Q.~Wang and L.-S.~Young,
\emph{Strange attractors for periodically forced parabolic equations},
Mem. Amer. Math. Soc. \textbf{224} (2013), no.~1054, vi+85 pp.,
\href{https://doi.org/10.1090/S0065-9266-2012-00669-1}{doi:10.1090/S0065-9266-2012-00669-1}.

\bibitem{LuoZhao24}
C.~Luo and Y.~Zhao,
\emph{Characterization of SRB measures for random dynamical systems in a Banach space},
J. Differential Equations \textbf{413} (2024), 411--461,
\href{https://doi.org/10.1016/j.jde.2024.08.067}{doi:10.1016/j.jde.2024.08.067}.

\bibitem{NZZ24}
V.~Nersesyan, D.~Zhang and C.~Zhou,
\emph{On the chaotic behavior of the Lagrangian flow of the 2D Navier--Stokes system with bounded degenerate noise},
preprint, 2024,
\href{https://arxiv.org/abs/2406.17612}{arXiv:2406.17612}.

\bibitem{Nualart}
D.~Nualart,
\emph{The Malliavin Calculus and Related Topics},
second edition, Probability and Its Applications, Springer, Berlin, 2006,
\href{https://doi.org/10.1007/3-540-28329-3}{doi:10.1007/3-540-28329-3}.

\bibitem{Pesin77}
Ya.~B.~Pesin,
\emph{Characteristic Lyapunov exponents and smooth ergodic theory},
Russian Math. Surveys \textbf{32} (1977), no.~4, 55--114,
\href{https://doi.org/10.1070/RM1977v032n04ABEH001639}{doi:10.1070/RM1977v032n04ABEH001639}.

\bibitem{PR26}
S.~Punshon-Smith and T.~Rosati,
\emph{Unique ergodicity of projective cocycles over the 2D stochastic Navier--Stokes equations},
Preprint, September 2026, \href{https://arxiv.org/abs/2609.01697}{arXiv:2609.01697}.

\bibitem{Ruelle78}
D.~Ruelle,
\emph{What are the measures describing turbulence?},
Prog. Theor. Phys. Suppl. \textbf{64} (1978), 339--345,
\href{https://doi.org/10.1143/PTPS.64.339}{doi:10.1143/PTPS.64.339}.

\bibitem{Ruelle79}
D.~Ruelle,
\emph{Sensitive dependence on initial condition and turbulent behavior of dynamical systems},
Ann. New York Acad. Sci. \textbf{316} (1979), no.~1, 408--416,
\href{https://doi.org/10.1111/j.1749-6632.1979.tb29485.x}{doi:10.1111/j.1749-6632.1979.tb29485.x}.

\bibitem{Ruelle82}
D.~Ruelle,
\emph{Characteristic exponents and invariant manifolds in Hilbert space},
Ann. of Math. (2) \textbf{115} (1982), no.~2, 243--290,
\href{https://doi.org/10.2307/1971392}{doi:10.2307/1971392}.

\bibitem{Ruelle84}
D.~Ruelle,
\emph{Characteristic exponents for a viscous fluid subjected to time dependent forces},
Comm. Math. Phys. \textbf{93} (1984), 285--300.

\bibitem{RT71}
D.~Ruelle and F.~Takens,
\emph{On the nature of turbulence},
Comm. Math. Phys. \textbf{20} (1971), 167--192,
\href{https://doi.org/10.1007/BF01646553}{doi:10.1007/BF01646553}.

\bibitem{Sinai89}
Ya.~G.~Sinai,
\emph{Kolmogorov's work on ergodic theory},
Ann. Probab. \textbf{17} (1989), no.~3, 833--839.

\bibitem{YoungICM}
L.-S.~Young,
\emph{Dynamical systems evolving},
in \emph{Proceedings of the International Congress of Mathematicians---Rio de Janeiro 2018},
Vol.~I, World Scientific, 2019, 1017--1048.

\end{thebibliography}
\end{document}